\documentclass[11pt]{article}
\usepackage{amsmath,amssymb,amsthm,mathtools,mathrsfs}
\usepackage{bm}
\usepackage[margin=1.05in]{geometry}
\usepackage{graphicx}
\usepackage[hidelinks]{hyperref}
\hypersetup{bookmarksdepth=3}
\hypersetup{pdftitle={Hydrodynamic Large Deviations for the Airy Lines and the Zero Dispersion Limit of the Kadomtsev--Petviashvili Equation},
  pdfauthor={Jeremy Quastel and C. Alexander Rodriguez}}
\usepackage{needspace}
\usepackage{placeins}
\usepackage{booktabs,longtable,enumitem,array}
\newtheorem{theorem}{Theorem}[section]
\newtheorem{definition}[theorem]{Definition}
\newtheorem{lemma}[theorem]{Lemma}
\newtheorem{proposition}[theorem]{Proposition}
\newtheorem{corollary}[theorem]{Corollary}

\theoremstyle{remark}
\newtheorem{remark}[theorem]{Remark}
\theoremstyle{plain}
\title{Hydrodynamic Large Deviations for the Airy Lines and the Zero Dispersion Limit of the Kadomtsev--Petviashvili Equation}
\author{Jeremy Quastel \and C. Alexander Rodriguez}
\date{December 15, 2026}

\newcommand{\E}{\mathbb E}
\providecommand{\R}{\mathbb R}
\newcommand{\Ai}{\operatorname{Ai}}
\providecommand{\diff}{\mathop{}\!\mathrm{d}}

\providecommand{\Jspec}{J_{\mathrm{spec}}}
\providecommand{\Bulk}{\mathcal B}
\providecommand{\lE}{\mathscr E}
\providecommand{\fp}{\mathfrak p}
\providecommand{\Sexp}{\mathscr S_{\exp}}
\providecommand{\Mp}{\mathscr M_+}
\providecommand{\Aib}{\bar{\mathcal A}}
\providecommand{\Ent}{\operatorname{Ent}}

\newcommand{\sH}{\mathsf H}
\newcommand{\Ltwo}{L^2(\diff y\,\diff m)}
\newcommand{\PP}{\mathbb P}
\renewcommand{\Ent}{\operatorname{Ent}}
\newcommand{\cJ}{\mathcal J}
\newcommand{\cL}{\mathcal L}
\newcommand{\cT}{\mathcal T}
\newcommand{\cD}{\mathcal D}
\newcommand{\cP}{\mathcal P}
\newcommand{\lEG}{\lE_G}
\newcommand{\lEB}{\lE_B}
\newcommand{\rmV}{{\rm V}}
\newcommand{\fm}{\mathfrak m}
\newcommand{\mass}{\lvert\fm\rvert}

\newcommand{\QR}{QuastelRodriguezAiryPI}
\begin{document}
\maketitle
\begin{center}
\begin{minipage}{0.85\textwidth}
\centering\itshape
``You would not expect your latch-key to open your neighbour's door as well.''
\end{minipage}

\vspace{0.35em}
{\small --- Erwin Schr\"odinger, \emph{What Is Life?} (1944)}
\end{center}
\vspace{0.6em}
\vspace{0.6em}

\vspace{0.4em}

\begin{abstract}
We prove a large deviation principle for the occupation measure of the stationary Airy line ensemble, in the scaling in which the lines have a deterministic limiting density. The rate function is an explicit local action of the density and the current of the lines, a kinetic energy plus a cubic pressure. The proof treats the lines as a diffusion with small noise. When the lines are labelled by the mass above them, the driving Brownian motions are normalized increments of a Brownian sheet, and the main probabilistic step is a hydrodynamic limit for the lines when the sheet is shifted by a square-integrable control.

In our path integral formula (\href{https://arxiv.org/abs/2611.31500}{arXiv:2611.31500}), the solution of the Kadomtsev--Petviashvili~II equation with dispersion $\varepsilon$ is given by twice the second derivative in $r$ of the free energy of this occupation measure in a potential built from the initial data, and the large deviation principle gives the limit of this free energy as $\varepsilon\to0$. For smooth compactly supported initial data we obtain the weak limits of the solution and of its square, and the limit of the square exceeds the square of the limit by a nonnegative defect measure. For a parabolic shock we determine the region where the defect measure is positive. For the Korteweg--de Vries equation the same limits hold for all real $L^2(\R)$ initial data. For bounded compactly supported data we also obtain spectral formulas. We express the limits through the variational problem of Lax and Levermore when the data are nonpositive and through a modified spectral problem when the data take both signs, and for a positive bump the limit is expressed through the variational problem of Venakides.
\end{abstract}

\tableofcontents
\clearpage
\numberwithin{equation}{section}

\section{Introduction}\label{sec:intro}

We consider the Kadomtsev--Petviashvili~II equation with dispersion $\varepsilon>0$, in the time $t$, the transverse variable $x$ and the height $r$,
\begin{equation}\label{KP}
 \partial_t\phi-\frac12\phi\,\partial_r\phi+\frac{\varepsilon^2}{12}\partial_r^3\phi+\frac14\partial_x^2\partial_r^{-1}\phi=0,
 \qquad \phi(0,x,r)=V(x,r),
\end{equation}
where $\partial_r^{-1}h(r)=-\int_r^\infty h(u)\diff u$. When $V$ does not depend on $x$, \eqref{KP} is the Korteweg--de Vries equation. In the zero-dispersion limit of the Korteweg--de Vries equation the solution develops, after the first gradient catastrophe, oscillations of wavelength of order $\varepsilon$ and amplitude of order one, so it converges only weakly and the limit of its square is not the square of its limit. Lax and Levermore \cite{LaxLevermoreI,LaxLevermoreII,LaxLevermoreIII} described the weak limit through a variational problem for the scattering data of a semiclassical Schr\"odinger operator.

In this paper we study the zero-dispersion limit of \eqref{KP}, starting from a formula of \cite{QuastelRodriguezAiryPI} in which the initial data enter directly, as a potential for the Airy line ensemble. Let $\Aib_1(y)>\Aib_2(y)>\cdots$, $y\in\R$, be the stationary Airy line ensemble \cite{CH,PS02}. Its law is invariant under translations of $y$, and each curve is locally absolutely continuous with respect to Brownian motion with diffusion coefficient $2$. The equilibrium law of the configuration at any fixed $y$ is the Airy point process. For $t>0$ let
\begin{equation}\label{scaled}
 \Aib_i^\varepsilon(y)=\varepsilon^{2/3}t^{1/3}\Aib_i(\varepsilon^{-1/3}t^{-2/3}y),
 \qquad
 \rho_\varepsilon(\diff y,\diff z)=\varepsilon\sum_{i\ge1}\diff y\,\delta_{\Aib_i^\varepsilon(y)}(\diff z).
\end{equation}
The measure $\rho_\varepsilon$ is the occupation measure of the rescaled lines $\Aib_i^\varepsilon$, each line with mass $\varepsilon$. For a function $U$ on $\R^2$, which we call a potential, let
\begin{equation}\label{free-energy}
 F_\varepsilon(U)=-\varepsilon^2\log\E\exp\bigl\{-\varepsilon^{-2}\langle U,\rho_\varepsilon\rangle\bigr\},
 \qquad
 \langle U,\rho_\varepsilon\rangle=\varepsilon\sum_{i\ge1}\int_\R U\bigl(y,\Aib_i^\varepsilon(y)\bigr)\diff y.
\end{equation}
We call $F_\varepsilon(U)$ the free energy of $U$. For real $V\in C_c^\infty(\R^2)$, the function
\begin{equation}\label{formula}
 \phi_\varepsilon(t,x,r)=2\partial_r^2F_\varepsilon(V_{t,x,r}),
 \qquad
 V_{t,x,r}(y,z)=V\Bigl(y,r+\frac{(y-x)^2}{t}-z\Bigr),
\end{equation}
is smooth on $(0,\infty)\times\R^2$ and solves \eqref{KP}, and $\phi_\varepsilon(t)\to V$ in $C^\infty_{\rm loc}(\R^2)$ as $t\downarrow0$. For $\varepsilon=1$ this is \cite[Theorems~1.3 and 2.7]{QuastelRodriguezAiryPI}, and the general case follows by scaling: if $\phi$ solves \eqref{KP} with $\varepsilon=1$ and initial data $V(\varepsilon\,\cdot,\varepsilon\,\cdot)$, then $\phi(t/\varepsilon,x/\varepsilon,r/\varepsilon)$ solves \eqref{KP} with initial data $V$.

For fixed $\varepsilon>0$ this is the global $L^2$ solution and belongs to $C([0,T];H^m(\R^2))$ for every finite $T$ and integer $m\ge0$ \cite[proof of Theorem~5.1, Lemma~D.2 and Proposition~D.3]{QuastelRodriguezAiryPI}. It is also unique among distributional solutions with initial trace $V$ satisfying $|\phi(t,x,r)|\le M e^{-\delta r_+}$ on each such strip for some $M,\delta>0$ \cite[Theorem~3.16 and Remark~3.17]{QuastelRodriguezAiryPI}. Sobolev embedding gives decay at spatial infinity, uniformly on bounded time intervals.

For $t>0$ the improper integral $\int_\R\phi_\varepsilon(t,x,r)\diff r$ vanishes by \cite[Theorem~2.2]{MST}, applied after rescaling to smooth compactly supported data.

\begin{figure}[htb]
\centering
\includegraphics[width=0.97\linewidth]{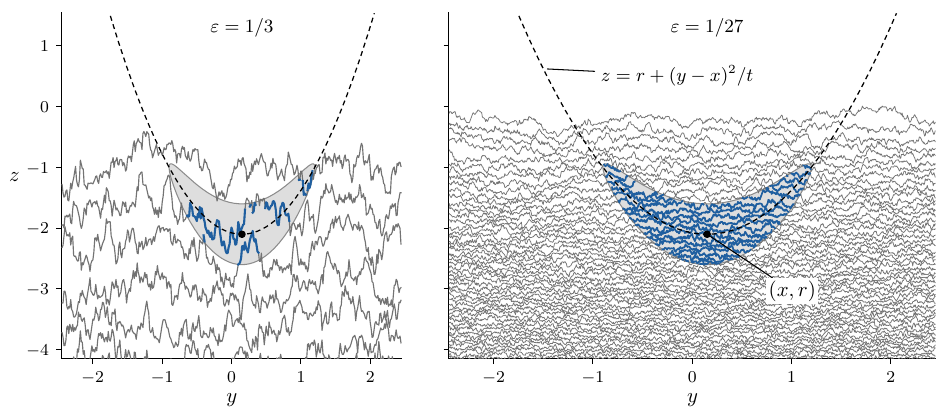}
\caption{Rescaled Airy lines at $t=1$ from a finite-size simulation. For illustration, take $V(y,s)=\mathbf 1_{\{((y-0.15)/1.05)^2+(s/0.5)^2<1\}}$. The shading shows the support of $V_{t,x,r}(y,z)=V(y,r+(y-x)^2/t-z)$ at $(x,r)=(0.15,-2.1)$.}
\label{fig:lines}
\end{figure}

In \eqref{formula} the initial data and the point $(x,r)$ enter only through the potential $V_{t,x,r}$, which is $V$ with its height measured downward from the parabola $z=r+(y-x)^2/t$ (Figure~\ref{fig:lines}); the law of $\rho_\varepsilon$ depends only on $t$ and $\varepsilon$. The zero-dispersion limit of $\phi_\varepsilon$ is therefore governed by the large deviations of $\rho_\varepsilon$ at speed $\varepsilon^{-2}$. Our main result is a large deviation principle for $\rho_\varepsilon$ (Theorem~\ref{thm:ldp}). Its rate function is an explicit action of a density of lines and of their current, and the limit of the free energy $F_\varepsilon(U)$ is the minimum, over densities and currents, of the action plus the integral of $U$ against the density (Theorem~\ref{thm:laplace}). Section~\ref{sec:intro-derivation} derives the action from the evolution of the lines in $y$, a diffusion with small noise.

From Theorem~\ref{thm:laplace} we obtain the zero-dispersion limit of \eqref{KP}. For smooth compactly supported $V$, the solution $\phi_\varepsilon$ and its square converge weakly, the limit of $\phi_\varepsilon^2$ exceeds the square of the limit of $\phi_\varepsilon$ by a nonnegative defect measure, and the defect measure appears as a forcing term in the equation satisfied by the limit of $\phi_\varepsilon$ (Theorem~\ref{thm:kp}). For the step $\mathbf 1_{\{r>-x^2\}}$ across a parabola, the defect measure is positive exactly between two explicit parabolas (Theorem~\ref{thm:shock}). For the Korteweg--de Vries equation the same limits hold for all bounded compactly supported initial data (Theorem~\ref{thm:kdv}). For this equation the limiting free energy is minus the value of a spectral variational problem when the data are nonpositive, the problem of Lax and Levermore in the case of a single well (Theorem~\ref{thm:ll}). When the data take both signs it is a limit of differences of such values (Theorem~\ref{thm:signed}), and for a positive bump the limit is expressed through the variational problem of Venakides \cite{Venakides1985}.

\subsection{Large deviations of the occupation measure}\label{sec:intro-ldp}

Fix $t>0$, and let $\Mp(\R^2)$ be the space of positive locally finite measures on $\R^2$ with the vague topology; the measures $\rho_\varepsilon$ have infinite mass.

 At each $y$, the empirical measure of the line heights and the occupation measure \eqref{scaled} are related by
\[
\begin{gathered}
\rho_\varepsilon(y,\diff z)=\varepsilon\sum_{i\ge1}\delta_{\Aib_i^\varepsilon(y)}(\diff z),\qquad
 \rho_\varepsilon(\diff y,\diff z)=\diff y\,\rho_\varepsilon(y,\diff z).
\end{gathered}
\]
 We also write $\rho_\varepsilon(y,z)\diff y\,\diff z$ for the occupation measure, with $\rho_\varepsilon(y,z)$ understood in the sense of distributions. As $\varepsilon\to0$ the lines $\Aib_i^\varepsilon$ fill the half-plane $z<0$ with the density
\begin{equation}\label{rhostar}
 \rho_*(z)=\frac{\sqrt{(-z)_+}}{\pi\sqrt t}
\end{equation}
in height.  It is the density $\sqrt{-x}/\pi$ of the Airy point process at large negative $x$, carried over by the scaling \eqref{scaled}. A deviation of the lines from $\rho_*$ is described by a density $\rho(y,z)\ge0$ and by a current $j(y,z)$, the flux of lines through the height $z$, which satisfy the conservation law
\begin{equation}\label{continuity}
 \partial_y\rho+\partial_zj=0
\end{equation}
in the sense of distributions. The action of $\rho$ and $j$ is
\begin{equation}\label{action}
 \Bulk(\rho,j)=\int_{\R^2}\Bigl\{\frac{j^2}{4\rho}+\frac{\pi^2}3(\rho-\rho_*)^2(\rho+2\rho_*)+\frac{z_+}t\,\rho\Bigr\}\diff y\,\diff z,
\end{equation}
where $j^2/(4\rho)$ is $0$ if $\rho=j=0$ and $+\infty$ if $\rho=0\ne j$. A pair of finite action is a pair $(\rho,j)$ of measurable functions on $\R^2$ with $\rho\ge0$ that satisfies \eqref{continuity} and $\Bulk(\rho,j)<\infty$. By Lemma~\ref{lem:pairs}(ii), the density of a pair of finite action determines its current, so that the action of such a pair is a function of the measure $\rho\,\diff y\,\diff z$.

\begin{theorem}\label{thm:ldp}
As $\varepsilon\to0$, the measures $\rho_\varepsilon$ satisfy a large deviation principle on $\Mp(\R^2)$ with speed $\varepsilon^{-2}$. The rate function is equal to $\Bulk(\rho,j)$ at the measure $\rho\,\diff y\,\diff z$ when $(\rho,j)$ is a pair of finite action, and to $+\infty$ at every other measure. It is convex, its sublevel sets are compact, and its only zero is the measure $\rho_*(z)\,\diff y\,\diff z$.
\end{theorem}

In particular $\rho_\varepsilon\to\rho_*(z)\,\diff y\,\diff z$ in probability. For a pair $(\rho,j)$ of finite action and any metric $d$ inducing the vague topology,
\[
 \lim_{\delta\downarrow0}\limsup_{\varepsilon\downarrow0}\varepsilon^2
 \log\PP\{d(\rho_\varepsilon,\rho\,\diff y\,\diff z)<\delta\}=-\Bulk(\rho,j),
\]
and the same holds with $\liminf$ in place of $\limsup$.

The action is local in $\rho$ and $j$. Its first term is the kinetic energy $\frac14\rho v^2$ of lines with the velocity $v=j/\rho$. Its other two terms are a pressure, which is nonnegative and vanishes only at $\rho=\rho_*$. Since $\pi^2\rho_*^2=(-z)_+/t$, the pressure is also
\begin{equation}\label{pressure}
 \frac{\pi^2}3(\rho-\rho_*)^2(\rho+2\rho_*)+\frac{z_+}t\,\rho
 =\frac{\pi^2}3\rho^3+\frac zt\,\rho+\frac2{3\pi}\Bigl(\Bigl(-\frac zt\Bigr)_+\Bigr)^{3/2}.
\end{equation}

The limit $\varepsilon\to0$ is a limit of large scales for the stationary lines $\Aib_i$. By \eqref{scaled}, replacing $\varepsilon$ by $\lambda\varepsilon$ multiplies lengths along $y$ by $\lambda^{1/3}$, heights by $\lambda^{2/3}$ and the mass of each line by $\lambda$, so that a density $\rho(y,z)$ and a current $j(y,z)$ of the lines become $\lambda^{1/3}\rho(\lambda^{-1/3}y,\lambda^{-2/3}z)$ and $\lambda^{2/3}j(\lambda^{-1/3}y,\lambda^{-2/3}z)$. This change leaves the density $\rho_*$ invariant and multiplies the action \eqref{action} by $\lambda^2$, in agreement with the speed $\varepsilon^{-2}$ of Theorem~\ref{thm:ldp}.

The applications to \eqref{KP} use Theorem~\ref{thm:ldp} only through the limit of the free energy \eqref{free-energy}. By Varadhan's lemma and a weighted bound on the exponential moments of $\rho_\varepsilon$ (Lemma~\ref{lem:weighted}), Theorem~\ref{thm:ldp} gives this limit for $U\in C_c(\R^2)$, and the same bound gives it for bounded potentials that vanish below a parabola (Theorem~\ref{thm:laplace-full}).

\begin{theorem}\label{thm:laplace}
Let $U$ be a bounded measurable function on $\R^2$ that vanishes outside a set $\{z\ge c_0y^2-C_0\}$, with $c_0>0$ and $C_0<\infty$. Then
\begin{equation}\label{F0}
 \lim_{\varepsilon\to0}F_\varepsilon(U)=F_0(U):=\min\Bigl\{\Bulk(\rho,j)+\int_{\R^2}U\rho\,\diff y\,\diff z\Bigr\},
\end{equation}
where the minimum is over the pairs of finite action, and it is attained at exactly one pair.
\end{theorem}

\subsection{The derivation of the action}\label{sec:intro-derivation}

We now explain where the action \eqref{action} comes from. We consider the rescaled Airy lines $\Aib_i^\varepsilon$ in equilibrium. At each fixed $y$ their configuration has the law of the Airy point process with its points multiplied by $\varepsilon^{2/3}t^{1/3}$, as in \eqref{scaled}. The equilibrium process is reversible in $y$. By the Airy diffusion equations of Osada and Tanemura \cite{OsadaTanemuraAiry}, in the normalization of Proposition~\ref{thm:diffusion},
\begin{equation}\label{sde}
 \diff\Aib_i^\varepsilon=b_\varepsilon\diff y+\sqrt{2\varepsilon}\diff B_i,\qquad
 b_\varepsilon=2\sH(\rho_\varepsilon-\rho_*)-2\sqrt{z_+/t},
\end{equation}
 with independent standard Brownian motions $B_i$. At the height $z$ of line $i$, $\sH$ is the principal value integral with kernel $1/(z-w)$. We first take the principal value at a finite lower cutoff and then send the cutoff to $-\infty$, as in \eqref{hilbert-improper}. Subtracting $\rho_*$ compensates for the infinitely many lines below $z$.

Applying It\^o's formula to \eqref{sde} gives a weak equation for the empirical measures $\rho_\varepsilon(y,\diff z)$, which we formally write as the Dean--Kawasaki equation
\begin{equation}\label{DK}
 \partial_y\rho_\varepsilon=-\partial_z(\rho_\varepsilon b_\varepsilon)+\varepsilon\,\partial_z^2\rho_\varepsilon+\sqrt2\,\varepsilon\,\partial_z\bigl(\sqrt{\rho_\varepsilon}\,\xi\bigr),
\end{equation}
where $\xi$ is a white noise in $(y,z)$. Remarkably, the Dean--Kawasaki equation admits only purely atomic measure-valued solutions. In the drift-free case, Konarovskyi, Lehmann and von Renesse \cite{KLRDeanKawasaki} proved this for finite mass, and Konarovskyi and M\"uller \cite{KMDeanKawasaki} extended it to tempered measures of infinite mass. The same conclusion holds for the Airy drift $b_\varepsilon$ in \eqref{DK}. Proposition~\ref{DKatoms} gives the precise statement for the symmetrized equation.

Instead of \eqref{DK}, we write an equation for the quantile function of the slice $\rho_\varepsilon(y,\diff z)$, $q_\varepsilon(y,m)=\inf\{z\in\R:\rho_\varepsilon(y,(z,\infty))\le m\}$ for $m>0$, which is equal to $\Aib^\varepsilon_i(y)$ for $(i-1)\varepsilon\le m<i\varepsilon$; we call $m$ the mass rank. In terms of $q_\varepsilon$, the equations \eqref{sde} become a single equation with additive noise,
\begin{equation}\label{sheet}
 \partial_yq_\varepsilon=b_\varepsilon(y,q_\varepsilon(y,m))+\sqrt2\,\varepsilon\,\tilde\xi,
\end{equation}
where $\tilde\xi(y,m)=\varepsilon^{-1/2}\diff B_i/\diff y$ for $(i-1)\varepsilon\le m<i\varepsilon$. In the language of fluid mechanics, \eqref{DK} is the Eulerian description of the Airy lines, by their density at each height, and \eqref{sheet} is the Lagrangian one, by the height of each mass rank.

The noise in \eqref{sheet} is additive. Formally, by Schilder's theorem, replacing the noise term by a drift $u$ costs $\frac14\iint u^2\diff m\,\diff y$ at speed $\varepsilon^{-2}$. For the quantile function $q$ of a pair $(\rho,j)$ of finite action, this suggests the following expression:
\begin{equation}\label{cost}
 \PP(q_\varepsilon\approx q)=\exp\Bigl\{-\frac1{4\varepsilon^2}\iint(\partial_yq-b)^2\diff m\,\diff y+o(\varepsilon^{-2})\Bigr\},
\end{equation}
where $b$ is the drift in \eqref{sde} with $\rho$ in place of $\rho_\varepsilon$, evaluated at $z=q(y,m)$. We call $\frac14\iint(\partial_yq-b)^2\diff m\,\diff y$ the cost of $q$.

We now show that the cost of $q$ is the action \eqref{action} of $\rho$ and of its current $j$:
\begin{equation}\label{symmetric}
 \frac14\iint(\partial_yq-b)^2\diff m\,\diff y
 =\iint\Bigl\{\frac{j^2}{4\rho}+\frac14\rho\,b^2\Bigr\}\diff z\,\diff y
 =\Bulk(\rho,j).
\end{equation}
For the first equality, the change of variables $z=q(y,m)$ sends $\diff m$ to $\rho\,\diff z$ and the velocity $\partial_yq$ to $v=j/\rho$, so that the cost of $q$ is $\frac14\iint\rho\,(v-b)^2\diff z\,\diff y$. To simplify this integral, we reverse $y$. The function $q(-y,m)$ has the density $\rho(-y,z)$ and the velocity $-v(-y,z)$, so its cost is $\frac14\iint\rho\,(v+b)^2\diff z\,\diff y$. On a strip it is the cost \emph{including the initial configuration} that is invariant under reversal. Let $I$ be the one-time rate function and $\nu_y$ the slice at $y$. Subtracting \eqref{backward} from \eqref{forward} gives
\[
 \tfrac14\int_{y_1}^{y_2}\!\!\int_\R\rho\bigl((v-b)^2-(v+b)^2\bigr)\diff z\,\diff y=I(\nu_{y_2})-I(\nu_{y_1}).
\]
On the whole plane, finiteness of the action and \eqref{halfplane-ineq} give $I(\nu_y)\to0$ at both ends, so the two dynamical costs are equal. Each of them is therefore equal to their average, in which the cross terms $\mp\frac12\rho\,v\,b$ cancel. For the second equality, the first term in braces is the kinetic energy in \eqref{action}, and the integral in $z$ of the second is the integral of the pressure (Proposition~\ref{prop:pressure}), which follows from the Cotlar identity $(\sH\bar{\rho})^2-\pi^2\bar{\rho}^2=2\sH(\bar{\rho}\,\sH\bar{\rho})$ for $\bar{\rho}=\rho-\rho_*$.

To make the derivation rigorous, we replace Schilder's theorem by a law of large numbers for the equation \eqref{sheet} with an added drift (Theorem~\ref{thm:hydro}), as in the approach of Donsker and Varadhan \cite{DonskerVaradhan1989} and of Kipnis, Olla and Varadhan \cite{KipnisOllaVaradhan1989}. The law of large numbers is needed because the drift $b_\varepsilon$ is a singular function of the positions of all the Airy lines. We first prove the large deviation principle on a strip $y_1\le y\le y_2$ (Theorem~\ref{thm:traj}), using the large deviation principle for the Airy lines at $y=y_1$, which we deduce from Zhong's results \cite{ZhongAiryCounts,ZhongAiryLDP}. Letting the strip grow gives Theorem~\ref{thm:ldp}.

The action \eqref{action} is the analogue at the edge of the bulk term in the rate function for Dyson Brownian motion. In our time normalization this term is
\[
 \iint\Bigl\{\frac{j^2}{4\rho}+\frac{\pi^2}3\rho^3\Bigr\}\diff z\,\diff y.
\]
The full rate function also contains the difference of the logarithmic energies at the two endpoints. Matytsin \cite{Matytsin1994} proposed the variational problem with fixed endpoints for spherical integrals. Guionnet and Zeitouni \cite{GuionnetZeitouni2002,GuionnetZeitouni2004} proved the large deviation principle (see also \cite{BianeCapitaineGuionnet2003,GuionnetHuang2023}). The Airy lines arise in the limit at the edge of Dyson's Brownian motion. There are infinitely many of them, the density $\rho_*$ has infinite mass, and the drift in \eqref{sde} and the pressure of \eqref{action} are both defined by the subtraction of $\rho_*$. For finitely many of the upper Airy lines, large deviation questions were studied through sharp tail and path-density estimates in \cite{DauvergneWiener2024,GangulyHegde2022}; Theorem~\ref{thm:ldp} concerns all the Airy lines together.

\subsection{The zero-dispersion limit of KP}\label{sec:intro-kp}

Let $V\in C_c^\infty(\R^2)$ be real. The potential $V_{t,x,r}$ is continuous with compact support, so by Theorem~\ref{thm:laplace} the free energy $F_\varepsilon(V_{t,x,r})$ converges to $F_0(V_{t,x,r})$. We write $F_\varepsilon(t,x,r)$ and $F_0(t,x,r)$ for these two functions of $(t,x,r)$.

\begin{theorem}\label{thm:kp}
Let $V\in C_c^\infty(\R^2)$ be real, let $\phi_\varepsilon$ be the solution \eqref{formula} of \eqref{KP}, and let $F_0(t,x,r)=F_0(V_{t,x,r})$ be the minimum \eqref{F0} for the potential $V_{t,x,r}$. Then, on $(0,\infty)\times\R^2$,
\begin{equation}\label{limits}
 \phi_\varepsilon\rightharpoonup\bar\phi:=2\partial_r^2F_0\ \text{ weakly in }L^2_{\rm loc},\qquad
 \phi_\varepsilon^2\diff t\,\diff x\,\diff r\to\overline{\phi^2}:=8\partial_r\partial_tF_0+2\partial_x^2F_0\ \text{ vaguely}.
\end{equation}
The distribution $\overline{\phi^2}$ is a nonnegative measure with a density in $L^{3/2}_{\rm loc}$, and so is the defect measure
\begin{equation}\label{defect}
 \mathfrak D:=\overline{\phi^2}-\bar\phi^2\diff t\,\diff x\,\diff r.
\end{equation}
For almost every $(t,x)$, the function $\bar\phi(t,x,\cdot)$ vanishes for large $r$, and with $\partial_r^{-1}$ as in \eqref{KP}, $\partial_r^{-1}\bar\phi=2\partial_rF_0$ on that slice. We have
\begin{equation}\label{limit-equation}
 \partial_t\bar\phi-\frac14\partial_r(\bar\phi^2)+\frac14\partial_x^2\partial_r^{-1}\bar\phi=\frac14\partial_r\mathfrak D
\end{equation}
in the sense of distributions. If $\mathfrak D$ vanishes on an open set $O$, then $\phi_\varepsilon\to\bar\phi$ in $L^2_{\rm loc}(O)$. Moreover, $\bar\phi(t)=2\partial_r^2F_0(t,\cdot,\cdot)$ converges to $V$ in $\mathcal D'(\R^2)$ as $t\downarrow0$.
\end{theorem}

\begin{proposition}[Before breaking]\label{prebreak}
For the data of Theorem~\ref{thm:kp}, the dispersionless equation admits a unique local mild solution in $C([0,T];H^3(\R^2))$. On every such interval the solution $v$ satisfies
\[
 \sup_{0\le t\le T}\|\phi_\varepsilon(t)-v(t)\|_{L^2(\R^2)}\le C_{v,T}\varepsilon^2.
\]
In particular $\bar\phi=v$ and $\mathfrak D=0$ on $(0,T)\times\R^2$.
\end{proposition}
The proof is at the end of Appendix~\ref{C:app:kp}. Manakov and Santini \cite[Section~3]{ManakovSantini} studied the formation of singularities in the dispersionless KP equation for small, localized initial data.

The limits \eqref{limits} come from an exact identity. The equation in \eqref{KP} for $\phi_\varepsilon=2\partial_r^2F_\varepsilon$, integrated once in $r$, is
\begin{equation}\label{square}
 \phi_\varepsilon^2=8\partial_r\partial_tF_\varepsilon+2\partial_x^2F_\varepsilon+\frac{2\varepsilon^2}3\partial_r^4F_\varepsilon
\end{equation}
(Lemma~\ref{C:lem:square}). The right side of \eqref{square} is linear in $F_\varepsilon$, and $F_\varepsilon\to F_0$ locally uniformly on $(0,\infty)\times\R^2$ (Lemma~\ref{C:lem:uniform}), so its last term tends to zero and its first two terms tend to $\overline{\phi^2}$ in the sense of distributions. Since $\phi_\varepsilon^2\ge0$, the limit $\overline{\phi^2}$ is a nonnegative measure, $\phi_\varepsilon$ is bounded in $L^2_{\rm loc}$, and its weak limit is $2\partial_r^2F_0$. Weak lower semicontinuity gives $\mathfrak D\ge0$. Finally,
\[
 \partial_t\bar\phi+\tfrac14\partial_x^2\partial_r^{-1}\bar\phi
 =\tfrac14\partial_r\bigl(8\partial_r\partial_tF_0+2\partial_x^2F_0\bigr)
 =\tfrac14\partial_r\bigl(\bar\phi^2+\mathfrak D\bigr),
\]
which is \eqref{limit-equation}.

The defect measure $\mathfrak D$ is the vague limit of $(\phi_\varepsilon-\bar\phi)^2\diff t\,\diff x\,\diff r$, and on an open set where it vanishes \eqref{limit-equation} is the dispersionless equation, \eqref{KP} with $\varepsilon=0$. For bounded data that are not smooth we prove such limits in two cases, the parabolic shock and the Korteweg--de Vries equation, by separate arguments (Sections~\ref{sec:intro-shock} and~\ref{sec:intro-kdv}).

Whitham modulation theory \cite{Whitham1974} predicts that, after the onset of oscillations, solutions with small dispersion are locally described by rapidly oscillating waves whose parameters vary on macroscopic scales. Ablowitz, Biondini and Wang \cite[(3.6)--(3.7)]{ABW} derived the Whitham equations for periodic waves of KP and showed that for parabolic fronts they reduce to the Whitham equations for cylindrical KdV. For \eqref{KP}, dispersive shocks were studied through modulation equations in \cite{AblowitzDemirciMa}, and oscillations at small dispersion were studied numerically in \cite{KleinRoidot2013,KleinSparberMarkowich2007}. Theorem~\ref{thm:kp} does not determine the waveform, the wavelength or the phase of the oscillations, which lie beyond the leading order of Theorem~\ref{thm:ldp}.

\subsection{A parabolic shock}\label{sec:intro-shock}

The step $\mathbf 1_{\{r>-x^2\}}$ across a parabola is a two-dimensional initial condition for which the limits can be computed. Its solution depends on $(x,r)$ through a single variable, in which it solves a cylindrical Korteweg--de Vries equation, and for this equation the Whitham theory can be worked out.

The step does not decay, and we define its solution through a Galilean transformation. Let $\phi_\varepsilon^-=2\partial_r^2F_\varepsilon(V_{t,x,r})$ for $V=-\mathbf 1_{\{r<-x^2\}}$; for these bounded data the formula \eqref{formula} gives a solution of \eqref{KP} by \cite[Theorem~3.1(ii)]{QuastelRodriguezAiryPI}. Let
\[
 \phi_\varepsilon(t,x,r)=1+\phi_\varepsilon^-(t,x,r+t/2).
\]
Then $\phi_\varepsilon$ solves the equation in \eqref{KP} with $\partial_r^{-1}(\phi_\varepsilon-1)$ in its last term, and $\phi_\varepsilon(t)\to\mathbf 1_{\{r>-x^2\}}$ in $\mathcal D'(\R^2)$ as $t\downarrow0$. Since the law of the lines is invariant under translations of $y$,
\[
 \phi_\varepsilon(t,x,r)=1+w_\varepsilon(t,\zeta),\qquad\zeta=r+\frac t2+\frac{x^2}{1+t},
\]
where, as we show in Appendix~\ref{B:ss:reduction}, $w_\varepsilon$ solves the cylindrical Korteweg--de Vries equation
\begin{equation}\label{cyl}
 \partial_tw-\frac12w\,\partial_\zeta w+\frac{\varepsilon^2}{12}\partial_\zeta^3w+\frac{w}{2(1+t)}=0,\qquad w(0,\zeta)=-\mathbf 1_{\{\zeta<0\}}.
\end{equation}

\begin{theorem}\label{thm:shock}
Let $\phi_\varepsilon$ be the solution defined above by the Galilean transformation, with initial data $\mathbf 1_{\{r>-x^2\}}$ and $\partial_r^{-1}(\phi_\varepsilon-1)$ in the transverse term of \eqref{KP}, and let
\begin{equation}\label{edges}
 L(t)=\sqrt{1+t}-(1+t),\qquad
 R(t)=\frac{\sqrt{1+4t/3}-1}{2}.
\end{equation}
On $(0,\infty)\times\R^2$, $\phi_\varepsilon\rightharpoonup\bar\phi$ weakly in $L^2_{\rm loc}$ and $\phi_\varepsilon^2\diff t\,\diff x\,\diff r\to\bar\phi^2\diff t\,\diff x\,\diff r+\mathfrak D$ vaguely, where $\mathfrak D$ is a measure with a continuous density, which is positive if $L(t)<\zeta<R(t)$ and zero otherwise. Moreover, $\bar\phi=1-(1+t)^{-1/2}$ if $\zeta\le L(t)$, $\bar\phi=1$ if $\zeta\ge R(t)$, and $\phi_\varepsilon\to\bar\phi$ in $L^2_{\rm loc}$ on the open sets $\{\zeta<L(t)\}$ and $\{\zeta>R(t)\}$.
\end{theorem}

\begin{figure}[htb]
\centering
\includegraphics[width=0.92\linewidth]{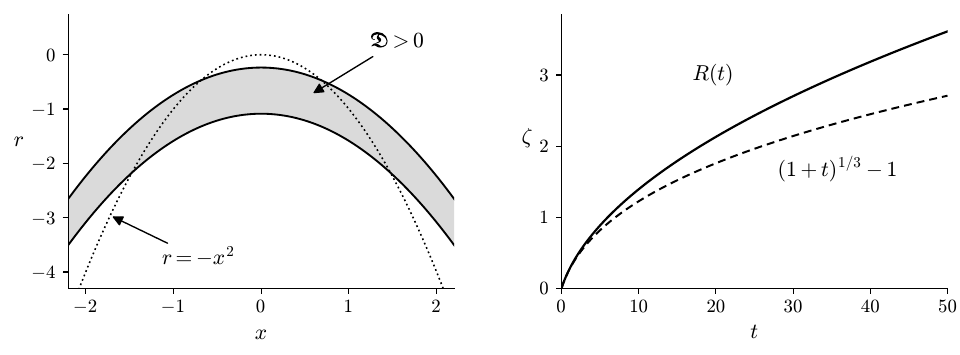}
\caption{Left: the region $L(t)<\zeta<R(t)$ of Theorem~\ref{thm:shock} at $t=1$ (shaded), and the initial step. Right: $R(t)$ (solid) compared up to $t=50$ with $\zeta_0(t)=(1+t)^{1/3}-1$ (dashed) of \cite{AblowitzColeRumanov}.}
\label{fig:shock}
\end{figure}

At time $t$ the density of the defect measure is therefore positive between the parabolas $r=L(t)-t/2-x^2/(1+t)$ and $r=R(t)-t/2-x^2/(1+t)$ (Figure~\ref{fig:shock}). The proof, in Appendix~\ref{B:app:shock}, computes $F_0$ for the potential of the downward step $V=-\mathbf1_{\{r<-x^2\}}$ by constructing the minimizing density and current of \eqref{F0}. In the region $L(t)<\zeta<R(t)$ the calculation gives
\[
 \bar\phi=1-\langle\mathcal U\rangle,\qquad
 \frac{\diff\mathfrak D}{\diff t\,\diff x\,\diff r}
 =\langle\mathcal U^2\rangle-\langle\mathcal U\rangle^2,
\]
where the brackets denote averages over one period of the Korteweg--de Vries travelling wave $\mathcal U$ in \eqref{B:sh:wave}. Its three parameters satisfy the Whitham equations of \eqref{cyl} (Appendix~\ref{B:ss:whitham}). The derivation of the two limits does not use modulation theory.

Ablowitz, Cole and Rumanov \cite[Appendix~D, (D.10)]{AblowitzColeRumanov} obtain the same left edge. Their right edge \cite[(D.7)--(D.8)]{AblowitzColeRumanov} lies strictly inside the region of positive defect for every $t>0$ (Figure~\ref{fig:shock}). The derivation in the arXiv version, between (D.7) and (D.8), misses a term that survives in the limit from the oscillatory region. We compute it in Appendix~\ref{B:ss:whitham}.

\subsection{The Korteweg--de Vries equation and the Lax--Levermore problem}\label{sec:intro-kdv}

When the initial potential is independent of the lateral variable $x$, we write it as $V(r)$. Then \eqref{KP} reduces to the Korteweg--de Vries equation
\begin{equation}\label{kdv}
 \partial_t\phi-\frac12\phi\,\partial_r\phi+\frac{\varepsilon^2}{12}\partial_r^3\phi=0,\qquad\phi(0,r)=V(r).
\end{equation}
After the shift $y\mapsto y+x$, which does not change the law of $\rho_\varepsilon$, the potential $V_{t,x,r}$ becomes $V_{t,r}(y,z)=V(r+y^2/t-z)$. For $V$ bounded and measurable with compact support, $V_{t,r}$ vanishes below a parabola, so Theorem~\ref{thm:laplace} applies to it, and we write $F_\varepsilon(t,r;V)=F_\varepsilon(V_{t,r})$ and $F_0(t,r;V)=F_0(V_{t,r})$. For such $V$, the solution $\phi_\varepsilon$ of \eqref{kdv} in $L^2(\R)$ \cite{KillipVisanKdV} satisfies $\phi_\varepsilon(t)=2\partial_r^2F_\varepsilon(t,\cdot\,;V)$ in the sense of distributions for $t>0$.

\begin{theorem}\label{thm:kdv}
Let $V\in L^\infty(\R)$ be real with compact support, and let $\phi_\varepsilon$ be the solution of \eqref{kdv} in $L^2(\R)$. Let $\bar\phi(t)=2\partial_r^2F_0(t,\cdot\,;V)$ for $t>0$, and $\bar\phi(0)=V$. Then the following hold as $\varepsilon\to0$.
\begin{enumerate}[label=\textup{(\roman*)}]
\item For every $t\ge0$, $\phi_\varepsilon(t)\rightharpoonup\bar\phi(t)$ weakly in $L^2(\R)$, uniformly for $t$ in bounded intervals against each fixed function of $L^2(\R)$.
\item On $(0,\infty)\times\R$, $\phi_\varepsilon^2\diff t\,\diff r\to8\partial_r\partial_tF_0(\cdot,\cdot\,;V)$ vaguely. The limit is a nonnegative measure, and so is the defect measure $8\partial_r\partial_tF_0(\cdot,\cdot\,;V)-\bar\phi^2\diff t\,\diff r$. Both have bounded densities.
\item For every $t\ge0$, $\operatorname*{ess\,inf}V\le\bar\phi(t,r)\le\operatorname*{ess\,sup}V$ for almost every $r$.
\end{enumerate}

For every real $V\in L^2(\R)$ the weak convergence in \textup{(i)} and the vague convergence of the squares in \textup{(ii)} hold with
\[
 \bar\phi=V+2\partial_r^2 H_0,\qquad \overline{\phi^2}=8\partial_r\partial_t H_0,
\]
where $H_0$ is defined as follows. For smooth compactly supported $V$, set $H_0(0,r;V)=0$ and
\[
 H_0(t,r;V)=F_0(t,r;V)-\tfrac12\partial_r^{-2}V(r),\qquad t>0,
\]
with $\partial_r^{-2}V(r)=\int_r^\infty(u-r)V(u)\diff u$. The map $V\mapsto H_0(\cdot,\cdot\,;V)$ extends continuously from the $L^2(\R)$ norm on the data to the uniform norm on $[0,T]\times\R$ for every $T>0$. The defect is nonnegative. For $V\in L^2\cap L^\infty$ the bounded density and range conclusions hold as well.
\end{theorem}

In Theorem~\ref{thm:kdv} the data may take both signs and may have any number of wells and bumps. Lax and Levermore \cite{LaxLevermoreI,LaxLevermoreII,LaxLevermoreIII} obtained the weak limit for reflectionless initial data approximating a smooth, decaying negative well in $L^2$. They also formulated the variational problem for potentials with two minima \cite[Section~8]{LaxLevermoreIII}. For the constraints in the case of several wells and numerical investigations of multiphase weak limits, see McLaughlin and Strain \cite[Sections~2.1 and~2.4]{McLaughlinStrain1994}. Venakides \cite{Venakides1985} treated decaying positive bumps, for which the semiclassical reflection coefficient is nontrivial, and derived a spectral formula for the weak limit subject to two unproved inputs, Claim~1.1 and Assumption~1.2 of that paper (see Remark~\ref{A:rem:venakides}). For a positive bump, Deift, Venakides and Zhou \cite{DeiftVenakidesZhou1997} applied steepest descent to a Riemann--Hilbert problem with WKB scattering data and obtained finer asymptotics, including the phase shifts of the oscillations. We now relate $F_0(t,r;V)$ to these spectral variational problems.

\paragraph{Nonpositive data.}
Following Lax and Levermore \cite{LaxLevermoreI}, we approximate $V$ by initial profiles of KdV multisolitons. We recall the multisoliton formula and explain how to choose its parameters for bounded, compactly supported measurable $V\le0$. For distinct $k_1,\dots,k_n>0$ and real $\theta^0_1,\dots,\theta^0_n$, let
\begin{equation}\label{tau}
 \tau(t,r)=\det(I+\mathsf C),\qquad
 \mathsf C_{il}=\frac{2\sqrt{k_ik_l}}{k_i+k_l}\,e^{(\theta_i+\theta_l)/\varepsilon},\qquad
 \theta_i=\theta^0_i-rk_i+\frac t3k_i^3.
\end{equation}
Then $-2\varepsilon^2\partial_r^2\log\tau$ is the $n$-soliton solution of the equation in \eqref{kdv} \cite{HirotaDirect}, and for its initial profile the free energy $F_\varepsilon(t,r;\cdot)$ is $-\varepsilon^2\log\tau(t,r)$ (Lemma~\ref{A:lem:soliton}).

\paragraph{Semiclassical states and phases.}
To choose the spectral parameters $k_i$ and phase constants $\theta_i^0$, one uses the semiclassical states of the Schr\"odinger operator. The Schr\"odinger operator $-\varepsilon^2\partial_s^2+V(s)$ in the KdV scattering problem has classical Hamiltonian $H(s,\xi)=\xi^2+V(s)$, where $s$ and $\xi$ are the position and momentum of a particle. In the variables $(E,s)$, with $E=H(s,\xi)$, the phase-space measure $\diff\xi\,\diff s/(2\pi)$ becomes $\sigma_V^E(\diff s)\,\diff E$, where
\begin{equation}\label{sigma-energy}
 \sigma_V^E(\diff s)=\frac{\diff s}{2\pi\sqrt{E-V(s)}}\quad\text{on }\{s:V(s)<E\},
 \qquad \sigma_V^E=0\quad\text{on }\{s:V(s)\ge E\}.
\end{equation}
Indeed, each energy $E>V(s)$ has two momenta $\xi=\pm\sqrt{E-V(s)}$. Thus $\sigma_V^E(I)$ is the number of states per unit energy with position in $I$. For negative energies write $E=-k^2$, $k>0$. Since $\lvert\diff E\rvert=2k\,\diff k$, the same measure in the variables $(k,s)$ is
\begin{equation}\label{sigma}
 \sigma_V(\diff k,\diff s)=2k\,\sigma_V^{-k^2}(\diff s)\,\diff k
 =\frac k\pi\,\frac{\mathbf 1\{-V(s)>k^2\}}{\sqrt{-V(s)-k^2}}\diff k\,\diff s,
\end{equation}
with density zero where $-V(s)\le k^2$. Write $\bar\sigma_V$ for its $k$-marginal.

\begin{proposition}[Semiclassical Weyl law]\label{prop:semiclassical-weyl}
Let $V$ be bounded and measurable with compact support, and let $N_\varepsilon(-k^2)$ count the eigenvalues of $-\varepsilon^2\partial_s^2+V$ strictly below $-k^2$, with multiplicity. For every $k>0$,
\[
 \lim_{\varepsilon\downarrow0}\varepsilon N_\varepsilon(-k^2)
 =\bar\sigma_V((k,\infty))
 =\frac1\pi\int_{\R}\sqrt{(-k^2-V(s))_+}\,\diff s.
\]
\end{proposition}
\begin{proof}
Imposing Dirichlet conditions at the endpoints of a bounded interval containing the support of $V$ in its interior changes the count by at most two. The exterior half-lines contribute no negative eigenvalues. By the min--max principle, the interval count equals the number of positive eigenvalues $\lambda<\varepsilon^{-2}$ of the Dirichlet problem $-u''=\lambda(-k^2-V)u$. If $-k^2-V\le0$ almost everywhere, this count is zero. Otherwise the asymptotic formula of Atkinson and Mingarelli \cite[Theorem~2.3]{AtkinsonMingarelli1987} gives the integral in the display. Integrating \eqref{sigma} over spectral parameters $k'>k$ gives the same integral.
\end{proof}

For $V\le0$ with $\|V\|_2>0$, let $|\sigma_V|=\pi^{-1}\int_\R\sqrt{-V(s)}\diff s$. Take independent points $(k_i,s_i)_{i\ge1}$ with common law $\sigma_V/|\sigma_V|$. For each $\varepsilon>0$ use the first $n_\varepsilon=\lfloor|\sigma_V|/\varepsilon\rfloor$ points. For $V=0$ take the empty determinant, $\tau=1$.

For a state $(k,s)$, define the initial phase
\begin{equation}\label{phase}
 \theta_V^0(k,s)=ks+\int_s^\infty\Bigl(k-\sqrt{(k^2+V(u))_+}\Bigr)\diff u.
\end{equation}
Since
\[
 \theta_V^0(k,s_2)-\theta_V^0(k,s_1)=\int_{s_1}^{s_2}\sqrt{(k^2+V(u))_+}\diff u,
\]
the phase is constant on each interval where $-V(s)>k^2$.
For the sampled state $(k_i,s_i)$, we take the spectral parameter $k_i$ and the phase constant $\theta_i^0=\theta_V^0(k_i,s_i)$.

Fix an interval $I=[s_-,s_+]$ containing the support of $V$. Since $V=0$ to the right of $s_+$, \eqref{phase} gives $\theta_V^0(k,s)=ks_+-\int_s^{s_+}\sqrt{(k^2+V(u))_+}\,\diff u$ for $s\in I$ and $\theta_V^0(k,s)=ks$ for $s>s_+$.

Let $G(k,k')=\log\frac{k+k'}{|k-k'|}$ for $k,k'>0$. Expanding the determinant over its principal minors, which are Cauchy determinants, gives
\begin{equation}\label{tau-subsets}
 \tau=\sum_{\Lambda\subset\{1,\dots,n\}}\exp\Bigl\{\frac2\varepsilon\sum_{i\in\Lambda}\theta_i-2\sum_{\substack{i<l\\ i,l\in\Lambda}}G(k_i,k_l)\Bigr\}.
\end{equation}
A subset $\Lambda$ selects the measure $\eta=\varepsilon\sum_{i\in\Lambda}\delta_{(k_i,s_i)}$. Multiplying the logarithm of its term by $\varepsilon^2$ gives  the expression for $\cL_{t,r}(\eta)$ below, with the diagonal omitted from the double integral.

\begin{definition}[Population and occupation fraction]\label{def:spectral-population}
A \emph{population} of a bounded, compactly supported nonpositive potential $U$ is a measure $\eta$ on $(0,\infty)\times\R$ satisfying
\[
 0\le\eta\le\sigma_U.
\]
We call its Radon--Nikodym derivative $n=\diff\eta/\diff\sigma_U$ the \emph{occupation fraction}; it satisfies $0\le n\le1$ $\sigma_U$-almost everywhere.
\end{definition}

For $t\ge0$ and $r\in\R$ let

\begin{equation}\label{Jspec}
\begin{gathered}
\Jspec(t,r;V)=\sup_{0\le\eta\le\sigma_V}\cL_{t,r}(\eta),\\
\cL_{t,r}(\eta)=2\int\Bigl(\theta_V^0(k,s)-rk+\frac t3k^3\Bigr)\,\eta(\diff k,\diff s)-\iint G(k,k')\,\eta(\diff k,\diff s)\,\eta(\diff k',\diff s').
\end{gathered}
\end{equation}

 We call $\cL_{t,r}(\eta)$ the \emph{spectral objective} of the population $\eta$ for the datum $V$ at $(t,r)$.

\begin{theorem}\label{thm:ll}
Let $V\le0$ be bounded and measurable with compact support. Then, for $t>0$ and $r\in\R$,
\begin{equation}\label{ll-identity}
 F_0(t,r;V)=-\Jspec(t,r;V).
\end{equation}
\end{theorem}

By Theorems~\ref{thm:kdv} and~\ref{thm:ll}, $\phi_\varepsilon(t)\rightharpoonup-2\partial_r^2\Jspec(t,\cdot\,;V)$ weakly in $L^2(\R)$ for $t>0$. When $V$ is continuous and has a single well, in the sense that $\{s:-V(s)>k^2\}$ is an interval or empty for every $k>0$, the phase $\theta_V^0(k,s)$ does not depend on $s$ in this interval. The supremum in \eqref{Jspec} is then a supremum over densities in $k$, which is the variational problem of Lax and Levermore in our normalization. For $m$ separated wells, as in Corollary~\ref{A:cor:wells}, there is one such density for each well.

With the sampling above, almost surely $\varepsilon^2\log\tau\to\Jspec(t,r;V)$ and the initial profiles $V_\varepsilon$ of the multisolitons converge to $V$ in $L^2(\R)$ (Section~\ref{A:ss:np}). The centred free energy $F_\varepsilon(t,r;V)-\E\langle V_{t,r},\rho_\varepsilon\rangle$ extends to a locally Lipschitz function of $V\in L^2(\R)$, uniformly in $\varepsilon$, $r$ and $0\le t\le T$ for every $T>0$ (Proposition~\ref{C:prop:lipschitz}). This controls the change in the centred free energy when we replace $V_\varepsilon$ by $V$. For the means we use \eqref{C:eq:mean-initial} and the convergence of $\varepsilon^2\log\tau$ at $t=0$, which gives $\partial_r^{-2}V_\varepsilon(r)\to\partial_r^{-2}V(r)$.

\paragraph{Data of both signs.}
Now let $V$ take both signs, and let $B>0$ with $V\le B$. If $\phi$ solves the equation in \eqref{kdv} with the initial data $V$, then $\phi(t,r-Bt/2)-B$ solves it with the initial data $V-B$, which are nonpositive. The constant $-B$ is not compactly supported, and we replace it by a long plateau of depth $B$.

\begin{theorem}\label{thm:signed}
Let $V\in L^\infty(\R)$ be real with support in $[s_-,s_+]$, and let $B>0$ with $V\le B$ almost everywhere. For each $R>0$, let $\chi_R\colon\R\to[0,1]$ be compactly supported, equal to $1$ on $[s_--R,s_++R]$, nondecreasing to the left of this interval and nonincreasing to its right. The plateau is $-B\chi_R$. Then, for $t>0$ and $r\in\R$,
\begin{equation}\label{signed}
 F_0(t,r;V)=\lim_{R\to\infty}\Bigl[\Jspec\bigl(t,r+\tfrac{Bt}2;-B\chi_R\bigr)-\Jspec\bigl(t,r+\tfrac{Bt}2;V-B\chi_R\bigr)\Bigr].
\end{equation}
\end{theorem}

Section~\ref{A:sec:ll} evaluates \eqref{signed} for general bounded compactly supported $V$. For a single positive bump satisfying the hypotheses of Proposition~\ref{A:prop:venakides}, the result is the variational formula of Venakides \cite{Venakides1985}, with the additive term in \eqref{A:ven-identity}.

\section{Large deviations for the Airy occupation}\label{sec:ld}

In this section we prove Theorems~\ref{thm:ldp} and~\ref{thm:laplace}. Throughout, $t>0$ is fixed. As in Section~\ref{sec:intro-derivation}, we first prove a large deviation principle for the trajectories of the Airy lines on a strip $y_1\le y\le y_2$ (Theorem~\ref{thm:traj}), from a law of large numbers for the Airy lines with a control (Theorem~\ref{thm:hydro}); the strip is fixed until the end of Section~\ref{ss:action}. In Section~\ref{ss:action} we write the rate function of this principle in terms of the density and the current, in Section~\ref{ss:plane} we pass from the strip to the plane, and in Section~\ref{ss:laplace} we prove Theorem~\ref{thm:laplace}.

\subsection{The Airy lines as a diffusion}\label{ss:diffusion}

In this subsection we state in what sense the Airy lines satisfy \eqref{sde} (Proposition~\ref{thm:diffusion}), and we define the Airy lines with a control. For a locally finite signed measure $\nu$ on $\R$, we write
\begin{equation}\label{hilbert-improper}
 \sH\nu(z)=\lim_{\ell\to\infty}\lim_{\delta\downarrow0}
 \int_{\{w\ge-\ell:\,|w-z|>\delta\}}\frac{\nu(\diff w)}{z-w}
\end{equation}
whenever the integrals and limits exist. The inner limit is the principal value at $z$ and omits any atom there. For a density $f$ we write $\sH f$ for the transform of $f(w)\diff w$.

\begin{proposition}\label{thm:diffusion}
Let $\varepsilon>0$ and consider the rescaled Airy lines on $[y_1,y_2]$ in equilibrium, so that the configuration at $y_1$ has the law of the Airy point process scaled by $\varepsilon^{2/3}t^{1/3}$. Then the lines satisfy
\begin{equation}\label{W}
 \diff\Aib_i^\varepsilon=b_\varepsilon\diff y+\sqrt{2\varepsilon}\diff B_i,\qquad
 b_\varepsilon=2\sH(\rho_\varepsilon-\rho_*)-2\sqrt{z_+/t},
\end{equation}
where the processes $B_i$ are independent standard Brownian motions with respect to the filtration generated by $\Aib^\varepsilon(y')$, $y_1\le y'\le y$. For each fixed $y$ and $i$, the limit \eqref{hilbert-improper} exists almost surely for $\nu(\diff w)=\rho_\varepsilon(y,\diff w)-\rho_*(w)\diff w$ and $z=\Aib^\varepsilon_i(y)$. Moreover, the process $y\mapsto\Aib^\varepsilon(y_1+y_2-y)$ has the same law as the process $\Aib^\varepsilon$ on $[y_1,y_2]$, and almost surely, for every $h\in\R$, only finitely many of the Airy lines take a value in $[h,\infty)$ on $[y_1,y_2]$.
\end{proposition}

We deduce Proposition~\ref{thm:diffusion} in Appendix~\ref{P:app:lda-diffusion} from the results of Osada and Tanemura \cite{OsadaTanemuraAiry}, using S.~Osada's formula \cite[Proposition~7.6]{SOsada2026} for the logarithmic derivative in the height cutoff \eqref{hilbert-improper}. We also prove the strong solution property for the stationary Airy lines by a direct comparison in Appendix~\ref{P:app:lda-diffusion}. To state this, we call a strictly decreasing sequence of real numbers that tends to $-\infty$ a \emph{configuration}.

\begin{lemma}\label{lem:strong}
There is a measurable, nonanticipating map $\Phi(z,w)$ of a configuration $z$ and a sequence $w$ of continuous functions on $[y_1,y_2]$ such that $\Aib^\varepsilon=\Phi(\Aib^\varepsilon(y_1),B)$ on $[y_1,y_2]$, almost surely, where $B=(B_i)_{i\ge1}$.
\end{lemma}

By Proposition~\ref{thm:diffusion}, the reversed process $y\mapsto\Aib^\varepsilon(y_1+y_2-y)$ also satisfies \eqref{W}, that is,
\begin{equation}\label{What}
 \diff\Aib^\varepsilon_i=-b_\varepsilon\diff y+\sqrt{2\varepsilon}\,\diff\hat B_i,
\end{equation}
Here $\hat B_i(y_2)=0$, and in reversed time $0\le s\le y_2-y_1$ the processes $s\mapsto\hat B_i(y_2-s)$ are independent standard Brownian motions for the filtration generated by the reversed lines up to time $s$.

\textit{Airy lines with a control.} We now add a control $u_i$ to the drift of $\Aib_i^\varepsilon$ in \eqref{W}, for each $i$. Let $B=(B_i)_{i\ge1}$ be independent standard Brownian motions for a filtration on $[y_1,y_2]$, let the initial configuration $\zeta_\varepsilon$ be measurable at $y_1$, and let the controls $u_i$ be predictable for this filtration. Put $u_\varepsilon(y,m)=u_i(y)$ for $(i-1)\varepsilon\le m<i\varepsilon$, and write $\|u_\varepsilon\|^2=\varepsilon\sum_i\int_{y_1}^{y_2}u_i(y)^2\diff y$. Assume that $\E\|u_\varepsilon\|^2$ and $\Ent(\zeta_\varepsilon\mid\Aib^\varepsilon(y_1))$ are finite, where $\Ent(X\mid Y)$ denotes the relative entropy of the law of $X$ with respect to that of $Y$. With the strong solution map of Lemma~\ref{lem:strong}, we define the controlled lines by
\begin{equation}\label{controlled-lines}
 Z^\varepsilon=\Phi\Bigl(\zeta_\varepsilon,\ B+\frac1{\sqrt{2\varepsilon}}\int_{y_1}^{\,\cdot}u_\varepsilon\diff y\Bigr).
\end{equation}
 This process is defined almost surely and satisfies
\begin{equation}\label{controlled-sde}
 \diff Z^\varepsilon_i=\bigl\{b_\varepsilon+u_i\bigr\}\diff y+\sqrt{2\varepsilon}\,\diff B_i,\qquad Z^\varepsilon(y_1)=\zeta_\varepsilon.
\end{equation}
Here $b_\varepsilon$ is evaluated at $Z_i^\varepsilon(y)$ using the empirical measure of the controlled lines. Their path law satisfies
\begin{equation}\label{entropy}
 \Ent\bigl(Z^\varepsilon\,\big|\,\Aib^\varepsilon\bigr)\le\Ent\bigl(\zeta_\varepsilon\,\big|\,\Aib^\varepsilon(y_1)\bigr)+\frac1{4\varepsilon^2}\E\|u_\varepsilon\|^2.
\end{equation}

In \eqref{entropy} we compare the controlled lines with the Airy lines themselves, which allows us to apply Girsanov's theorem to the Brownian motions $B_i$ alone. By Lemma~\ref{lem:strong} the Airy lines are $\Phi(\Aib^\varepsilon(y_1),B)$. To add $u_i$ to the drift of line $i$, the map $\Phi$ lets us shift its driving Brownian motion $B_i$ as in \eqref{controlled-lines}. Thus the drift $b_\varepsilon$ enters only through $\Phi$, which is the same for the controlled lines and for the Airy lines. Girsanov's theorem bounds the entropy cost of this shift by $\frac{1}{4\varepsilon}\E\sum_i\int_{y_1}^{y_2}u_i^2\diff y$. Adding the initial entropy gives the right side of \eqref{entropy}. Its finiteness ensures that the argument of $\Phi$ in \eqref{controlled-lines} lies almost surely in the set where $\Phi$ solves \eqref{W}. Applying $\Phi$ gives \eqref{controlled-sde} and can only decrease relative entropy, proving \eqref{entropy}. We give the details in Appendix~\ref{P:app:lda-controlled}, where Girsanov's theorem is first applied to finitely many of the controls $u_i$, set to zero once their cost reaches a bound.

\subsection{The controlled equation}\label{ss:controlled}

In this subsection we define the solutions of the controlled equation
\begin{equation}\label{controlled}
 \partial_yq=b+u
\end{equation}
on the strip $y_1\le y\le y_2$, and show that a solution is determined by $u$ and by its value at $y=y_1$ (Proposition~\ref{prop:unique}). Equation \eqref{controlled} is \eqref{sheet} with a function $u(y,m)$ in place of the noise. At each $y$, the map $m\mapsto q(y,m)$ sends Lebesgue measure $\diff m$ to the measure of heights $\nu_y$. For almost every $y$ this measure has a density $\rho(y,\cdot)$. The drift $b(y,m)$ in \eqref{controlled} is the drift of this density evaluated at height $q(y,m)$, as in \eqref{cost}. We call $u$ a \emph{control} and $\frac14\|u\|^2$ its \emph{cost}, where $\|\cdot\|$ is the norm of $L^2([y_1,y_2]\times(0,\infty),\diff y\,\diff m)$.

To make \eqref{controlled} precise we need the quantile function of a measure and the drift of a density. Let $\Mp(\R)$ be the space of positive locally finite measures on $\R$ with the vague topology. As in Section~\ref{sec:intro-derivation}, the \emph{quantile function} of a measure $\nu\in\Mp(\R)$ is $q_\nu(m)=\inf\{z\in\R:\nu((z,\infty))\le m\}$ for $m>0$.  The quantile is finite for every $m>0$ precisely when $\nu$ has infinite total mass and finite mass on every right half-line. In this case $\nu((z,\infty))$ decreases from $\infty$ to $0$ as $z$ increases. If $\nu(\R)=M<\infty$, then $q_\nu(m)=-\infty$ for $m\ge M$. If one right half-line has infinite mass, local finiteness gives infinite mass on all of them and $q_\nu(m)=+\infty$ for every $m>0$. For $\rho_*(z)\diff z$ we write $q_*(m)=-(3\pi\sqrt t\,m/2)^{2/3}$.

We write $g_t(z,\rho)$ for the pressure \eqref{pressure}. A \emph{density of finite pressure} is a measurable function $\rho\ge0$ on $\R$ with $\int_\R g_t(z,\rho(z))\diff z<\infty$, and its \emph{drift} is $b=2\sH(\rho-\rho_*)-2\sqrt{z_+/t}$, as in \eqref{sde}.

\begin{definition}\label{def:solution}
Let $u\in\Ltwo$ and $\nu\in\Mp(\R)$. A \emph{solution of \eqref{controlled} with the control $u$ starting from $\nu$} is a measurable function $q$ on $[y_1,y_2]\times(0,\infty)$, nonincreasing in $m$, with $q(y_1,\cdot)=q_\nu$ almost everywhere and with the following two properties.
\begin{enumerate}[label=\textup{(\alph*)}]
\item For almost every $y$ the image of Lebesgue measure on $(0,\infty)$ under $q(y,\cdot)$ has a density $\rho(y,\cdot)$, and $\int_{y_1}^{y_2}\!\int_\R g_t(z,\rho(y,z))\diff z\,\diff y<\infty$. We call $\rho$ the \emph{density} of $q$.
\item For every $y\in[y_1,y_2]$,
\begin{equation}\label{integral-eq}
 q(y,\cdot)-q_\nu=\int_{y_1}^y(b+u)\diff y'\qquad\text{in }L^2(\diff m),
\end{equation}
where $b$ is the drift of $\rho(y',\cdot)$ at the height $q(y',m)$.
\end{enumerate}

We identify two solutions if, for each $y$, they agree for almost every $m$. With the absolutely continuous representatives supplied by \eqref{integral-eq}, agreement at a countable dense set of times gives agreement at all times outside a single null set of ranks.
\end{definition}

Equation \eqref{integral-eq} is \eqref{controlled} in integrated form. Its integrand belongs to $\Ltwo$. Indeed, as in \eqref{symmetric} (Proposition~\ref{prop:pressure}), for almost every $y$,
\begin{equation}\label{force-norm}
 \int_0^\infty b^2\diff m=\int_\R\rho\,b^2\diff z=4\int_\R g_t(z,\rho(y,z))\diff z,
\end{equation}
and by \textup{(a)} the right side is integrable in $y$. Consequently, $q$ has a version for which, for almost every $m$, the function $y\mapsto q(y,m)$ is absolutely continuous and $\partial_yq=b+u$.

\begin{proposition}\label{prop:unique}
Let $u\in\Ltwo$ and $\nu\in\Mp(\R)$. Then \eqref{controlled} has at most one solution with the control $u$ starting from $\nu$.
\end{proposition}

Proposition~\ref{prop:unique} is the case $\tilde u=u$ of the following inequality.

\begin{lemma}\label{lem:contraction}
Let $q$ and $\tilde q$ be solutions of \eqref{controlled} with the controls $u$ and $\tilde u$, starting from the same measure. Then, for every $y\in[y_1,y_2]$,
\[
 \|q(y,\cdot)-\tilde q(y,\cdot)\|_{L^2(\diff m)}\le\int_{y_1}^y\|u(y',\cdot)-\tilde u(y',\cdot)\|_{L^2(\diff m)}\diff y'.
\]
\end{lemma}

Lemma~\ref{lem:contraction} follows from the inequality
\begin{equation}\label{monotone}
 \int_0^\infty(q-\tilde q)(b-\tilde b)\diff m\le0\qquad\text{for almost every }y,
\end{equation}
where $\tilde b$ is the drift of the density of $\tilde q$. Indeed, by \eqref{integral-eq} and \eqref{monotone}, the derivative in $y$ of $\frac12\|q(y,\cdot)-\tilde q(y,\cdot)\|^2_{L^2(\diff m)}$ is at most $\|q-\tilde q\|_{L^2(\diff m)}\|u-\tilde u\|_{L^2(\diff m)}$.

Fix $y$ and write $\Delta q=q(y,m)-q(y,m')$, and similarly for $\Delta\tilde q$. Formally, changing from height to mass rank in the drift and taking a common rank cutoff cancels the common subtraction in $b-\tilde b$. Symmetrizing in $m,m'$ then gives the left side of \eqref{monotone} as
\[
 \iint(\Delta q-\Delta\tilde q)
 \Bigl(\frac1{\Delta q}-\frac1{\Delta\tilde q}\Bigr)\diff m\,\diff m'.
\]
The integrand is nonpositive: the two gaps have the same sign by monotonicity of the quantiles, and taking reciprocals reverses their order. The proof of Lemma~\ref{lem:contraction} in Appendix~\ref{P:app:lda-controlled} justifies the symmetrization with a regularized kernel in \eqref{P:eq:monotone-h} and then removes the cutoffs.

\subsection{The hydrodynamic limit with a control}\label{ss:hydro}

 In this subsection we show that, as $\varepsilon\to0$, the controlled lines of Section~\ref{ss:diffusion} with a control of bounded cost converge to the solution of the controlled equation \eqref{controlled} (Theorem~\ref{thm:hydro}). The solution starts from a measure $\nu$ with $I(\nu)<\infty$, where $I$ is the rate function of the large deviation principle for the Airy lines at a fixed $y$ (Proposition~\ref{prop:static}). We state this principle first.

\textit{The Airy lines at a fixed $y$.} The large deviations of the measure $\rho_\varepsilon(y,\diff z)$ have the rate function
\begin{equation}\label{static-rate}
 I(\nu)=\lE(\nu-\rho_*\diff z)+\frac4{3\sqrt t}\int_0^\infty z^{3/2}\,\nu(\diff z)\in[0,\infty],\qquad\nu\in\Mp(\R),
\end{equation}
where, for a signed measure $\sigma$ that is the difference of two measures in $\Mp(\R)$,
\begin{equation}\label{log-energy}
 \lE(\sigma)=\sup_{\varphi\in C_c^\infty(\R)}\Bigl\{2\langle\sigma,\varphi\rangle-\frac1{2\pi^2}\int_\R\lvert\omega\rvert\,\lvert\hat\varphi(\omega)\rvert^2\diff\omega\Bigr\},
 \qquad\hat\varphi(\omega)=\int_\R e^{-i\omega z}\varphi(z)\diff z.
\end{equation}
We call $\lE(\sigma)$ the logarithmic energy of $\sigma$, since for $\sigma$ with compact support, total mass zero and a density in $L^2(\R)$, we have $\lE(\sigma)=-\iint\log\lvert z-z'\rvert\,\sigma(\diff z)\,\sigma(\diff z')=\frac12\int_\R\frac{\lvert\hat\sigma(\omega)\rvert^2}{\lvert\omega\rvert}\diff\omega$.

\begin{proposition}\label{prop:static}
For each fixed $y$, the measures $\rho_\varepsilon(y,\diff z)$ satisfy, as $\varepsilon\to0$, a large deviation principle on $\Mp(\R)$ with speed $\varepsilon^{-2}$ and the rate function $I$, and the sublevel sets of $I$ are compact.
\end{proposition}

For $\varepsilon=1/k$, Zhong \cite[Theorem~1.1]{ZhongAiryLDP} proved a large deviation principle at speed $k^2$ for the centred measures at fixed $y$ on each sufficiently large fixed window $[-R,R]$, in the bounded Lipschitz metric. In Appendix~\ref{P:sec:lda-app-static} we combine these window principles with the count estimates of \cite{ZhongAiryCounts} to obtain the large deviation principle on the line in the vague topology with rate \eqref{static-rate}, for arbitrary $\varepsilon\downarrow0$. A measure $\nu$ with $I(\nu)<\infty$ has infinite total mass and finite mass on every right half-line (Lemma~\ref{P:lem:lda-finite-rate}), so its quantile function $q_\nu$ is finite.

\textit{Trajectory measures.}  The measure $\Pi_\varepsilon=\varepsilon\sum_i\delta_{Z_i^\varepsilon}$ on $C[y_1,y_2]$, with the uniform norm, records the entire paths. Evaluation at $y$ gives its slice $\nu_y^\varepsilon=\varepsilon\sum_i\delta_{Z_i^\varepsilon(y)}$. A \emph{trajectory measure} is a positive measure $\Pi$ on $C[y_1,y_2]$ with $\Pi\{\gamma:\max\gamma\ge-L\}<\infty$ for every $L<\infty$. We give the set of trajectory measures the coarsest topology for which $\Pi\mapsto\int F\diff\Pi$ is continuous for every bounded continuous function $F$ on $C[y_1,y_2]$ that vanishes on $\{\gamma:\max\gamma\le-L\}$ for some $L$. By the last assertion of Proposition~\ref{thm:diffusion} and \eqref{entropy}, $\Pi_\varepsilon$ is almost surely a trajectory measure. The trajectory measure of a solution $q$ of \eqref{controlled} is the image of Lebesgue measure on $(0,\infty)$ under $m\mapsto q(\cdot,m)$, for the version of $q$ with continuous paths $y\mapsto q(y,m)$.

Here is a useful description of the topology. For integers $L\ge1$ put $w_L(\gamma)=\min\{1,(1+L+\max\gamma)_+\}$. The map $\Pi\mapsto(w_L\Pi)_{L\ge1}$ is a homeomorphism onto the closed subset
\[
 \mu_L=w_L\mu_{L+1},\quad L\ge1,
\]
of the product of the spaces of finite positive measures with weak convergence. Indeed, $w_{L+1}=1$ wherever $w_L>0$. Conversely the restrictions of $\mu_L$ to $\{\max\gamma\ge-L\}$ agree on overlaps and define $\Pi$ by exhaustion; then $w_L\Pi=\mu_L$. Multiplication by $w_L$ is continuous for finite measures, and every test $F$ above satisfies $F=w_LF$ for some $L$. This proves the assertion about the topology and, since the finite-measure spaces are Polish, also that the trajectory space is Polish.

\begin{theorem}[Hydrodynamic limit]\label{thm:hydro}
For each $\varepsilon$, let $Z^\varepsilon$ be  the controlled lines \eqref{controlled-lines} with the initial configuration $\zeta_\varepsilon$ and the control $u_\varepsilon$. Write $\nu_{y_1}^\varepsilon=\varepsilon\sum_{i\ge1}\delta_{\zeta_{\varepsilon,i}}$ for the empirical measure of the initial configuration. Suppose that
\begin{equation}\label{budget}
 \sup_{\varepsilon}\Bigl\{\varepsilon^2\Ent\bigl(\zeta_\varepsilon\,\big|\,\Aib^\varepsilon(y_1)\bigr)+\frac14\E\|u_\varepsilon\|^2\Bigr\}<\infty.
\end{equation}
\begin{enumerate}[label=\textup{(\roman*)}]
\item The laws of the triples $(\nu^\varepsilon_{y_1},u_\varepsilon,\Pi_\varepsilon)$ are tight as $\varepsilon\to0$.
\item If $(\nu^\varepsilon_{y_1},u_\varepsilon)$ converges in law to a random pair $(\nu,u)$, then $(\nu^\varepsilon_{y_1},u_\varepsilon,\Pi_\varepsilon)$ converges in law to $(\nu,u,\Pi)$, where, almost surely, $I(\nu)<\infty$, \eqref{controlled} has a solution with the control $u$ starting from $\nu$, and $\Pi$ is the trajectory measure of this solution.
\end{enumerate}
Here $\nu^\varepsilon_{y_1}$ and $\Pi_\varepsilon$ are taken in $\Mp(\R)$ and in the space of trajectory measures, and $u_\varepsilon$ in $\Ltwo$ with the weak topology.
\end{theorem}

By Proposition~\ref{prop:unique} the solution in \textup{(ii)} is unique. For the Airy lines themselves, that is, for $\zeta_\varepsilon=\Aib^\varepsilon(y_1)$ and $u_\varepsilon=0$, Theorem~\ref{thm:hydro} gives a law of large numbers: the trajectory measures $\Pi_\varepsilon$ converge in probability to the trajectory measure of $q(y,m)=q_*(m)$. Indeed, by Proposition~\ref{prop:static}, $\rho_\varepsilon(y_1,\diff z)\to\rho_*(z)\diff z$ in probability. The solution of \eqref{controlled} with the control $0$ starting from $\rho_*(z)\diff z$ is $q(y,m)=q_*(m)$, because for $\rho=\rho_*$ the Hilbert-transform term vanishes, and the remaining drift $-2\sqrt{z_+/t}$ is zero at every height $z=q_*(m)$, since $q_*(m)<0$ for $m>0$.

\textit{The idea of the proof.}  Here we derive the identities used in the proof of Theorem~\ref{thm:hydro}; the limits and the estimates are in Appendix~\ref{P:app:lda-controlled}. The main difficulty is to show that a limit of the controlled lines solves the controlled equation \eqref{controlled}. For this we must pass to the limit $\varepsilon\to0$ in the drift $b_\varepsilon$. The hypothesis \eqref{budget} bounds the cost of the control $u_\varepsilon$ and gives no estimate on $b_\varepsilon$. Moreover, vague convergence of the empirical measures does not imply convergence of the drifts at the line positions.  Indeed, a line at height $w\ne z$ contributes $2\varepsilon/(z-w)$ to the drift at $z$. Moving the line from $w=z+\varepsilon$ to $z+\varepsilon/2$ changes the empirical measure by at most $2\varepsilon$ in total variation norm, but changes its contribution to the drift at $z$ from $-2$ to $-4$.

To overcome this difficulty, we write a second equation for the controlled lines, in the direction of decreasing $y$.  In this direction the equilibrium Airy lines satisfy \eqref{What}, and the controlled lines satisfy the same equation with a backward control, whose cost is bounded in terms of relative entropy. Comparing this equation with \eqref{controlled-sde} gives the limiting drift in terms of $u_\varepsilon$ and the backward control.  The use of relative entropy to obtain the backward drift goes back to F\"ollmer \cite{Follmer85}. We obtain the backward control from the following form of Girsanov's theorem under finite relative entropy (cf.~L\'eonard \cite[Theorems~1 and~2]{LeonardGirsanov}). We include the short proof for a countable family of Brownian motions in a common filtration in Appendix~\ref{P:app:lda-controlled}.

\begin{lemma}\label{lem:follmer}
Let $(\Omega,\mathcal F,(\mathcal F_t)_{0\le t\le T},\PP)$ be a filtered probability space. Under $\PP$, let every finite subfamily of $(B_i)_{i\ge1}$ be a standard Brownian motion with respect to $(\mathcal F_t)$. Let $\PP'$ be a probability measure on $(\Omega,\mathcal F)$ with $\Ent(\PP'\mid\PP)<\infty$. Then there are $(\mathcal F_t)$-predictable processes $h_i$, $i\ge1$, such that, under $\PP'$, every finite subfamily of $(B_i-\int_0^{\,\cdot}h_i\diff s)_{i\ge1}$ is a standard Brownian motion with respect to the same $(\mathcal F_t)$, and
\begin{equation}\label{follmer}
 \frac12\,\E'\sum_{i\ge1}\int_0^Th_i^2\diff s\le\Ent(\PP'\mid\PP),
\end{equation}
where $\E'$ is the expectation under $\PP'$.
\end{lemma}

 We apply Lemma~\ref{lem:follmer} to the law $\PP$ of the equilibrium Airy lines and the law $\PP'$ of the controlled lines, in the time $s=y_2-y$, with the filtration  $(\mathcal G_s)$ generated by the paths on $[y_2-s,y_2]$. Under  $\PP$, reversibility and \eqref{What} give independent standard Brownian motions $s\mapsto\hat B_i(y_2-s)$ for $(\mathcal G_s)$.  By \eqref{entropy}, $\Ent(\PP'\mid\PP)\le C\varepsilon^{-2}$, where $C$ is the supremum in \eqref{budget}.  Therefore, writing the processes $h_i$ of Lemma~\ref{lem:follmer}  as $h_i(s)=\hat u_i(y_2-s)/\sqrt{2\varepsilon}$, we obtain
\begin{equation}\label{pm}
 \diff Z^\varepsilon_i=-\bigl\{b_\varepsilon+\hat u_i\bigr\}\diff y+\sqrt{2\varepsilon}\,\diff\hat\beta_i,\qquad i\ge1,
\end{equation}
where, as $y$ decreases from $y_2$, the processes $\hat\beta_i$ are independent standard Brownian motions, and the control $\hat u_\varepsilon(y,m)=\hat u_i(y)$, $(i-1)\varepsilon\le m<i\varepsilon$, has $\frac14\E\|\hat u_\varepsilon\|^2\le C$. Both \eqref{controlled-sde} and \eqref{pm} are equations for the increments of $Z^\varepsilon_i$, and half their sum and half their difference are
\begin{align}
 \diff Z^\varepsilon_i&=\tfrac12\bigl(u_i-\hat u_i\bigr)\diff y+\sqrt{\varepsilon/2}\,\bigl(\diff B_i+\diff\hat\beta_i\bigr),\label{pmu-sum}\\
 b_\varepsilon\diff y&=-\tfrac12\bigl(u_i+\hat u_i\bigr)\diff y-\sqrt{\varepsilon/2}\,\bigl(\diff B_i-\diff\hat\beta_i\bigr).\label{pmu-diff}
\end{align}

In equilibrium, $u_i=\hat u_i=0$, and \eqref{pmu-sum} is the forward--backward martingale decomposition of Lyons and Zheng \cite[(1.7), p.~253]{LyonsZheng}.

Along a subsequence, $(\nu^\varepsilon_{y_1},u_\varepsilon,\hat u_\varepsilon,\Pi_\varepsilon)$ converges in law to a limit $(\nu,u,\hat u,\Pi)$: the two controls are tight for the weak topology of $\Ltwo$ by the bounds on $\E\|u_\varepsilon\|^2$ and $\E\|\hat u_\varepsilon\|^2$, and the trajectory measures $\Pi_\varepsilon$ by \eqref{entropy} and the exponential tightness of the trajectory measures of the Airy lines (Lemma~\ref{P:lem:rank-exp-tight}).  Thus, by \eqref{pmu-sum}, almost surely, $\Pi$ is the image of Lebesgue measure under $m\mapsto q(\cdot,m)$ for a function $q$, nonincreasing in $m$, such that for every $y$
\begin{equation}\label{velocity-limit}
 q(y,\cdot)-q_\nu=\frac12\int_{y_1}^y(u-\hat u)\diff y'\qquad\text{in }L^2(\diff m).
\end{equation}
In \eqref{pmu-diff} the drift converges to $-\frac12(u+\hat u)$ when tested against smooth compactly supported functions of $(y,m)$. Indeed, after integration over the rank intervals, each noise term tested against $g$ has variance at most $\tfrac12\varepsilon^2\|g\|^2$, by Cauchy--Schwarz on each interval. No uniform $L^2$ bound on the microscopic drift is needed.  It remains to show that this limit is the drift $b$ of the density of $q$. Indeed, then $\frac12(u-\hat u)=b+u$, and \eqref{velocity-limit} is the equation \eqref{integral-eq} of a solution with the control $u$ starting from $\nu$.

 To identify the limiting drift in height coordinates, test the drift against $\varphi(Z_i^\varepsilon)$ and sum over $i$. Pairing the $i,j$ and $j,i$ terms replaces the Coulomb kernel by the divided difference of $\varphi$. For $\nu\in\Mp(\R)$ and $\varphi\in C_c^\infty(\R)$ let
\begin{equation}\label{force}
 \hat b_\nu(\varphi)=\lim_{\ell\to\infty}\Bigl\{\iint_{[-\ell,\infty)^2}\frac{\varphi(z)-\varphi(w)}{z-w}\,\nu(\diff z)\,\nu(\diff w)-\frac{4\sqrt\ell}{\pi\sqrt t}\int_\R\varphi\,\diff\nu\Bigr\},
\end{equation}
when the limit exists, where the quotient is $\varphi'(z)$ at $w=z$. We call $\hat b_\nu$ the symmetrized drift functional, including the diagonal. If $\nu=\rho\,\diff z$ for a density $\rho$ of finite pressure, then by Lemma~\ref{P:lem:lda-force-density},
\[
 \hat b_\nu(\varphi)=\int\varphi\,b\,\rho\,\diff z.
\]
For the measure $\nu^\varepsilon_y$ of the controlled lines we have
\[
 \hat b_{\nu^\varepsilon_y}(\varphi)=\varepsilon\sum_{i\ge1}\varphi(Z^\varepsilon_i)\,b_\varepsilon(Z^\varepsilon_i)+\varepsilon^2\sum_{i\ge1}\varphi'(Z^\varepsilon_i),
\]
where the last sum is the diagonal $w=z$ of the double integral. For $\nu^\varepsilon_y$ and $\varepsilon$ small, the limit \eqref{force} exists in $L^1$ with respect to $\diff y$ and the probability (Appendix~\ref{P:app:lda-controlled}), including the case of the Airy lines with zero control.  To express $\hat b_{\nu^\varepsilon_y}(\varphi)$ through the two controls, we apply It\^o's formula to $\langle f,\nu^\varepsilon_y\rangle=\varepsilon\sum_if(Z^\varepsilon_i)$, where $f(z)=\int_{-\infty}^z\varphi(w)\diff w$.  Its second-order term is the sum $\varepsilon^2\sum_i\varphi'(Z^\varepsilon_i)$, so that, by \eqref{controlled-sde},
\begin{equation}\label{weak-eq}
 \diff\langle f,\nu^\varepsilon_y\rangle=\Bigl\{\hat b_{\nu^\varepsilon_y}(\varphi)+\varepsilon\sum_{i\ge1}\varphi(Z^\varepsilon_i)\,u_i\Bigr\}\diff y+\sqrt2\,\varepsilon^{3/2}\sum_{i\ge1}\varphi(Z^\varepsilon_i)\diff B_i,
\end{equation}
which is the weak form of the Dean--Kawasaki equation \eqref{DK} with the added control drift.

 By \eqref{pm}, the same equation holds as $y$ decreases, with $-\diff\langle f,\nu^\varepsilon_y\rangle$ on the left, $\hat u_i$ in place of $u_i$, and a stochastic integral against the Brownian motions $\hat\beta_i$. Since the Brownian motions $B_i$ are independent, the stochastic integral in \eqref{weak-eq} has the quadratic variation
\[
 2\varepsilon^3\sum_{i\ge1}\varphi(Z^\varepsilon_i(y))^2\,\diff y=2\varepsilon^2\langle\varphi^2,\nu^\varepsilon_y\rangle\,\diff y,
\]
and so does the stochastic integral against the $\hat\beta_i$. We remark also that this quadratic variation is the meaning of the square root in \eqref{DK} for the atomic measure $\nu^\varepsilon_y$: it is linear in $\nu^\varepsilon_y$ and weights the square of $f'=\varphi$. As $\varepsilon\to0$ the two stochastic integrals vanish, and the sum of the two equations gives in the limit, almost surely, for almost every $y$ and every $\varphi\in C_c^\infty(\R)$,
\begin{equation}\label{force-limit}
 \hat b_{\nu_y}(\varphi)=-\frac12\int_0^\infty\varphi(q(y,m))\,(u+\hat u)(y,m)\diff m,
\end{equation}
where $\nu_y$ is the image of Lebesgue measure under $q(y,\cdot)$.

By \eqref{force-limit} and the Cauchy--Schwarz inequality, $\lvert\hat b_{\nu_y}(\varphi)\rvert\le\frac12\|(u+\hat u)(y,\cdot)\|_{L^2(\diff m)}\|\varphi\|_{L^2(\nu_y)}$. By the Riesz representation theorem, there is therefore a function $b_y\in L^2(\nu_y)$ such that $\hat b_{\nu_y}(\varphi)=\int\varphi\,b_y\diff\nu_y$ for every $\varphi$. The following lemma, which we prove in Appendix~\ref{P:app:lda-controlled}, shows that under the count bound \eqref{count}, $\nu_y$ then has a density and that $b_y$ is its drift.

\begin{lemma}\label{lem:force}
Let $\nu\in\Mp(\R)$ with $\nu((z,\infty))<\infty$ for every $z\in\R$, and suppose that there is a constant $c$ such that
\begin{equation}\label{count}
 \Bigl|\nu((-r,\infty))-\int_{-r}^0\rho_*(z)\diff z\Bigr|\le c\sqrt{\log(2+r)},\qquad r\ge1.
\end{equation}
Suppose that there is a function $b\in L^2(\nu)$ such that, for every $\varphi\in C_c^\infty(\R)$, the limit \eqref{force} exists and $\hat b_\nu(\varphi)=\int\varphi\,b\,\diff\nu$. Then $\nu$ has a density $\rho$,
\[
 \int_\R g_t(z,\rho(z))\diff z=\frac14\int_\R b^2\diff\nu,
\]
and $b$ is the drift of $\rho$, $\nu$-almost everywhere.
\end{lemma}

The hypothesis \eqref{count} cannot be dropped: for $c'\ne0$ the measure $\rho_*(z-c')\diff z$ satisfies the other hypothesis with $b(z)=-2\sqrt{(z-c')_+/t}$, which vanishes almost everywhere for this measure, whereas its pressure is infinite.

The measures $\nu_y$ of \eqref{force-limit} satisfy \eqref{count}: almost surely $\sup_yI(\nu_y)<\infty$, by Proposition~\ref{prop:static}, the stationarity of the Airy lines and \eqref{entropy} (Appendix~\ref{P:app:lda-controlled}), and every $\nu$ with $I(\nu)<\infty$ satisfies \eqref{count} (Lemma~\ref{P:lem:lda-finite-rate}). By Lemma~\ref{lem:force}, for almost every $y$ the measure $\nu_y$ therefore has a density $\rho(y,\cdot)$, and $b_y$ is the drift $b$ of $\rho(y,\cdot)$. Since $\nu_y$ has no atoms, $q(y,\cdot)$ is strictly decreasing, the functions $\varphi(q(y,\cdot))$, $\varphi\in C_c^\infty(\R)$, are dense in $L^2(\diff m)$, and \eqref{force-limit} becomes
\begin{equation}\label{force-controls}
 b=-\tfrac12(u+\hat u)\quad\text{at the height }q(y,m),\text{ for almost every }(y,m).
\end{equation}
With \eqref{velocity-limit} this is \eqref{integral-eq}, and the density of $q$ has finite pressure by the identity of Lemma~\ref{lem:force}, since $u+\hat u\in\Ltwo$. Hence $q$ is the solution of \eqref{controlled} with the control $u$ starting from $\nu$, and by Proposition~\ref{prop:unique} the limit $\Pi$ is determined by $(\nu,u)$.

\subsection{Large deviations of the trajectories}\label{ss:traj}

In this subsection we prove the large deviation principle for the trajectory measures of the Airy lines on the strip. For a trajectory measure $\Pi$ in the sense of Section~\ref{ss:hydro}, let
\begin{equation}\label{J}
 J(\Pi)=I(\nu)+\frac14\|u\|^2
\end{equation}
if $\Pi$ is the trajectory measure of a solution of \eqref{controlled} with a control $u$ starting from a measure $\nu$, and let $J(\Pi)=+\infty$ otherwise. This defines $J$, because the trajectory measure $\Pi$ of a solution $q$ determines $\nu$ and $u$: $q(y,\cdot)$ is the quantile of the image of $\Pi$ under $\gamma\mapsto\gamma(y)$, $\nu$ is this image for $y=y_1$, and $u=\partial_yq-b$.

\begin{theorem}\label{thm:traj}
As $\varepsilon\to0$, the trajectory measures $\Pi_\varepsilon$ of the Airy lines on $[y_1,y_2]$ satisfy a large deviation principle with speed $\varepsilon^{-2}$ and the rate function $J$, and the sublevel sets of $J$ are compact.
\end{theorem}

We first obtain from Theorem~\ref{thm:hydro} the existence of solutions of \eqref{controlled}.

\begin{proposition}\label{prop:exist}
For every $u\in\Ltwo$ and every $\nu\in\Mp(\R)$ with $I(\nu)<\infty$, \eqref{controlled} has exactly one solution with the control $u$ starting from $\nu$.
\end{proposition}

\begin{proof}
The uniqueness claim is Proposition~\ref{prop:unique}.  For existence, we apply Theorem~\ref{thm:hydro}(ii) to controlled lines whose initial measures converge to $\nu$ and whose controls converge to $u$. Let $\zeta_\varepsilon$ have the law of $\Aib^\varepsilon(y_1)$ conditioned on the event that $\rho_\varepsilon(y_1,\diff z)$ lies in a ball around $\nu$ for a metric of the vague topology. Then $\Ent(\zeta_\varepsilon\mid\Aib^\varepsilon(y_1))$ is minus the logarithm of the probability of the conditioning event. By the lower bound in Proposition~\ref{prop:static}, the radius of the ball can therefore be chosen to tend to $0$ with $\varepsilon$ so slowly that
\begin{equation}\label{recovery}
 \limsup_{\varepsilon\to0}\varepsilon^2\Ent\bigl(\zeta_\varepsilon\,\big|\,\Aib^\varepsilon(y_1)\bigr)\le I(\nu).
\end{equation}
Let $u_\varepsilon(y,\cdot)$ be the average of $u(y,\cdot)$ over each interval $[(i-1)\varepsilon,i\varepsilon)$, so that $\|u_\varepsilon\|\le\|u\|$ and $u_\varepsilon\to u$ in $\Ltwo$.  The controlled lines \eqref{controlled-lines} with the initial configuration $\zeta_\varepsilon$ and the control $u_\varepsilon$ then satisfy \eqref{budget}, and $(\nu^\varepsilon_{y_1},u_\varepsilon)\to(\nu,u)$ in probability. By Theorem~\ref{thm:hydro}(ii), \eqref{controlled} has a solution with the control $u$ starting from $\nu$.
\end{proof}

\begin{proof}[Proof of Theorem~\ref{thm:traj}]
\textit{Lower bound.} Let $O$ be an open set of trajectory measures, and let $\Pi\in O$ with $J(\Pi)<\infty$, so that $\Pi$ is the trajectory measure of the solution with a control $u$ starting from a measure $\nu$ with $I(\nu)<\infty$. Let $Z^\varepsilon$ be the controlled lines constructed in the proof of Proposition~\ref{prop:exist}, let $\PP'$ be their law, and let $E$ be the event that the trajectory measure lies in $O$. By Theorem~\ref{thm:hydro}(ii), the trajectory measures of $Z^\varepsilon$ converge to $\Pi$ in probability, so $\PP'(E)\to1$.

Since $\PP'(E)\log(1/\PP(E))\le\Ent(\PP'\mid\PP)+\log2$ for any two probability measures and any event, we have, with $\PP$ the law of the Airy lines,
\[
 \varepsilon^2\log\PP\{\Pi_\varepsilon\in O\}\ge-\frac{\varepsilon^2\Ent(\PP'\mid\PP)+\varepsilon^2\log2}{\PP'(E)}.
\]
By \eqref{entropy}, \eqref{recovery} and $\|u_\varepsilon\|\le\|u\|$, the $\limsup$ of $\varepsilon^2\Ent(\PP'\mid\PP)$ is at most $I(\nu)+\frac14\|u\|^2=J(\Pi)$, and therefore
\[
 \liminf_{\varepsilon\to0}\varepsilon^2\log\PP\{\Pi_\varepsilon\in O\}\ge-J(\Pi).
\]
Since $\Pi\in O$ was arbitrary, this is the lower bound.

\textit{Upper bound.} Let $\mathcal C$ be a closed set of trajectory measures, and suppose that $-\varepsilon^2\log\PP\{\Pi_\varepsilon\in\mathcal C\}$ converges to a limit $d<\infty$ along a sequence $\varepsilon\to0$. It suffices to show that $d\ge\inf_{\mathcal C}J$. Let $Z^\varepsilon$ have the law of the Airy lines conditioned on $\{\Pi_\varepsilon\in\mathcal C\}$, whose relative entropy with respect to the law of the Airy lines is $-\log\PP\{\Pi_\varepsilon\in\mathcal C\}$.  We show in Lemma~\ref{P:lem:traj-conditioned} that $Z^\varepsilon$ are controlled lines \eqref{controlled-lines}, with the initial configuration $\zeta_\varepsilon=Z^\varepsilon(y_1)$ and a control $u_\varepsilon$ given by Lemma~\ref{lem:follmer}, and that, by the chain rule for relative entropy and \eqref{follmer},
\begin{equation}\label{cond-budget}
 -\varepsilon^2\log\PP\{\Pi_\varepsilon\in\mathcal C\}\ge\varepsilon^2\Ent\bigl(\zeta_\varepsilon\,\big|\,\Aib^\varepsilon(y_1)\bigr)+\frac14\E\|u_\varepsilon\|^2.
\end{equation}
 Hence \eqref{budget} holds along the sequence. By Theorem~\ref{thm:hydro}, along a subsequence the triples $(\nu^\varepsilon_{y_1},u_\varepsilon,\Pi_\varepsilon)$ of the controlled lines $Z^\varepsilon$ converge in law to $(\nu,u,\Pi)$,  and $\Pi\in\mathcal C$ almost surely, because $\mathcal C$ is closed. The right side of \eqref{cond-budget} is lower semicontinuous in this limit. First, $\liminf\E\|u_\varepsilon\|^2\ge\E\|u\|^2$, because the norm of $\Ltwo$ is lower semicontinuous for the weak topology. Second, $\liminf\varepsilon^2\Ent(\zeta_\varepsilon\mid\Aib^\varepsilon(y_1))\ge\E I(\nu)$, by the variational formula for the relative entropy and Varadhan's lemma for the principle of Proposition~\ref{prop:static} (Lemma~\ref{P:lem:traj-entropy}). Therefore
\[
 d\ge\E\Bigl[I(\nu)+\frac14\|u\|^2\Bigr]=\E J(\Pi)\ge\inf_{\mathcal C}J.
\]

\textit{Compactness.} Let $a<\infty$. By Proposition~\ref{prop:static}, the set of the pairs $(\nu,u)$ with $I(\nu)+\frac14\|u\|^2\le a$ is compact for the topology of $\Mp(\R)$ and the weak topology of $\Ltwo$. By Lemma~\ref{P:lem:traj-continuity}, the map from $(\nu,u)$ to the trajectory measure of the solution is continuous on this set, and $\{J\le a\}$ is its image.
\end{proof}
\subsection{The rate function in density and current}\label{ss:action}
In this subsection we prove the large deviation principle for the restriction of $\rho_\varepsilon$ to the strip $[y_1,y_2]\times\R$ (Proposition~\ref{cor:strip}).

Let $A\subset\R$ be an interval with nonempty interior. For measurable functions $\rho\ge0$ and $j$ on $A\times\R$ let
\begin{equation}\label{BA}
 \Bulk_A(\rho,j)=\int_A\int_\R\Bigl\{\frac{j^2}{4\rho}+g_t(z,\rho)\Bigr\}\diff z\,\diff y,
\end{equation}
with the conventions of \eqref{action} where $\rho=0$, so that $\Bulk_\R=\Bulk$. As in Section~\ref{sec:intro-ldp}, a \emph{pair of finite action on $A\times\R$} is a pair $(\rho,j)$ of such functions with $\Bulk_A(\rho,j)<\infty$ that satisfies \eqref{continuity} in the interior of $A\times\R$, in the sense of distributions.

\begin{lemma}\label{lem:pairs}
Let $(\rho,j)$ be a pair of finite action on $A\times\R$, and let $\bar A$ be the closure of $A$.
\begin{enumerate}[label=\textup{(\roman*)}]
\item There is exactly one family $(\nu_y)_{y\in\bar A}$ of measures in $\Mp(\R)$ that is continuous in $y$ and satisfies $\nu_y=\rho(y,z)\diff z$ for almost every $y\in A$.
\item If $(\rho,j')$ is also a pair of finite action on $A\times\R$, then $j'=j$ almost everywhere.
\end{enumerate}
\end{lemma}

We prove Lemma~\ref{lem:pairs} in Appendix~\ref{P:app:lda-variational}. We call $\nu_y$ the \emph{slice} of $(\rho,j)$ at $y$. For a pair $(\rho,j)$ of finite action on the strip $[y_1,y_2]\times\R$ let
\begin{equation}\label{strip-action}
 I_{y_1,y_2}(\rho,j)=\frac12I(\nu_{y_1})+\frac12I(\nu_{y_2})+\Bulk_{[y_1,y_2]}(\rho,j)\in[0,\infty].
\end{equation}
We show in Propositions~\ref{thm:halfplane} and~\ref{thm:relax} that $\frac12I(\nu)$ is the least action of a pair of finite action on a half-plane whose slice at the edge of the half-plane is $\nu$, so that $I_{y_1,y_2}(\rho,j)$ is the least action of a pair of finite action on $\R^2$ that is equal to $(\rho,j)$ on the strip (Proposition~\ref{prop:extension}).

\begin{proposition}\label{cor:strip}
As $\varepsilon\to0$, the restrictions of $\rho_\varepsilon$ to $[y_1,y_2]\times\R$ satisfy a large deviation principle with speed $\varepsilon^{-2}$ on the space $\Mp([y_1,y_2]\times\R)$ of positive locally finite measures on $[y_1,y_2]\times\R$, with the vague topology. The rate function is equal to $I_{y_1,y_2}(\rho,j)$ at the measure $\rho\,\diff y\,\diff z$ when $(\rho,j)$ is a pair of finite action on $[y_1,y_2]\times\R$, and to $+\infty$ at every other measure. Its sublevel sets are compact. The same holds for the restrictions of $\rho_\varepsilon$ to the open strip $(y_1,y_2)\times\R$, on $\Mp((y_1,y_2)\times\R)$.
\end{proposition}

We derive Proposition~\ref{cor:strip} from Theorem~\ref{thm:traj} by the contraction principle and the following correspondence between solutions of \eqref{controlled} and pairs of finite action.

\begin{proposition}\label{prop:control-action}
\begin{enumerate}[label=\textup{(\roman*)}]
\item Let $q$ be a solution of \eqref{controlled} with a control $u$, and let $\rho$ be its density. Then there is a function $j$ with $j=\rho\,\partial_yq$ at $z=q(y,m)$ for almost every $(y,m)$, and $(\rho,j)$ is a pair of finite action on $[y_1,y_2]\times\R$ whose slice at every $y$ is the image of Lebesgue measure under $q(y,\cdot)$. We call $(\rho,j)$ the \emph{pair} of $q$.
\item Let $(\rho,j)$ be a pair of finite action on $[y_1,y_2]\times\R$ with slices $\nu_y$ and $I(\nu_{y_1})<\infty$. Then there is exactly one solution $q$ of \eqref{controlled} whose pair is $(\rho,j)$. Moreover, $I(\nu_{y_2})<\infty$, and the trajectory measure $\Pi$ of $q$ has
\begin{equation}\label{control-action}
 J(\Pi)=I_{y_1,y_2}(\rho,j).
\end{equation}
\end{enumerate}
\end{proposition}

The hypothesis $I(\nu_{y_1})<\infty$ in Proposition~\ref{prop:control-action}\textup{(ii)} does not follow from the finiteness of the action: if $\chi\ge0$ is a nonzero function in $C_c^\infty(\R)$, then $(\rho_*+\chi,0)$ is a pair of finite action on the strip, and $I((\rho_*+\chi)\diff z)=+\infty$, because the logarithmic energy \eqref{log-energy} of a finite measure of nonzero total mass is infinite.

\begin{proof}[Proof of Proposition~\ref{cor:strip}]
For a trajectory measure $\Pi$ let $\mu_\Pi$ be the measure on $[y_1,y_2]\times\R$ with
\[
 \langle f,\mu_\Pi\rangle=\int\!\!\int_{y_1}^{y_2}f(y,\gamma(y))\diff y\,\Pi(\diff\gamma),\qquad f\in C_c([y_1,y_2]\times\R).
\]
The map $\Pi\mapsto\mu_\Pi$ is continuous, because the inner integral is a bounded continuous function of $\gamma$ that vanishes if $\max\gamma$ is below the support of $f$, and for $\Pi=\Pi_\varepsilon$ the measure $\mu_\Pi$ is the restriction of $\rho_\varepsilon$ to $[y_1,y_2]\times\R$. By Theorem~\ref{thm:traj} and the contraction principle, these restrictions satisfy a large deviation principle with the rate function $\eta\mapsto\inf\{J(\Pi):\mu_\Pi=\eta\}$, whose sublevel sets are compact. By Proposition~\ref{prop:control-action}, the trajectory measures $\Pi$ with $J(\Pi)<\infty$ are those of the solutions whose pairs $(\rho,j)$ have $I_{y_1,y_2}(\rho,j)<\infty$; for them $\mu_\Pi=\rho\,\diff y\,\diff z$ and $J(\Pi)=I_{y_1,y_2}(\rho,j)$, and $\rho$ determines $\Pi$. The rate function is therefore the one in the statement. The restriction of a measure from $[y_1,y_2]\times\R$ to $(y_1,y_2)\times\R$ is continuous, and a measure $\rho\,\diff y\,\diff z$ gives no mass to the sets $\{y=y_1\}$ and $\{y=y_2\}$, so the contraction principle also gives the last assertion.
\end{proof}

For a pair $(\rho,j)$ of finite action we write $v=j/\rho$ for its velocity, with $v=0$ where $\rho=0$, and $b$ for the drift of its density $\rho(y,\cdot)$, which has finite pressure for almost every $y$.

\begin{proof}[Proof of Proposition~\ref{prop:control-action}]
\textup{(i)} For almost every $y$ the image of Lebesgue measure under $q(y,\cdot)$ has the density $\rho(y,\cdot)$, so $q(y,\cdot)$ is strictly decreasing, and there is a function $v$ with $v(y,q(y,m))=\partial_yq(y,m)$; let $j=\rho v$. The change of variables $z=q(y,m)$ sends $\diff m$ to $\rho\,\diff z$ and $\partial_yq$ to $v$. Under this change of variables, the integral over $y$ and $m$ of the derivative in $y$ of $\varphi(y,q(y,m))$, which vanishes for $\varphi\in C_c^\infty((y_1,y_2)\times\R)$, becomes $\iint(\partial_y\varphi+v\,\partial_z\varphi)\,\rho\,\diff z\,\diff y$, so $(\rho,j)$ satisfies \eqref{continuity}. In the same way, since $u=\partial_yq-b$,
\begin{equation}\label{control-height}
 \|u\|^2=\int_{y_1}^{y_2}\!\!\int_\R\rho\,(v-b)^2\diff z\,\diff y,
\end{equation}
and $\iint j^2/\rho\,\diff z\,\diff y=\|\partial_yq\|^2$, which is finite because $\partial_yq=b+u$ by \eqref{integral-eq}; with \textup{(a)} of Definition~\ref{def:solution}, $(\rho,j)$ is therefore a pair of finite action. Finally, by \eqref{integral-eq}, $y\mapsto q(y,\cdot)-q(y_1,\cdot)$ is continuous in $L^2(\diff m)$ and $\sup_y\lvert q(y,\cdot)-q(y_1,\cdot)\rvert$ is square integrable, so the image of Lebesgue measure under $q(y,\cdot)$ is continuous in $y$. This image is $\rho(y,z)\diff z$ for almost every $y$, and hence the slice of $(\rho,j)$ at every $y$, by the uniqueness in Lemma~\ref{lem:pairs}\textup{(i)}.

\textup{(ii)} We pass from height to mass rank, as in Section~\ref{sec:intro-derivation}: let $q(y,\cdot)$ be the quantile function of the slice $\nu_y$. If $\rho$ is smooth and positive, then $N(y,q(y,m))=m$, where $N(y,z)=\nu_y((z,\infty))$ is the mass above the height $z$, and differentiating in $y$ gives $\rho\,\partial_yq=j$ at $z=q(y,m)$, because $\partial_yN=j$ and $\partial_zN=-\rho$ by \eqref{continuity}. In general, Lemma~\ref{prop:quantile} shows that $q$ can be chosen so that $\partial_yq(y,m)=v(y,q(y,m))$, with $y\mapsto q(y,m)$ absolutely continuous for almost every $m$ and $q(y,\cdot)$ nonincreasing with the image $\nu_y$ for every $y$. Then $u=\partial_yq-b$, with $b$ taken at the height $q(y,m)$, is in $\Ltwo$, because $(\rho,j)$ has finite action: by the change of variables, $\|\partial_yq\|^2=\iint j^2/\rho\,\diff z\,\diff y$, and, by \eqref{force-norm}, $b$ is square integrable, since the pressure of $\rho$ is integrable. By the definition of $u$, $q$ satisfies \eqref{integral-eq} with $\nu=\nu_{y_1}$, so $q$ is a solution with the control $u$ starting from $\nu_{y_1}$, and its pair is $(\rho,j)$. No other solution has the pair $(\rho,j)$: at every $y$, such a solution is nonincreasing in $m$ with the image $\nu_y$, and is therefore the quantile of $\nu_y$ for almost every $m$.

It remains to prove that $I(\nu_{y_2})<\infty$ and \eqref{control-action}, which we obtain from the reversibility of the Airy lines. For a trajectory measure $\Pi$ let $\hat\Pi$ be its image under the reversal $\gamma\mapsto\gamma(y_1+y_2-\,\cdot\,)$ of $y$. We first show that $J(\hat\Pi)=J(\Pi)$ for every trajectory measure $\Pi$. The map $\Pi\mapsto\hat\Pi$ is a homeomorphism of the space of trajectory measures, so by Theorem~\ref{thm:traj} the measures $\hat\Pi_\varepsilon$ satisfy a large deviation principle with the rate function $\Pi\mapsto J(\hat\Pi)$. By the reversibility of the Airy lines (Proposition~\ref{thm:diffusion}), $\hat\Pi_\varepsilon$ has the law of $\Pi_\varepsilon$, and the rate function of a large deviation principle is unique.

Now let $\Pi$ be the trajectory measure of $q$. By \eqref{J} and \eqref{control-height},
\begin{equation}\label{forward}
 J(\Pi)=I(\nu_{y_1})+\frac14\int_{y_1}^{y_2}\!\!\int_\R\rho\,(v-b)^2\diff z\,\diff y.
\end{equation}
Since $J(\hat\Pi)=J(\Pi)<\infty$, by the definition \eqref{J} of $J$ the measure $\hat\Pi$ is the trajectory measure of a solution $\hat q$ of \eqref{controlled} that starts from a measure at which $I$ is finite. The image of $\hat\Pi$ under $\gamma\mapsto\gamma(y)$ is $\nu_{y_1+y_2-y}$, so $\hat q(y,m)=q(y_1+y_2-y,m)$ for almost every $m$. Hence $\hat q$ starts from $\nu_{y_2}$, so that $I(\nu_{y_2})<\infty$, and its density, its velocity and its drift at $(y,z)$ are $\rho$, $-v$ and $b$ at $(y_1+y_2-y,z)$. After the substitution $y\mapsto y_1+y_2-y$ in the integral, \eqref{forward} for $\hat q$ is
\begin{equation}\label{backward}
 J(\Pi)=I(\nu_{y_2})+\frac14\int_{y_1}^{y_2}\!\!\int_\R\rho\,(v+b)^2\diff z\,\diff y.
\end{equation}
In the average of \eqref{forward} and \eqref{backward} the cross terms $\mp\frac12\rho\,v\,b$ cancel, as in \eqref{symmetric}. Since $\rho v^2=j^2/\rho$, the average is
\[
 J(\Pi)=\frac12I(\nu_{y_1})+\frac12I(\nu_{y_2})+\int_{y_1}^{y_2}\!\!\int_\R\Bigl\{\frac{j^2}{4\rho}+\frac14\rho\,b^2\Bigr\}\diff z\,\diff y,
\]
and the right side is $I_{y_1,y_2}(\rho,j)$, because $\frac14\int_\R\rho\,b^2\diff z=\int_\R g_t(z,\rho)\diff z$ for almost every $y$, by the identity \eqref{pressure-id} of Proposition~\ref{prop:pressure} below.
\end{proof}

\begin{proposition}\label{prop:pressure}
Let $\rho$ be a density of finite pressure with drift $b$, and let $\bar{\rho}=\rho-\rho_*$. Then $\bar{\rho}\in L^3(\R)\cap L^2(\R,\lvert z\rvert^{1/2}\diff z)$, and the limit \eqref{hilbert-improper} exists for $\nu(\diff w)=\bar{\rho}(w)\diff w$ at almost every $z$.{}
Moreover, $b\in L^2(\rho\,\diff z)$ and
\begin{equation}\label{pressure-id}
 \frac14\int_\R\rho\,b^2\diff z=\int_\R g_t(z,\rho(z))\diff z.
\end{equation}
Finally, the quantile function $q$ of $\rho\,\diff z$ is finite, and $q(m)-q_*(m)\to0$ as $m\to\infty$.
\end{proposition}

The identity \eqref{pressure-id}, which gives the second equality in \eqref{symmetric}, comes from the Cotlar identity $(\sH\bar{\rho})^2-\pi^2\bar{\rho}^2=2\sH(\bar{\rho}\,\sH\bar{\rho})$. We give the computation for $\bar{\rho}\in C_c^\infty(\R)$; in Appendix~\ref{P:app:lda-mass} we extend it to all densities of finite pressure and prove the other assertions of Proposition~\ref{prop:pressure}. Integrated against $\bar{\rho}$ and against $\rho_*$, the Cotlar identity gives
\begin{equation}\label{cotlar-pair}
 \int_\R\bar{\rho}(\sH\bar{\rho})^2\diff z=\frac{\pi^2}3\int_\R\bar{\rho}^3\diff z,\qquad
 \int_\R\rho_*(\sH\bar{\rho})^2\diff z=\pi^2\int_\R\rho_*\bar{\rho}^2\diff z+2\int_\R\sqrt{z_+/t}\;\bar{\rho}\,\sH\bar{\rho}\,\diff z.
\end{equation}
Both identities use that $\sH$ is skew-adjoint, that is, $\int_\R f\,\sH g\,\diff z=-\int_\R g\,\sH f\,\diff z$; in particular, $\int_\R\bar{\rho}\,\sH\bar{\rho}\,\diff z=0$. For the first identity we integrate the Cotlar identity against $\bar{\rho}$, and its right side becomes $2\int_\R\bar{\rho}\,\sH(\bar{\rho}\,\sH\bar{\rho})\diff z=-2\int_\R\bar{\rho}\,(\sH\bar{\rho})^2\diff z$. For the second identity we integrate the Cotlar identity against $\rho_*$. Since $\rho_*$ has infinite mass, we cut it off at the height $-\ell$, where its Hilbert transform is
\begin{equation}\label{finite-part}
 \mathrm{p.v.}\!\int_{-\ell}^0\frac{\rho_*(w)}{z-w}\diff w=\frac{2\sqrt\ell}{\pi\sqrt t}-\sqrt{z_+/t}+o(1)\qquad(\ell\to\infty),
\end{equation}
uniformly for $z$ in compact sets. The constant $\frac{2\sqrt\ell}{\pi\sqrt t}$ multiplies $\int_\R\bar{\rho}\,\sH\bar{\rho}\,\diff z=0$, so the right side of the Cotlar identity becomes
\[
 2\int_\R\rho_*\,\sH(\bar{\rho}\,\sH\bar{\rho})\diff z=-2\lim_{\ell\to\infty}\int_\R\Bigl(\frac{2\sqrt\ell}{\pi\sqrt t}-\sqrt{z_+/t}\Bigr)\bar{\rho}\,\sH\bar{\rho}\,\diff z=2\int_\R\sqrt{z_+/t}\;\bar{\rho}\,\sH\bar{\rho}\,\diff z.
\]
Finally, $\frac14\rho\,b^2=(\rho_*+\bar{\rho})\bigl(\sH\bar{\rho}-\sqrt{z_+/t}\bigr)^2$. Since $\rho_*(z)\,z_+=0$, the cross term of this square integrates to $-2\int_\R\sqrt{z_+/t}\;\bar{\rho}\,\sH\bar{\rho}\,\diff z$, which cancels the last term of \eqref{cotlar-pair}, and
\[
 \frac14\int_\R\rho\,b^2\diff z=\int_\R\Bigl\{\pi^2\rho_*\bar{\rho}^2+\frac{\pi^2}3\bar{\rho}^3+\frac{z_+}t\bar{\rho}\Bigr\}\diff z.
\]
The integrand on the right is $g_t(z,\rho_*+\bar{\rho})$, by the first expression in \eqref{pressure}.

\subsection{From the strip to the plane}\label{ss:plane}
In this subsection we prove Theorem~\ref{thm:ldp}. By the Dawson--G\"artner theorem, the measures $\rho_\varepsilon$ satisfy a large deviation principle on $\Mp(\R^2)$ whose rate function is the supremum over $n$ of the rate functions of Proposition~\ref{cor:strip} on the strips $(-n,n)\times\R$. To show that this supremum is the action $\Bulk$, we bound the terms $\frac12I(\nu_{y_1})$ and $\frac12I(\nu_{y_2})$ of \eqref{strip-action} by the action outside the strip.

\begin{proposition}\label{thm:halfplane}
Let $(\rho,j)$ be a pair of finite action on $\R^2$ with slices $\nu_y$. Then, for every $y\in\R$,
\begin{equation}\label{halfplane-ineq}
 \frac12I(\nu_y)\le\Bulk_{(-\infty,y]}(\rho,j)\qquad\text{and}\qquad\frac12I(\nu_y)\le\Bulk_{[y,\infty)}(\rho,j).
\end{equation}
The first inequality holds also for a pair of finite action on $(-\infty,y]\times\R$, and the second for a pair of finite action on $[y,\infty)\times\R$.
\end{proposition}

Let $(\rho,j)$ be a pair of finite action on $\R^2$, and let $y_1<y_2$. The terms $\frac12I(\nu_{y_1})$ and $\frac12I(\nu_{y_2})$ of \eqref{strip-action} are nonnegative, and by \eqref{halfplane-ineq} they are at most $\Bulk_{(-\infty,y_1]}(\rho,j)$ and $\Bulk_{[y_2,\infty)}(\rho,j)$. Therefore
\begin{equation}\label{strip-below-plane}
 \Bulk_{[y_1,y_2]}(\rho,j)\le I_{y_1,y_2}(\rho,j)\le\Bulk(\rho,j).
\end{equation}

\begin{proof}[Proof of Theorem~\ref{thm:ldp}]
For $\mu\in\Mp(\R^2)$ we write $\Bulk(\mu)$ for the function in Theorem~\ref{thm:ldp}: $\Bulk(\mu)=\Bulk(\rho,j)$ if $\mu=\rho\,\diff y\,\diff z$ for a pair $(\rho,j)$ of finite action on $\R^2$, and $\Bulk(\mu)=+\infty$ otherwise. In the same way, we write $I_{y_1,y_2}(\eta)$ for the rate function of Proposition~\ref{cor:strip} at a measure $\eta$ on the closed strip $[y_1,y_2]\times\R$ or on the open strip $(y_1,y_2)\times\R$.

The restriction maps from $\Mp((-n-1,n+1)\times\R)$ to $\Mp((-n,n)\times\R)$ are continuous, and $\Mp(\R^2)$ is the projective limit of these spaces. By Proposition~\ref{cor:strip}, the restrictions of $\rho_\varepsilon$ to the open strips $(-n,n)\times\R$ satisfy large deviation principles with speed $\varepsilon^{-2}$ and the rate functions $I_{-n,n}$, whose sublevel sets are compact. By the Dawson--G\"artner theorem \cite[Theorem~4.6.1]{DemboZeitouni}, the measures $\rho_\varepsilon$ satisfy a large deviation principle on $\Mp(\R^2)$ with speed $\varepsilon^{-2}$ and the rate function $\mu\mapsto\sup_nI_{-n,n}(\mu_n)$, where $\mu_n$ is the restriction of $\mu$ to $(-n,n)\times\R$, and the sublevel sets of this rate function are compact.

We now show that $\sup_nI_{-n,n}(\mu_n)=\Bulk(\mu)$ for every $\mu\in\Mp(\R^2)$. If $\mu=\rho\,\diff y\,\diff z$ for a pair $(\rho,j)$ of finite action on $\R^2$, then $I_{-n,n}(\mu_n)=I_{-n,n}(\rho,j)$, and $\sup_nI_{-n,n}(\rho,j)=\Bulk(\rho,j)$ by \eqref{strip-below-plane}, because $\Bulk_{[-n,n]}(\rho,j)$ increases to $\Bulk(\rho,j)$ as $n\to\infty$. Conversely, let $\sup_nI_{-n,n}(\mu_n)$ be finite. Then, for every $n$, $\mu_n=\rho_n\,\diff y\,\diff z$ for a pair $(\rho_n,j_n)$ of finite action on $[-n,n]\times\R$ with $\Bulk_{[-n,n]}(\rho_n,j_n)\le I_{-n,n}(\mu_n)$. On $(-n,n)\times\R$ we have $\rho_{n+1}=\rho_n$ almost everywhere, and therefore $j_{n+1}=j_n$, by Lemma~\ref{lem:pairs}(ii). Hence there is a pair $(\rho,j)$ on $\R^2$ that satisfies \eqref{continuity} and is equal to $(\rho_n,j_n)$ on $(-n,n)\times\R$ for every $n$. Then $\mu=\rho\,\diff y\,\diff z$, and $\Bulk(\rho,j)=\lim_n\Bulk_{[-n,n]}(\rho,j)<\infty$, which is the case already treated.

The function $\Bulk$ on $\Mp(\R^2)$ is convex, because \eqref{continuity} is linear and the integrand of \eqref{action} is a convex function of $(\rho,j)$. By the first form of the pressure in \eqref{pressure}, $\Bulk(\rho,j)=0$ if and only if $\rho=\rho_*$ and $j=0$ almost everywhere.
\end{proof}

It remains to prove Proposition~\ref{thm:halfplane}. For a pair of finite action on $\R^2$ with $y\mapsto(\rho(y,\cdot)-\rho_*,j(y,\cdot))$ smooth from $\R$ to $L^3(\R)\times L^{3/2}(\R)$ and with $(\rho,j)=(\rho_*,0)$ outside a compact set, \eqref{halfplane-ineq} follows from the identity
\[
 \frac{\diff}{\diff y}I(\nu_y)=-\int_\R j\,b\,\diff z,
\]
which is obtained from the definition \eqref{static-rate} of $I$ by differentiating in $y$, substituting $\partial_y\rho=-\partial_zj$ and integrating by parts in $z$. By the Cauchy--Schwarz inequality and \eqref{pressure-id},
\[
 \frac12\Bigl\lvert\frac{\diff}{\diff y}I(\nu_y)\Bigr\rvert\le\Bigl(\int_\R\frac{j^2}\rho\diff z\Bigr)^{1/2}\Bigl(\int_\R g_t(z,\rho)\diff z\Bigr)^{1/2}\le\int_\R\Bigl\{\frac{j^2}{4\rho}+g_t(z,\rho)\Bigr\}\diff z.
\]
Since $I(\nu_y)=0$ for $\lvert y\rvert$ large, integrating over $(-\infty,y]$ and over $[y,\infty)$ gives \eqref{halfplane-ineq}. In Appendix~\ref{P:app:lda-endpoint} we extend \eqref{halfplane-ineq} to all pairs of finite action on $\R^2$ by approximation, using that $I$ is lower semicontinuous. The last assertion of Proposition~\ref{thm:halfplane} follows from the first by reflection: a pair $(\rho,j)$ of finite action on $[y,\infty)\times\R$ extends to a pair of finite action on $\R^2$, equal to $(\rho,-j)(2y-y',z)$ at the points $(y',z)$ with $y'<y$, and similarly for a pair on $(-\infty,y]\times\R$.

We end this subsection with two results that explain the terms $\frac12I(\nu_{y_1})$ and $\frac12I(\nu_{y_2})$ of \eqref{strip-action}; they are not used in the rest of the paper. The bounds \eqref{halfplane-ineq} are attained, by the solution of \eqref{controlled} with the control $0$.

\begin{proposition}\label{thm:relax}
Let $\nu\in\Mp(\R)$ with $I(\nu)<\infty$. There is exactly one function $q$ on $[0,\infty)\times(0,\infty)$ that, on every strip $0\le y\le Y$, is the solution of \eqref{controlled} with the control $0$ starting from $\nu$. Its density $\rho$ and the current $j=\rho\,b$ form a pair of finite action on $[0,\infty)\times\R$, with slices $\nu_y$ and $\nu_0=\nu$. For every $Y>0$,
\begin{equation}\label{dissipation}
 I(\nu_Y)+\int_0^Y\!\!\int_\R\rho\,b^2\diff z\,\diff y=I(\nu),
\end{equation}
$I(\nu_Y)\to0$ as $Y\to\infty$, and
\begin{equation}\label{relax-min}
 \Bulk_{[0,\infty)}(\rho,j)=\frac12I(\nu)=\min\Bulk_{[0,\infty)}(\rho',j'),
\end{equation}
where the minimum is over the pairs $(\rho',j')$ of finite action on $[0,\infty)\times\R$ whose slice at $y=0$ is $\nu$. The pair $(\rho,j)$ is the only minimizer.
\end{proposition}

\begin{proof}
By Proposition~\ref{prop:exist}, for every $Y>0$ there is exactly one solution on $0\le y\le Y$ with the control $0$ starting from $\nu$, and these solutions agree on their common strips, so that they define one function $q$. By Proposition~\ref{prop:control-action}(i), $(\rho,j)$ is a pair of finite action on every strip $[0,Y]\times\R$, with $j=\rho\,b$ and $\nu_0=\nu$.

Let $Y>0$, and let $(\rho',j')$ be a pair of finite action on $[0,Y]\times\R$ whose slice at $y=0$ is $\nu$, with the slices $\nu'_y$, the velocity $v'$ and the drift $b'$. The two expressions \eqref{forward} and \eqref{control-action} for $J$ give
\begin{equation}\label{relax-Y}
 \Bulk_{[0,Y]}(\rho',j')=\frac12\bigl\{I(\nu)-I(\nu'_Y)\bigr\}+\frac14\int_0^Y\!\!\int_\R\rho'\,(v'-b')^2\diff z\,\diff y.
\end{equation}
For $(\rho,j)$ the last term vanishes, because $v=b$, and $\Bulk_{[0,Y]}(\rho,j)=\frac12\int_0^Y\!\int_\R\rho\,b^2\diff z\,\diff y$ by \eqref{pressure-id}, so that \eqref{relax-Y} becomes \eqref{dissipation}. In particular $\Bulk_{[0,\infty)}(\rho,j)\le\frac12I(\nu)$, and $(\rho,j)$ is a pair of finite action on $[0,\infty)\times\R$.

Now let $(\rho',j')$ be a pair of finite action on $[0,\infty)\times\R$ whose slice at $y=0$ is $\nu$. Then \eqref{relax-Y} holds for every $Y>0$. By Proposition~\ref{thm:halfplane}, $\frac12I(\nu'_Y)\le\Bulk_{[Y,\infty)}(\rho',j')$, which tends to $0$ as $Y\to\infty$; for $(\rho,j)$ this is the limit $I(\nu_Y)\to0$. Letting $Y\to\infty$ in \eqref{relax-Y} gives
\[
 \Bulk_{[0,\infty)}(\rho',j')=\frac12I(\nu)+\frac14\int_0^\infty\!\!\int_\R\rho'\,(v'-b')^2\diff z\,\diff y.
\]
Hence $\Bulk_{[0,\infty)}(\rho',j')\ge\frac12I(\nu)$, with equality for $(\rho,j)$. If equality holds for $(\rho',j')$, then on every strip $0\le y\le Y$ the solution of Proposition~\ref{prop:control-action}(ii) for $(\rho',j')$ has the control $0$, by \eqref{control-height}. This solution is therefore $q$, by Proposition~\ref{prop:unique}, and $(\rho',j')=(\rho,j)$.
\end{proof}

By Propositions~\ref{thm:halfplane} and~\ref{thm:relax}, the rate function on a strip is the least action of an extension to the plane.

\begin{proposition}\label{prop:extension}
Let $y_1<y_2$. Every pair $(\rho,j)$ of finite action on $[y_1,y_2]\times\R$ with $I_{y_1,y_2}(\rho,j)<\infty$ is the restriction of a pair of finite action on $\R^2$ whose action is $I_{y_1,y_2}(\rho,j)$. Consequently, for every $\eta\in\Mp([y_1,y_2]\times\R)$,
\begin{equation}\label{extension}
 I_{y_1,y_2}(\eta)=\inf\bigl\{\Bulk(\mu):\ \mu\in\Mp(\R^2),\ \mu|_{[y_1,y_2]\times\R}=\eta\bigr\},
\end{equation}
and the infimum is attained if it is finite.
\end{proposition}

\begin{proof}
Let $(\rho^-,j^-)$ and $(\rho^+,j^+)$ be the pairs of Proposition~\ref{thm:relax} for the measures $\nu_{y_1}$ and $\nu_{y_2}$. Let $(\rho^{\rm ext},j^{\rm ext})$ be equal to $(\rho,j)$ on $[y_1,y_2]\times\R$, to $(\rho^+(y-y_2,z),j^+(y-y_2,z))$ for $y>y_2$, and to $(\rho^-(y_1-y,z),-j^-(y_1-y,z))$ for $y<y_1$. The slices of the three pieces agree at $y=y_1$ and at $y=y_2$, so $(\rho^{\rm ext},j^{\rm ext})$ satisfies \eqref{continuity} on $\R^2$, and by \eqref{relax-min}
\[
 \Bulk(\rho^{\rm ext},j^{\rm ext})=\frac12I(\nu_{y_1})+\Bulk_{[y_1,y_2]}(\rho,j)+\frac12I(\nu_{y_2})=I_{y_1,y_2}(\rho,j).
\]
This proves the first assertion, which gives \eqref{extension} with $\ge$ in place of the equality, and the attainment. The inequality $\le$ is the second inequality in \eqref{strip-below-plane}.
\end{proof}
\subsection{The limit of the free energy}\label{ss:laplace}
In this subsection we prove Theorem~\ref{thm:laplace}, and we state the properties of the minimum $F_0(U)$ and of its minimizer that are used in the rest of the paper. The limit in \eqref{F0} is contained in the following theorem.

\begin{theorem}\label{thm:laplace-full}
Let $c_0>0$ and $C_0,M<\infty$, and let $U$ be a measurable function on $\R^2$ with $\lvert U\rvert\le M$ that vanishes outside $\{z\ge c_0y^2-C_0\}$. Then $F_\varepsilon(U)$ is finite for $\varepsilon>0$, and $F_\varepsilon(U)\to F_0(U)$ as $\varepsilon\to0$. The convergence is uniform for $U$ in every set of such functions that is compact in $L^1_{\rm loc}(\R^2)$ and for $t$ in every compact subset of $(0,\infty)$. Moreover, $F_0$ is continuous on the set of such functions for the convergence in $L^1_{\rm loc}(\R^2)$.
\end{theorem}

For $U\in C_c(\R^2)$ the convergence follows from Theorem~\ref{thm:ldp} by Varadhan's lemma, which requires a bound on the exponential moments of $\langle U,\rho_\varepsilon\rangle$. We prove the following bound in Appendix~\ref{P:app:lda-laplace}.

\begin{lemma}\label{lem:weighted}
Let $s,\kappa,M>0$, and let $U$ be a measurable function on $\R^2$ with $0\le U\le M$. Then, for $\varepsilon>0$,
\begin{equation}\label{weighted}
 \varepsilon^2\log\E\exp\bigl\{\kappa\varepsilon^{-2}\langle U,\rho_\varepsilon\rangle\bigr\}\le\frac\kappa{\sqrt{4\pi s}}\exp\Bigl\{s\kappa M+\frac{\varepsilon^2s^3}{12t^2}\Bigr\}\int_{\R^2}e^{-sz/t}U\,\diff y\,\diff z,
\end{equation}
and, for every pair $(\rho,j)$ of finite action on $\R^2$,
\begin{equation}\label{weighted-action}
 \kappa\int_{\R^2}U\rho\,\diff y\,\diff z\le\Bulk(\rho,j)+\frac\kappa{\sqrt{4\pi s}}e^{s\kappa M}\int_{\R^2}e^{-sz/t}U\,\diff y\,\diff z.
\end{equation}
\end{lemma}

\begin{proof}[Proof of the convergence in Theorem~\ref{thm:laplace-full} for $U\in C_c(\R^2)$]
The function $\mu\mapsto\langle U,\mu\rangle$ is continuous on $\Mp(\R^2)$, and by \eqref{weighted} applied to $\lvert U\rvert$ with $\kappa=2$ and $s=1$,
\[
 \limsup_{\varepsilon\to0}\varepsilon^2\log\E\exp\bigl\{2\varepsilon^{-2}\lvert\langle U,\rho_\varepsilon\rangle\rvert\bigr\}<\infty.
\]
Varadhan's lemma \cite[Theorem~4.3.1]{DemboZeitouni} therefore applies to the large deviation principle of Theorem~\ref{thm:ldp}, and gives $F_\varepsilon(U)\to\inf_\mu\{\Bulk(\mu)+\langle U,\mu\rangle\}=F_0(U)$.
\end{proof}

We prove the rest of Theorem~\ref{thm:laplace-full} in Appendix~\ref{P:app:lda-laplace}, by approximating $U$ by functions in $C_c(\R^2)$. The approximation uses a bound for $\lvert F_\varepsilon(U)-F_\varepsilon(\tilde U)\rvert$, uniform in $0\le\varepsilon\le1$, in terms of $\int e^{-z/t}\lvert U-\tilde U\rvert\diff y\,\diff z$, which is finite because $e^{-z/t}$ is integrable over $\{z\ge c_0y^2-C_0\}$. The bound follows from Lemma~\ref{lem:weighted} and from the concavity and the monotonicity of $F_\varepsilon$ in $U$.

The minimum in \eqref{F0} is attained at exactly one pair, by the following lemma.

\begin{lemma}\label{lem:minimizer}
Let $c_0>0$ and $C_0,M<\infty$, and let $U$ be a measurable function on $\R^2$ with $\lvert U\rvert\le M$ that vanishes outside $\{z\ge c_0y^2-C_0\}$. There is a constant $C_U$, which depends on $U$ only through $c_0$, $C_0$ and $M$, such that
\begin{equation}\label{coercive}
 \Bigl\lvert\int_{\R^2}U\rho\,\diff y\,\diff z\Bigr\rvert\le\frac12\Bulk(\rho,j)+C_U
\end{equation}
for every pair $(\rho,j)$ of finite action on $\R^2$. The infimum $F_0(U)$ in \eqref{F0} is finite and is attained at exactly one pair $(\rho_U,j_U)$, and $\Bulk(\rho_U,j_U)\le4C_U$.
\end{lemma}

We prove Lemma~\ref{lem:minimizer} in Appendix~\ref{P:app:lda-variational}. The measure $\rho_U\,\diff y\,\diff z$ is the limit of $\rho_\varepsilon$ under the weight $\exp\{-\varepsilon^{-2}\langle U,\rho_\varepsilon\rangle\}$ of \eqref{free-energy}, in the following sense.

\begin{corollary}\label{cor:tilt}
Let $U\in C_c(\R^2)$ be real, and let $\PP^U_\varepsilon$ be the probability measure whose density with respect to the law of the Airy lines $\Aib^\varepsilon_i$ is proportional to $\exp\{-\varepsilon^{-2}\langle U,\rho_\varepsilon\rangle\}$. Then, for every neighbourhood $O$ of $\rho_U\,\diff y\,\diff z$ in $\Mp(\R^2)$,
\[
 \limsup_{\varepsilon\to0}\varepsilon^2\log\PP^U_\varepsilon\{\rho_\varepsilon\notin O\}<0.
\]
\end{corollary}

The proof of Theorem~\ref{thm:kp} uses that $\rho_U$ depends continuously on $U$ and is the derivative of $F_0$ in $U$.

\begin{lemma}\label{lem:stability}
Let $U,\tilde U\in C_c(\R^2)$ be real, and let $\rho=\rho_U$ and $\tilde\rho=\rho_{\tilde U}$ be the densities of the minimizers of Lemma~\ref{lem:minimizer}. Then
\begin{equation}\label{stability}
 \pi^2\int_{\R^2}(\rho+\tilde\rho)(\rho-\tilde\rho)^2\diff y\,\diff z\le\int_{\R^2}(\tilde U-U)(\rho-\tilde\rho)\diff y\,\diff z,
 \qquad
 \|\rho-\tilde\rho\|_3^2\le\pi^{-2}\|U-\tilde U\|_{3/2}.
\end{equation}
Moreover, for every real $U_1\in C_c(\R^2)$ the function $\lambda\mapsto F_0(U+\lambda U_1)$ is continuously differentiable on $\R$, and
\begin{equation}\label{F0-derivative}
 \frac{\diff}{\diff\lambda}F_0(U+\lambda U_1)=\int_{\R^2}U_1\,\rho_{U+\lambda U_1}\diff y\,\diff z.
\end{equation}
\end{lemma}

We prove Corollary~\ref{cor:tilt} and Lemma~\ref{lem:stability} in Appendix~\ref{P:app:lda-laplace}.

\textit{The dual problem.} In Section~\ref{A:sec:ll} and Appendix~\ref{B:app:shock} we compute $F_0(U)$ for particular potentials through a dual formula, in which a function $h$ is a multiplier for the constraint \eqref{continuity}.  Let $U$ be as in Lemma~\ref{lem:minimizer} and $h\in C_c^\infty(\R^2)$. For a pair $(\rho,j)$ of finite action on $\R^2$, \eqref{continuity} gives $\int(\rho\,\partial_yh+j\,\partial_zh)\diff y\,\diff z=0$, so that $\Bulk(\rho,j)+\int U\rho\,\diff y\,\diff z$ is the integral over $\R^2$ of
\begin{equation}\label{dual-integrand}
 \frac{j^2}{4\rho}+g_t(z,\rho)+U\rho-\rho\,\partial_yh-j\,\partial_zh.
\end{equation}
At each point $(y,z)$, the minimum of \eqref{dual-integrand} over $j\in\R$ is attained at $j=2\rho\,\partial_zh$ and, by the second form of the pressure in \eqref{pressure}, is equal to $\frac{\pi^2}3\rho^3-\Xi_{U,h}\rho+\fp(-z/t)$, where
\begin{equation}\label{fp}
 \Xi_{U,h}=\partial_yh+(\partial_zh)^2-\frac zt-U,\qquad
 \fp(u)=\frac2{3\pi}(u_+)^{3/2}=\sup_{\rho\ge0}\Bigl\{u\rho-\frac{\pi^2}3\rho^3\Bigr\}.
\end{equation}
By the second expression for $\fp$ in \eqref{fp}, the minimum of \eqref{dual-integrand} over $j\in\R$ and $\rho\ge0$ is therefore $\fp(-z/t)-\fp(\Xi_{U,h})$, the integrand of the dual functional
\begin{equation}\label{dual-def}
 \mathcal P_U(h)=\int_{\R^2}\bigl\{\fp(-z/t)-\fp(\Xi_{U,h})\bigr\}\diff y\,\diff z.
\end{equation}

\begin{lemma}\label{lem:dual}
Let $U$ be as in Lemma~\ref{lem:minimizer} and let $h\in C_c^\infty(\R^2)$. The integrand of $\mathcal P_U(h)$ vanishes outside a compact set, and for every pair $(\rho,j)$ of finite action on $\R^2$,
\begin{equation}\label{gap}
 \Bulk(\rho,j)+\int_{\R^2}U\rho\,\diff y\,\diff z-\mathcal P_U(h)
 =\int_{\R^2}\Bigl\{\frac{(j-2\rho\,\partial_zh)^2}{4\rho}+\frac{\pi^2}3\rho^3-\Xi_{U,h}\rho+\fp(\Xi_{U,h})\Bigr\}\diff y\,\diff z\ge0.
\end{equation}
Moreover,
\begin{equation}\label{dual}
 F_0(U)=\sup_{h\in C_c^\infty(\R^2)}\mathcal P_U(h).
\end{equation}
\end{lemma}

\begin{proof}[Proof of the first two assertions]
Outside the support of $h$ we have $\Xi_{U,h}=-z/t-U$. The integrand of $\mathcal P_U(h)$ therefore vanishes outside the union of the support of $h$ and the set $\{c_0y^2-C_0\le z<tM\}$, which is bounded.

Next we prove \eqref{gap}. We expand the square, in which $\rho(\partial_zh)^2$ cancels against the same term of $\Xi_{U,h}\rho$, and use the second form of the pressure in \eqref{pressure}. The integrand on the right of \eqref{gap} is then \eqref{dual-integrand} minus the integrand of $\mathcal P_U(h)$, also on $\{\rho=0\}$, where $j=0$ almost everywhere.
Each term of this difference is integrable: $U\rho$ by \eqref{coercive} for $\lvert U\rvert$, and $\rho\,\partial_yh+j\,\partial_zh$ by Lemma~\ref{lem:compact}, since $h$ has compact support. By \eqref{continuity}, $\int(\rho\,\partial_yh+j\,\partial_zh)\diff y\,\diff z=0$, and this proves the equality in \eqref{gap}. The integrand on the right of \eqref{gap} is nonnegative, because $\fp(\Xi_{U,h})\ge\Xi_{U,h}\rho-\frac{\pi^2}3\rho^3$ by \eqref{fp}.
\end{proof}

We prove \eqref{dual} in Appendix~\ref{P:app:lda-variational}. The integrand on the right of \eqref{gap} vanishes exactly when $j=2\rho\,\partial_zh$, $\pi^2\rho^2=\Xi_{U,h}$ where $\rho>0$, and $\Xi_{U,h}\le0$ where $\rho=0$. Consequently, if a pair $(\rho,j)$ of finite action on $\R^2$ and a function $h\in C_c^\infty(\R^2)$ satisfy these three conditions almost everywhere, then $(\rho,j)$ is the minimizer $(\rho_U,j_U)$ and $h$ attains the supremum in \eqref{dual}.

\section{The connection with Lax--Levermore}\label{A:sec:ll}

We first prove the Lax--Levermore formula for bounded, compactly supported nonpositive data. For data of both signs, Theorem~\ref{thm:signed} expresses the free energy as a limit of differences of two such spectral values. We then evaluate this limit as a single variational problem.

\subsection{Nonpositive data}\label{A:ss:np}

For a measure $\eta(\diff k,\diff s)$ on $(0,\infty)\times\R$ we write $\bar\eta$ for its $k$-marginal. For a function $h$ on $\R$ we write $\partial_r^{-2}h(r)=\int_r^\infty(u-r)h(u)\diff u$, which is the operator $\partial_r^{-1}$ of (\ref{KP}) applied twice.

Let $V\le0$ be bounded and measurable with support in $[s_-,s_+]$.

\begin{proposition}\label{A:prop:ll}
Let $t\ge0$ and $r\in\R$.
\begin{enumerate}[label=\textup{(\roman*)}]
\item The supremum in \textup{(\ref{Jspec})} is attained, and all the maximizers have the same $k$-marginal, which we denote by $\bar\eta_{t,r}$.
\item The function $\Jspec(\cdot,\cdot\,;V)$ is continuously differentiable on $[0,\infty)\times\R$, with a one-sided derivative in $t$ at $t=0$, and
\begin{equation}\label{A:J-derivative}
 \partial_r\Jspec(t,r;V)=-2\int k\,\bar\eta_{t,r}(\diff k),\qquad\partial_t\Jspec(t,r;V)=\frac23\int k^3\,\bar\eta_{t,r}(\diff k).
\end{equation}
\item $\Jspec(0,r;V)=-\frac12\partial_r^{-2}V(r)$, and the population $\mathbf 1\{s\ge r\}\,\sigma_V$ is a maximizer at $(0,r)$.
\end{enumerate}
\end{proposition}

We prove Proposition~\ref{A:prop:ll} in Appendix~\ref{A:app:ll}. If two maximizers had distinct $k$-marginals, their difference $\nu$ would have strictly positive interaction energy $\lEG(\nu)=\iint G(k,k')\,\nu(\diff k)\nu(\diff k')$ by Lemma~\ref{A:lem:energy}. Their average would then have strictly larger value in \mbox{\eqref{Jspec}}, proving uniqueness of the marginal in \textup{(i)}. By \eqref{A:J-derivative} and Theorems~\ref{thm:kdv} and~\ref{thm:ll}, the weak limit of $\phi_\varepsilon(t)$ for $t>0$ is $-2\partial_r^2\Jspec(t,\cdot\,;V)=4\partial_r\!\int k\,\bar\eta_{t,r}(\diff k)$.

The following theorem extends the multisoliton approximation of Lax and Levermore \cite{LaxLevermoreI} from a smooth single well to bounded, compactly supported nonpositive data.

\begin{theorem}\label{A:thm:multisoliton}
Let $V$ be as above and not almost everywhere zero, and let $n_\varepsilon=\lfloor\varepsilon^{-1}\sigma_V((0,\infty)\times\R)\rfloor$. There are points $(k_i,s_i)$, $i\ge1$, with distinct $k_i>0$, such that the functions $\tau_\varepsilon$ given by \textup{(\ref{tau})} with $n=n_\varepsilon$ and $\theta^0_i=\theta_V^0(k_i,s_i)$ satisfy, as $\varepsilon\to0$,
\begin{equation}\label{A:multisoliton-limit}
 \varepsilon^2\log\tau_\varepsilon\to\Jspec(\cdot,\cdot\,;V)\quad\text{uniformly on compact subsets of }[0,\infty)\times\R,
 \qquad V_\varepsilon\to V\quad\text{in }L^2(\R),
\end{equation}
where $V_\varepsilon=-2\varepsilon^2\partial_r^2\log\tau_\varepsilon(0,\cdot)$.
\end{theorem}

The proof of Theorem~\ref{A:thm:multisoliton} is in Appendix~\ref{A:app:multisoliton}; the points $(k_i,s_i)$ are a realization of the samples of Section~\ref{sec:intro-kdv}.

The reason for the first limit in \eqref{A:multisoliton-limit} is the following. By (\ref{tau-subsets}), $\tau_\varepsilon$ is a sum of $2^{n_\varepsilon}$ positive terms, one for each subset $\Lambda$ of $\{1,\dots,n_\varepsilon\}$, and $\varepsilon^2$ times the logarithm of the term of $\Lambda$ is
\begin{equation}\label{A:L-eps}
 \cL_\varepsilon(\Lambda)=2\varepsilon\sum_{i\in\Lambda}\Bigl(\theta_V^0(k_i,s_i)-rk_i+\frac t3k_i^3\Bigr)-\varepsilon^2\sum_{\substack{i,l\in\Lambda\\ i\ne l}}G(k_i,k_l).
\end{equation}
 The sum defining $\tau_\varepsilon$ lies between its largest term and $2^{n_\varepsilon}$ times that term. Taking logarithms gives

\begin{equation}\label{A:max-subsets}
 0\le\varepsilon^2\log\tau_\varepsilon(t,r)-\max_\Lambda\cL_\varepsilon(\Lambda)\le\varepsilon^2n_\varepsilon\log2.
\end{equation}
Since $n_\varepsilon=O(\varepsilon^{-1})$, the error is $O(\varepsilon)$. It therefore suffices to find the limit of the maximum over subsets. As noted in Section~\ref{sec:intro-kdv}, $\cL_\varepsilon(\Lambda)$ is   the spectral objective $\cL_{t,r}$ of \eqref{Jspec} evaluated at $\varepsilon\sum_{i\in\Lambda}\delta_{(k_i,s_i)}$ without its diagonal terms. Almost surely every weak subsequential limit of the selected measures is dominated by $\sigma_V$. Conversely, fix a population $\eta$ and a Borel version $n$ of $\diff\eta/\diff\sigma_V$ with $0\le n\le1$ before sampling the states. Given the states, keep the points independently with probabilities $n(k_i,s_i)$. The selected measures converge weakly to $\eta$ almost surely. We use this construction for one maximizer at each rational pair $(t,r)$. From this we show in Appendix~\mbox{\ref{A:app:multisoliton}} that the maximum in \mbox{\eqref{A:max-subsets}} converges to \mbox{$\Jspec(t,r;V)$}.

The second limit in \eqref{A:multisoliton-limit} follows from the first at $t=0$, which with Proposition~\ref{A:prop:ll}\textup{(iii)} gives $V_\varepsilon\to V$ in the sense of distributions, and from the identity $\|V_\varepsilon\|_2^2=\frac{16}3\,\varepsilon\sum_{i\le n_\varepsilon}k_i^3$ of Lemma~\ref{A:lem:soliton}, whose right side tends to $\frac{16}3\int k^3\,\bar\sigma_V(\diff k)=\|V\|_2^2$ by \eqref{A:moments} and the strong law. Boundedness of the norms upgrades distributional convergence to weak $L^2$ convergence, by density of $C_c^\infty(\R)$ in $L^2$. Convergence of the norms then gives strong convergence.

To prove Theorem~\ref{thm:ll}, we replace $V_\varepsilon$ by $V$ in the free energy, using two bounds of Appendix~\ref{C:app:kdv}. Let $\Sexp$ be the space of real Schwartz functions $V$ on $\R$ such that, for some $\delta>0$, $e^{\delta r}\partial_r^jV(r)$ is bounded on $[0,\infty)$ for every $j\ge0$. By Lemma~\ref{A:lem:soliton}, $V_\varepsilon\in\Sexp$. Proposition~\ref{C:prop:representation} gives finiteness of the expectation in \eqref{free-energy} for the potential $(V_\varepsilon)_{t,r}(y,z)=V_\varepsilon(r+y^2/t-z)$. Thus we may write $F_\varepsilon(t,r;V_\varepsilon)=F_\varepsilon((V_\varepsilon)_{t,r})$. For $t>0$ and $r\in\R$,
\begin{equation}\label{A:soliton-F}
 F_\varepsilon(t,r;V_\varepsilon)=-\varepsilon^2\log\tau_\varepsilon(t,r),\qquad\tfrac12\partial_r^{-2}V_\varepsilon(r)=-\varepsilon^2\log\tau_\varepsilon(0,r).
\end{equation}
For initial data $V_1,V_2$, each either in $\Sexp$ or bounded, measurable and compactly supported, write $\bar F_\varepsilon(t,r;V_i)=F_\varepsilon(t,r;V_i)-\E\langle(V_i)_{t,r},\rho_\varepsilon\rangle$, $i=1,2$. By Proposition~\ref{C:prop:lipschitz} and Lemma~\ref{C:lem:mean}, for $t>0$ and $r\in\R$,
\begin{equation}\label{A:L-bounds}
\begin{aligned}
 \bigl\lvert\bar F_\varepsilon(t,r;V_1)-\bar F_\varepsilon(t,r;V_2)\bigr\rvert&\le C t\bigl(\|V_1\|_2+\|V_2\|_2\bigr)\|V_1-V_2\|_2,\\
 \Bigl\lvert\E\langle (V_1)_{t,r},\rho_\varepsilon\rangle-\tfrac12\partial_r^{-2}V_1(r)\Bigr\rvert&\le\frac{\varepsilon\sqrt t}{12}\|V_1\|_2,
\end{aligned}
\end{equation}
where $C$ is an absolute constant.

\begin{proof}[Proof of Theorem~\ref{thm:ll}]
Let $t>0$ and $r\in\R$. If $V=0$ almost everywhere, both sides of (\ref{ll-identity}) vanish. Otherwise let $\tau_\varepsilon$ and $V_\varepsilon$ be as in Theorem~\ref{A:thm:multisoliton}. We show that $F_\varepsilon(t,r;V)\to-\Jspec(t,r;V)$. Since $F_\varepsilon(t,r;V)\to F_0(t,r;V)$ by Theorem~\ref{thm:laplace}, this proves (\ref{ll-identity}).

By the first identity in \eqref{A:soliton-F} and the definition of $\bar F_\varepsilon$,
\begin{multline*}
 F_\varepsilon(t,r;V)+\Jspec(t,r;V)=\bigl\{\E\langle V_{t,r},\rho_\varepsilon\rangle-\E\langle(V_\varepsilon)_{t,r},\rho_\varepsilon\rangle\bigr\}+\bigl\{\bar F_\varepsilon(t,r;V)-\bar F_\varepsilon(t,r;V_\varepsilon)\bigr\}\\
 +\bigl\{\Jspec(t,r;V)-\varepsilon^2\log\tau_\varepsilon(t,r)\bigr\}.
\end{multline*}
The third term tends to $0$ by \eqref{A:multisoliton-limit}. By \eqref{A:L-bounds}, the second term is at most $C t(\|V\|_2+\|V_\varepsilon\|_2)\|V-V_\varepsilon\|_2$ in absolute value, which tends to $0$ by \eqref{A:multisoliton-limit}, and the first term differs from $\frac12\partial_r^{-2}V(r)-\frac12\partial_r^{-2}V_\varepsilon(r)$ by at most $\frac{\varepsilon\sqrt t}{12}(\|V\|_2+\|V_\varepsilon\|_2)$, which also tends to $0$. By Proposition~\ref{A:prop:ll}\textup{(iii)} and the second identity in \eqref{A:soliton-F}, $\frac12\partial_r^{-2}V(r)-\frac12\partial_r^{-2}V_\varepsilon(r)=\varepsilon^2\log\tau_\varepsilon(0,r)-\Jspec(0,r;V)$, which tends to $0$ by \eqref{A:multisoliton-limit}.
\end{proof}

\textit{Several wells.} Let $V\in C_c(\R)$ be nonpositive. We say that $V$ \emph{consists of $m$ separated wells} if there are compact intervals $I_1,\dots,I_m$, each to the left of the next at a positive distance, such that $V=0$ outside $I_1\cup\dots\cup I_m$, $V$ is not identically zero on any $I_j$, and for every $j$ and every $k>0$ the set $\{s\in I_j:-V(s)>k^2\}$ is an interval or empty.  At fixed $k$ the phase is constant on the allowed interval in each well, since its derivative there is zero by \eqref{phase}. It therefore suffices to specify the occupied density per unit $k$, which we denote by $\eta_j(k)$ in well $j$. Let $c_j\in I_j$ be a point where $V$ attains its minimum on $I_j$. Write $\sigma_j(k)$ for the density of states in the $j$-th well per unit $k$. By \eqref{sigma},
\[
 \sigma_j(k)\,\diff k=\sigma_V(\diff k,I_j),\qquad
 \sigma_j(k)=2k\,\sigma_V^{-k^2}(I_j).
\]

\begin{corollary}\label{A:cor:wells}
Let $V$ consist of $m$ separated wells. Then, for $t\ge0$ and $r\in\R$,
\begin{equation}\label{A:wells}
 \Jspec(t,r;V)=\sup\Bigl\{2\sum_{j=1}^m\int_0^\infty\Bigl(\theta_V^0(k,c_j)-rk+\frac t3k^3\Bigr)\eta_j(k)\diff k-\iint G(k,k')\,\bar\eta(k)\,\bar\eta(k')\diff k\,\diff k'\Bigr\},
\end{equation}
the supremum over the measurable functions $\eta_1,\dots,\eta_m$ with $0\le \eta_j\le\sigma_j$ almost everywhere, where $\bar\eta=\eta_1+\dots+\eta_m$. For $t>0$ the right side of \eqref{A:wells} is $-F_0(t,r;V)$.
\end{corollary}

\begin{proof}
 The phase on each nonempty allowed interval in $I_j$ is $\theta_V^0(k,c_j)$, since $c_j$ belongs to that interval. Hence   the spectral objective $\cL_{t,r}(\eta)$ of \eqref{Jspec} is the expression in braces in \eqref{A:wells} for the densities $\eta_j$ of the $k$-marginals of the restrictions of $\eta$ to $(0,\infty)\times I_j$, and $0\le \eta_j\le\sigma_j$ almost everywhere. Conversely, for functions $\eta_j$ as in the corollary, the population $\sum_j\frac{\eta_j(k)}{\sigma_j(k)}\mathbf 1_{I_j}(s)\,\sigma_V(\diff k,\diff s)$, with the ratio taken on $0<\sigma_j(k)<\infty$ and set to $0$ elsewhere, has these marginals. So the two suprema are equal, and the last assertion is Theorem~\ref{thm:ll}.
\end{proof}

\subsection{The spectral problem for data of both signs}\label{A:ss:signed}

Let $V$ be real and bounded with support in $I=[s_-,s_+]$, and take $B>0$ with $V\le B$ almost everywhere.

We compute the change in the spectral supremum \eqref{Jspec} when $V$ is added to the plateau $-B\chi_R$, for any cutoff family as in Theorem~\ref{thm:signed}. By \eqref{sigma}, the restrictions of the two state measures to $(0,\infty)\times(s_+,\infty)$ agree, since $V=0$ there. We take this common restriction as the reference population. We measure the change in occupied mass from this population at each energy. For sufficiently large $R$, the difference of the suprema is itself a variational problem in this relative density, and the cutoff enters only through the bounds on the density.

\textit{The states.} For the potential $V-B\chi_R$, write $\theta_R^0$ for the phase \eqref{phase} and use the shifted energy $E=B-k^2$. By \eqref{sigma-energy}, the measure of states in these coordinates is $\sigma_{V-B\chi_R}^{E-B}(\diff s)\,\diff E$. On $I=[s_-,s_+]$, we have $\chi_R=1$, so $(E-B)-(V(s)-B\chi_R(s))=E-V(s)$. Hence
\begin{equation}\label{A:states}
 \sigma_{V-B\chi_R}^{E-B}\big|_I=\sigma_V^E\big|_I .
\end{equation} The states of $V$ are the points $(E,s)$ with $s\in I$ and $V(s)<E$. Outside $I$ there are states only at energies $0<E<B$, since $\chi_R\le1$.

\begin{definition}[Relative density]\label{def:relative-density}
Let $\eta$ be a population of $V-B\chi_R$ (Definition~\ref{def:spectral-population}), and write its occupation fraction in the shifted coordinates $E=B-k^2$ as $n(E,s)$, so that
\[
 \eta(\diff E,\diff s)=n(E,s)\,\sigma_{V-B\chi_R}^{E-B}(\diff s)\,\diff E,\qquad 0\le n\le1.
\]
The reference population is the population with occupation fraction $\mathbf 1_{\{s>s_+\}}$. The \emph{relative density} of $\eta$ is the function
\begin{equation}\label{A:relative-density}
 p(E)=\int_{\R}\bigl(n(E,s)-\mathbf 1_{\{s>s_+\}}\bigr)\,\sigma_{V-B\chi_R}^{E-B}(\diff s),
\end{equation}
defined for almost every $E<B$.
\end{definition}
For any energy interval $J\subset(-\infty,B)$, $\int_J p(E)\,\diff E$ equals $\eta(J\times\R)$ minus the measure of $J\times\R$ under the reference population. Since $0\le n\le1$, \eqref{A:relative-density} gives, for almost every $E<B$,
\begin{equation}\label{A:bounds}
 -\sigma_{V-B\chi_R}^{E-B}((s_+,\infty))\le p(E)\le\sigma_{V-B\chi_R}^{E-B}((-\infty,s_+]).
\end{equation}
For $E<0$, all states lie in $I$, so the bounds reduce to $0\le p(E)\le\sigma_V^E(I)$. For $0<E<B$, the intervals $[s_--R,s_-]$ and $[s_+,s_++R]$ each contribute $R/(2\pi\sqrt E)$ to the state density, since $\chi_R=1$ there.

\textit{The cost of a state.} The relative density determines how much mass is occupied at each energy. To maximize \eqref{Jspec} at this density, we must also choose which states to occupy, since their phases depend on position. We call $\beta_V(E,s)$ the \emph{cost of occupying the state $(E,s)$}. At energy $E=B-k^2$ it is the phase difference $\theta_R^0(k,s_+)-\theta_R^0(k,s)$. On $I$, \eqref{phase} gives $\partial_s\theta_R^0(k,s)=\sqrt{(V(s)-E)_+}$ almost everywhere. Integrating from $s$ to $s_+$ gives the \hypertarget{spectral-barrier-definition}{cost of occupying the state at $s$},
\[
 \beta_V(E,s)=\theta_R^0(k,s_+)-\theta_R^0(k,s)
 =\int_s^{s_+}\sqrt{(V(u)-E)_+}\,\diff u.
\]
Only the part of $[s,s_+]$ where $V(u)>E$ contributes to this cost.
 For an available state $(E,s)$ outside $I$, $k^2-B\chi_R(s)<0$. The plateau $-B\chi_R$ decreases toward $I$ on either side, so $k^2-B\chi_R(u)\le0$ for every $u$ between $s$ and the nearer endpoint of $I$. By \eqref{phase}, $\partial_u\theta_R^0(k,u)=\sqrt{(k^2-B\chi_R(u))_+}=0$ almost everywhere on this segment. Thus $\theta_R^0(k,s)=\theta_R^0(k,s_+)$ for an available state to the right of $I$, and $\theta_R^0(k,s)=\theta_R^0(k,s_-)$ for one to the left. Set $\beta_V(E,s)=0$ for $s>s_+$ and $\beta_V(E,s)=\beta_V(E,s_-)$ for $s<s_-$. Then $\beta_V(E,s)=\theta_R^0(k,s_+)-\theta_R^0(k,s)$ at every available state.

Define the \emph{cost of a population} $\eta$ to be $\int\beta_V(E,s)\,\eta(\diff E,\diff s)$. Substituting $\theta_R^0(k,s)=\theta_R^0(k,s_+)-\beta_V(E,s)$ in \eqref{Jspec} shows that the cost enters $\cL_{t,r+Bt/2}(\eta)$ with coefficient $-2$. All remaining terms depend on $\eta$ only through its energy marginal, since $k=\sqrt{B-E}$. Thus, at fixed relative density $p$, maximizing the spectral objective $\cL_{t,r+Bt/2}(\eta)$ of \eqref{Jspec} amounts to minimizing $\int\beta_V(E,s)\,\eta(\diff E,\diff s)$.

Write $m_V(E)$ for the total number of states in $I$ per unit energy and $N_E(b)$ for the number with cost at most $b$. These are
\begin{equation}\label{A:N}
 m_V(E)=\sigma_V^E(I),\qquad N_E(b)=\sigma_V^E\bigl(\{s\in I:\beta_V(E,s)\le b\}\bigr).
\end{equation}
Integrating \eqref{sigma-energy} first over $V(s)<E<B$ gives $\int_{-\infty}^B m_V(E)\diff E=\pi^{-1}\int_I\sqrt{B-V(s)}\diff s<\infty$ by Tonelli's theorem. Also $m_V(E)=0$ for $E<-\|V_-\|_\infty$.

Fix $E<B$ for which $\sigma_{V-B\chi_R}^{E-B}$ is finite, and let $x=p(E)$ satisfy \eqref{A:bounds}. Among measurable functions $n\colon\R\to[0,1]$, solve
\[
 \left\{
 \begin{aligned}
 &\text{minimize}   &&\int_{\R}\beta_V(E,s)n(s)\,\sigma_{V-B\chi_R}^{E-B}(\diff s)\\[3pt]
 &\text{subject to} &&\int_{\R}n(s)\,\sigma_{V-B\chi_R}^{E-B}(\diff s)
     =\sigma_{V-B\chi_R}^{E-B}\bigl((s_+,\infty)\bigr)+x .
 \end{aligned}
 \right.
\]
The constraint follows by setting $p(E)=x$ in \eqref{A:relative-density}.

Take $n(s)=\mathbf 1_{\{s>a\}}$. By \eqref{A:relative-density}, we must choose $a$ so that
\[
 \sigma_{V-B\chi_R}^{E-B}((a,\infty))-\sigma_{V-B\chi_R}^{E-B}((s_+,\infty))=x .
\]
As $a$ decreases from $+\infty$ to $-\infty$, the left side increases from $-\sigma_{V-B\chi_R}^{E-B}((s_+,\infty))$ to $\sigma_{V-B\chi_R}^{E-B}((-\infty,s_+])$, passing through zero at $a=s_+$. It is continuous because $\sigma_{V-B\chi_R}^{E-B}$ has a density in $s$ by \eqref{sigma-energy} and \eqref{A:states}. The state measure has bounded support in $s$, since $V-B\chi_R$ has compact support and $E-B<0$ in \eqref{sigma-energy}. Thus both endpoint values are attained. These are the bounds on $x$ in \eqref{A:bounds}, so such an $a$ exists. If $x\le0$, we can take $a\ge s_+$. The minimum is then zero since all occupied states have cost zero.

Suppose $x>0$. For every feasible $n$, the constraint gives
\[
 \int_{(-\infty,s_+]} n(s)\,\sigma_{V-B\chi_R}^{E-B}(\diff s)
 =x+\int_{(s_+,\infty)}(1-n(s))\,\sigma_{V-B\chi_R}^{E-B}(\diff s)
 \ge x .
\] For $0\le b<\beta_V(E,s_-)$, the mass available in $s\le s_+$ at cost at most $b$ is exactly $N_E(b)$, since every state with $s<s_-$ has cost $\beta_V(E,s_-)>b$. Thus at least $(x-N_E(b))_+$ of the occupied mass has cost greater than $b$.

For our choice $n(s)=\mathbf 1_{\{s>a\}}$, the interval $(a,s_+]$ has mass exactly $x$. Since $\beta_V(E,s)$ is nonincreasing in $s$, the positions in $s\le s_+$ with cost at most $b$ also form a rightmost interval in $(-\infty,s_+]$, possibly empty. Its intersection with $(a,s_+]$ has mass $\min\{x,N_E(b)\}$. Our choice therefore attains the lower bound for every $b$. By Tonelli's theorem the cost is the integral over $b$ of the occupied mass at cost greater than $b$. Hence for every feasible $x$ the minimum is given by
\begin{equation}\label{A:cost}
 \Psi_E(x)=\int_0^{\beta_V(E,s_-)}\bigl(x-N_E(b)\bigr)_+\diff b,\qquad x\in\R.
\end{equation}
Lemma~\ref{A:lem:filling} in Appendix~\ref{A:app:reservoirs} gives a jointly measurable $n(E,s)$ attaining this minimum at almost every energy. The minimum total cost for the relative density $p$ is therefore $\int_{-\infty}^B\Psi_E(p(E))\diff E$.

\textit{ Maximizing at fixed relative density.} For $E<B$ let $k=\sqrt{B-E}$.
In the energy variable $E=B-k^2$ the interaction kernel of \eqref{Jspec} is
\[
 G_B(E,E')=\log\frac{\bigl(\sqrt{B-E}+\sqrt{B-E'}\bigr)^2}{\lvert E-E'\rvert}=G\bigl(\sqrt{B-E},\sqrt{B-E'}\bigr).
\]
For a locally finite signed measure $\nu$ on $(-\infty,B)$ with $\lEB(|\nu|)<\infty$, its logarithmic energy is
\begin{equation}\label{A:energy-B}
 \lEB(\nu)=\iint G_B(E,E')\,\nu(\diff E)\,\nu(\diff E').
\end{equation}
For a locally integrable signed density $p$ we write $\lEB(p)=\lEB(p(E)\diff E)$ whenever $\lEB(|p|)<\infty$, so the double integral converges absolutely.
For the flat plateau, when $0<E<B$ and $r+tE\in[s_--R,s_++R]$, insert $n(E,s)=\mathbf 1_{\{s>r+tE\}}$ in \eqref{A:relative-density}. Between $r+tE$ and $s_+$ the state measure at energy $E$ is $\diff s/(2\pi\sqrt E)$ by \eqref{sigma-energy}. The oriented integral from $r+tE$ to $s_+$ gives $p^0_{t,r}(E)$ below. The linear coefficient $\omega_{t,r}$ at negative energies and the flat relative density are
\begin{equation}\label{A:free}
 \omega_{t,r}(E)=\begin{cases}(s_+-r)\sqrt{-E}+\frac t3(-E)^{3/2},& E<0,\\0,&0\le E<B,\end{cases}
 \quad p^0_{t,r}(E)=\begin{cases}0,& E\le0,\\ \dfrac{s_+-r-tE}{2\pi\sqrt E},&0<E<B.\end{cases}
\end{equation}
In the limiting variational problem, $p$ ranges over the class $\cD$ of all measurable functions $p\colon(-\infty,B)\to\R$, identified up to equality almost everywhere, that satisfy
\begin{equation}\label{A:admissible-density}
 0\le p\le m_V\ \text{ on }(-\infty,0),\qquad\lEB(\lvert p\rvert)<\infty,\qquad\int_{-\infty}^B\Psi_E\bigl(p(E)\bigr)\diff E<\infty.
\end{equation}
 \textit{The functional $\Phi_{t,r}$.} For $p\in\cD$, define
\begin{equation}\label{A:Phi}
 \Phi_{t,r}(p)=2\int_{-\infty}^0\omega_{t,r}(E)\,p(E)\diff E-\lEB\bigl(p-p^0_{t,r}\bigr)-2\int_{-\infty}^B\Psi_E\bigl(p(E)\bigr)\diff E,
\end{equation}
and let
\begin{equation}\label{A:cJ}
 \cJ(t,r;V)=\sup_{p\in\cD}\Phi_{t,r}(p).
\end{equation}

\begin{theorem}\label{A:thm:signed-value}
Let $V\in L^\infty(\R)$ be real with support in $[s_-,s_+]$, and let $B>0$ with $V\le B$ almost everywhere. Then, for $t>0$ and $r\in\R$,
\begin{equation}\label{A:signed-value}
 F_0(t,r;V)=-\cJ(t,r;V).
\end{equation}
\end{theorem}

Since $\lEB(\lvert p^0_{t,r}\rvert)<\infty$ by \eqref{A:free-energy} and $\lvert p-p^0_{t,r}\rvert\le\lvert p\rvert+\lvert p^0_{t,r}\rvert$, the inequalities \eqref{A:triangle} give $\lEB(\lvert p-p^0_{t,r}\rvert)<\infty$ for $p\in\cD$, so $\lEB(p-p^0_{t,r})$ is defined, and it is nonnegative by Lemma~\ref{A:lem:energy}. By \eqref{A:triangle} and since each $\Psi_E$ is convex, the set $\cD$ is convex, and $\Phi_{t,r}$ is concave on $\cD$, because $\lEB$ is a nonnegative quadratic form (Lemma~\ref{A:lem:energy}). The supremum $\cJ(t,r;V)$ is finite: $0\in\cD$, and for $p\in\cD$ the function $p$ vanishes below $-\|V_-\|_\infty$, where $m_V$ does, so that $\Phi_{t,r}(p)\le2\int_{-\infty}^0\omega_{t,r}\,p\diff E\le2\sup_{[-\|V_-\|_\infty,0]}\lvert\omega_{t,r}\rvert\int_{-\infty}^0m_V\diff E$. For $V=0$ we have $p=0$ on $E<0$ and $\beta_0(E,s_-)=0$ on $0<E<B$. Hence \eqref{A:Phi} reduces to $-\lEB(p-p^0_{t,r})\le0$, with equality at $p=p^0_{t,r}$.

For a family of cutoffs $\chi_R$ as in Theorem~\ref{thm:signed}, let $\cJ_R(t,r;V)$ be the supremum of $\Phi_{t,r}$ over the functions $p\in\cD$ that satisfy \eqref{A:bounds}.

\begin{proposition}\label{A:prop:reservoirs}
Let $\chi_R$ be as in Theorem~\ref{thm:signed}, and let $t\ge0$ and $r\in\R$.
\begin{enumerate}[label=\textup{(\roman*)}]
\item If $R\ge\max\{r+tB-s_+,\,s_--r\}$, then
\begin{equation}\label{A:exact}
 \Jspec(t,r+Bt/2;V-B\chi_R)-\Jspec(t,r+Bt/2;-B\chi_R)=\cJ_R(t,r;V).
\end{equation}
\item $\cJ_R(t,r;V)\to\cJ(t,r;V)$ as $R\to\infty$.
\end{enumerate}
\end{proposition}

At fixed $p$ satisfying \eqref{A:bounds}, substitute the minimum cost \eqref{A:filling} in the expression \eqref{A:objective-main} for the spectral objective $\cL_{t,r+Bt/2}(\eta)$. This gives the maximum $C_R+\Phi_{t,r}(p)$, where $C_R$ in \eqref{A:CR} is the same for both potentials. For sufficiently large $R$, the flat plateau attains $C_R$ at $p=p^0_{t,r}$, so subtraction gives \eqref{A:exact}. At each $0<E<B$ the flat intervals on either side of $I$ each contribute at least $R/(2\pi\sqrt E)$ to the state density. For part \textup{(ii)}, fix any $p\in\cD$ and set $p_R=p$ on $E<0$. On $0<E<B$, keep the sign of $p(E)$ and replace $|p(E)|$ by $\min\{|p(E)|,R/(2\pi\sqrt E)\}$. Lemma~\ref{A:lem:truncation} in Appendix~\ref{A:app:reservoirs} proves that $p_R$ satisfies \eqref{A:bounds} and that $\Phi_{t,r}(p_R)\to\Phi_{t,r}(p)$.

\begin{proof}[Proof of Theorems~\ref{thm:signed} and~\ref{A:thm:signed-value}]
Fix $t>0$ and $r\in\R$. By Proposition~\ref{A:prop:reservoirs}, the difference in \eqref{A:exact} tends to $\cJ(t,r;V)$ for every admissible cutoff family. To identify this common limit, choose $\chi\in C_c^\infty(\R)$ with $0\le\chi\le1$, equal to $1$ on $[-1,1]$ and to $0$ outside $[-2,2]$, nondecreasing on $[-2,-1]$ and nonincreasing on $[1,2]$. Put $R_0=\max(|s_-|,|s_+|)$ and take $\chi_R(s)=\chi(s/(R+R_0))$, so that $\chi_R=1$ on $[s_--R,s_++R]$. Each transition has width of order $R$, so $\|\chi_R'\|_\infty=O(R^{-1})$.

The potentials $V-B\chi_R$ and $-B\chi_R$ are nonpositive. By Theorem~\ref{thm:ll}, the left side of \eqref{A:exact} equals $F_0(t,r+Bt/2;-B\chi_R)-F_0(t,r+Bt/2;V-B\chi_R)$. By \eqref{A:plateau} in Appendix~\ref{A:app:plateau}, this tends to $-F_0(t,r;V)$. Hence $\cJ(t,r;V)=-F_0(t,r;V)$, proving both \eqref{A:signed-value} and \eqref{signed}.
\end{proof}

\subsection{Regularity of \texorpdfstring{$\cJ$}{J} and the proof of Theorem~\ref{thm:kdv}}\label{A:ss:regularity}

\begin{proposition}\label{A:prop:regularity}
The function $\cJ(\cdot,\cdot\,;V)$ is continuously differentiable on $[0,\infty)\times\R$, with a one-sided derivative in $t$ at $t=0$, and its gradient is Lipschitz. For $t\ge0$ and $r<r'$,
\begin{equation}\label{A:curvature}
 -\frac B2(r'-r)\le\partial_r\cJ(t,r';V)-\partial_r\cJ(t,r;V)\le\frac12\|V_-\|_\infty(r'-r).
\end{equation}
\end{proposition}

We prove Proposition~\ref{A:prop:regularity} in Appendix~\ref{A:app:regularity}.

\begin{corollary}\label{A:cor:normalization}
The supremum $\cJ(t,r;V)$, $t\ge0$, $r\in\R$, does not depend on the choice of the interval $[s_-,s_+]$ that contains the support of $V$, nor on the choice of $B>0$ with $V\le B$ almost everywhere. For $r\in\R$,
\begin{equation}\label{A:initial}
 \cJ(0,r;V)=-\tfrac12\partial_r^{-2}V(r),
\end{equation}
and at $t=0$ the supremum in \eqref{A:cJ} is attained at
\begin{equation}\label{A:initial-maximizer}
 p(E)=\frac1{2\pi}\int_r^{s_+}\frac{\mathbf 1\{V(s)<E\}}{\sqrt{E-V(s)}}\diff s,\qquad\text{for almost every }E<B,
\end{equation}
where for $r>s_+$ the integral is minus the integral over $(s_+,r)$. If $V\le0$, then $\cJ(t,r;V)=\Jspec(t,r;V)$.
\end{corollary}

For $R$ large enough that $r\in[s_--R,s_++R]$, substitute the occupation fraction $\mathbf 1_{\{s\ge r\}}$ of Proposition~\ref{A:prop:ll}\textup{(iii)} in \eqref{A:relative-density}. The resulting relative density is \eqref{A:initial-maximizer}, with integrand zero on $\{V(s)\ge E\}$ as in \eqref{sigma-energy}. The proof of Corollary~\ref{A:cor:normalization} is in Appendix~\ref{A:app:regularity}. For $t>0$ the first assertion follows from \eqref{A:signed-value}, whose left side does not involve $[s_-,s_+]$ or $B$, and the last assertion from \eqref{A:signed-value} and Theorem~\ref{thm:ll}.

\begin{proof}[Proof of Theorem~\ref{thm:kdv}\textup{(iii)} and of the last assertion of Theorem~\ref{thm:kdv}\textup{(ii)}]
By \eqref{A:signed-value} and \eqref{A:initial},
\[
 \bar\phi(t)=-2\partial_r^2\cJ(t,\cdot\,;V)\quad\text{for every }t\ge0,\qquad
 8\partial_r\partial_tF_0(\cdot,\cdot\,;V)=-8\partial_r\partial_t\cJ(\cdot,\cdot\,;V)\quad\text{on }(0,\infty)\times\R.
\]
By Proposition~\ref{A:prop:regularity}, $\partial_r\cJ(t,\cdot\,;V)$ is Lipschitz, so $\bar\phi(t)$ is a bounded function, and \eqref{A:curvature} gives $-\|V_-\|_\infty\le\bar\phi(t)\le B$ almost everywhere. The function $\bar\phi(t)$ does not depend on $B$, so this holds for every $B>0$ with $V\le B$ almost everywhere, and $\bar\phi(t)\le\|V_+\|_\infty$. Since $V$ vanishes on a set of positive measure, $-\|V_-\|_\infty=\operatorname*{ess\,inf}V$ and $\|V_+\|_\infty=\operatorname*{ess\,sup}V$, which proves \textup{(iii)}. The gradient of $\cJ(\cdot,\cdot\,;V)$ is Lipschitz, so $\partial_r\partial_t\cJ(\cdot,\cdot\,;V)$ is a bounded function. Since $\bar\phi$ is bounded, the measure $8\partial_r\partial_tF_0(\cdot,\cdot\,;V)$ and the defect measure of Theorem~\ref{thm:kdv}\textup{(ii)} have bounded densities.
\end{proof}

\subsection{A positive bump}\label{A:ss:venakides}

In this subsection $V\in C_c^\infty(\R)$ is positive on $(s_-,s_+)$ and zero outside this interval, and there is a point $s_m\in(s_-,s_+)$ with $V(s_m)=1$, $V'>0$ on $(s_-,s_m)$ and $V'<0$ on $(s_m,s_+)$. For such $V$, we recover Venakides's formula for the weak limit \cite{Venakides1985}. Our time $t$ corresponds to time $t/12$ in Venakides's paper.

By Corollary~\ref{A:cor:normalization} we may take $B=1$. For $0<E<1$ let $s_1(E)<s_m<s_2(E)$ be the two solutions of $V(s)=E$. The barrier integral between these two turning points is
\begin{equation}\label{A:beta}
 \Gamma_V(E)=\int_{s_1(E)}^{s_2(E)}\sqrt{V(s)-E}\,\diff s=\beta_V(E,s_-).
\end{equation}
For $0<k<1$, $r\in\R$ and $t\ge0$ let
\begin{equation}\label{A:ven-phase}
 \alpha_\rmV(k,r,t)=\int_{s_m}^{s_2(1-k^2)}\sqrt{k^2-1+V(s)}\diff s+(s_m-r-\tfrac t2)k+\tfrac t3 k^3.
\end{equation}

Here we use the phase of \cite[(7.8), p.~149]{Venakides1985}, with time $t/12$.
For a real function $\psi$ on $(0,1)$ we write $\psi_+=\max(\psi,0)$ and $\lEG(\psi)=\iint G(k,k')\,\psi(k)\,\psi(k')\diff k\,\diff k'$, which converges absolutely if $\lEG(\lvert\psi\rvert)<\infty$. Let
\begin{align}
 \mathcal Q_\rmV(\psi;r,t)&=2\int_0^1\alpha_\rmV(k,r,t)\,\psi(k)\diff k-2\int_0^1\Gamma_V(1-k^2)\,\psi_+(k)\diff k-\frac1\pi\lEG(\psi),\label{A:ven-objective}\\
 M_\rmV(r,t;V)&=\sup\bigl\{\mathcal Q_\rmV(\psi;r,t):\ \psi\in L^1(0,1)\text{ real},\ \lEG(\lvert\psi\rvert)<\infty\bigr\}.\label{A:ven-value}
\end{align}

Venakides \cite[(1.32)]{Venakides1985} takes the supremum over real $L^1$ functions. With the energy extended by closure as in \eqref{A:closed-energy}, this gives the same value: the one-sided smoothing in the variable $k^2$ in Lemma~\ref{A:lem:ven-L1} approximates each function of finite extended energy without changing the limiting objective.

\begin{proposition}\label{A:prop:venakides}
Let $V$ be as above. For $t\ge0$ and $r\in\R$,
\begin{equation}\label{A:ven-identity}
 \cJ(t,r;V)=\frac1\pi M_\rmV(r,t;V)-\frac14\int_0^1\Bigl(r-s_2(E)+\frac t2E\Bigr)^2\diff E.
\end{equation}
Consequently, for every $t\ge0$, the solution $\phi_\varepsilon$ of \textup{(\ref{kdv})} satisfies
\begin{equation}\label{A:ven-limit}
 \phi_\varepsilon(t)\rightharpoonup1-\frac2\pi\partial_r^2M_\rmV(\cdot,t;V)\qquad\text{weakly in }L^2(\R).
\end{equation}
The supremum \eqref{A:ven-value} does not change if it is taken over the bounded functions $\psi$ that vanish outside a compact subset of $(0,1)$.
\end{proposition}

The change of variables in Lemma~\ref{A:lem:ven-change} of Appendix~\ref{A:app:venakides} is $E=1-k^2$ and $\psi(k)=2\pi k[p(E)-N_E(0)]$. Here $N_E(0)$ in \eqref{A:N} counts the zero-cost states in $I$. Equation~\eqref{A:ven-expansion} identifies the two functionals under this substitution, and Lemma~\ref{A:lem:ven-suprema} identifies the suprema in \eqref{A:ven-identity}.

The quadratic term in \eqref{A:ven-identity} contributes exactly $+1$ under $-2\partial_r^2$, accounting for the constant in \eqref{A:ven-limit}.

\begin{remark}\label{A:rem:venakides}
Venakides derives his variational problem from a reduction to a distant reference step \cite[Claim~1.1]{Venakides1985} and from a truncation of the scattering data \cite[Assumption~1.2]{Venakides1985}, and he notes that these two inputs lack rigorous proofs \cite[pp.~126--131]{Venakides1985}.  Our proof of his weak-limit formula uses neither input.
\end{remark}

\appendix

\section{Variational analysis}\label{P:app:lda-variational}

In this appendix we prove Lemmas~\ref{lem:pairs} and~\ref{lem:minimizer}, the dual formula \eqref{dual}, and a compactness lemma for pairs of finite action (Lemma~\ref{lem:compact}). In Section~\ref{P:sec:lda-app-localization} we show that a pair of finite action on $\R^2$ is a limit of pairs equal to $(\rho_*,0)$ outside a rectangle (Lemma~\ref{P:lem:lda-localization}); this is used in Appendix~\ref{P:app:lda-endpoint} and in Appendices~\ref{A:app:plateau} and~\ref{B:app:shock}. The proofs rest on the following bounds, which hold for every pair of finite action.

\begin{lemma}\label{P:lem:lda-bounds}
Let $A\subset\R$ be an interval with nonempty interior, and let $(\rho,j)$ be a pair of finite action on $A\times\R$.
\begin{enumerate}
\item[\textup{(i)}] For every $L>0$ there is a constant $C$, depending only on $t$ and $L$, such that, for every measurable set $K\subset A\times[-L,L]$ of finite area $\lvert K\rvert$,
\begin{equation}\label{P:eq:lda-local-cubic}
 \int_K\rho^3\le C\bigl(\Bulk_A(\rho,j)+\lvert K\rvert\bigr),\qquad
 \int_K\lvert j\rvert^{3/2}\le\bigl(4\Bulk_A(\rho,j)\bigr)^{3/4}\Bigl(\int_K\rho^3\Bigr)^{1/4}.
\end{equation}
\item[\textup{(ii)}] For every $L>0$,
\begin{equation}\label{P:eq:lda-forcing-tail}
 \int_A\int_L^\infty\rho\,\diff z\,\diff y\le\frac tL\,\Bulk_A(\rho,j).
\end{equation}
\item[\textup{(iii)}] Let $\bar A$ be the closure of $A$, and let $\nu_y$, $y\in\bar A$, be the slices of $(\rho,j)$. For every $\varphi\in C_c^\infty(\R)$ there is a constant $C_\varphi$, depending only on $t$ and $\varphi$, such that
\begin{equation}\label{P:eq:lda-slice-holder}
 \lvert\langle\varphi,\nu_{y'}-\nu_y\rangle\rvert\le C_\varphi\bigl(1+\Bulk_A(\rho,j)\bigr)\lvert y'-y\rvert^{1/3},\qquad y,y'\in\bar A,\ \lvert y'-y\rvert\le1.
\end{equation}
\end{enumerate}
\end{lemma}

\begin{proof}[Proof of Lemma~\ref{P:lem:lda-bounds} and of Lemma~\ref{lem:pairs}\textup{(i)}]
We write $\Bulk_A$ for $\Bulk_A(\rho,j)$.

\textup{(i)} Let $\lvert z\rvert\le L$. By the second form of the pressure in \eqref{pressure}, $g_t(z,\rho)\ge\frac{\pi^2}3\rho^3-\frac Lt\rho$, and by Young's inequality $\frac Lt\rho\le\frac{\pi^2}6\rho^3+C$, so that
\[
 g_t(z,\rho)\ge\frac{\pi^2}6\rho^3-C.
\]
Both terms of the integrand of $\Bulk_A$ are nonnegative, so $\int_Kg_t(z,\rho)\le\Bulk_A$, and integrating this inequality over $K$ gives the first bound in \eqref{P:eq:lda-local-cubic}. The second bound is H\"older's inequality, with the exponents $\frac43$ and $4$, applied to $\lvert j\rvert^{3/2}=(j^2/\rho)^{3/4}\rho^{3/4}$, together with $\int_Kj^2/\rho\le4\Bulk_A$.

\textup{(ii)} By the first form of the pressure in \eqref{pressure}, $g_t(z,\rho)\ge z_+\rho/t$, so
\[
 \int_A\int_L^\infty\rho\,\diff z\,\diff y\le\frac1L\int_A\int_\R z_+\rho\,\diff z\,\diff y\le\frac tL\,\Bulk_A.
\]

\textup{(iii)} and Lemma~\ref{lem:pairs}\textup{(i)}. Let $\varphi$ be a function in $C_c^\infty(\R)$ with support in $[-L,L]$, and let $m_\varphi(y)=\int\varphi(z)\rho(y,z)\diff z$. Testing \eqref{continuity} against $\chi(y)\varphi(z)$, with $\chi$ smooth and compactly supported in the interior of $A$, shows that the derivative of $m_\varphi$ in the sense of distributions in the interior of $A$ is $\int\varphi'(z)j(y,z)\diff z$, which is integrable on bounded subintervals of $A$, by \textup{(i)}. Hence $m_\varphi$ agrees almost everywhere with a function that is continuous on $\bar A$, which we also call $m_\varphi$. For $y<y'$ in $\bar A$ with $y'-y\le1$, let $K=[y,y']\times[-L,L]$, so that $\lvert K\rvert=2L(y'-y)\le2L$. By the Cauchy--Schwarz inequality, H\"older's inequality and \textup{(i)},
\begin{align*}
 \lvert m_\varphi(y')-m_\varphi(y)\rvert
 &\le\Bigl(\int_K\frac{j^2}\rho\Bigr)^{1/2}\Bigl(\int_K\rho\,\varphi'^2\Bigr)^{1/2}
 \le(4\Bulk_A)^{1/2}\|\varphi'\|_\infty\lvert K\rvert^{1/3}\Bigl(\int_K\rho^3\Bigr)^{1/6}\\
 &\le C_\varphi(1+\Bulk_A)\lvert y'-y\rvert^{1/3}.
\end{align*}

Next we construct the slices. Let $\mathcal C\subset C_c^\infty(\R)$ be a countable set such that every function in $C_c(\R)$ is a uniform limit of functions in $\mathcal C$ supported in a fixed compact set, and such that $\mathcal C$ contains, for every $k\ge1$, a nonnegative function equal to $1$ on $[-k,k]$. Outside a null set $N\subset A$, $m_\varphi(y)=\int\varphi(z)\rho(y,z)\diff z$ for every $\varphi\in\mathcal C$. Let $y\in\bar A$ and $y_n\to y$ with $y_n\in A\setminus N$. The masses of $[-k,k]$ under the measures $\rho(y_n,z)\diff z$ are bounded in $n$, and $\int\varphi(z)\rho(y_n,z)\diff z\to m_\varphi(y)$ for every $\varphi\in\mathcal C$, because each $m_\varphi$ is continuous. These measures therefore converge vaguely to a measure $\nu_y\in\Mp(\R)$ with $\langle\varphi,\nu_y\rangle=m_\varphi(y)$ for $\varphi\in\mathcal C$, which does not depend on the sequence. The family $(\nu_y)_{y\in\bar A}$ is vaguely continuous, since each $m_\varphi$ is continuous, and $\nu_y=\rho(y,z)\diff z$ for $y\in A\setminus N$. It is unique, because two vaguely continuous families that agree for almost every $y$ agree for every $y$. This proves Lemma~\ref{lem:pairs}\textup{(i)}, and, since $\langle\varphi,\nu_y\rangle=m_\varphi(y)$ for every $\varphi\in C_c^\infty(\R)$ and every $y$, the bound on $m_\varphi$ is \eqref{P:eq:lda-slice-holder}.
\end{proof}

\begin{proof}[Proof of Lemma~\ref{lem:pairs}\textup{(ii)}]
Let $(\rho,j)$ and $(\rho,j')$ be pairs of finite action on $A\times\R$. By \eqref{continuity} for both pairs, $\partial_z(j-j')=0$ in the interior of $A\times\R$, so $j-j'=c(y)$ almost everywhere, for a locally integrable function $c$ of $y$ alone. Since the action is finite, $j=j'=0$ almost everywhere on $\{\rho=0\}$, so $c(y)=0$ for almost every $y$ such that $\rho(y,\cdot)$ vanishes on a set of positive measure. For almost every other $y$, $\rho(y,\cdot)>0$ almost everywhere, and moreover
\[
 \int_0^\infty\rho(y,z)\diff z<\infty,\qquad
 c(y)^2\int_\R\frac{\diff z}{\rho(y,z)}=\int_\R\frac{(j-j')^2}{\rho}\diff z\le2\int_\R\frac{j^2+j'^2}{\rho}\diff z<\infty,
\]
the first by Lemma~\ref{P:lem:lda-bounds}\textup{(i)} on $[0,L]$ and \textup{(ii)}, the second because the action of both pairs is finite. By the Cauchy--Schwarz inequality, $R^2\le\int_0^R\rho(y,z)\diff z\int_0^R\rho(y,z)^{-1}\diff z$ for every $R>0$, so $\int_0^\infty\rho(y,z)^{-1}\diff z=\infty$. Hence $c(y)=0$ for almost every $y$.
\end{proof}

\begin{lemma}\label{lem:compact}
Let $A\subset\R$ be an interval with nonempty interior, with closure $\bar A$. If $(\rho,j)$ is a pair of finite action on $A\times\R$, then $\rho\in L^3(K)$ and $j\in L^{3/2}(K)$ for every compact set $K\subset\bar A\times\R$. If $(\rho_n,j_n)$, $n\ge1$, are pairs of finite action on $A\times\R$ with $\sup_n\Bulk_A(\rho_n,j_n)<\infty$, then there are a subsequence and a pair $(\rho,j)$ of finite action on $A\times\R$ such that, along the subsequence, $\rho_n\to\rho$ weakly in $L^3(K)$ and $j_n\to j$ weakly in $L^{3/2}(K)$ for every compact set $K\subset\bar A\times\R$, the slices of $(\rho_n,j_n)$ converge to the slices of $(\rho,j)$ in $\Mp(\R)$, uniformly for $y$ in compact subsets of $\bar A$, and
\[
 \Bulk_A(\rho,j)\le\liminf_{n\to\infty}\Bulk_A(\rho_n,j_n).
\]
\end{lemma}

\begin{proof}
Let $K\subset\bar A\times\R$ be compact. By Lemma~\ref{P:lem:lda-bounds}\textup{(i)}, $\rho\in L^3(K)$ and $j\in L^{3/2}(K)$, and if $\sup_n\Bulk_A(\rho_n,j_n)<\infty$, then $\rho_n$ is bounded in $L^3(K)$ and $j_n$ in $L^{3/2}(K)$. Applied to an increasing sequence of compact sets that exhausts $\bar A\times\R$, with a diagonal argument, this gives a subsequence and functions $\rho\ge0$ and $j$ such that $\rho_n\to\rho$ weakly in $L^3(K)$ and $j_n\to j$ weakly in $L^{3/2}(K)$ for every compact $K$. The pair $(\rho,j)$ satisfies \eqref{continuity}, because this equation is linear. The integrand $(\rho,j)\mapsto j^2/(4\rho)+g_t(z,\rho)$ is nonnegative, convex and lower semicontinuous, so its integral over each compact $K$ is weakly lower semicontinuous, and letting $K$ increase gives $\Bulk_A(\rho,j)\le\liminf_n\Bulk_A(\rho_n,j_n)$. In particular $(\rho,j)$ is a pair of finite action.

It remains to show that the slices converge. Let $\nu^n_y$ be the slices of $(\rho_n,j_n)$, and let $\mathcal C$ be as in the proof of Lemma~\ref{lem:pairs}\textup{(i)}. For each $\varphi\in\mathcal C$, the functions $y\mapsto\langle\varphi,\nu^n_y\rangle$ are equicontinuous on compact subsets of $\bar A$, by \eqref{P:eq:lda-slice-holder}, and bounded uniformly in $n$ there, by \eqref{P:eq:lda-slice-holder} and because their integrals over bounded intervals are bounded, by Lemma~\ref{P:lem:lda-bounds}\textup{(i)}. By the Arzel\`a--Ascoli theorem and a further diagonal argument, along a subsequence they converge uniformly on compact subsets of $\bar A$, for every $\varphi\in\mathcal C$. The limit is $\langle\varphi,\nu_y\rangle$ for almost every $y$, because $\rho_n\to\rho$ weakly, and hence for every $y$, since both functions are continuous.
Since every function in $C_c(\R)$ is a uniform limit of functions in $\mathcal C$ with supports in a fixed compact set, and the masses $\nu^n_y([-k,k])$ are bounded uniformly in $n$ and in $y$ in compact sets, the slices $\nu^n_y$ converge to $\nu_y$ in $\Mp(\R)$, uniformly for $y$ in compact subsets of $\bar A$.
\end{proof}

\begin{proof}[Proof of Lemma~\ref{lem:minimizer}]
Let $\mathscr X$ be the set of pairs $(\rho,j)$ of measurable functions on $\R^2$ with $\rho\ge0$ and $\Bulk(\rho,j)<\infty$, which need not satisfy \eqref{continuity}. We first prove that, for every $(\rho,j)\in\mathscr X$,
\begin{equation}\label{P:eq:lda-coercive-strong}
 \int_{\R^2}\lvert U\rvert\rho\,\diff y\,\diff z\le\frac12\Bulk(\rho,j)+C_U,
\end{equation}
which implies \eqref{coercive}. By \eqref{fp} with $u=2\lvert U\rvert-z/t$, and since $g_t(z,\rho)=\frac{\pi^2}3\rho^3+\frac zt\rho+\fp(-z/t)$, for every $\rho\ge0$
\begin{equation}\label{P:eq:lda-coercive-pointwise}
 \lvert U\rvert\rho\le\tfrac12g_t(z,\rho)+a_U,\qquad a_U=\tfrac12\bigl\{\fp(2\lvert U\rvert-z/t)-\fp(-z/t)\bigr\}.
\end{equation}
 The remainder $a_U$ is nonnegative and vanishes outside $c_0y^2-C_0\le z\le2Mt$. In this bounded region it is at most $\frac12\fp(2M+C_0/t)$. Thus $\int a_U\le C_U$, with $C_U$ depending only on $c_0,C_0,M,t$. Integrating \eqref{P:eq:lda-coercive-pointwise} gives \eqref{P:eq:lda-coercive-strong}.

Next, for $c\in\R$ let $\mathscr X_c$ be the set of $(\rho,j)\in\mathscr X$ with $\Bulk(\rho,j)+\int U\rho\le c$. We show that $\mathscr X_c$ is compact for weak convergence in $L^3_{\rm loc}\times L^{3/2}_{\rm loc}$. By \eqref{P:eq:lda-coercive-strong}, $\Bulk(\rho,j)\le2(c+C_U)$ on $\mathscr X_c$. The proof of Lemma~\ref{P:lem:lda-bounds}\textup{(i)} does not use \eqref{continuity}, so $\mathscr X_c$ is bounded in $L^3(K)\times L^{3/2}(K)$ for every compact $K$, and on $\mathscr X_c$ this weak convergence is metrizable. By \eqref{P:eq:lda-coercive-pointwise}, the function $j^2/(4\rho)+g_t(z,\rho)+U\rho+a_U$ is at least half the integrand of $\Bulk$, and it is convex and lower semicontinuous in $(\rho,j)$; its integral is $\Bulk(\rho,j)+\int U\rho+\int a_U$. The proof of Lemma~\ref{lem:compact}, with this function in place of the integrand of $\Bulk$ and without \eqref{continuity}, therefore shows that every sequence in $\mathscr X_c$ has a subsequence that converges weakly in $L^3_{\rm loc}\times L^{3/2}_{\rm loc}$ to an element of $\mathscr X_c$. Hence $\mathscr X_c$ is compact.

Now we show that $F_0(U)$ is finite and attained. The pair $(\rho_*,0)$ has finite action and $\Bulk(\rho_*,0)=0$, since $g_t(z,\rho_*(z))=0$. By \eqref{coercive}, therefore, $-C_U\le F_0(U)\le\int U\rho_*\le C_U$. Let $(\rho_n,j_n)$ be pairs of finite action with $\Bulk(\rho_n,j_n)+\int U\rho_n\le F_0(U)+1/n$. They lie in the compact set $\mathscr X_{F_0(U)+1}$, so a subsequence converges to some $(\rho,j)$. The limit lies in every $\mathscr X_{F_0(U)+1/n}$, since these sets are compact and hence closed, so $(\rho,j)\in\mathscr X_{F_0(U)}$, and it satisfies \eqref{continuity}, since this equation is linear. Hence $(\rho,j)$ is a pair of finite action at which the infimum $F_0(U)$ is attained. Since $F_0(U)\le C_U$, \eqref{coercive} gives $\frac12\Bulk(\rho,j)\le F_0(U)+C_U\le2C_U$, that is, $\Bulk(\rho,j)\le4C_U$.

Finally, let $(\rho_1,j_1)$ and $(\rho_2,j_2)$ be two pairs at which $F_0(U)$ is attained. Their average is a pair of finite action, and by convexity $F_0(U)$ is attained at it too. Since $\rho\mapsto g_t(z,\rho)$ is strictly convex, this forces $\rho_1=\rho_2$ almost everywhere, and then $j_1=j_2$, by Lemma~\ref{lem:pairs}\textup{(ii)}.
\end{proof}

\begin{proof}[Proof of \eqref{dual}]
Let $\mathscr X$ and $\mathscr X_c$ be as in the proof of Lemma~\ref{lem:minimizer}. We give $\mathcal D'(\R^2)$ the weak topology $\sigma(\mathcal D',C_c^\infty)$, whose dual is $C_c^\infty(\R^2)$, and for $\eta\in\mathcal D'(\R^2)$ we let
\[
 \mathscr F(\eta)=\inf\Bigl\{\Bulk(\rho,j)+\int U\rho:\ (\rho,j)\in\mathscr X,\ \partial_y\rho+\partial_zj=\eta\Bigr\},\qquad\inf\emptyset=+\infty.
\]
The pairs in $\mathscr X$ with $\partial_y\rho+\partial_zj=0$ are the pairs of finite action, so $\mathscr F(0)=F_0(U)$. We show that $\mathscr F$ is convex and lower semicontinuous; \eqref{dual} then follows from the Fenchel--Moreau theorem.

The function $\mathscr F$ is convex, because the integrand of $\Bulk$ is convex and the constraint is linear, and $\mathscr F\ge-C_U$, by \eqref{P:eq:lda-coercive-strong}. The map $(\rho,j)\mapsto\partial_y\rho+\partial_zj$ is continuous from weak convergence in $L^3_{\rm loc}\times L^{3/2}_{\rm loc}$ to the topology of $\mathcal D'(\R^2)$, because $\langle\partial_y\rho+\partial_zj,h\rangle=-\int(\rho\,\partial_yh+j\,\partial_zh)$ and the derivatives of $h\in C_c^\infty(\R^2)$ are bounded and have compact support. Let $c\in\R$ and $\mathscr F(\eta)\le c$, and take $(\rho_n,j_n)\in\mathscr X_{c+1/n}$ with $\partial_y\rho_n+\partial_zj_n=\eta$. As in the proof of Lemma~\ref{lem:minimizer}, a subsequence converges to some $(\rho,j)\in\mathscr X_c$, and $\partial_y\rho+\partial_zj=\eta$, by the continuity of the map. Hence the infimum $\mathscr F(\eta)$ is attained whenever it is finite, and $\{\mathscr F\le c\}$ is the image of the compact set $\mathscr X_c$ under this continuous map. This set is therefore compact, hence closed, and $\mathscr F$ is lower semicontinuous.

By the Fenchel--Moreau theorem, $F_0(U)=\mathscr F(0)=\sup_h\inf_\eta\{\mathscr F(\eta)+\langle\eta,h\rangle\}$, the supremum over $h\in C_c^\infty(\R^2)$. By the definition of $\mathscr F$, and since $\langle\partial_y\rho+\partial_zj,h\rangle=-\int(\rho\,\partial_yh+j\,\partial_zh)$, the infimum over $\eta$ is
\[
 \inf_{(\rho,j)\in\mathscr X}\int_{\R^2}\Bigl\{\frac{j^2}{4\rho}+g_t(z,\rho)+U\rho-\rho\,\partial_yh-j\,\partial_zh\Bigr\}\diff y\,\diff z.
\]
By the computation in the proof of \eqref{gap}, which does not use \eqref{continuity}, the integrand here is the integrand on the right of \eqref{gap} plus $\fp(-z/t)-\fp(\Xi_{U,h})$. The integrand on the right of \eqref{gap} is nonnegative, and it vanishes at
\[
 \rho_h=\pi^{-1}\sqrt{(\Xi_{U,h})_+},\qquad j_h=2\rho_h\,\partial_zh,
\]
because the supremum in \eqref{fp} with $u=\Xi_{U,h}$ is attained at $\rho=\pi^{-1}\sqrt{u_+}$. Thus the integrand of $\mathcal P_U(h)$ is, at each point, the minimum over $\rho\ge0$ and $j$ of the integrand of $\Bulk(\rho,j)+\int U\rho-\int(\rho\,\partial_yh+j\,\partial_zh)$, attained at $(\rho_h,j_h)$. The pair $(\rho_h,j_h)$ lies in $\mathscr X$: it is equal to $(\rho_*,0)$ outside the bounded set in the proof of the first assertion of Lemma~\ref{lem:dual}, and it is bounded on this set. Hence the infimum is $\mathcal P_U(h)$, which proves \eqref{dual}.
\end{proof}

\subsection{Localization of pairs of finite action}\label{P:sec:lda-app-transports}\label{P:sec:lda-app-localization}

We call a pair of finite action on $\R^2$ \emph{compactly perturbed} if it is equal to $(\rho_*,0)$ outside a rectangle.

\begin{lemma}\label{P:lem:lda-localization}
Let $(\rho,j)$ be a pair of finite action on $\R^2$. There are compactly perturbed pairs $(\rho_n,j_n)$ such that $\Bulk(\rho_n,j_n)\to\Bulk(\rho,j)$, $\rho_n\to\rho$ weakly in $L^3_{\rm loc}$, $j_n\to j$ weakly in $L^{3/2}_{\rm loc}$, and the slices of $(\rho_n,j_n)$ converge vaguely to those of $(\rho,j)$, uniformly for $y$ in compact sets. For $U$ as in Lemma~\ref{lem:minimizer}, moreover, $\int U\rho_n\to\int U\rho$. Consequently, $F_0(U)$ is the infimum of $\Bulk(\rho,j)+\int U\rho$ over the compactly perturbed pairs.
\end{lemma}

\begin{proof}
We first smooth the pair in $y$ and mix it with a small proportion of $(\rho_*,0)$. For the resulting pair, write $\Psi(y,z)=\int_z^\infty(\rho(y,w)-\rho_*(w))\diff w$ for the excess mass above height $z$. We reduce $\lvert\Psi(y,z)\rvert$ by $\eta\max(1,-z)$, stopping at zero and retaining the sign of $\Psi$. The resulting function $\Psi_\eta$ has compact support, and the new pair is $(\rho_*-\partial_z\Psi_\eta,\partial_y\Psi_\eta)$. Each step changes $\Bulk$ by an arbitrarily small amount. For a pair $(\rho,j)$ of finite action we write $P(y)=\int_\R g_t(z,\rho(y,z))\diff z$ for its pressure at $y$; then $\int P\le\Bulk(\rho,j)$.

We say that pairs $(\rho_n,j_n)$ of finite action \emph{approximate} $(\rho,j)$ if $\rho_n\to\rho$ in the sense of distributions and $\limsup_n\Bulk(\rho_n,j_n)\le\Bulk(\rho,j)$. We first show that such pairs converge to $(\rho,j)$ in every sense of the lemma. By Lemma~\ref{lem:compact}, every subsequence has a further subsequence that converges in these senses to a pair $(\rho',j')$ of finite action with $\Bulk(\rho',j')\le\liminf_n\Bulk(\rho_n,j_n)$. Then $\rho'=\rho$, so $j'=j$, by Lemma~\ref{lem:pairs}\textup{(ii)}, and $\Bulk(\rho,j)\le\liminf_n\Bulk(\rho_n,j_n)$, so that $\Bulk(\rho_n,j_n)\to\Bulk(\rho,j)$. On sets of bounded action these convergences are metrizable, so it suffices to show that each step below gives pairs that approximate the pair it starts from; a diagonal choice through the steps then gives the compactly perturbed pairs $(\rho_n,j_n)$.

\emph{Smoothing in $y$ and a floor.} We show that $(\rho,j)$ is approximated by pairs with $\rho\ge\theta\rho_*$ for some $\theta>0$, and whose pressure $P$ is bounded, integrable and tends to $0$ as $\lvert y\rvert\to\infty$. Let $(\rho_\delta,j_\delta)$ be the convolution of $(\rho,j)$ in $y$ with a mollifier of width $\delta$. It satisfies \eqref{continuity}. Since $(\rho,j)\mapsto j^2/(4\rho)+g_t(z,\rho)$ is jointly convex and $g_t$ does not depend on $y$, Jensen's inequality gives $\Bulk(\rho_\delta,j_\delta)\le\Bulk(\rho,j)$, and bounds the pressure of $\rho_\delta$ at $y$ by the convolution of $P$ with the same mollifier. Hence these pairs approximate $(\rho,j)$ as the width of the mollifier tends to $0$, and the pressure of $\rho_\delta$ is bounded, integrable and tends to $0$ as $\lvert y\rvert\to\infty$, because the convolution of the integrable function $P$ with the mollifier has these properties. Next, by convexity and $\Bulk(\rho_*,0)=0$, the pair $((1-\theta)\rho_\delta+\theta\rho_*,(1-\theta)j_\delta)$ has action at most $(1-\theta)\Bulk(\rho_\delta,j_\delta)$ and pressure at most $1-\theta$ times that of $\rho_\delta$; it approximates $(\rho_\delta,j_\delta)$ as $\theta\to0$.

\emph{Truncation.} Let $(\rho,j)$ now be one of these pairs, with the mollifier and $\theta$ fixed, so that $P$ is bounded and integrable, $P(y)\to0$ as $\lvert y\rvert\to\infty$, and $\rho\ge\theta\rho_*$. We show that it is approximated, as $\eta\to0$, by pairs $(\rho_\eta,j_\eta)$ such that $\rho_\eta-\rho_*$ and $j_\eta$ vanish outside a compact set. Let $\bar{\rho}=\rho-\rho_*$, and let
\[
 \Psi(y,z)=\int_z^\infty\bar{\rho}(y,z')\diff z'
\]
be its primitive, so that $\Psi(y,0)=\int_0^\infty\rho(y,z)\diff z$ is the mass at positive heights. In this step $C_t$ is a constant that depends only on $t$.

We first bound the mass at positive heights,
\begin{equation}\label{P:eq:lda-transport-mass}
 \Psi(y,0)\le C_tP(y)^{3/5}.
\end{equation}
Indeed, on $z>0$ we have $\rho_*=0$ and $g_t(z,\rho)=\frac{\pi^2}3\rho^3+\frac zt\rho$. We split $\int_0^\infty\rho$ at the height $P(y)^{2/5}$: below it, H\"older's inequality bounds the integral by $C_tP(y)^{4/15}P(y)^{1/3}$, and above it the bound $\int z\rho\le tP(y)$ gives $tP(y)^{3/5}$. On $z<0$ we have $g_t(z,\rho)=\frac{\pi^2}3\bar{\rho}^2(\rho+2\rho_*)$, which is at least $\frac{2\pi^2}3\rho_*\bar{\rho}^2$ and at least $\frac{\pi^2}3\lvert\bar{\rho}\rvert^3$, so
\[
 \int_{-\infty}^0\lvert z\rvert^{1/2}\bar{\rho}(y,z)^2\diff z\le C_tP(y),\qquad\int_{-\infty}^0\lvert\bar{\rho}(y,z)\rvert^3\diff z\le C_tP(y).
\]
Hence $\Psi(y,z)$ is finite for every $z$ and almost every $y$, and in the sense of distributions
\begin{equation}\label{P:eq:lda-transport-u}
 \partial_z\Psi=-\bar{\rho},\qquad\partial_y\Psi=j.
\end{equation}
For the second identity, integrate \eqref{continuity} in $z$ over $[z,z']$ and average over $z'\in[R,R+1]$. For every bounded interval $J$, finite action and \eqref{P:eq:lda-forcing-tail} give
\[
 \int_J\Big|\int_R^{R+1}j(y,z')\diff z'\Big|\diff y
 \le\Big(\int_J\int_R^\infty\frac{j^2}{\rho}\diff z'\diff y\Big)^{1/2}
 \Big(\int_J\int_R^\infty\rho\diff z'\diff y\Big)^{1/2}\longrightarrow0
\]
as $R\to\infty$. Thus the upper endpoint contributes zero in the limit. By the Cauchy--Schwarz inequality and the bound on $\int\lvert z\rvert^{1/2}\bar{\rho}^2$,
\begin{equation}\label{P:eq:lda-transport-u-bound}
 \lvert\Psi(y,-x)\rvert\le\Psi(y,0)+C_tx^{1/4}P(y)^{1/2},\qquad x>0,
\end{equation}
and by Hardy's inequality, applied to $\Psi(y,-x)-\Psi(y,0)=\int_0^x\bar{\rho}(y,-x')\diff x'$,
\begin{equation}\label{P:eq:lda-transport-hardy}
 \int_1^\infty x^{-3/2}\lvert\Psi(y,-x)\rvert^2\diff x\le C_t\Bigl\{\Psi(y,0)^2+\int_0^\infty x^{1/2}\lvert\bar{\rho}(y,-x)\rvert^2\diff x\Bigr\}.
\end{equation}
By \eqref{P:eq:lda-transport-mass}, $\Psi(y,0)^2\le C_t\|P\|_\infty^{1/5}P(y)$, so the right side of \eqref{P:eq:lda-transport-hardy} is integrable in $y$.

For $\eta>0$ let
\[
 \Psi_\eta=\operatorname{sgn}(\Psi)\bigl(\lvert\Psi\rvert-\eta\max(1,-z)\bigr)_+,\qquad\rho_\eta=\rho_*-\partial_z\Psi_\eta,\qquad j_\eta=\partial_y\Psi_\eta.
\]
The pair $(\rho_\eta,j_\eta)$ satisfies \eqref{continuity}, and $\rho_\eta\to\rho$ in the sense of distributions as $\eta\to0$, since $\rho=\rho_*-\partial_z\Psi$ and $\lvert\Psi_\eta-\Psi\rvert\le\eta\max(1,-z)$.

Next we show that $\Psi_\eta$ vanishes outside a compact set. For $z>0$ we have $0\le\Psi(y,z)\le\Psi(y,0)$, so by \eqref{P:eq:lda-transport-mass} and \eqref{P:eq:lda-transport-u-bound}
\[
 \lvert\Psi(y,z)\rvert\le C_t\bigl(P(y)^{3/5}+P(y)^{1/2}\bigr)\max(1,-z)^{1/4}\qquad\text{for all }z.
\]
Hence $\Psi_\eta(y,z)\ne0$ forces $C_t(P(y)^{3/5}+P(y)^{1/2})>\eta\max(1,-z)^{3/4}$, which bounds $-z$ and, since $P(y)\to0$ as $\lvert y\rvert\to\infty$, also $\lvert y\rvert$. For $z>0$ it forces $\eta<\Psi(y,z)\le tP(y)/z$, so $z<t\|P\|_\infty/\eta$.

Next we compute $(\rho_\eta,j_\eta)$. By the bound above and \eqref{P:eq:lda-transport-u}, $\Psi$ and its first derivatives are locally integrable, so the chain rule for Sobolev functions gives, almost everywhere,
\[
 \rho_\eta=\rho-\eta\operatorname{sgn}(\Psi)\mathbf 1_{\{z<-1\}},\quad j_\eta=j\quad\text{where }\lvert\Psi\rvert>\eta\max(1,-z),\qquad(\rho_\eta,j_\eta)=(\rho_*,0)\quad\text{elsewhere}.
\]
On $z<-1$ we have $\rho\ge\theta\rho_*\ge\theta/(\pi\sqrt t)$, so $\rho_\eta\ge(1-\pi\sqrt t\,\eta/\theta)\rho$ where $\lvert\Psi\rvert>\eta\max(1,-z)$. In particular $\rho_\eta\ge0$ for $\eta<\theta/(\pi\sqrt t)$, and $j_\eta^2/\rho_\eta\le(1-\pi\sqrt t\,\eta/\theta)^{-1}j^2/\rho$, so the integral of $j_\eta^2/(4\rho_\eta)$ is at most $(1-\pi\sqrt t\,\eta/\theta)^{-1}$ times that of $j^2/(4\rho)$.

Finally we show that $\limsup_{\eta\to0}\iint g_t(z,\rho_\eta)\le\iint g_t(z,\rho)$. Since $g_t\ge0$, $g_t(z,\rho_*(z))=0$, and $\rho_\eta=\rho$ where $\lvert\Psi\rvert>\eta\max(1,-z)$ and $z\ge-1$, it suffices to show that $\iint_{E_\eta}\lvert g_t(z,\rho_\eta)-g_t(z,\rho)\rvert\to0$, where $E_\eta=\{z<-1,\ \lvert\Psi\rvert>\eta\lvert z\rvert\}$. On $z<0$, $g_t(z,\rho)=\pi^2\rho_*\bar{\rho}^2+\frac{\pi^2}3\bar{\rho}^3$, and $\iint_{z<0}(\rho_*\bar{\rho}^2+\lvert\bar{\rho}\rvert^3)\le C_t\Bulk(\rho,j)$ by the bounds on $\int\lvert z\rvert^{1/2}\bar{\rho}^2$ and $\int\lvert\bar{\rho}\rvert^3$. Since $\rho_\eta-\rho=\mp\eta$ on $E_\eta$, H\"older's inequality reduces the claim to $\eta^2\iint_{E_\eta}\rho_*\to0$ and $\eta^3\lvert E_\eta\rvert\to0$. On $E_\eta$ we have $\eta<\lvert\Psi\rvert/\lvert z\rvert$, so $\eta^2\rho_*\le C_t\lvert z\rvert^{-3/2}\Psi^2$, which is integrable over $z<-1$ by \eqref{P:eq:lda-transport-hardy}. Hence $\eta^2\iint_{E_\eta}\rho_*\to0$, by dominated convergence, and $\eta^3\lvert E_\eta\rvert\le\pi\sqrt t\,\eta\cdot\eta^2\iint_{E_\eta}\rho_*\to0$. The compactly perturbed pairs $(\rho_\eta,j_\eta)$ therefore approximate $(\rho,j)$ as $\eta\to0$, which proves the first assertion of the lemma.

For the second assertion, let $\lvert U\rvert\le M$ with $U=0$ outside $\{z\ge c_0y^2-C_0\}$, let $L$ be large, and let $K=[-L,L]\times[-C_0,L]$. Then $U\mathbf 1_K\in L^{3/2}$, so $\int_KU\rho_n\to\int_KU\rho$. Outside $K$, $U$ vanishes below the height $L'=\min(L,c_0L^2-C_0)$, so by \eqref{P:eq:lda-forcing-tail}
\[
 \int_{\R^2\setminus K}\lvert U\rvert\rho_n\le M\frac t{L'}\sup_n\Bulk(\rho_n,j_n),
\]
and the same bound holds for $\rho$. The right side tends to $0$ as $L\to\infty$. Applied to the minimizer $(\rho_U,j_U)$ of Lemma~\ref{lem:minimizer}, this gives the last assertion.
\end{proof}
\section{Mass coordinates and the pressure identity}\label{P:app:lda-mass}

In this appendix we prove Proposition~\ref{prop:pressure} and Lemma~\ref{prop:quantile}, which is used in the proof of Proposition~\ref{prop:control-action}, and, in Lemma~\ref{P:lem:lda-force-density}, the expression of $\hat b_\nu(\varphi)$ for a density of finite pressure that is used in Section~\ref{ss:hydro}.

\begin{proof}[Proof of Proposition~\ref{prop:pressure}]
\textit{The integrability of $\bar{\rho}$.} We first show that
\begin{equation}\label{P:eq:lda-pressure-bounds}
 \int_\R\lvert\bar{\rho}\rvert^3\diff z+\int_\R\lvert z\rvert^{1/2}\bar{\rho}^2\diff z+\int_\R\frac{z_+}t\,\rho\,\diff z\le C_t\int_\R g_t(z,\rho(z))\diff z,
\end{equation}
with a constant $C_t$ that depends only on $t$. For $z<0$, by the first form of the pressure in \eqref{pressure}, $g_t(z,\rho)=\frac{\pi^2}3\bar{\rho}^2(\rho+2\rho_*)$, and $\rho+2\rho_*\ge\lvert\bar{\rho}\rvert$ and $\rho+2\rho_*\ge2\rho_*=2\lvert z\rvert^{1/2}/(\pi\sqrt t)$, since $\bar{\rho}\ge-\rho_*$. For $z>0$ we have $\bar{\rho}=\rho$ and $g_t(z,\rho)=\frac{\pi^2}3\rho^3+\frac zt\rho$, and $\int_0^\infty z^{1/2}\rho^2\diff z\le(\int_0^\infty z\rho\,\diff z)^{1/2}(\int_0^\infty\rho^3\diff z)^{1/2}$ by the Cauchy--Schwarz inequality.

\textit{The drift.} Next we show that the limit \eqref{hilbert-improper} exists for $\nu(\diff w)=\bar{\rho}(w)\diff w$ at almost every $z$ and is the Hilbert transform $\sH\bar{\rho}$ of $\bar{\rho}\in L^3(\R)$, and that the drift $b=2\sH\bar{\rho}-2\sqrt{z_+/t}$ of $\rho$ belongs to $L^2(\rho\,\diff z)$. The Hilbert transform is bounded on $L^3(\R)$, and on $L^2(\R,\lvert z\rvert^{1/2}\diff z)$ by the theorem of Hunt, Muckenhoupt and Wheeden \cite{HuntMuckenhouptWheeden1973}, since $\lvert z\rvert^{1/2}$ is an $A_2$ weight; and for almost every $z$, $\sH\bar{\rho}(z)$ is the principal value integral. For $\lvert z\rvert\le a$ and $\ell\ge2a$, the Cauchy--Schwarz inequality gives
\begin{equation}\label{P:eq:lda-far-tail}
 \Bigl\lvert\int_{-\infty}^{-\ell}\frac{\bar{\rho}(w)}{z-w}\diff w\Bigr\rvert
 \le\Bigl(\int_{-\infty}^{-\ell}\lvert w\rvert^{1/2}\bar{\rho}(w)^2\diff w\Bigr)^{1/2}\Bigl(\int_\ell^\infty r^{-1/2}(r-\lvert z\rvert)^{-2}\diff r\Bigr)^{1/2},
\end{equation}
which tends to $0$ as $\ell\to\infty$, uniformly for $\lvert z\rvert\le a$. Hence $\mathrm{p.v.}\!\int_{-\ell}^\infty\frac{\bar{\rho}(w)}{z-w}\diff w\to\sH\bar{\rho}(z)$ at every $z$ at which $\sH\bar{\rho}(z)$ exists: the integral that defines $\sH(\rho-\rho_*)$ in \eqref{sde}, improper at $-\infty$, is the Hilbert transform of $\bar{\rho}$, and $b=2\sH\bar{\rho}-2\sqrt{z_+/t}$. For the form of the drift with the constant $\frac{4\sqrt\ell}{\pi\sqrt t}$, write $\rho\mathbf 1_{[-\ell,\infty)}=\bar{\rho}\mathbf 1_{[-\ell,\infty)}+\rho_*\mathbf 1_{[-\ell,0]}$. By \eqref{P:eq:lda-far-tail} and \eqref{finite-part}, for every $a>0$,
\begin{equation}\label{P:eq:lda-common-cutoff}
 \lim_{\ell\to\infty}\ \operatorname*{ess\,sup}_{\lvert z\rvert\le a}\ \Bigl\lvert2\,\mathrm{p.v.}\!\int_{-\ell}^\infty\frac{\rho(w)}{z-w}\diff w-\frac{4\sqrt\ell}{\pi\sqrt t}-b(z)\Bigr\rvert=0.
\end{equation}
Finally, since $\rho\le\rho_*+\lvert\bar{\rho}\rvert$ and $\rho_*\le\lvert z\rvert^{1/2}/(\pi\sqrt t)$, H\"older's inequality gives
\[
 \int_\R\rho\,(\sH\bar{\rho})^2\diff z\le\frac1{\pi\sqrt t}\int_\R\lvert z\rvert^{1/2}(\sH\bar{\rho})^2\diff z+\|\bar{\rho}\|_{L^3}\|\sH\bar{\rho}\|_{L^3}^2<\infty,
\]
and $\int\frac{z_+}t\rho<\infty$ by \eqref{P:eq:lda-pressure-bounds}. Therefore $b\in L^2(\rho\,\diff z)$.

\textit{The identity \eqref{pressure-id}.} The computation after Proposition~\ref{prop:pressure} shows, with $f$ in place of $\bar{\rho}$, that for every real $f\in C_c^\infty(\R)$
\begin{equation}\label{P:eq:lda-cotlar-pair}
 \int_\R(\rho_*+f)\bigl(\sH f-\sqrt{z_+/t}\bigr)^2\diff z=\int_\R\Bigl\{\pi^2\rho_*f^2+\frac{\pi^2}3f^3+\frac{z_+}tf\Bigr\}\diff z.
\end{equation}
That computation does not use $\rho_*+f\ge0$. In the second identity of \eqref{cotlar-pair}, the limit $\ell\to\infty$ is taken on both sides: on the left because $\sH f=O(\lvert z\rvert^{-1})$ as $\lvert z\rvert\to\infty$, so that $\rho_*(\sH f)^2$ and $\rho_*f^2$ are integrable, and on the right because $f\,\sH f$ has compact support, on which \eqref{finite-part} holds uniformly. For $f=\bar{\rho}$, the left side of \eqref{P:eq:lda-cotlar-pair} is $\frac14\int\rho\,b^2\diff z$, and the right side is $\int g_t(z,\rho(z))\diff z$, by the first form of the pressure in \eqref{pressure}; so \eqref{pressure-id} is \eqref{P:eq:lda-cotlar-pair} for $f=\bar{\rho}$.

We obtain it by approximation. Choose functions $f_n\in C_c^\infty(\R)$ that converge to $\bar{\rho}$ in $L^3(\R)$ and in $L^2(\R,\lvert z\rvert^{1/2}\diff z)$, with $\int z_+\lvert f_n-\bar{\rho}\rvert\diff z\to0$: multiply $\bar{\rho}$ by the indicator of $[-R,R]$, and then mollify. This is possible because $\int z_+\lvert\bar{\rho}\rvert\diff z=\int z_+\rho\,\diff z<\infty$. Since $\rho_*\sqrt{z_+/t}=0$, the left side of \eqref{P:eq:lda-cotlar-pair} is
\[
 \int_\R\rho_*(\sH f)^2\diff z+\int_\R f(\sH f)^2\diff z-2\int_\R\sqrt{z_+/t}\,f\,\sH f\,\diff z+\int_\R\frac{z_+}tf\,\diff z.
\]
Each term converges as $f=f_n\to\bar{\rho}$: the first because $\rho_*\le\lvert z\rvert^{1/2}/(\pi\sqrt t)$ and $\sH$ is bounded on $L^2(\R,\lvert z\rvert^{1/2}\diff z)$; the second because $\sH$ is bounded on $L^3(\R)$; the third because $\sqrt{z_+/t}\le t^{-1/2}\lvert z\rvert^{1/2}$, so that $(f,g)\mapsto\int\sqrt{z_+/t}\,f\,\sH g\,\diff z$ is a bounded bilinear form on $L^2(\R,\lvert z\rvert^{1/2}\diff z)$; and the fourth by the choice of $f_n$. The three terms on the right side converge for the same reasons. Hence \eqref{P:eq:lda-cotlar-pair} holds for $f=\bar{\rho}$, which is \eqref{pressure-id}.

\textit{The quantile.} It remains to show that the quantile function $q$ of $\rho\,\diff z$ is finite and that $q(m)-q_*(m)\to0$. Let $N(z)=\int_z^\infty\rho(w)\diff w$ be the mass of $\rho\,\diff z$ above the height $z$. By \eqref{P:eq:lda-pressure-bounds}, $\int_0^\infty\rho\le(\int_0^1\rho^3)^{1/3}+\int_1^\infty z\rho<\infty$, and $\rho\le\rho_*+\lvert\bar{\rho}\rvert$ is integrable on bounded intervals, so $N(z)<\infty$ for every $z$. For $z<0$ we compare $N$ with the mass of $\rho_*$, through $(\partial_z^{-1}\bar{\rho})(z)=-\int_z^\infty\bar{\rho}(w)\diff w=\int_z^0\rho_*(w)\diff w-N(z)$. For $r>R>1$, the Cauchy--Schwarz inequality gives
\[
 \lvert(\partial_z^{-1}\bar{\rho})(-r)\rvert\le\lvert(\partial_z^{-1}\bar{\rho})(-R)\rvert+\sqrt2\,r^{1/4}\Bigl(\int_{-\infty}^{-R}\lvert z\rvert^{1/2}\bar{\rho}^2\diff z\Bigr)^{1/2}.
\]
Dividing by $r^{1/4}$, letting $r\to\infty$ and then $R\to\infty$ gives $(\partial_z^{-1}\bar{\rho})(-r)=o(r^{1/4})$ as $r\to\infty$. Since $\int_{-r}^0\rho_*=\frac2{3\pi\sqrt t}r^{3/2}$, it follows that $N(-r)\to\infty$, so $\rho\,\diff z$ has infinite mass and a quantile $q$.
Let $m>0$, $r=\lvert q_*(m)\rvert$, so that $\int_{-r}^0\rho_*=m$, and let $\delta>0$ and $h=\delta r^{-1/4}$. Since $\rho_*$ is increasing in $-z$,
\[
 N(-r-h)\ge m+\frac{\delta r^{1/4}}{\pi\sqrt t}-(\partial_z^{-1}\bar{\rho})(-r-h),\qquad N(-r+h)\le m-\frac{\delta r^{-1/4}\sqrt{r-h}}{\pi\sqrt t}-(\partial_z^{-1}\bar{\rho})(-r+h).
\]
For $m$ large, $(\partial_z^{-1}\bar{\rho})(-r\mp h)=o(r^{1/4})$ gives $N(-r-h)>m$ and $N(-r+h)<m$. Since $N$ is nonincreasing, the definition of the quantile then gives $-r-h\le q(m)\le-r+h$, that is, $\lvert q(m)-q_*(m)\rvert\le\delta\lvert q_*(m)\rvert^{-1/4}$. As $\delta$ is arbitrary, $q(m)-q_*(m)=o(\lvert q_*(m)\rvert^{-1/4})$ as $m\to\infty$.
\end{proof}

\begin{lemma}\label{P:lem:lda-force-density}
Let $\rho$ be a density of finite pressure on $\R$ in the sense of Section~\ref{ss:controlled}, and let $\nu=\rho\,\diff z$. For every $\varphi\in C_c^\infty(\R)$ the limit defining $\hat b_\nu(\varphi)$ in \eqref{force} exists, and $\hat b_\nu(\varphi)=\int_\R\varphi\,b\,\rho\,\diff z$, where $b$ is the drift of $\rho$.
\end{lemma}

\begin{proof}
Let $\varphi$ vanish outside $[-a,a]$, let $\ell\ge2a$, and let $\rho_\ell=\rho\mathbf 1_{[-\ell,\infty)}$. By the proof of Proposition~\ref{prop:pressure}, $\rho_\ell$ is integrable, and it is in $L^3(\R)$, since $\rho\le\rho_*+\lvert\bar{\rho}\rvert$ with $\bar{\rho}=\rho-\rho_*\in L^3(\R)$. The integrand of the double integral in \eqref{force} is at most $\|\varphi'\|_\infty\rho_\ell(z)\rho_\ell(w)$, so the double integral converges absolutely and is the limit as $\delta\to0$ of its part over $\lvert z-w\rvert>\delta$. By the symmetry in $z$ and $w$, this part is
\[
 2\iint_{\lvert z-w\rvert>\delta}\frac{\varphi(z)\rho_\ell(z)\rho_\ell(w)}{z-w}\diff z\,\diff w=2\int_\R\varphi\,\rho\,\sH_\delta\rho_\ell\,\diff z,\qquad\sH_\delta f(z)=\int_{\lvert z-w\rvert>\delta}\frac{f(w)}{z-w}\diff w.
\]
As $\delta\to0$, $\sH_\delta\rho_\ell\to\sH\rho_\ell$ in $L^3(\R)$, and $\varphi\rho\in L^{3/2}(\R)$. The expression in braces in \eqref{force} is therefore
\[
 \int_\R\varphi(z)\rho(z)\Bigl\{2\,\mathrm{p.v.}\!\int_{-\ell}^\infty\frac{\rho(w)}{z-w}\diff w-\frac{4\sqrt\ell}{\pi\sqrt t}\Bigr\}\diff z,
\]
which converges to $\int\varphi\,b\,\rho\,\diff z$ as $\ell\to\infty$, by \eqref{P:eq:lda-common-cutoff}, since $\varphi\rho$ is integrable.
\end{proof}

\begin{lemma}\label{prop:quantile}
Let $(\rho,j)$ be a pair of finite action on $[y_1,y_2]\times\R$ with slices $\nu_y$. Then $\nu_y((z,\infty))<\infty$ and $\nu_y(\R)=\infty$ for every $y$ and $z$, and there is a function $q$ on $[y_1,y_2]\times(0,\infty)$ with the following properties. For every $y$, $q(y,\cdot)$ is nonincreasing and $\nu_y$ is the image of Lebesgue measure on $(0,\infty)$ under $q(y,\cdot)$. For almost every $m$ the function $y\mapsto q(y,m)$ is absolutely continuous, and
\begin{equation}\label{quantile-velocity}
 \partial_yq(y,m)=v(y,q(y,m)),\qquad
 \int_{y_1}^{y_2}\!\!\int_0^\infty\lvert\partial_yq\rvert^2\diff m\,\diff y=\int_{y_1}^{y_2}\!\!\int_\R\frac{j^2}\rho\diff z\,\diff y,
\end{equation}
where $v=j/\rho$ is the velocity of the pair.
\end{lemma}

\begin{proof}[Proof of Lemma~\ref{prop:quantile}]
We write $\Bulk$ for $\Bulk_{[y_1,y_2]}(\rho,j)$; then $\int_{y_1}^{y_2}\!\int_\R j^2/\rho\,\diff z\,\diff y\le4\Bulk$.

\textit{The mass above a height.} Let $N(y,z)=\int_z^\infty\rho(y,w)\diff w$. We first show that $N$ is locally integrable on $[y_1,y_2]\times\R$, with $\partial_zN=-\rho$ and $\partial_yN=j$ in the sense of distributions on $(y_1,y_2)\times\R$. By Lemma~\ref{P:lem:lda-bounds}\textup{(i)}, $\rho$ and $j$ are integrable on bounded sets, and by Lemma~\ref{P:lem:lda-bounds}\textup{(ii)} and the Cauchy--Schwarz inequality,
\[
 \int_{y_1}^{y_2}\!\!\int_L^\infty\rho\,\diff z\,\diff y\le\frac tL\Bulk,\qquad
 \int_{y_1}^{y_2}\!\!\int_L^\infty\lvert j\rvert\,\diff z\,\diff y\le\Bigl(4\Bulk\cdot\frac tL\Bulk\Bigr)^{1/2},\qquad L>0.
\]
Hence $\rho$ and $j$ are integrable on $[y_1,y_2]\times[z_0,\infty)$ for every $z_0$, $N$ is locally integrable, and $\partial_zN=-\rho$. For $\partial_yN=j$, let $\zeta\in C_c^\infty((y_1,y_2)\times\R)$ and $\Xi(y,z)=\int_{-\infty}^z\zeta(y,w)\diff w$, and test \eqref{continuity} against $\Xi(y,z)\chi(z/R)$, where $\chi\in C_c^\infty(\R)$ is equal to $1$ on $[-1,1]$. As $R\to\infty$, the term in which $\chi$ is differentiated is at most $\sup\lvert\Xi\rvert\,\|\chi'\|_\infty$ times the integral of $\lvert j\rvert$ over $z>R$, and tends to $0$, since $\Xi$ vanishes below the support of $\zeta$; the other two terms converge, by dominated convergence, and give $\iint\rho\,\partial_y\Xi+\iint j\zeta=0$. By Fubini's theorem $\iint\rho\,\partial_y\Xi=\iint N\,\partial_y\zeta$, so $\iint N\,\partial_y\zeta=-\iint j\zeta$, which is $\partial_yN=j$.

Let $\mathcal Y$ be the set of $y$ such that $\nu_y=\rho(y,z)\diff z$ and $\rho(y,\cdot)$ has finite pressure; by Lemma~\ref{lem:pairs}\textup{(i)} and since $(\rho,j)$ has finite action, its complement is a null set. For $y\in\mathcal Y$, by Proposition~\ref{prop:pressure}, the quantile function of $\nu_y$, which we write $q(y,\cdot)$, is finite, and $N(y,\cdot)=\nu_y((\cdot,\infty))$ is continuous and nonincreasing, from $+\infty$ at $-\infty$ to $0$ at $+\infty$. Hence $N(y,q(y,m))=m$ for every $m>0$, and $\nu_y$ is the image of Lebesgue measure under $q(y,\cdot)$ (Section~\ref{ss:controlled}).

\textit{The velocity of a truncated quantile.} For $R>0$ let $L_R(z)=\max(-R,\min(z,R))$ and $V_R(y,m)=\mathbf 1_{\{\lvert q(y,m)\rvert<R\}}\,v(y,q(y,m))$, $y\in\mathcal Y$. We show that, for almost every $m$,
\begin{equation}\label{P:eq:lda-truncated-velocity}
 L_R(q(y,m))-L_R(q(y',m))=\int_{y'}^yV_R(\tau,m)\diff\tau\qquad\text{for almost every }y,y'\in\mathcal Y.
\end{equation}
Let $\theta\in C_c^\infty((0,\infty))$ and $\Theta(n)=\int_0^n\theta$. For $y\in\mathcal Y$, since $\{m:q(y,m)>z\}=(0,N(y,z))$ and $L_R(x)=-R+\int_{-R}^R\mathbf 1_{\{x>z\}}\diff z$,
\[
 \int_0^\infty\theta(m)L_R(q(y,m))\diff m=-R\int_0^\infty\theta\,\diff m+\int_{-R}^R\Theta(N(y,z))\diff z.
\]
By the first step $N$ is a local Sobolev function, so by the chain rule $\partial_y\Theta(N)=\theta(N)\,j$, and the derivative in $y$ of the right side, in the sense of distributions, is
\[
 \int_{-R}^R\theta(N(y,z))\,v(y,z)\rho(y,z)\diff z=\int_0^\infty\theta(m)V_R(y,m)\diff m,
\]
by the change of variables $z=q(y,m)$ and $N(y,q(y,m))=m$. By the same change of variables, $\iint V_R^2\diff m\,\diff y\le\iint j^2/\rho\,\diff z\,\diff y\le4\Bulk$. Taking for $\theta$ and for the test function in $y$ countable families, dense in $C_c^\infty((0,\infty))$ and in $C_c^\infty((y_1,y_2))$, Fubini's theorem shows that for almost every $m$ the function $V_R(\cdot,m)$ is square integrable and is the derivative in $y$, in the sense of distributions, of $y\mapsto L_R(q(y,m))$. This gives \eqref{P:eq:lda-truncated-velocity}.

\textit{Removing the truncation.} By Fubini's theorem there is $y_0\in\mathcal Y$ such that, for every integer $R$ and almost every $m$, \eqref{P:eq:lda-truncated-velocity} holds with $y'=y_0$ for almost every $y\in\mathcal Y$. Let $V(y,m)=v(y,q(y,m))$. As $R\to\infty$, $V_R\to V$ in $\Ltwo$, and for almost every $m$, $V(\cdot,m)$ is square integrable and $V_R(\cdot,m)\to V(\cdot,m)$ in $L^1(\diff y)$, by dominated convergence. Since $q$ is finite, $L_R(q)\to q$. Hence, for every $m$ outside a null set,
\begin{equation}\label{P:eq:lda-quantile-path}
 q(y,m)=q(y_0,m)+\int_{y_0}^yV(\tau,m)\diff\tau\qquad\text{for almost every }y\in\mathcal Y.
\end{equation}
For these $m$ we now let $q(y,m)$ be the right side of \eqref{P:eq:lda-quantile-path} for every $y\in[y_1,y_2]$. This changes $q$ on a null set of $(y,m)$, and makes $y\mapsto q(y,m)$ absolutely continuous, with $\partial_yq(y,m)=v(y,q(y,m))$ for almost every $y$. For almost every $y$, $q(y,\cdot)$ is still the quantile of $\nu_y$ for almost every $m$, so that $\int_0^\infty\lvert\partial_yq\rvert^2\diff m=\int_\R v^2\rho\,\diff z=\int_\R j^2/\rho\,\diff z$; this gives \eqref{quantile-velocity}.

\textit{Every slice.} It remains to show the assertions for every $y$. Let $\mathcal D\subset\mathcal Y$ be countable and dense in $[y_1,y_2]$, with $q(y,\cdot)$ the quantile of $\nu_y$ for almost every $m$, for $y\in\mathcal D$. There is a set $M$ of full measure such that, for $m\in M$, $y\mapsto q(y,m)$ is continuous and $q(y,m)$ is the quantile of $\nu_y$ at $m$ for every $y\in\mathcal D$. For $m<m'$ in $M$ we then have $q(y,m)\ge q(y,m')$ for $y\in\mathcal D$, hence for every $y$, by continuity.
For $m\notin M$ we set $q(y,m)=\lim q(y,m')$ as $m'\uparrow m$ in $M$. Then $q(y,\cdot)$ is nonincreasing for every $y$.

Next, for every height $h$, the set of $m$ with $\max_yq(y,m)\ge h$ has finite measure. Indeed, it is contained in the union of $\{m:q(y_0,m)>h-1\}$, whose measure is $N(y_0,h-1)<\infty$, and of the set of $m$ with $\sup_y\lvert q(y,m)-q(y_0,m)\rvert\ge1$, whose measure is finite because, by the Cauchy--Schwarz inequality and \eqref{quantile-velocity},
\[
 \int_0^\infty\sup_y\lvert q(y,m)-q(y_0,m)\rvert^2\diff m\le(y_2-y_1)\int_{y_1}^{y_2}\!\!\int_0^\infty\lvert\partial_yq\rvert^2\diff m\,\diff y\le4(y_2-y_1)\Bulk.
\]
In particular, the image of Lebesgue measure under $m\mapsto q(\cdot,m)$ is a trajectory measure in the sense of Section~\ref{ss:hydro}. Let $\tilde\nu_y$ be the image of Lebesgue measure under $q(y,\cdot)$. For $\varphi\in C_c(\R)$ that vanishes below a height $h$, the function $\int_0^\infty\varphi(q(y,m))\diff m$ is continuous in $y$, by dominated convergence on the set of $m$ with $\max_yq(y,m)\ge h$. So $y\mapsto\tilde\nu_y$ is continuous, and $\tilde\nu_y=\nu_y=\rho(y,z)\diff z$ for almost every $y$. By Lemma~\ref{lem:pairs}\textup{(i)}, $\tilde\nu_y=\nu_y$ for every $y$. Therefore $\nu_y$ is the image of Lebesgue measure under $q(y,\cdot)$, $\nu_y((z,\infty))$ is at most the measure of the set of $m$ with $\max_yq(y,m)\ge z$, which is finite, and $\nu_y(\R)=\infty$, because $q(y,\cdot)$ is finite.
\end{proof}
\section{The stationary diffusion and the initial law}\label{P:app:lda-diffusion}

In this appendix we prove Proposition~\ref{thm:diffusion} from the results of Osada and Tanemura \cite{OsadaTanemuraAiry}, and Proposition~\ref{prop:static} from the results of Zhong \cite{ZhongAiryLDP,ZhongAiryCounts}. We prove Lemma~\ref{lem:strong} by comparing two stationary solutions with the same initial configuration and driving motions. We also prove the properties of the rate function $I$ that Sections~\ref{ss:controlled} and~\ref{ss:hydro} use (Lemma~\ref{P:lem:lda-finite-rate}).

\subsection{The Airy lines as a diffusion}\label{P:sec:lda-app-sde}

We first state the results of Osada and Tanemura that we use.

\begin{theorem}[{\cite{OsadaTanemuraAiry}}]\label{P:thm:lda-ot}
Let $\Aib=(\Aib_i)_{i\ge1}$ be the stationary Airy line ensemble.
\begin{enumerate}[label=\textup{(\roman*)}]
\item For every $T<\infty$, the process $\Aib(T-y)$, $0\le y\le T$, has the law of $\Aib(y)$, $0\le y\le T$.
\item There is a measurable function $b_{\mathrm{Ai}}$ of a real number and a configuration such that, with $b_{\mathrm{Ai},i}(z)=b_{\mathrm{Ai}}(z_i,(z_k)_{k\ne i})$ for a configuration $z$, the processes
\begin{equation}\label{P:eq:lda-innovations}
 B_i(y)=\frac1{\sqrt2}\Bigl\{\Aib_i(y)-\Aib_i(0)-\int_0^yb_{\mathrm{Ai},i}(\Aib(y'))\diff y'\Bigr\},\qquad i\ge1,
\end{equation}
are independent standard Brownian motions with respect to the filtration generated by $\Aib(y')$, $0\le y'\le y$.

\item Almost surely, for all $R<\infty$ and $T<\infty$, only finitely many of the lines $\Aib_i$ take a value in $[-R,R]$ on $[0,T]$.
\end{enumerate}
\end{theorem}

To see the normalization, let $X$ denote the stationary labelled process of \cite[Theorems~2.1, 2.2 and 2.6]{OsadaTanemuraAiry} at $\beta=2$. Their extended kernel has $(t-s)u/2$ in the exponential, so $\Aib_i(y)=X_i(2y)$ in joint law. Their Brownian part has variance one per unit time and their drift is half the logarithmic derivative of the point field. The identity in law holds jointly in the ranks and times. The change of clock gives variance two and makes $b_{\mathrm{Ai}}$ the logarithmic derivative itself. In their cutoff the subtracted integral before the time change is
\[
 \int_{-\ell}^{0}\frac{\sqrt{-x}}{\pi(-x)}\diff x=\frac{2\sqrt{\ell}}\pi .
\]
Theorem~2.6 of \cite{OsadaTanemuraAiry} identifies the stationary dynamics and also states a strong solution result. We use the weak equation and prove the stationary strong representation separately. Subtracting the integrated drift recovers the driving motions in the path filtration; they remain Brownian in this smaller filtration. For \textup{(iii)}, the closed sets $\{y\in[0,T]:\Aib_i(y)\ge-R\}$ are nested in $i$ and have empty intersection by local finiteness of the configurations at all times. Compactness gives the assertion, first for integer $R,T$ and then for all $R,T$.

The next lemma writes the drift $b_{\mathrm{Ai},i}$ in \eqref{P:eq:lda-innovations} as a limit of sums over the lines above a height, as in the Hilbert transform \eqref{hilbert-improper}.

\begin{lemma}\label{P:lem:lda-drift}
For every $y$, almost surely, for every $i$,
\begin{equation}\label{P:eq:lda-drift-cut}
 b_{\mathrm{Ai},i}(\Aib)=\lim_{\ell\to\infty}\Bigl(2\sum_{k\ne i:\,\Aib_k\ge-\ell}\frac1{\Aib_i-\Aib_k}-\frac{4\sqrt\ell}\pi\Bigr),
\end{equation}
where $\Aib=\Aib(y)$.
\end{lemma}

\begin{proof}
The logarithmic derivative is determined by integration by parts up to a null set for the reduced one-point Campbell measure. If $N$ is the exceptional set in \cite[Proposition~7.6, (7.28)]{SOsada2026} or in the choice of version of this derivative, then for the stationary configuration $\xi$ and each integer $a>0$,
\[
 \E\sum_{x\in\xi\cap[-a,a]}\mathbf1_N(x,\xi-\delta_x)=0.
\]
Thus almost surely no rank belongs to the exceptional set. This holds at each fixed time and, by stationarity and Fubini, along almost every path at almost every time, as required in \eqref{P:eq:lda-innovations}.
At fixed $y$, $\Aib(y)$ has the Airy point process law, so S.~Osada's formula \cite[Proposition~7.6, (7.28)]{SOsada2026} gives \eqref{P:eq:lda-drift-cut} with the cutoff $\lvert\Aib_k\rvert<\ell$. Once $\ell>\Aib_1$, this is $\Aib_k>-\ell$. Including equality adds at most one term, of size $2/(\Aib_i+\ell)$ for all sufficiently large $\ell$, which tends to zero.
\end{proof}

\begin{proof}[Proof of Proposition~\ref{thm:diffusion}]
Since the Airy line ensemble is stationary, we may take $y_1=0$. For a configuration $z$ and $i\ge1$ let
\begin{equation}\label{P:eq:lda-height-drift}
 b_i(z)=\lim_{\ell\to\infty}\Bigl(2\varepsilon\sum_{k\ne i:\,z_k\ge-\ell}\frac1{z_i-z_k}-\frac{4\sqrt\ell}{\pi\sqrt t}\Bigr),
\end{equation}
when the limit exists, and $b_i(z)=0$ otherwise. We first show that, for every $y$, almost surely, $b_i(\Aib^\varepsilon(y))=\tfrac ac\,b_{\mathrm{Ai},i}(\Aib(y/c))$ for every $i$, where $a=\varepsilon^{2/3}t^{1/3}$ and $c=\varepsilon^{1/3}t^{2/3}$.
Indeed, $\Aib^\varepsilon_i(y)=a\,\Aib_i(y/c)$ by \eqref{scaled}, so this identity is \eqref{P:eq:lda-drift-cut} at $y/c$, multiplied by $a/c$ and with $\ell/a$ in place of $\ell$, since $a^2/c=\varepsilon$ and $\sqrt a/c=1/\sqrt t$. By Fubini's theorem, almost surely, the identity holds for every $i$ and almost every $y$.

Next we show that
\begin{equation}\label{P:eq:lda-scaled-sde}
 \Aib^\varepsilon_i(y)-\Aib^\varepsilon_i(0)=\int_0^yb_i(\Aib^\varepsilon(y'))\diff y'+\sqrt{2\varepsilon}\,c^{1/2}B_i(y/c),
\end{equation}
where the processes $c^{1/2}B_i(y/c)$ are independent standard Brownian motions with respect to the filtration generated by $\Aib^\varepsilon(y')$, $0\le y'\le y$. Indeed, by the first step, \eqref{P:eq:lda-scaled-sde} is \eqref{P:eq:lda-innovations} at $y/c$, multiplied by $a\sqrt2$, since $a\sqrt2=\sqrt{2\varepsilon}\,c^{1/2}$, and the processes $c^{1/2}B_i(y/c)$ are Brownian motions by Theorem~\ref{P:thm:lda-ot}\textup{(ii)} and Brownian scaling.

It remains to show that $b_i(\Aib^\varepsilon(y))$ is the drift $b_\varepsilon$ at $z=\Aib^\varepsilon_i(y)$; with \eqref{P:eq:lda-scaled-sde}, this gives \eqref{W}.
Since $\rho_\varepsilon(y,\cdot)$ is $\varepsilon$ times the sum of the unit masses at the points $\Aib^\varepsilon_k(y)$, by \eqref{finite-part} the expression under the limit in \eqref{P:eq:lda-height-drift}, for $z=\Aib^\varepsilon(y)$, is
\[
 2\,\mathrm{p.v.}\!\int_{[-\ell,\infty)}\frac{\rho_\varepsilon(y,\diff w)-\rho_*(w)\diff w}{\Aib^\varepsilon_i(y)-w}-2\sqrt{(\Aib^\varepsilon_i(y))_+/t}+o(1)\qquad(\ell\to\infty).
\]
Since the limit in \eqref{P:eq:lda-height-drift} exists almost surely, the limit \eqref{hilbert-improper} therefore exists for $\nu(\diff w)=\rho_\varepsilon(y,\diff w)-\rho_*(w)\diff w$ and $z=\Aib^\varepsilon_i(y)$, almost surely, and the drift $b_\varepsilon$ at $z=\Aib^\varepsilon_i(y)$ is $b_i(\Aib^\varepsilon(y))$.

By Theorem~\ref{P:thm:lda-ot}\textup{(i)} and \eqref{scaled}, the process $y\mapsto\Aib^\varepsilon(y_2-y)$ has the law of $\Aib^\varepsilon$ on $[0,y_2]$. Finally, an Airy line that takes a value in $[h,\infty)$ on $[0,y_2]$ starts in $[h,\infty)$ or takes the value $h$. Only finitely many Airy lines start in $[h,\infty)$, and by Theorem~\ref{P:thm:lda-ot}\textup{(iii)} and \eqref{scaled}, almost surely, for every $h$ only finitely many of them take the value $h$ on $[0,y_2]$.
\end{proof}

\begin{proof}[Proof of Lemma~\ref{lem:strong}]
By the changes of variables in the proof of Proposition~\ref{thm:diffusion}, it suffices to take $\varepsilon=t=1$ and $y_1=0$. Then $B=(B_i)_{i\ge1}$ are the Brownian motions \eqref{P:eq:lda-innovations}.

We show that two conditionally independent copies of the lines given the initial configuration and the driving motions coincide. To compare infinitely many lines we first control the heights at large ranks.

Put $R_i=(3\pi i/2)^{2/3}$. For every $T>0$, almost surely,
\[
 \lim_{i\to\infty}\sup_{0\le y\le T}|\Aib_i(y)+R_i|=0.
\]
Indeed, let $N(r)$ count the points of $\Aib(0)$ in $[-r,\infty)$. The Airy kernel
\[
 K(x,w)=\int_0^\infty\Ai(x+u)\Ai(w+u)\diff u
 =\frac{\Ai(x)\Ai'(w)-\Ai'(x)\Ai(w)}{x-w}
\]
is an orthogonal projection. Indeed, it is the conjugate of multiplication by $\mathbf1_{[0,\infty)}$ under the Airy transform with kernel $\Ai(x+u)$, which in Fourier coordinates is reflection followed by multiplication by a phase. From $K(x,x)=\Ai'(x)^2-x\Ai(x)^2$ and \cite[Section~9.7]{DLMF},
\[
 \E N(r)=\frac{2r^{3/2}}{3\pi}+O(\log(2+r)),\qquad
 \operatorname{Var}N(r)=\int_{-r}^\infty\int_{-\infty}^{-r}|K(x,w)|^2\diff w\,\diff x=O(\log(2+r)).
\]
For the variance identity use the determinantal two-point function and $K^2=K$. On $[-r,-r/2]\times[-2r,-r]$, $r\ge1$, Cauchy--Schwarz and the quotient above give $|K(x,w)|^2\le C\min(r,|x-w|^{-2})$. The integral there is bounded by $C\int_0^{2r}u\min(r,u^{-2})\diff u$. Elsewhere $x-w\ge |w|/2$; the two terms of the numerator, squared separately and divided by $(x-w)^2$, have integrals of orders at most $r^{1/2}r^{-1/2}$ and $r^{3/2}r^{-3/2}$ by the same Airy estimates.

The determinantal formula gives $\E v^{N(r)}=\det(1+(v-1)K_{[-r,\infty)})$, where the subscript denotes compression. Factoring over the eigenvalues of this positive contraction shows that $N(r)$ has the law of a sum of independent Bernoulli variables. For fixed $\delta>0$ the means at $R_i\pm\delta$ differ from $i$ by $\pm\delta\sqrt{R_i}/\pi+O_\delta(\log i)$. Bernstein's inequality at these two levels gives
\[
 \PP\{|\Aib_i(y)+R_i|>\delta\}\le C_\delta e^{-c_\delta i^{1/3}}
\]
by stationarity. Use a mesh of spacing $1/i$ on $[0,T]$. On each mesh interval the forward and backward equations \eqref{W} and \eqref{What} give, for $a\le b$ in the interval,
\[
 \Aib_i(b)-\Aib_i(a)=\tfrac1{\sqrt2}\{B_i(b)-B_i(a)+\hat B_i(b)-\hat B_i(a)\}.
\]
The drifts cancel. By the Brownian reflection principle the probability of an oscillation larger than $\delta$ on any of the intervals is at most $C(1+Ti)e^{-c\delta^2 i}$. These two estimates bound the probability that the supremum exceeds $2\delta$ by $C_{\delta,T}(1+i)(e^{-c_\delta i^{1/3}}+e^{-c\delta^2i})$, summable in $i$. Borel--Cantelli and a countable sequence $\delta\downarrow0$ prove the assertion.

Fix $0<T\le y_2$. Given $(\Aib(0),B|_{[0,T]})$, take two independent samples $X,\widetilde X$ from the conditional law of the lines on $[0,T]$. Both satisfy \eqref{P:eq:lda-innovations} with the same driving motions. Thus $d_i=X_i-\widetilde X_i$ is absolutely continuous, $d_i(0)=0$, and almost surely $d_i\to0$ uniformly on $[0,T]$. For $\delta>0$ choose $M$ so that $|d_j|<\delta$ on this interval for $j>M$. Consider
\[
 D(y)=\max\{\delta,d_1(y),\dots,d_M(y)\}.
\]
At almost every $y$ with $D(y)>\delta$ we have $D'=d_i'$ for a maximizing rank $i$, and both drift limits \eqref{P:eq:lda-drift-cut} hold for every rank. At this $y$ use the cutoffs $-X_n$ and $-\widetilde X_n$ in the respective sums, so that both include exactly the first $n$ ranks apart from $i$. The difference of the compensators tends to zero since $X_n,\widetilde X_n\to-\infty$ and $d_n\to0$. Hence
\[
 D'=-2\lim_{n\to\infty}\sum_{\substack{j\le n\\j\ne i}}
 \frac{d_i-d_j}{(X_i-X_j)(\widetilde X_i-\widetilde X_j)}\le0.
\]
The denominators are positive by strict ordering. Since $D$ is absolutely continuous and starts at $\delta$, it stays at $\delta$. Interchanging the two copies and letting $\delta\downarrow0$ gives $X=\widetilde X$ almost surely.

Thus the conditional law on each such interval is almost surely a point mass. Take $T=y_2$. For almost every $(z,w)$ the conditional law given $(\Aib(0),B)=(z,w)$ is $\delta_{\Phi(z,w)}$ for a unique sequence of paths $\Phi(z,w)$. On the exceptional set take a fixed sequence of paths. Then $\Aib=\Phi(\Aib(0),B)$ almost surely, and $\Phi$ is measurable, since a regular conditional law is a measurable function of $(z,w)$.

Next we show that $\Phi$ is nonanticipating, that is, there is a set of full measure for the law of $(\Aib(0),B)$ such that, if $(z,w)$ and $(z,w')$ belong to it and $w=w'$ on $[0,y]$, then $\Phi(z,w)=\Phi(z,w')$ on $[0,y]$. Indeed, let $y'\in[0,y_2]$ be rational. By the same argument with $T=y'$ if $y'>0$, and trivially if $y'=0$, $\Aib(y')$ is almost surely a function of $\Aib(0)$ and of the Brownian motions $B_i$ on $[0,y']$. As in the construction of $\Phi$, there is therefore a measurable function of $z$ and of $w$ on $[0,y']$ that is equal to $\Phi(z,w)$ at $y'$ for almost every $(z,w)$. If $(z,w)$ and $(z,w')$ are such pairs for every rational $y'$, and $w=w'$ on $[0,y]$, then $\Phi(z,w)=\Phi(z,w')$ at every rational $y'\le y$, and hence on $[0,y]$, since both are continuous.
\end{proof}

\subsection{The Airy lines at a fixed \texorpdfstring{$y$}{y}}\label{P:sec:lda-app-static}\label{P:app:lda-static-cutoff}

For $\rho\in\Mp(\R)$ write $\bar{\rho}=\rho-\rho_*(z)\diff z$. For measures we take the right-continuous version of the primitive in \eqref{KP}, using the open half-line $(w,\infty)$.

\begin{lemma}\label{P:lem:lda-finite-rate}
Let $\rho\in\Mp(\R)$ with $I(\rho)\le A<\infty$. Then $\rho((w,\infty))<\infty$ for every $w\in\R$, and
\begin{equation}\label{P:eq:rank-static-discrepancy}
 |(\partial_z^{-1}\bar{\rho})(-r)|\le C_t(1+A)+C\sqrt{A\log(2+r)},\qquad r\ge1,
\end{equation}
where $C_t$ depends only on $t$ and $C$ is a numerical constant. In particular, $\rho(\R)=\infty$, and $\rho$ satisfies \eqref{count} with a constant $c$ that depends only on $t$ and $A$.
\end{lemma}

\begin{proof}
Let $r\ge1$ and $\delta=r^{-1/2}$. Let $\varphi_-$ and $\varphi_+$ be smooth functions with values in $[0,1]$, built by translation and dilation from two fixed profiles: $\varphi_-$ rises from $0$ to $1$ on $[-r,-r+\delta]$, $\varphi_+$ rises from $0$ to $1$ on $[-r-\delta,-r]$, and both equal $1$ from there to $1$ and fall from $1$ to $0$ on $[1,2]$. Since $\rho\ge0$,
\[
 \langle\rho,\varphi_-\rangle\le\rho((-r,\infty))\le\langle\rho,\varphi_+\rangle+\rho([1,\infty)).
\]
The last term is at most $3\sqrt t\,A/4$, by \eqref{static-rate}, since $\lE\ge0$ (take $\varphi=0$ in \eqref{log-energy}) and $z^{3/2}\ge1$ on $[1,\infty)$. Since $\varphi_+$ has compact support, $\rho((-r,\infty))<\infty$; this proves the first assertion.

Each of the functions $\varphi_\pm$ differs from the indicator of $(-r,\infty)$ only on an interval of length $\delta$ around $-r$, where $\rho_*\le\sqrt{r+\delta}/(\pi\sqrt t)$, and on $[1,\infty)$, where $\rho_*=0$. Hence $\langle\rho_*\diff z,\varphi_\pm\rangle$ differs from $\int_{-r}^\infty\rho_*(z)\diff z$ by at most $C_t\sqrt{r+\delta}\,\delta\le C_t$. It remains to show that, for $\varphi=\varphi_\pm$,
\begin{equation}\label{P:eq:lda-test-bound}
 \lvert\langle\bar{\rho},\varphi\rangle\rvert\le C\sqrt{A\log(2+r)}.
\end{equation}
Taking the multiples $\lambda\varphi$, $\lambda\in\R$, in \eqref{log-energy} and maximizing over $\lambda$ gives
\[
 2\pi^2\langle\bar{\rho},\varphi\rangle^2\le\lE(\bar{\rho})\int_\R|\omega||\hat\varphi(\omega)|^2\diff\omega,
\]
and $\lE(\bar{\rho})\le I(\rho)\le A$. The $L^1$ norms of $\varphi$, $\varphi'$ and $\varphi''$ are $O(r)$, $O(1)$ and $O(\delta^{-1})$, so $|\hat\varphi(\omega)|\le C\min(r,|\omega|^{-1},\delta^{-1}|\omega|^{-2})$. Splitting the integral at $|\omega|=r^{-1}$ and $|\omega|=\delta^{-1}$ gives $\int|\omega||\hat\varphi(\omega)|^2\diff\omega\le C\log(2+r)$, and \eqref{P:eq:lda-test-bound} follows. With the two sandwich inequalities, this proves \eqref{P:eq:rank-static-discrepancy}.

Since $\int_{-r}^\infty\rho_*(z)\diff z=2r^{3/2}/(3\pi\sqrt t)$, \eqref{P:eq:rank-static-discrepancy} gives $\rho((-r,\infty))\to\infty$ as $r\to\infty$, so $\rho(\R)=\infty$.
Finally, $\rho_*=0$ on $(0,\infty)$, so $\lvert(\partial_z^{-1}\bar{\rho})(-r)\rvert$ is the left side of \eqref{count}, and since $\log(2+r)\ge\log3$ for $r\ge1$, \eqref{P:eq:rank-static-discrepancy} gives \eqref{count} with $c=C_t(1+A)/\sqrt{\log3}+C\sqrt A$.
\end{proof}

For the equilibrium Airy lines, write $\rho_y^\varepsilon=\rho_\varepsilon(y,\diff z)$ and $\bar{\rho}_y^\varepsilon=\rho_y^\varepsilon-\rho_*(z)\diff z$. By stationarity the law of $\rho_y^\varepsilon$ is independent of $y$.

\begin{lemma}\label{P:lem:lda-counts}
Let $K\ge1$, $3/4<\alpha<1$ and $M_y=\rho_y^\varepsilon([-K,\infty))$. There are constants $c_K>0$ and $C_K<\infty$ such that, for $r\ge2K+2$ and all sufficiently small $\varepsilon$,
\begin{equation}\label{P:eq:rank-count-moments}
 \varepsilon^2\log\E e^{c_KM_y^2/\varepsilon^2}\le C_K,\qquad
 \varepsilon^2\log\E\exp\Bigl\{\frac{c_K|(\partial_z^{-1}\bar{\rho}_y^\varepsilon)(-r)|^2}{\varepsilon^2r^{2\alpha}}\Bigr\}\le C_K .
\end{equation}
Moreover, for every $\eta>0$,
\begin{equation}\label{P:eq:rank-positive-tail}
 \lim_{H\to\infty}\limsup_{\varepsilon\to0}\varepsilon^2\log
 \PP\bigl\{\rho_y^\varepsilon([H,\infty))>\eta\bigr\}=-\infty .
\end{equation}
\end{lemma}

\begin{proof}
Put $\lambda=r/(\varepsilon^{2/3}t^{1/3})$, and let $N(\lambda)$ count the unscaled Airy points above $-\lambda$. There is almost surely no point at the fixed endpoint. The reference count in \cite[Propositions~3.1--3.2]{ZhongAiryCounts} is the Airy-zero count $k=N_0(\lambda)=2\lambda^{3/2}/(3\pi)+O(1)$. In particular
\[
 \big|(\partial_z^{-1}\bar\rho_y^\varepsilon)(-r)\big|
 =\varepsilon\big|N(\lambda)-2\lambda^{3/2}/(3\pi)\big|.
\]
We claim that for $s\ge1$ and $r\ge2K+2$ the probability that the left side exceeds $sr^\alpha$ is at most $C\exp(-cs^2/\varepsilon^2)$, uniformly for sufficiently small $\varepsilon$. Take $n=\lfloor sr^\alpha/(2\varepsilon)\rfloor$. The event implies $|N(\lambda)-k|\ge n$, and $(\log k)^3\le n$ uniformly, since $k\asymp_t r^{3/2}/\varepsilon$.

If $n\le 15\lambda^{3/2}$, set $m=\min(n,k)$. Then $m\ge c n$ and $(\log k)^3\le m$. The bound in \cite[(3.2)]{ZhongAiryCounts} is
\[
 \exp\{Ck\log k-cm^2/\log(2k/m)\}.
\]
The ratio of the positive term to the magnitude of the negative term is at most
\[ C_t\varepsilon r^{3/2-2\alpha}\log(r^{3/2}/\varepsilon)\log(2+r). \]
Its supremum tends to zero since $2\alpha>3/2$, and $m^2/\log(2k/m)\ge c_t s^2/\varepsilon^2$. For $n>15\lambda^{3/2}$ only the upper deviation is possible. Put $\lambda'=(n/15)^{2/3}$. Then $N(\lambda')\ge N(\lambda)\ge n$ on this event. By \cite[(3.1)]{ZhongAiryCounts} the probability is at most $C\exp(-15c(\lambda')^3)\le Ce^{-c'n^2}$. This proves the claim.

Integrating $2a s\varepsilon^{-2}\exp(a s^2/\varepsilon^2)$ against this tail for $s\ge1$, with $0<a<c$, and using the trivial probability bound below $1$, gives the second estimate of \eqref{P:eq:rank-count-moments}. For the first, dominate $M_y$ by the mass above $-(2K+2)$, which is the sum of a fixed background mass and a discrepancy covered by the second estimate.

For \eqref{P:eq:rank-positive-tail}, the number $N=\rho_y^\varepsilon([H,\infty))/\varepsilon$ of the Airy lines in $[H,\infty)$ at $y$ has mean at most $C_te^{-c_tH^{3/2}/\varepsilon}$, by the asymptotics of the Airy density $\rho_{\rm Ai}$ \cite{DLMF}. The number of points of a determinantal point process in a set is a sum of independent Bernoulli variables, hence $\log\E e^{vN}\le(e^v-1)\E N$ for $v>0$. Take $v=c_tH^{3/2}/(2\varepsilon)$. Then $(e^v-1)\E N\le C_t$, and Chebyshev's inequality gives
\[
 \varepsilon^2\log\PP\{N>\eta/\varepsilon\}\le-\tfrac12c_tH^{3/2}\eta+\varepsilon^2C_t,
\]
which proves \eqref{P:eq:rank-positive-tail}.
\end{proof}

\begin{proof}[Proof of Proposition~\ref{prop:static}]
\emph{Zhong's theorem in the present variables.} Take $\varepsilon=1/k$, $k\in\mathbb N$, and a window $[-R,R]$ with $R\ge10t^{1/3}$. In \cite[Definitions~1.1--1.3 and Theorem~1.1]{ZhongAiryLDP}, the particles are the eigenvalues of the stochastic Airy operator divided by $k^{2/3}$. For $\beta=2$ they have the law of the negatives of the Airy points divided by $k^{2/3}$. Thus the change of variables is $x=-z/t^{1/3}$, the window radius is $R/t^{1/3}$ and the background $\pi^{-1}\sqrt{x_+}\diff x$ pulls back to $\rho_*(z)\diff z$. The speed is $k^2$ and the rate prefactor is $\beta/2=1$.\footnote{For $\beta=2$ take $n=k^{1500000}$ after \cite[(5.490)]{ZhongAiryLDP} to satisfy both (5.1) and the restriction preceding (5.46) there. Then (5.46) follows from \cite[v6, Lemma~7.4]{ZhongAiryCounts} with $R_1=R_0(\varphi)$ and $R_2=R'_0(\varphi)$. For fixed auxiliary parameters the logarithmic counting errors remain $O(k\log k)=o(k^2)$.}

Write $d_R$ for the bounded Lipschitz distance on finite positive measures on $[-R,R]$, and $\lambda_R$ for restriction to that interval. For a window measure $\mu$ the rate is
\[
 \lim_{\delta\downarrow0}\ \inf_{\substack{\lambda\ge0,\ d_R(\lambda_R,\mu)\le\delta\\
 \bar\lambda\ {\rm compactly\ supported},\ \bar\lambda(\R)=0}}
 \left\{-\iint\log|z-z'|\,\bar\lambda(\diff z)\bar\lambda(\diff z')
       +\int V_+\diff\lambda\right\},\qquad
 V_+(z)=\frac{4z_+^{3/2}}{3\sqrt t},
\]
where $\bar\lambda=\lambda-\rho_*\diff z$. Indeed, Zhong takes the infimum over neutral compact perturbations within distance $\delta$ after restriction, then sends $\delta$ to zero. Adding back the background cancels in the distance, and the linear change of coordinate changes the distance by at most fixed multiplicative factors in either direction. The additive constant in the transformed logarithm integrates to zero by neutrality. The external field $\frac43(-x)_+^{3/2}$ becomes $V_+$ and vanishes on the background.

\emph{The logarithmic energy of a compact perturbation.} Next we show that, for any compactly supported neutral perturbation $\bar{\rho}=\rho-\rho_*\diff z$ of the background, the logarithmic term of the cost is $\lE(\bar{\rho})$ of \eqref{log-energy}, with the value $+\infty$ allowed; by \eqref{static-rate}, the cost of $\bar{\rho}$ is then $I(\rho)$. Since $\bar{\rho}^-$ is bounded by the background on the support of $\bar{\rho}$, the logarithmic singularity is integrable against $\bar{\rho}^-\otimes\bar{\rho}^-$ and against $\bar{\rho}^+\otimes\bar{\rho}^-$. Replace $-\log|z|$ by $-\frac12\log(z^2+\delta^2)$. By neutrality and the cosine integral, the energy of $\bar{\rho}$ for this kernel is $\int_0^\infty e^{-\delta\omega}|\widehat{\bar{\rho}}(\omega)|^2\diff\omega/\omega$. Let $\delta\downarrow0$: on the left, after adding a constant that makes the kernel positive on the support, by monotone convergence for each of the positive measures $\bar{\rho}^\pm\otimes\bar{\rho}^\pm$; on the right, by monotone convergence. The limit is the last expression following \eqref{log-energy}, which is equal to the supremum in \eqref{log-energy} by Fourier duality on the completion of $C_c^\infty(\R)$ in the norm $(\int|\omega||\hat\varphi(\omega)|^2\diff\omega)^{1/2}$. Equivalently, one can first truncate the frequencies away from zero and infinity, and then approximate the resulting Schwartz functions by functions in $C_c^\infty(\R)$ in this norm.

\emph{Upper bound.} We first prove the upper bound for small neighbourhoods. Let $\rho\in\Mp(\R)$ and $A<I(\rho)$. By \eqref{static-rate} and \eqref{log-energy} choose $\varphi\in C_c^\infty(\R)$ and $g\in C_c(\R)$, $0\le g\le V_+$, such that the affine functional
\[
 \rho'\longmapsto 2\langle\rho'-\rho_*\diff z,\varphi\rangle
 -\frac1{2\pi^2}\int_\R|\omega|\,|\hat\varphi(\omega)|^2\diff\omega+\langle\rho',g\rangle
\]
exceeds $A$ at $\rho'=\rho$. Choose $R\ge10t^{1/3}$ so that both supports lie in $(-R,R)$. The functional is vaguely continuous and depends only on the restriction of $\rho'$ to $[-R,R]$. On this window it is bounded above by the cost of compact neutral perturbations, and hence by the window rate. Its closed superlevel set at $A$ therefore contains a vague neighbourhood of $\rho$, and has upper exponent at most $-A$ by Zhong's upper bound.

\emph{Lower bound.} First suppose that $\bar{\rho}$ has a bounded density, compact support and total mass zero. A vague neighbourhood of $\rho$ contains a cylinder set defined by finitely many functions in $C_c(\R)$ supported in the interior of a single window of radius at least $10t^{1/3}$. Its preimage in the space of restrictions to the window is open, and the window rate at the restriction of $\rho$ is at most the cost of $\bar{\rho}$, which is $I(\rho)$. Zhong's lower bound therefore gives the lower bound at $\rho$. For a general $\rho$ with $I(\rho)<\infty$, Lemma~\ref{P:lem:lda-static-approx} below gives such measures $\rho_k\to\rho$ with $I(\rho_k)\to I(\rho)$, and the lower bound at $\rho$ follows.

\emph{Closed sets and compactness.} Fix $D>0$. For each integer $j\ge1$, \eqref{P:eq:rank-count-moments} gives $a_j<\infty$ with
\[
 \PP\{\rho_y^{1/k}((-j,j))>a_j\}\le 2^{-j}e^{-Dk^2}
\]
for all sufficiently large $k$. Increase $a_j$ to cover the finitely many other $k$ at that $j$. The inequalities $\lambda((-j,j))\le a_j$ define a vaguely closed set $K_D$ by lower semicontinuity. It is compact by the local mass bounds, and the probability of its complement is at most $e^{-Dk^2}$. If $C$ is closed and $A<\inf_C I$, cover $C\cap K_D$ by finitely many of the neighbourhoods in the upper bound, all with exponent at most $-A$. Taking $D>A$ gives the closed-set upper bound on letting $A$ increase to $\inf_C I$. The rate $I$ is lower semicontinuous as a supremum of continuous affine functionals. On each sublevel, testing \eqref{log-energy} with a nonnegative function equal to one on a given compact interval bounds the mass there. Thus its sublevels are compact.

\emph{General $\varepsilon$.} For arbitrary $\varepsilon\to0$, let $k=\lfloor1/\varepsilon\rfloor$ and use the same Airy point process at $\varepsilon$ and at $1/k$. The measure at $\varepsilon$ is obtained from the measure at $1/k$ by multiplying its mass by $k\varepsilon$ and dilating the heights by $(k\varepsilon)^{2/3}$. These maps tend to the identity uniformly on vaguely compact sets, so by the exponential tightness the two families are exponentially equivalent, and $(k\varepsilon)^2\to1$.

Indeed, for $a=k\varepsilon$ and $f\in C_c(\R)$, the functions $a f(a^{2/3}\,\cdot\,)-f$ converge uniformly to zero with supports in a fixed compact set. The masses of that set are uniformly bounded on $K_D$. Applying this to finitely many tests at a time in a metric for vague convergence gives uniform convergence of the maps on $K_D$. Thus for any fixed positive distance the probability of exceeding it is at most $e^{-Dk^2}$ eventually, for every $D$.
\end{proof}

\begin{lemma}\label{P:lem:lda-static-approx}
Let $\rho\in\Mp(\R)$ with $I(\rho)<\infty$. Then there are measures $\rho_k\in\Mp(\R)$ with $\rho_k\to\rho$ vaguely and $I(\rho_k)\to I(\rho)$, such that each $\rho_k-\rho_*\diff z$ has a bounded density with compact support and total mass zero.
\end{lemma}

The energy $\lE$ is not continuous for vague convergence, so we control it through its dual form \eqref{log-energy}. For $\varphi\in C_c^\infty(\R)$ let $\varphi^{[1]}(z,z')=(\varphi(z)-\varphi(z'))/(z-z')$ be its divided difference, and let $\|\cdot\|$ be the norm of $L^2(\R^2)$. By Plancherel's theorem and $\int_\R4\sin^2(\xi h/2)h^{-2}\diff h=2\pi\lvert\xi\rvert$, $\|\varphi^{[1]}\|^2=\int_\R\lvert\xi\rvert\,\lvert\hat\varphi(\xi)\rvert^2\diff\xi$, so \eqref{log-energy}, maximized over the multiples of each $\varphi$, reads
\begin{equation}\label{P:eq:lda-static-dual}
 \lE(\varsigma)=2\pi^2\sup_{\varphi\ne0}\frac{\langle\varsigma,\varphi\rangle^2}{\|\varphi^{[1]}\|^2}
\end{equation}
for a signed Radon measure $\varsigma$. In particular, $\lE^{1/2}$ is a seminorm.

\begin{proof}[Proof of Lemma~\ref{P:lem:lda-static-approx}]
Since $\lE(\bar{\rho})\le I(\rho)<\infty$, by \eqref{P:eq:lda-static-dual} the map $\varphi^{[1]}\mapsto\langle\bar{\rho},\varphi\rangle$ is bounded on the subspace $\{\varphi^{[1]}:\varphi\in C_c^\infty(\R)\}$ of $L^2(\R^2)$, so by the Riesz representation theorem there is $f\in L^2(\R^2)$ with
\begin{equation}\label{P:eq:lda-static-riesz}
 \langle\bar{\rho},\varphi\rangle=\iint f\,\varphi^{[1]}\diff z\diff z',\qquad\varphi\in C_c^\infty(\R).
\end{equation}

\emph{A cutoff with compensating mass.}
Cutting off the excess measure at scale $R$ leaves mass $\langle\bar\rho,\chi_R\rangle$. To obtain an excess of total mass zero, we subtract this amount against a probability density $\kappa_R$ supported in $[-4R,-3R]$, where the equilibrium density is of order $\sqrt R$. Let $\chi\in C_c^\infty(\R)$ be even, with $0\le\chi\le1$, $\chi=1$ on $[-1,1]$, $\chi=0$ outside $[-2,2]$ and $\chi$ nonincreasing on $[0,\infty)$, and let $\kappa\ge0$ be smooth with support in $[-4,-3]$ and $\int\kappa=1$.
For $R\ge1$ let $\chi_R(z)=\chi(z/R)$, $\kappa_R(z)=R^{-1}\kappa(z/R)$, and
\[
 \rho_R=\rho_*\diff z+\chi_R\bar{\rho}-\langle\bar{\rho},\chi_R\rangle\kappa_R\diff z.
\]
Then $\rho_R=\rho$ on $[-R,R]$, so $\rho_R\to\rho$ vaguely; $\bar{\rho}_R=\rho_R-\rho_*\diff z$ has support in $[-4R,2R]$ and mass zero; and $\rho_R=\chi_R\rho$ on $(0,\infty)$, so $\int_0^\infty z^{3/2}\rho_R(\diff z)\to\int_0^\infty z^{3/2}\rho(\diff z)$.
Moreover $\rho_R\ge0$ for $R$ large.
Indeed, by \eqref{P:eq:lda-static-riesz} and the invariance of $\|\varphi^{[1]}\|$ under dilations, $\lvert\langle\bar{\rho},\chi_R\rangle\rvert\le\|f\|\,\|\chi^{[1]}\|$, so on $[-4R,-3R]$, where $\chi_R=0$, the density of $\rho_R$ is at least $(3R)^{1/2}/(\pi\sqrt t)-\|f\|\,\|\chi^{[1]}\|\,\|\kappa\|_\infty/R$, and outside $[-4R,-3R]$ the last term in the definition of $\rho_R$ vanishes.

Next we show that $\lE(\rho_R-\rho)\to0$.
For $\varphi\in C_c^\infty(\R)$ we have $\langle\rho_R-\rho,\varphi\rangle=\langle\bar{\rho},\varphi_R-\varphi\rangle$, where $\varphi_R=\chi_R(\varphi-\int\kappa_R\varphi)$.
The function $\varphi_R-\varphi$ is constant on $[-R,R]$, so $(\varphi_R-\varphi)^{[1]}$ vanishes on $[-R,R]^2$, and by \eqref{P:eq:lda-static-riesz}
\[
 \lvert\langle\rho_R-\rho,\varphi\rangle\rvert\le\bigl\|f\,\mathbf 1_{\R^2\setminus[-R,R]^2}\bigr\|\,\bigl(\|\varphi_R^{[1]}\|+\|\varphi^{[1]}\|\bigr).
\]
We show below that $\|\varphi_R^{[1]}\|\le C\|\varphi^{[1]}\|$ with $C$ depending only on $\chi$ and $\kappa$.
Then \eqref{P:eq:lda-static-dual} gives $\lE(\rho_R-\rho)\le2\pi^2(C+1)^2\|f\,\mathbf 1_{\R^2\setminus[-R,R]^2}\|^2$, which tends to $0$, and $\lE(\bar{\rho}_R)\to\lE(\bar{\rho})$ because $\lE^{1/2}$ is a seminorm.
Hence $I(\rho_R)\to I(\rho)$.

The bound on $\|\varphi_R^{[1]}\|$ is invariant under the dilation $z\mapsto Rz$, so let $R=1$, and let $\psi=\varphi-\int\kappa\varphi$.
Since $(\chi\psi)^{[1]}(z,z')=\chi(z)\psi^{[1]}(z,z')+\psi(z')\chi^{[1]}(z,z')$ and $\psi^{[1]}=\varphi^{[1]}$, it suffices that $\int\psi(z')^2\int\chi^{[1]}(z,z')^2\diff z\diff z'\le C\|\varphi^{[1]}\|^2$.
The inner integral is at most $C\min\{1,z'^{-2}\}$, since $\chi$ vanishes outside $[-2,2]$.
By Jensen's inequality with respect to $\kappa(v)\diff v$, and since $\lvert z'-v\rvert\le\lvert z'\rvert+4$ for $v\in[-4,-3]$,
\[
 \psi(z')^2\le\int\kappa(v)\bigl(\varphi(z')-\varphi(v)\bigr)^2\diff v\le\|\kappa\|_\infty(\lvert z'\rvert+4)^2\int_{-4}^{-3}\varphi^{[1]}(z',v)^2\diff v.
\]
Since $(\lvert z'\rvert+4)^2\min\{1,z'^{-2}\}\le25$, integrating against $\min\{1,z'^{-2}\}\diff z'$ proves the claim.

\emph{One-sided mollification.}
Now fix $R$.
Let $\theta\ge0$ be smooth with support in $(-1,0)$ and $\int\theta=1$, let $\theta_a(w)=a^{-1}\theta(w/a)$, and
\[
 \rho_R^a=\rho_*\diff z+\theta_a*\bar{\rho}_R=\theta_a*\rho_R+(\rho_*-\theta_a*\rho_*)\diff z.
\]
Since $\rho_*$ is nonincreasing and $\theta_a$ is supported in $(-a,0)$, $\theta_a*\rho_*\le\rho_*$, so $\rho_R^a\ge0$.
The measure $\theta_a*\bar{\rho}_R$ has a bounded density, compact support and mass zero, and $\rho_R^a\to\rho_R$ vaguely as $a\to0$.
The Fourier transform of $\theta_a$ has modulus at most $1$, so \eqref{log-energy} gives $\lE(\theta_a*\bar{\rho}_R)\le\lE(\bar{\rho}_R)$, and the lower semicontinuity of $\lE$ gives $\lE(\theta_a*\bar{\rho}_R)\to\lE(\bar{\rho}_R)$.
On $(0,\infty)$ we have $\theta_a*\rho_*=0$ and $\rho_R^a=\theta_a*\rho_R$, which moves mass downwards by less than $a$, so $\int_0^\infty z^{3/2}\rho_R^a(\diff z)\to\int_0^\infty z^{3/2}\rho_R(\diff z)$ by dominated convergence.
Hence $I(\rho_R^a)\to I(\rho_R)$.

The vague topology on $\Mp(\R)$ is metrizable, so a diagonal choice of $R$ and then of $a$ gives the measures $\rho_k$.
\end{proof}
\section{Proof of the controlled hydrodynamic limit}\label{P:app:lda-controlled}

In this appendix we prove Theorem~\ref{thm:hydro}, following the outline in Section~\ref{ss:hydro}. Before the theorem we prove Lemma~\ref{lem:follmer} and the exponential tightness of the trajectory measures of the Airy lines (Lemma~\ref{P:lem:rank-exp-tight}); after it we prove Lemma~\ref{lem:force}, and then the inequality \eqref{monotone}, which gives Lemma~\ref{lem:contraction}.

\begin{proof}[Proof of Lemma~\ref{lem:follmer}]
Let $H=\Ent(\PP'\mid\PP)$. We first show that, for every bounded predictable step process $\xi=(\xi_i)_{i\ge1}$ with only finitely many nonzero $\xi_i$,
\begin{equation}\label{P:eq:follmer-duality}
 \Bigl(\E'\sum_{i\ge1}\int_0^T\xi_i\diff B_i\Bigr)^2\le2H\,\E'\sum_{i\ge1}\int_0^T\xi_i^2\diff s.
\end{equation}
Indeed, for $\lambda\in\R$ let $F=\lambda\sum_i\int_0^T\xi_i\diff B_i-\frac{\lambda^2}2\sum_i\int_0^T\xi_i^2\diff s$. Since $\E e^F=1$, the entropy inequality $\E'F\le H+\log\E e^F$ gives $\lambda\,\E'\sum_i\int\xi_i\diff B_i\le H+\frac{\lambda^2}2\E'\sum_i\int\xi_i^2\diff s$, and \eqref{P:eq:follmer-duality} follows by optimizing over $\lambda$.

By \eqref{P:eq:follmer-duality}, $\xi\mapsto\E'\sum_i\int_0^T\xi_i\diff B_i$ extends to a bounded linear functional, of norm at most $\sqrt{2H}$, on the Hilbert space of predictable processes $(h_i)_{i\ge1}$ with $\E'\sum_i\int_0^Th_i^2\diff s<\infty$, in which the step processes are dense. Let $h$ be its Riesz representative. Then $\E'\sum_i\int_0^Th_i^2\diff s\le2H$, which is \eqref{follmer}, and
\[
 \E'\sum_{i\ge1}\int_0^T\xi_i\diff B_i=\E'\sum_{i\ge1}\int_0^T\xi_ih_i\diff s
\]
for every step process $\xi$. With $\xi_i=\mathbf1_E\mathbf1_{(s,s']}$ for an event $E$ of the filtration at $s$, and $\xi_k=0$ for $k\ne i$, this says that $B_i-\int_0^{\,\cdot}h_i\diff s$ is a martingale under $\PP'$. Its quadratic covariations are those of the $B_i$ under $\PP$, because $\PP'$ is absolutely continuous with respect to $\PP$. By L\'evy's characterization, the processes $B_i-\int_0^{\,\cdot}h_i\diff s$ are independent standard Brownian motions for the filtration under $\PP'$.
\end{proof}

\begin{lemma}\label{P:lem:rank-exp-tight}
The trajectory measures $\varepsilon\sum_i\delta_{\Aib^\varepsilon_i}$ of the Airy lines on $[y_1,y_2]$ are exponentially tight with speed $\varepsilon^{-2}$.
\end{lemma}

\begin{proof}
Let $\omega_i(h)$ be the modulus of continuity of $\Aib_i^\varepsilon$ on $[y_1,y_2]$ at distances at most $h$. The mass of a set of Airy lines is $\varepsilon$ times their number. We first show that, for $A,\eta,d>0$ and $0<h\le y_2-y_1$,
\begin{equation}\label{P:eq:rank-path-modulus}
 \limsup_{\varepsilon\to0}\varepsilon^2\log\PP\Bigl\{\varepsilon\,\#\bigl\{i\le\lceil A/\varepsilon\rceil:\ \omega_i(h)>d\bigr\}>\eta\Bigr\}\le-c\,\eta d^2/h .
\end{equation}
Indeed, the drifts cancel in the sum of the equations \eqref{W} and \eqref{What}, so that, for $y\le y'$,
\[
 2\bigl(\Aib^\varepsilon_i(y')-\Aib^\varepsilon_i(y)\bigr)=\sqrt{2\varepsilon}\,\bigl\{B_i(y')-B_i(y)+\hat B_i(y')-\hat B_i(y)\bigr\}.
\]
Hence $\omega_i(h)>d$ only if $B_i$ or $\hat B_i$ has an oscillation greater than $d/\sqrt{2\varepsilon}$ on an interval of length $h$. For one Brownian motion this has probability at most $C(1+(y_2-y_1)/h)e^{-d^2/(C\varepsilon h)}$, by the reflection principle and a cover of $[y_1,y_2]$ by intervals of length $2h$. If the Airy lines $\Aib^\varepsilon_i$, $i\le\lceil A/\varepsilon\rceil$, with $\omega_i(h)>d$ have mass greater than $\eta$, then at least $\eta/(2\varepsilon)$ of the $B_i$, or at least $\eta/(2\varepsilon)$ of the $\hat B_i$, have such an oscillation. The $B_i$ are independent, and so are the $\hat B_i$, and a union bound over the at most $2^{\lceil A/\varepsilon\rceil}$ sets of indices gives \eqref{P:eq:rank-path-modulus}.

Next we fix a height $z$ and show that the cost $-\varepsilon^2\log\PP$ of the event that Airy lines of mass $A$ visit $[z,\infty)$ on $[y_1,y_2]$ tends to infinity with $A$, and that, for every $\eta>0$, the cost of the event that mass $\eta$ of the Airy lines that visit $[z,\infty)$ leaves $[-H,H]$ tends to infinity with $H$. For the first, if Airy lines of mass $A$ visit $[z,\infty)$, then, since the Airy lines are ordered, $\Aib^\varepsilon_i$ visits it for every $i\le\lfloor A/\varepsilon\rfloor$. Either mass at least $A/2-O(\varepsilon)$ of these Airy lines start above $z-1$, or that much mass has $\omega_i(y_2-y_1)\ge1$, and the claim follows from the first bound in \eqref{P:eq:rank-count-moments} and from \eqref{P:eq:rank-path-modulus} with $h=y_2-y_1$. For the second, an Airy line that visits $[z,\infty)$ and reaches below $-H$ oscillates by at least $H+z$, and one that reaches above $H$ starts above $H/2$ or oscillates by at least $H/2$; the claim follows from \eqref{P:eq:rank-positive-tail} and \eqref{P:eq:rank-path-modulus}.

Fix $D,\eta>0$. Choose $A,H$ so that the probabilities that the visiting mass exceeds $A$, or that the visiting mass leaving $[-H,H]$ exceeds $\eta/2$, are each at most $\tfrac14 e^{-D/\varepsilon^2}$ for $0<\varepsilon\le1$. Indeed the preceding estimates give this for small $\varepsilon$ with a strict margin in the exponent. On $[\varepsilon_0,1]$, couple the ensembles by \eqref{scaled}: the time intervals lie in a common compact interval and the rescaled thresholds are bounded below. Almost surely only finitely many original lines visit this half-line, and their paths are uniformly bounded and equicontinuous after these rescalings. Thus enlarging $A,H$ suffices on the remaining compact range.
Choose $d_k\downarrow0$ and then $h_k\downarrow0$ so that the mass among the first $\lceil A/\varepsilon\rceil$ lines with $\omega_i(h_k)>d_k$ exceeds $\eta2^{-k-2}$ with probability at most $2^{-k-2}e^{-D/\varepsilon^2}$. For each $k$ use \eqref{P:eq:rank-path-modulus} first for small $\varepsilon$, then the same equicontinuity argument for the remaining range. Outside events of total probability at most $e^{-D/\varepsilon^2}$, all but mass at most $\eta/2+\sum_{k\ge1}\eta2^{-k-2}<\eta$ of visiting paths lie in the compact set defined by $\|\gamma\|_\infty\le H$ and $\omega_\gamma(h_k)\le d_k$ for all $k$.

For clarity, for each $L\ge1$ use $z=-L-1$. For each $j\ge1$ choose a compact set $K_{Lj}$ of paths as above so that the mass visiting $[z,\infty)$ outside $K_{Lj}$ is at most $2^{-j}$ except with probability $2^{-L-j-1}e^{-D/\varepsilon^2}$ or less. These factors are obtained by increasing the target exponent before choosing the bounds, since $\varepsilon\le1$. Also bound the total visiting mass by $A_L$ with failure probability at most $2^{-L-1}e^{-D/\varepsilon^2}$. For $\mu_L=w_L\Pi_{\varepsilon}$ the resulting constraints
\[
 \mu_L(C[y_1,y_2])\le A_L,\qquad \mu_L(K_{Lj}^c)\le2^{-j}\quad(j\ge1)
\]
are closed and imply uniform tightness. By Prokhorov's theorem they give a compact set of finite measures for each $L$. Intersect the product of these sets with the closed consistency relations $\mu_L=w_L\mu_{L+1}$ of Section~\ref{ss:hydro}. The inverse image is compact in trajectory space and the union bound gives total failure probability at most $e^{-D/\varepsilon^2}$.
\end{proof}

\begin{proof}[Proof of Theorem~\ref{thm:hydro}]
Throughout the proof, $C$ is the supremum in \eqref{budget}.

\textit{The equation \eqref{controlled-sde} and the bound \eqref{entropy}.} We first prove \eqref{entropy}, and that $Z^\varepsilon$ solves \eqref{controlled-sde}.

Set $a_i=u_i/\sqrt{2\varepsilon}$, and let $a_i^n$ be zero for $i>n$. For $i\le n$ use $a_i$ up to the first time $\sum_{j\le n}\int_{y_1}^y a_j(s)^2\diff s$ reaches $n$, and zero thereafter. On the original probability space put
\[
 \frac{\diff Q_n}{\diff\PP}=
 \exp\left\{-\sum_{i\le n}\int a_i^n\diff B_i-\tfrac12\sum_{i\le n}\int(a_i^n)^2\diff y\right\}.
\]
The energy bound makes this exponential a martingale of conditional mean one given the initial sigma field. Under $Q_n$ the initial law is unchanged and $W^n=B+\int a^n\diff y$ is a family of independent Brownian motions independent of the initial configuration: apply Girsanov's theorem to any finite set of coordinates containing the first $n$. Writing $\mu$ for the law of $\zeta_\varepsilon$ and $\mathcal W$ for product Wiener measure, contraction of entropy under $(\zeta_\varepsilon,W^n)$ gives
\[
 \Ent\bigl(\operatorname{Law}_{\PP}(\zeta_\varepsilon,W^n)\mid\mu\otimes\mathcal W\bigr)
 \le\Ent(\PP\mid Q_n)=\tfrac12\E\sum_i\int(a_i^n)^2\diff y
 \le\frac1{4\varepsilon^2}\E\|u_\varepsilon\|^2 .
\]
Almost surely the full energy is finite, so eventually there is no stopping and every fixed coordinate converges uniformly in time to the corresponding coordinate of $B+\int a\diff y$. Lower semicontinuity gives the same bound for the full shift. Replacing $\mu$ in the reference law by the equilibrium initial law adds exactly the initial entropy by the chain rule. Applying $\Phi$ can only decrease entropy, which gives \eqref{entropy} and hence
\begin{equation}\label{P:eq:rank-path-entropy}
 \varepsilon^2\Ent\bigl(Z^\varepsilon\,\big|\,\Aib^\varepsilon\bigr)\le\varepsilon^2\Ent\bigl(\zeta_\varepsilon\,\big|\,\Aib^\varepsilon(y_1)\bigr)+\tfrac14\E\|u_\varepsilon\|^2\le C .
\end{equation}
Since $\Phi(\Aib^\varepsilon(y_1),B)$ solves \eqref{W} almost surely, absolute continuity transfers \eqref{W} to the shifted pair, and $Z^\varepsilon$ solves \eqref{controlled-sde}, also when the filtration of the $B_i$ is larger than that generated by $Z^\varepsilon$.

\textit{The backward equation \eqref{pm}.} Next we show that $Z^\varepsilon$ satisfies \eqref{pm}, for processes $\hat u_i$ and $\hat\beta_i$ that are functions of the paths of $Z^\varepsilon$, and that the control $\hat u_\varepsilon(y,m)=\hat u_i(y)$, $(i-1)\varepsilon\le m<i\varepsilon$, satisfies
\begin{equation}\label{P:eq:rank-reverse-entropy}
 \tfrac14\E\|\hat u_\varepsilon\|^2\le\varepsilon^2\bigl\{\Ent\bigl(Z^\varepsilon\,\big|\,\Aib^\varepsilon\bigr)-\Ent\bigl(Z^\varepsilon(y_2)\,\big|\,\Aib^\varepsilon(y_2)\bigr)\bigr\}\le C.
\end{equation}
Let
\[
 \hat B_i(y)=(2\varepsilon)^{-1/2}\Bigl\{Z^\varepsilon_i(y)-Z^\varepsilon_i(y_2)-\int_y^{y_2}b_i(Z^\varepsilon(y'))\diff y'\Bigr\};
\]
these are the processes of \eqref{What} with $Z^\varepsilon$ in place of $\Aib^\varepsilon$. Let $\tilde\PP$ be the law of the Airy lines on $[y_1,y_2]$ with the law of the configuration at $y_2$ replaced by that of $Z^\varepsilon(y_2)$, that is, the mixture of the conditional laws of $\Aib^\varepsilon$ given $\Aib^\varepsilon(y_2)$ against the law of $Z^\varepsilon(y_2)$. Under $\tilde\PP$, as under the law of the Airy lines, the $\hat B_i$ are independent standard Brownian motions as $y$ decreases from $y_2$, for the filtration generated by the paths on $[y,y_2]$, and by the chain rule for the relative entropy the law of $Z^\varepsilon$ has the relative entropy $\Ent(Z^\varepsilon\mid\Aib^\varepsilon)-\Ent(Z^\varepsilon(y_2)\mid\Aib^\varepsilon(y_2))$ with respect to $\tilde\PP$. Lemma~\ref{lem:follmer}, applied in the variable $y_2-y$ to the $\hat B_i$, to $\tilde\PP$ and to the law of $Z^\varepsilon$, with $h_i=(2\varepsilon)^{-1/2}\hat u_i$, therefore gives processes $\hat u_i$, predictable as $y$ decreases from $y_2$, which satisfy \eqref{P:eq:rank-reverse-entropy}, and for which the processes $\hat\beta_i(y)=\hat B_i(y)-(2\varepsilon)^{-1/2}\int_y^{y_2}\hat u_i\diff y'$ are independent standard Brownian motions as $y$ decreases. By the definitions of $\hat B_i$ and $\hat\beta_i$, for $y\le y'$,
\[
 Z^\varepsilon_i(y)-Z^\varepsilon_i(y')=\int_y^{y'}\bigl\{b_i(Z^\varepsilon(y''))+\hat u_i(y'')\bigr\}\diff y''+\sqrt{2\varepsilon}\,\bigl\{\hat\beta_i(y)-\hat\beta_i(y')\bigr\},
\]
which is \eqref{pm}.

Since $\hat u_i$ and $\hat\beta_i$ are functions of the paths of $Z^\varepsilon$, this equation and \eqref{controlled-sde} hold on the same probability space, and half their difference is \eqref{pmu-sum} in integrated form. Between $y_1$ and $y$, and in terms of the quantile $Z^\varepsilon(y,\cdot)$ of $\nu^\varepsilon_y$, that is, $Z^\varepsilon(y,m)=Z^\varepsilon_i(y)$ for $(i-1)\varepsilon\le m<i\varepsilon$, it reads
\begin{equation}\label{P:eq:velocity-eps}
\begin{gathered}
 Z^\varepsilon(y,\cdot)-Z^\varepsilon(y_1,\cdot)=\frac12\int_{y_1}^y(u_\varepsilon-\hat u_\varepsilon)(y',\cdot)\diff y'+e_\varepsilon(y,\cdot),\\
 \E\int_0^S\sup_{y_1\le y\le y_2}\lvert e_\varepsilon(y,m)\rvert^2\diff m\le C'\varepsilon(y_2-y_1)S,
\end{gathered}
\end{equation}
where $e_\varepsilon(y,m)=\sqrt{\varepsilon/2}\,\bigl\{B_i(y)-B_i(y_1)+\hat\beta_i(y)-\hat\beta_i(y_1)\bigr\}$ for $(i-1)\varepsilon\le m<i\varepsilon$. The bound on $e_\varepsilon$ holds for every $S<\infty$, with an absolute constant $C'$, by Doob's maximal inequality in each direction of $y$.

\textit{Tightness.} Fix any sequence $\varepsilon\to0$. For $D<\infty$, Lemma~\ref{P:lem:rank-exp-tight} gives a compact set $\mathcal K$ of trajectory measures such that, for $\varepsilon$ small, the trajectory measure of the Airy lines lies outside $\mathcal K$ with probability at most $e^{-D/\varepsilon^2}$. Let $E$ be the event that the trajectory measure is not in $\mathcal K$. By the inequality $\PP(Z^\varepsilon\in E)\log(1/\PP(\Aib^\varepsilon\in E))\le\Ent(Z^\varepsilon\mid\Aib^\varepsilon)+\log2$ and \eqref{P:eq:rank-path-entropy}, $\PP\{\Pi_\varepsilon\notin\mathcal K\}\le(C+\varepsilon^2\log2)/D$, so the laws of $\Pi_\varepsilon$ are tight. The map from a trajectory measure to its image under $\gamma\mapsto\gamma(y_1)$ is continuous, so the laws of $\nu^\varepsilon_{y_1}$ are tight too. The balls of $\Ltwo$ are compact and metrizable in the weak topology, so the bounds \eqref{budget} and \eqref{P:eq:rank-reverse-entropy} make the laws of $(\nu^\varepsilon_{y_1},u_\varepsilon,\hat u_\varepsilon,\Pi_\varepsilon)$ tight. This proves Theorem~\ref{thm:hydro}\textup{(i)}.

\textit{The limit of the trajectory measures.} Record each control by its coordinates in a fixed orthonormal basis of $\Ltwo$, together with its norm as a separate real variable. These variables and the measures are jointly tight in a countable product of Polish spaces. Pass to a convergent subsequence and use Skorokhod's representation there. If the coordinates of one control converge to $(a_j)$ and its norm to $N$, then $\sum_{j\le m}a_j^2\le N^2$ for every $m$. Thus $(a_j)$ represents a control of norm at most $N$, possibly strictly smaller. On each sample the approximating norms are bounded, so approximation by finite linear combinations of basis vectors gives weak convergence. Denote the resulting almost sure limit by $(\nu,u,\hat u,\Pi)$, and by $\nu_y$ the image of $\Pi$ under evaluation at $y$. In particular $\nu_{y_1}=\nu$.

\textit{The measures $\nu_y$ satisfy \eqref{count}.} Next we show that
\[
 \E\sup_{y_1\le y\le y_2}I(\nu_y)\le C .
\]
Then $I(\nu)<\infty$ almost surely. For the controlled measures and their limit write
\[
 \bar\nu_y^\varepsilon=\nu_y^\varepsilon-\rho_*(z)\diff z,\qquad
 \bar\nu_y=\nu_y-\rho_*(z)\diff z.
\]
We use the right-continuous primitive
\[
 (\partial_z^{-1}\bar\nu_y^\varepsilon)(w)=\int_w^\infty\rho_*(z)\diff z-\nu_y^\varepsilon((w,\infty))
\]
and the same convention for $\bar\nu_y$. By Lemma~\ref{P:lem:lda-finite-rate} with $A=\sup_yI(\nu_y)$, almost surely, every $\nu_y$ has a finite quantile function $q(y,\cdot)$ and there is a finite random $c$ with
\begin{equation}\label{P:eq:rank-random-background}
 \lvert(\partial_z^{-1}\bar\nu_y)(-r)\rvert\le c\sqrt{\log(2+r)}\qquad(y_1\le y\le y_2,\ r\ge1),
\end{equation}
which is \eqref{count} for every $\nu_y$, since $\rho_*=0$ on $(0,\infty)$. Inverting the count $\int_{-r}^\infty\rho_*\diff z=2r^{3/2}/(3\pi\sqrt t)$, we obtain from \eqref{P:eq:rank-random-background} that $q(y,m)-q_*(m)\to0$ as $m\to\infty$, uniformly in $y$ on each sample.

To prove the bound on $\E\sup_yI(\nu_y)$, choose a dense sequence $(\tilde y_k)$ in $[y_1,y_2]$ and bounded continuous functions $0\le f_n\uparrow I$ on $\Mp(\R)$, which exist because $I$ is lower semicontinuous and the vague topology is metrizable. For a configuration of paths on $[y_1,y_2]$, with the measure $\nu_y$ at $y$, let $X_n=\max_{k\le n}f_n(\nu_{\tilde y_k})$. By the stationarity of the Airy lines and the bound of a maximum by a sum,
\[
 \E\exp\bigl(X_n(\Aib^\varepsilon)/\varepsilon^2\bigr)\le n\,\E\exp\bigl(f_n(\rho_\varepsilon(y_1,\diff z))/\varepsilon^2\bigr).
\]
For fixed $n$, $\varepsilon^2$ times the logarithm of the right side tends to $\sup_\nu\{f_n(\nu)-I(\nu)\}=0$, by Proposition~\ref{prop:static} and Varadhan's lemma. For a functional $X$ of a configuration of paths on $[y_1,y_2]$, the entropy inequality reads
\begin{equation}\label{P:eq:entropy-inequality}
 \E X(Z^\varepsilon)\le\varepsilon^2\Ent\bigl(Z^\varepsilon\,\big|\,\Aib^\varepsilon\bigr)+\varepsilon^2\log\E e^{X(\Aib^\varepsilon)/\varepsilon^2}.
\end{equation}
For $X=X_n$, with \eqref{P:eq:rank-path-entropy}, it gives $\limsup_{\varepsilon\to0}\E X_n(Z^\varepsilon)\le C$. Since $X_n$ is a bounded continuous function of the trajectory measure, $\E\max_{k\le n}f_n(\nu_{\tilde y_k})\le C$ for the measures $\nu_y$ of the limit $\Pi$. These measures are vaguely continuous in $y$, so the lower semicontinuous $I$ has the same supremum over the sequence $(\tilde y_k)$ as over $[y_1,y_2]$, and monotone convergence as $n\to\infty$ gives the bound.

\textit{The equation \eqref{velocity-limit}.} Next we show that, almost surely, $q$ has a version that satisfies \eqref{velocity-limit} for every $y$, and that $\Pi$ is the image of Lebesgue measure on $(0,\infty)$ under $m\mapsto q(\cdot,m)$ for this version.

For each $y$, $\nu^\varepsilon_y((z,\infty))\to\nu_y((z,\infty))$ at the heights $z$ that are not atoms of $\nu_y$, and so, by monotone inversion, $Z^\varepsilon(y,m)\to q(y,m)$ for almost every $m$. The error $e_\varepsilon$ in \eqref{P:eq:velocity-eps} is a function of the other quantities in \eqref{P:eq:velocity-eps}, so we may include it in the joint law; by the bound in \eqref{P:eq:velocity-eps} it tends to $0$ in $L^2((0,S),\diff m)$ uniformly in $y$, for every $S$, almost surely along a further subsequence. On $[\delta,S]\subset(0,\infty)$ the quantiles $Z^\varepsilon(y_1,\cdot)$ are bounded on each sample, by their convergence at the mass ranks where $q_\nu$ is continuous, since $\nu$ has infinite mass, and \eqref{P:eq:velocity-eps} then bounds $Z^\varepsilon(y,\cdot)$ in $L^2((\delta,S),\diff m)$ for every $y$. The almost everywhere limit $q(y,\cdot)$ is therefore also the weak limit in $L^2((\delta,S),\diff m)$. Testing \eqref{P:eq:velocity-eps} at each $y$ in a fixed countable dense set containing both endpoints against functions supported in $[\delta,S]$, with $\mathbf1_{[y_1,y]}$ in the weak convergence of the controls, and letting $\delta\to0$ and $S\to\infty$, we find that
\[
 q_\nu+\frac12\int_{y_1}^y(u-\hat u)(y',\cdot)\diff y'
\]
agrees with the quantile at every one of these times on a common full-measure set of ranks. On this set we take the displayed expression as our representative, discarding also the null set where the time integral fails to give an absolutely continuous path. Monotonicity in rank now holds at all times by continuity. At every missing rank extend by right limits along a countable dense subset of the retained ranks. This gives a measurable nonincreasing function, finite by comparison with retained ranks on either side. The formula gives \eqref{velocity-limit} for every $y$. Only the retained ranks are needed for the image measure on path space.

It remains to show that $\Pi$ is the image of Lebesgue measure under $m\mapsto q(\cdot,m)$.
A trajectory measure is \emph{ordered} if any two paths in its support are comparable pointwise. If two paths in the support cross strictly, take bounded open balls about them small enough that all pairs still cross. Both balls have positive mass and $w_L=1$ on both for some $L$. Weak convergence of $w_L\Pi_\varepsilon$ then gives positive mass to both balls for all sufficiently small $\varepsilon$, contradicting ordering. Thus $\Pi$ is ordered. On an ordered support the sets $\{\gamma:\gamma(s)>z\}$ are nested, so that
\begin{equation}\label{P:eq:rank-joint-counts}
 \Pi\{\gamma(s_i)>z_i,\ 1\le i\le k\}=\min_{1\le i\le k}\nu_{s_i}((z_i,\infty)).
\end{equation}
At the chosen times $s_i$ the image measure satisfies \eqref{P:eq:rank-joint-counts} as well, since $q(s_i,\cdot)$ is the quantile of $\nu_{s_i}$. Intersect the cylinders with $\{\gamma(y_1)>-k\}$. Both restricted measures are finite and agree on this intersection-stable family, which generates the Borel sets there since evaluations at our dense times generate the Borel sets of continuous paths. Uniqueness of finite measures and then $k\to\infty$ give the asserted equality.

In particular the representative has image $\nu_y$ at every $y$, so it agrees almost everywhere in rank with the quantile at that time.

\textit{The limit \eqref{force} for the controlled lines.} Let $\varphi(y,z)$ be smooth with support in $[y_1,y_2]\times[-K,K]$, $K\ge1$, and write $\varphi_y=\varphi(y,\cdot)$. For $R\ge1$ let $\chi_R(z)=\chi_1(z/R)$, where $\chi_1$ is a smooth function equal to $1$ on $[-1,1]$ and to $0$ outside $[-2,2]$, and for $\nu\in\Mp(\R)$ let
\[
 \hat b^R_\nu(\varphi_y)=\iint_{\R^2}\chi_R(z)\chi_R(w)\,\frac{\varphi_y(z)-\varphi_y(w)}{z-w}\,\nu(\diff z)\,\nu(\diff w)-2\int_{-\infty}^0\chi_R(w)\,\frac{\rho_*(w)}{-w}\diff w\int_\R\varphi_y\diff\nu .
\]
This is the expression in braces in \eqref{force} with the cutoff $\chi_R$ in place of the cutoff at the height $-\ell$, since $\frac{4\sqrt\ell}{\pi\sqrt t}=2\int_{-\ell}^0\rho_*(w)/(-w)\diff w$. By \eqref{P:eq:rank-path-entropy}, the controlled path law is absolutely continuous with respect to the stationary law. Thus \eqref{P:eq:lda-height-drift} holds along the controlled lines for every rank at almost every $y$, almost surely. For $\ell>K$, pair the off-diagonal terms of the double integral in \eqref{force} by interchanging the two particles. This gives the truncated drift sum tested against $\varphi_y$. Its limit follows term by term since only finitely many particles lie in the support of $\varphi_y$. The diagonal contributes $\varepsilon^2\sum_i\varphi_y'(Z_i^\varepsilon)$, giving
\begin{equation}\label{P:eq:force-lines}
 \hat b_{\nu^\varepsilon_y}(\varphi_y)=\varepsilon\sum_{i\ge1}\varphi_y(Z^\varepsilon_i)\,b_i(Z^\varepsilon)+\varepsilon^2\sum_{i\ge1}\varphi_y'(Z^\varepsilon_i).
\end{equation}
We now prove convergence in $L^1$ with respect to $\diff y$ and the probability and, for $3/4<\alpha<1$, the uniform estimate
\begin{equation}\label{P:eq:rank-remote-force}
 \sup_{\varepsilon\ {\rm small}}\E\int_{y_1}^{y_2}\bigl\lvert\hat b_{\nu^\varepsilon_y}(\varphi_y)-\hat b^R_{\nu^\varepsilon_y}(\varphi_y)\bigr\rvert\diff y\le C_{K,\varphi}\,R^{\alpha-1},
\end{equation}
where $C_{K,\varphi}$ depends only on $K$, $\varphi$ and $C$.

Let $M_y=\nu^\varepsilon_y([-K,\infty))$. The inequality \eqref{P:eq:entropy-inequality} holds also for functionals of the configuration at one $y$, with $\Ent(Z^\varepsilon(y)\mid\Aib^\varepsilon(y))\le\Ent(Z^\varepsilon\mid\Aib^\varepsilon)$ on the right. Applied to the exponentials in \eqref{P:eq:rank-count-moments}, it gives with \eqref{P:eq:rank-path-entropy}, for $r\ge2K+2$ and $\varepsilon$ small, uniformly in $y$,
\[
 \E M_y^2\le C_K',\qquad\E\lvert(\partial_z^{-1}\bar\nu_y^\varepsilon)(-r)\rvert^2\le C_K'\,r^{2\alpha},
\]
where $C_K'$ depends only on $K$ and $C$. We compare $\hat b^R_{\nu^\varepsilon_y}(\varphi_y)$ with the expression in braces in \eqref{force}. Integration by parts against $\partial_z^{-1}\bar\nu_y^\varepsilon$ bounds the error from the heights below $-R$, up to a constant depending on $\varphi$ and $K$, by
\[
 M_y\int_R^\infty\lvert(\partial_z^{-1}\bar\nu_y^\varepsilon)(-r)\rvert\bigl(r^{-2}+R^{-2}\mathbf1_{[R,2R]}(r)\bigr)\diff r .
\]
Replacing $(z+r)^{-1}$ by $r^{-1}$ in the term of the background $\rho_*$ far below costs $O_K(M_yR^{-1/2})$, and the heights above $R$ cost $O_\varphi(M_y^2/R)$. For the cutoff at $-\ell$ in \eqref{force} there is one more boundary term, using the left limit of $\partial_z^{-1}\bar\nu_y^\varepsilon$ at $-\ell$ since the cutoff includes the endpoint. At fixed $y,\ell$ there is almost surely no atom at $-\ell$ by absolute continuity with respect to equilibrium. The expected absolute value of the boundary term is $O(\ell^{\alpha-1})$ by the Cauchy--Schwarz inequality. The expressions in braces in \eqref{force} for $\nu^\varepsilon_y$ are therefore Cauchy in $L^1$ with respect to $\diff y$ and the probability as $\ell\to\infty$, and their limit satisfies \eqref{P:eq:rank-remote-force}.

\textit{The equation \eqref{weak-eq}.} Let $f(y,z)=\int_{-\infty}^z\varphi(y,w)\diff w$. Since $f(y,\cdot)$ vanishes below $-K$, only the finitely many controlled lines that reach $[-K,\infty)$ enter $\langle f(y,\cdot),\nu^\varepsilon_y\rangle$. By It\^o's formula,
\[
 \diff\langle f(y,\cdot),\nu^\varepsilon_y\rangle-\langle\partial_yf(y,\cdot),\nu^\varepsilon_y\rangle\diff y=\sum_{i\ge1}\bigl\{\varepsilon\varphi_y(Z^\varepsilon_i)\diff Z^\varepsilon_i+\varepsilon^2\varphi_y'(Z^\varepsilon_i)\diff y\bigr\},
\]
which by \eqref{controlled-sde} and \eqref{P:eq:force-lines} is the right side of \eqref{weak-eq} with $\varphi_y$ in place of $\varphi$. As $y$ decreases, by \eqref{pm}, minus the left side is the same expression with $\hat u_i$ in place of $u_i$ and with a stochastic integral against the Brownian motions $\hat\beta_i$. In both equations the stochastic integral has the quadratic variation $2\varepsilon^2\langle\varphi_y^2,\nu^\varepsilon_y\rangle\diff y$.

\textit{The limit \eqref{force-limit}.} Next we show that, almost surely, with $u^+=u$ and $u^-=\hat u$,
\begin{equation}\label{P:eq:rank-two-tests}
 \pm A_f=\int_{y_1}^{y_2}\hat b_{\nu_y}(\varphi_y)\diff y+\int_{y_1}^{y_2}\!\!\int_0^\infty\varphi(y,q(y,m))\,u^\pm(y,m)\diff m\,\diff y ,
\end{equation}
where
\[
 A_f=\langle f(y_2,\cdot),\nu_{y_2}\rangle-\langle f(y_1,\cdot),\nu_{y_1}\rangle-\int_{y_1}^{y_2}\langle\partial_yf(y,\cdot),\nu_y\rangle\diff y .
\]

For this we integrate the two equations of the preceding step over $[y_1,y_2]$ and let $\varepsilon\to0$. The left sides converge to $\pm A_f$, since $\Pi_\varepsilon\to\Pi$. In either direction of $y$ the stochastic integral has the expected quadratic variation $2\varepsilon^2\E\int_{y_1}^{y_2}\langle\varphi_y^2,\nu^\varepsilon_y\rangle\diff y=O(\varepsilon^2)$, and so tends to zero in probability. This estimate transfers to the representation above: the integrated stochastic term equals the residual after subtracting the force and control terms from the left side. These are measurable functions of the measures and controls, using quantiles and limits of the cutoffs. We need convergence in probability only. The terms with the controls converge to the last term of \eqref{P:eq:rank-two-tests}, by the weak convergence of $u_\varepsilon$ and $\hat u_\varepsilon$ and because
\begin{equation}\label{P:eq:test-strong}
 \varphi(y,Z^\varepsilon(y,m))\longrightarrow\varphi(y,q(y,m))\qquad\text{strongly in }\Ltwo .
\end{equation}
Indeed, $Z^\varepsilon(y,m)\to q(y,m)$ for almost every $(y,m)$. Recall that $w_K$ is a bounded continuous function of the path, equal to one when $\max\gamma\ge-K$ and zero when $\max\gamma\le-K-1$. Hence $\int w_K\,\diff\Pi_\varepsilon\to\int w_K\,\diff\Pi$ by trajectory-measure convergence. On each sample these integrals give a uniform upper bound on the mass of lines reaching $[-K,\infty)$. Since the lines are ordered, $\varphi(y,Z^\varepsilon(y,m))$ vanishes for all mass ranks above this bound. Dominated convergence gives \eqref{P:eq:test-strong}.

It remains to show that $\int\hat b_{\nu^\varepsilon_y}(\varphi_y)\diff y$ converges to the first term on the right of \eqref{P:eq:rank-two-tests}. At fixed $R$, $\int_{y_1}^{y_2}\hat b^R_{\nu_y}(\varphi_y)\diff y$ is a continuous function of the trajectory measure $\Pi$: the double integral in it is the integral, against the square of the finite measure $w_{2R}\Pi$, of a bounded continuous function of a pair of paths that vanishes unless both paths reach $[-2R,\infty)$, where $w_{2R}=1$, and $w_{2R}\Pi$ depends continuously on $\Pi$. The linear term is continuous for the same reason. The mass above $-K$ in any limiting slice is bounded by $\int w_K\diff\Pi$. Thus \eqref{P:eq:rank-random-background} in the integration by parts above bounds the limiting cutoff error, uniformly in $y$ on each sample, by a finite random constant times
\[
 R^{-1/2}+R^{-1}+\int_R^\infty r^{-2}\sqrt{\log(2+r)}\diff r,
\]
which tends to zero. For the approximating paths \eqref{P:eq:rank-remote-force} gives an error tending uniformly to zero in probability. Taking first $\varepsilon\to0$ at fixed $R$ and then $R\to\infty$ gives convergence in probability of the force integrals. This proves \eqref{P:eq:rank-two-tests}.

For each integer $K$ take a countable family dense in the $C^1$ norm among smooth functions supported in $[-K,K]$, and a countable family of smooth time tests dense in $C[y_1,y_2]$ in the uniform norm. Use their products in \eqref{P:eq:rank-two-tests} on one event of probability one. Adding the two identities shows that for each spatial test the difference in \eqref{force-limit} integrates to zero against every time test in the family. It is integrable by \eqref{P:eq:rank-random-background}, the cutoff estimate and Cauchy--Schwarz for the controls. Density of the time tests therefore gives \eqref{force-limit} outside one null set of times for all the chosen spatial tests.

By \eqref{finite-part}, \eqref{P:eq:rank-random-background} and an integration by parts against $\partial_z^{-1}\bar\nu_y$, at every such $y$ the limit \eqref{force} exists for every $\varphi\in C_c^\infty(\R)$ and, like the right side of \eqref{force-limit}, depends continuously on $\varphi$ in $C^1$ with supports in a fixed compact set; indeed, the divided difference on the compact square is bounded by $\|\varphi'\|_\infty$ and the tail by a sample-dependent constant times $\|\varphi\|_\infty$. Thus \eqref{force-limit} holds for every $\varphi\in C_c^\infty(\R)$.

\textit{The drift of the limit.} By \eqref{force-limit} and the Cauchy--Schwarz inequality, for almost every $y$, $\hat b_{\nu_y}(\varphi)=\int\varphi\,b_y\diff\nu_y$ for a function $b_y\in L^2(\nu_y)$, the conditional mean of $-\frac12(u+\hat u)(y,\cdot)$ given $q(y,\cdot)$. By \eqref{P:eq:rank-random-background}, Lemma~\ref{lem:force} applies to $\nu_y$: it has a density $\rho(y,\cdot)$, $b_y$ is the drift $b$ of this density, and $\int g_t(z,\rho(y,z))\diff z=\frac14\int b_y^2\diff\nu_y$. Since $\nu_y$ has no atoms, $m\mapsto q(y,m)$ has a measurable inverse modulo null sets, and \eqref{force-limit} becomes
\begin{equation}\label{P:eq:rank-force-controls}
 b_y(q(y,m))=-\tfrac12(u+\hat u)(y,m)\qquad\text{in }\Ltwo,
\end{equation}
which is \eqref{force-controls}. Hence $\frac12(u-\hat u)=b+u$, and \eqref{velocity-limit} is \eqref{integral-eq}. The pressure of $\rho$ is integrable on the strip, since $\int g_t(z,\rho(y,z))\diff z=\frac14\int b_y^2\diff\nu_y\le\frac1{16}\int_0^\infty(u+\hat u)^2(y,m)\diff m$ and $u+\hat u\in\Ltwo$. Therefore, almost surely, $q$ is a solution of \eqref{controlled} with the control $u$ starting from $\nu$, and $\Pi$ is its trajectory measure.

\textit{The law of the limit.}

The weak Borel structure of $\Ltwo$ is standard: the space is the union of its weakly compact metrizable balls and the basis coordinates generate the Borel sets on each ball. Consider two subsequential limits with the same law of $(\nu,u)$. Disintegrate both laws over $(\nu,u)$ and, given a common sample of these data, sample the remaining coordinates from the two conditional laws. We may retain the backward controls, so that \eqref{velocity-limit} supplies the two representatives. Almost surely both solve \eqref{integral-eq} with the same data. Proposition~\ref{prop:unique} gives equality for almost every rank at each time. Intersecting over a countable dense set of times and using continuity of the paths for almost every rank gives the same trajectory measure. Thus the joint laws of $(\nu,u,\Pi)$ agree. In particular, for deterministic data two independent copies of the limiting trajectory measure agree almost surely, so it is deterministic. Tightness now gives \textup{(ii)}.
\end{proof}
\begin{proof}[Proof of Lemma~\ref{lem:force}]
We cut the hypothesis off at the heights $\pm2R$, show that $\nu$ has a density, prove the identity for the pressure with the cutoff, and let $R\to\infty$. Constants $C$ may depend on $\nu$ and $t$, but not on $R$. Let $\bar{\rho}=\nu-\rho_*(z)\diff z$. By \eqref{count}, and since $\partial_z^{-1}\bar{\rho}$ is bounded on $[-1,\infty)$, $\lvert(\partial_z^{-1}\bar{\rho})(w)\rvert\le C\sqrt{\log(2+\lvert w\rvert)}$ for all $w$; in particular $\nu([-2R,2R])\le CR^{3/2}$ for $R\ge1$.

\emph{Localization.} Let $\chi_1$ be an even smooth function, nonincreasing on $[0,\infty)$, equal to $1$ on $[-1,1]$ and to $0$ outside $[-2,2]$, and let $\chi_R(z)=\chi_1(z/R)$, so that $\chi_R$ increases to $1$ as $R\uparrow\infty$. For a smooth function $\varphi$ let $K_\varphi(z,w)=(\varphi(z)-\varphi(w))/(z-w)$, with $K_\varphi(z,z)=\varphi'(z)$, as in \eqref{force}. We first show that the measure $\sigma=\chi_R\nu$ satisfies, for every function $\varphi$ that is smooth on a neighbourhood of $[-2R,2R]$,
\begin{equation}\label{P:eq:force-local}
 \iint K_\varphi(z,w)\,\sigma(\diff z)\,\sigma(\diff w)=\int\varphi\,b_R\diff\sigma,\qquad b_R=\chi_Rb-2k_\nu,
\end{equation}
where, for $\lvert z\rvert\le2R$,
\[
 k_\nu(z)=\lim_{\ell\to\infty}\Bigl\{\int_{[-\ell,\infty)}K_{\chi_R}(z,w)\,\nu(\diff w)-\frac{2\sqrt\ell}{\pi\sqrt t}\,\chi_R(z)\Bigr\}.
\]
 This limit exists uniformly for $\lvert z\rvert\le2R$. For the equilibrium measure $\rho_*(z)\diff z$ the same limit equals $-F_R$, where
\begin{gather}
 F_R=\sH(\chi_R\rho_*)+\chi_R\sqrt{z_+/t},\label{P:eq:force-kstar}\\
 \lvert k_\nu(z)+F_R(z)\rvert\le C\sqrt{\log(2+R)}/R,\qquad\lvert z\rvert\le2R.\label{P:eq:force-k}
\end{gather}
Indeed, for $\ell>2R$, $\int_{-\ell}^0K_{\chi_R}(z,w)\rho_*(w)\diff w=\chi_R(z)\,\sH(\rho_*\mathbf 1_{[-\ell,0]})(z)-\sH(\chi_R\rho_*)(z)$, and \eqref{finite-part} gives \eqref{P:eq:force-kstar}. Since $\nu-\rho_*\diff z=\diff(\partial_z^{-1}\bar{\rho})$, an integration by parts on $[-\ell,\infty)$, whose boundary term at $-\ell$ is $O(\ell^{-1}\sqrt{\log\ell})$, shows that $k_\nu$ exists and that $k_\nu(z)+F_R(z)=-\int_\R\partial_wK_{\chi_R}(z,w)\,(\partial_z^{-1}\bar{\rho})(w)\diff w$. For $\lvert z\rvert\le2R$ the derivative $\partial_wK_{\chi_R}(z,w)$ is $O(R^{-2})$ for $\lvert w\rvert\le4R$, and it is $\chi_R(z)(z-w)^{-2}=O(w^{-2})$ for $\lvert w\rvert>4R$. With the bound on $\partial_z^{-1}\bar{\rho}$ this gives \eqref{P:eq:force-k}. As a uniform limit of bounded functions, $k_\nu$ is bounded on $[-2R,2R]$, so that $b_R\in L^2(\sigma)$.

To prove \eqref{P:eq:force-local}, we apply the hypothesis of the lemma to the function $\chi_R^2\varphi$, for which
\[
 K_{\chi_R^2\varphi}(z,w)=\chi_R(z)\chi_R(w)K_\varphi(z,w)+\bigl\{(\chi_R\varphi)(z)+(\chi_R\varphi)(w)\bigr\}K_{\chi_R}(z,w).
\]
Integrating this identity against $\nu(\diff z)\,\nu(\diff w)$ on $[-\ell,\infty)^2$, subtracting $\frac{4\sqrt\ell}{\pi\sqrt t}\int\chi_R^2\varphi\diff\nu$ and letting $\ell\to\infty$ gives, by the symmetry of the second term, $\hat b_\nu(\chi_R^2\varphi)=\iint K_\varphi\diff\sigma\diff\sigma+2\int\varphi\,k_\nu\diff\sigma$. By hypothesis, $\hat b_\nu(\chi_R^2\varphi)=\int\varphi\,\chi_Rb\diff\sigma$, and \eqref{P:eq:force-local} follows.

\emph{The density.} Next we show that $\sigma$ has a density $p\in L^3(\R)$, and that
\begin{equation}\label{P:eq:force-density}
 2\sH p=b_R\qquad\sigma\text{-almost everywhere}.
\end{equation}
Let $\operatorname{Im}\lambda>0$ and $\varphi(w)=(\lambda-w)^{-1}$. Then $K_\varphi(z,w)=(\lambda-z)^{-1}(\lambda-w)^{-1}$, so that \eqref{P:eq:force-local} says that the Cauchy transform $G(\lambda)=\int(\lambda-w)^{-1}\sigma(\diff w)$ satisfies
\[
 G(\lambda)^2=\int\frac{b_R(w)}{\lambda-w}\,\sigma(\diff w).
\]
Let $P_\eta(z)=\eta/(\pi(z^2+\eta^2))$ be the Poisson kernel and $p_\eta=P_\eta*\sigma$. Then $G(z+i\eta)=\sH p_\eta(z)-i\pi p_\eta(z)$, and the imaginary parts of the last display at $\lambda=z+i\eta$ give $2p_\eta\,\sH p_\eta=P_\eta*(b_R\sigma)$. By the Cauchy--Schwarz inequality for the measure $P_\eta(z-w)\,\sigma(\diff w)$, $(P_\eta*(b_R\sigma))^2\le p_\eta\,P_\eta*(b_R^2\sigma)$. Integrating in $z$, and using the first identity in \eqref{cotlar-pair} for $p_\eta$ (by approximation in $L^3$), we obtain
\[
 \frac{4\pi^2}3\int_\R p_\eta^3\diff z=4\int_\R p_\eta(\sH p_\eta)^2\diff z\le\int b_R^2\diff\sigma.
\]
Hence $p_\eta$ is bounded in $L^3$ as $\eta\downarrow0$. Since $p_\eta\to\sigma$ vaguely, $\sigma=p\,\diff z$ with $p\in L^3$, and $p_\eta\to p$ in $L^3$. Then $\sH p_\eta\to\sH p$ in $L^3$ and $P_\eta*(b_R\sigma)\to b_Rp$ in $L^1$, so that $2p\,\sH p=b_Rp$ almost everywhere, which is \eqref{P:eq:force-density}. Since $R$ is arbitrary, $\nu=\rho\,\diff z$ with $\rho\in L^3_{\rm loc}(\R)$, and $p=\chi_R\rho$.

\emph{The pressure.} Let $\bar{\rho}=\rho-\rho_*$ and $f=\chi_R\bar{\rho}$. Since $\sH p=\sH f+\sH(\chi_R\rho_*)$, \eqref{P:eq:force-density} and \eqref{P:eq:force-kstar} give, almost everywhere on $\{\chi_R\rho>0\}$,
\begin{equation}\label{P:eq:force-drift}
 \sH f-\chi_R\sqrt{z_+/t}=\tfrac12\chi_Rb-(F_R+k_\nu).
\end{equation}
Next we show that
\begin{equation}\label{P:eq:force-cotlar}
 \int_\R\chi_R\rho\,\bigl(\sH f-\chi_R\sqrt{z_+/t}\bigr)^2\diff z=\int_\R\chi_R^3\,g_t(z,\rho(z))\diff z-\iint K_{F_R}(z,w)\,f(z)f(w)\diff z\diff w.
\end{equation}

Write $\chi_R\rho=\chi_R\rho_*+f$ and expand the square; the terms with $\rho_*\sqrt{z_+/t}$ vanish. The pairings below are valid for compactly supported $f\in L^3$: approximate by smooth compactly supported functions in $L^3$, use boundedness of $\sH$ in $L^3$ and $L^{3/2}$, and pass to the limit by H\"older's inequality. The Cotlar identity $(\sH f)^2-\pi^2f^2=2\sH(f\,\sH f)$, integrated against $f$ and against $\chi_R\rho_*$, gives, with the skew-adjointness of $\sH$, $\int f(\sH f)^2=\frac{\pi^2}3\int f^3$ and $\int\chi_R\rho_*(\sH f)^2=\pi^2\int\chi_R\rho_*f^2-2\int\sH(\chi_R\rho_*)\,f\,\sH f$. By the first form of the pressure in \eqref{pressure}, the terms in $f^3$, $\chi_R\rho_*f^2$ and $\chi_R^2\frac{z_+}tf$ add up to $\int\chi_R^3g_t(z,\rho)\diff z$, and the remaining terms, $-2\int F_R\,f\,\sH f\diff z$, are the last term in \eqref{P:eq:force-cotlar} after symmetrization in $z$ and $w$.

Now let $R\to\infty$ in \eqref{P:eq:force-cotlar}. On the left, by \eqref{P:eq:force-drift}, the function $\sH f-\chi_R\sqrt{z_+/t}$ differs from $\frac12\chi_Rb$ by $-(F_R+k_\nu)$, whose square integral against $\chi_R\nu$ is at most $CR^{-1/2}\log(2+R)$, by \eqref{P:eq:force-k} and $\nu([-2R,2R])\le CR^{3/2}$; and $\frac14\int\chi_R^3b^2\diff\nu$ increases to $\frac14\int b^2\diff\nu<\infty$. The left side therefore tends to $\frac14\int b^2\diff\nu$. The first term on the right tends to $\int g_t(z,\rho(z))\diff z$ by monotone convergence. The last term tends to $0$. Indeed, let $K_R(z,w)=\chi_R(z)\chi_R(w)K_{F_R}(z,w)$. Since $\rho_*$ and $\sqrt{z_+/t}$ are homogeneous of degree $\frac12$, we have $F_R(z)=\sqrt RF_1(z/R)$, and hence $K_R(z,w)=R^{-1/2}K_1(z/R,w/R)$. The function $K_1$ is smooth with compact support, because  $F_1$ is smooth on $[-2,2]$: $K_{\chi_1}$ is smooth, and  in the equilibrium cutoff limit for $-F_1$ the integrand for $w<-4$ is $\chi_1(z)\rho_*(w)/(z-w)$, whose integral over $[-\ell,-4]$ minus $\frac{2\sqrt\ell}{\pi\sqrt t}\chi_1(z)$ converges, with all its derivatives in $z$, uniformly for $\lvert z\rvert\le2$.
Using $\bar{\rho}(z)\diff z=\diff(\partial_z^{-1}\bar{\rho})(z)$ and integrating by parts in both variables gives
\[
\begin{aligned}
 \Bigl\lvert\iint K_{F_R}(z,w)f(z)f(w)\diff z\diff w\Bigr\rvert
 &=\Bigl\lvert\iint K_R(z,w)\,\bar{\rho}(z)\bar{\rho}(w)\diff z\diff w\Bigr\rvert\\
 &\le\sup_{\lvert z\rvert\le2R}\lvert(\partial_z^{-1}\bar{\rho})(z)\rvert^2\,R^{-1/2}\,\|\partial_1\partial_2K_1\|_{L^1(\R^2)}\\
 &=O\bigl(R^{-1/2}\log(2+R)\bigr).
\end{aligned}
\]
This proves the identity of the lemma.

\emph{The drift.} By the identity of the lemma, $\rho$ has finite pressure, so that $\bar{\rho}\in L^3$ by Proposition~\ref{prop:pressure}, and $\sH(\chi_R\bar{\rho})\to\sH\bar{\rho}$ in $L^3$ as $R\to\infty$. Since $\chi_R=1$ on $[-R,R]$, \eqref{P:eq:force-drift} and \eqref{P:eq:force-k} give $b=2\sH\bar{\rho}-2\sqrt{z_+/t}$ $\nu$-almost everywhere, which is the drift of $\rho$.
\end{proof}

\begin{proof}[Proof of \eqref{monotone} and of Lemma~\ref{lem:contraction}]
We first prove \eqref{monotone}, and at the end we deduce the lemma from it.

By \textup{(a)} of Definition~\ref{def:solution} and the last assertion of Proposition~\ref{prop:pressure}, for almost every $y$ the densities $\rho$ and $\tilde\rho$ of $q$ and $\tilde q$ at $y$ have finite pressure, and $q(y,m)-q_*(m)\to0$ and $\tilde q(y,m)-q_*(m)\to0$ as $m\to\infty$. Fix such a $y$, and omit it from the notation. Since $\rho\,\diff z$ and $\tilde\rho\,\diff z$ have no atoms, $q$ and $\tilde q$ are strictly decreasing. We write $b$ and $\tilde b$ for the drifts of $\rho$ and $\tilde\rho$, as functions of the height, so that the drifts in \eqref{monotone} are $b(q(m))$ and $\tilde b(\tilde q(m))$.

The proof of \eqref{monotone} follows the formal computation of Section~\ref{ss:controlled}, with three changes: the kernel $1/x$ is replaced by the bounded kernel $k_h(x)=\operatorname{sgn}(x)/(\lvert x\rvert+h)$, $h>0$, so that $m$ and $m'$ can be exchanged; the integral in $m'$ is cut off at a mass rank $N$; and $d=q-\tilde q$ is replaced by $T_\delta(d)$, where $T_\delta(x)=\operatorname{sgn}(x)(\lvert x\rvert-\delta)_+$, which vanishes for large $m$, so that only the drifts on a bounded interval of mass ranks enter. Then we let $h\downarrow0$, $N\uparrow\infty$ and $\delta\downarrow0$.

\emph{The inequality with the three changes.} Since $d(m)\to0$ as $m\to\infty$, there is $S<\infty$ such that $T_\delta(d(m))=0$ for $m>S$; and $T_\delta(d)\in L^2(\diff m)$, since $\lvert T_\delta(d)\rvert\le\lvert d\rvert$ and $d\in L^2(\diff m)$ by \eqref{integral-eq}. Let $N>S$, and write $\Delta q=q(m)-q(m')$ and $\Delta\tilde q=\tilde q(m)-\tilde q(m')$. Then
\begin{equation}\label{P:eq:monotone-h}
\begin{aligned}
 &2\int_0^NT_\delta(d(m))\int_0^N\bigl[k_h(\Delta q)-k_h(\Delta\tilde q)\bigr]\diff m'\diff m\\
 &\qquad=\iint_{(0,N)^2}\bigl[T_\delta(d(m))-T_\delta(d(m'))\bigr]\bigl[k_h(\Delta q)-k_h(\Delta\tilde q)\bigr]\diff m\diff m'\le0.
\end{aligned}
\end{equation}
The equality follows by exchanging $m$ and $m'$ in half of the left side, since $k_h$ is odd and bounded by $1/h$. For the inequality, let $m<m'$, so that $\Delta q>0$ and $\Delta\tilde q>0$. Since $T_\delta$ is nondecreasing, $T_\delta(d(m))-T_\delta(d(m'))$ is $0$ or has the sign of $d(m)-d(m')=\Delta q-\Delta\tilde q$, and since $k_h$ is decreasing on $(0,\infty)$, $k_h(\Delta q)-k_h(\Delta\tilde q)$ has the opposite sign. The case $m>m'$ is the same, on $(-\infty,0)$.

\emph{The limit $h\downarrow0$.} Let $f_N$ be the density of the image of Lebesgue measure on $(0,N)$ under $q$, that is, $\rho$ on $(q(N),\infty)$ and $0$ below. The first term in the inner integral in \eqref{P:eq:monotone-h} is $(k_h*f_N)(q(m))$, and $f_N\in L^3(\R)$, because $\bar{\rho}=\rho-\rho_*\in L^3$ by Proposition~\ref{prop:pressure} and $\rho_*$ is bounded on $(q(N),\infty)$. As $h\downarrow0$, $k_h*f_N\to\sH f_N$ in $L^3$. Indeed, $k_h(x)=\int_0^\infty\mathbf 1_{\{\lvert x\rvert>r\}}\,x^{-1}\,h(r+h)^{-2}\diff r$, so that $k_h*f_N$ is the average, against the probability measure $h(r+h)^{-2}\diff r$, of the truncations $\int_{\lvert z-w\rvert>r}f_N(w)(z-w)^{-1}\diff w$ of the Hilbert transform, which are uniformly bounded on $L^3$ and converge to $\sH f_N$ in $L^3$ as $r\downarrow0$. By H\"older's inequality, $\int\lvert k_h*f_N-\sH f_N\rvert^2f_N\diff z\le\|k_h*f_N-\sH f_N\|_3^2\,\|f_N\|_3\to0$, that is, $(k_h*f_N)(q(m))\to\sH f_N(q(m))$ in $L^2((0,N),\diff m)$. The same holds for $\tilde q$, with the density $\tilde f_N$ of its first $N$ mass ranks. Letting $h\downarrow0$ in \eqref{P:eq:monotone-h}, we obtain
\begin{equation}\label{P:eq:monotone-N}
 \int_0^ST_\delta(d(m))\bigl[2\sH f_N(q(m))-2\sH\tilde f_N(\tilde q(m))\bigr]\diff m\le0.
\end{equation}

\emph{The limit $N\uparrow\infty$.}

Let $N\to\infty$ through common continuity points of $q,\tilde q$ (their discontinuities form a countable set) and put $c_N=4\sqrt{-q_*(N)}/(\pi\sqrt t)$. Subtracting $c_N$ from both terms in the brackets in \eqref{P:eq:monotone-N} does not change the integral. We show that
\begin{equation}\label{P:eq:monotone-limit}
 2\sH f_N(q(m))-c_N\longrightarrow b(q(m))\qquad\text{in }L^2((0,S),\diff m),
\end{equation}
and the same for $\tilde q$; then \eqref{P:eq:monotone-N} gives $\int_0^\infty T_\delta(d)\,\bigl(b(q)-\tilde b(\tilde q)\bigr)\diff m\le0$. Let $L=-q(N)$. Since $q(N)-q_*(N)\to0$, $c_N-4\sqrt L/(\pi\sqrt t)\to0$. Since $f_N=\bar{\rho}\mathbf 1_{(-L,\infty)}+\rho_*\mathbf 1_{(-L,0)}$ and $b=2\sH\bar{\rho}-2\sqrt{z_+/t}$,
\[
 2\sH f_N-\frac{4\sqrt L}{\pi\sqrt t}-b=-2\sH\bigl(\bar{\rho}\mathbf 1_{(-\infty,-L]}\bigr)+2\Bigl\{\sH\bigl(\rho_*\mathbf 1_{(-L,0)}\bigr)-\frac{2\sqrt L}{\pi\sqrt t}+\sqrt{z_+/t}\Bigr\}.
\]
For $z\ge q(S)$ and $L$ large, the Cauchy--Schwarz inequality bounds the first term on the right by
\[
 C\Bigl(\int_{-\infty}^{-L}\rho_*\bar{\rho}^2\diff w\Bigr)^{1/2}\Bigl(\int_{-\infty}^{-L}\frac{\diff w}{w^2\rho_*(w)}\Bigr)^{1/2}=O(L^{-3/4}),
\]
since the first factor is bounded by the pressure. The term in braces tends to $0$ by \eqref{finite-part}, uniformly on $[q(S),0]$ when this interval is not empty. For $z>0$ it is $\sqrt{z/t}\,\bigl(1-\frac2\pi\arctan\sqrt{L/z}\bigr)$, which tends to $0$ and lies between $0$ and $\sqrt{z/t}$.
For $z\ge q(S)$, therefore, the difference $2\sH f_N-4\sqrt L/(\pi\sqrt t)-b$ tends to $0$ and is bounded by $C(1+\sqrt{z_+})$ for all large $L$. Since $\int_0^S(1+q(m)_+)\diff m\le S+\int z_+\rho\diff z$, which is finite by the term $z_+\rho/t$ of the pressure, dominated convergence gives \eqref{P:eq:monotone-limit}.

\emph{The limit $\delta\downarrow0$.} As $\delta\downarrow0$, $T_\delta(d)\to d$ in $L^2(\diff m)$, and $b(q)$ and $\tilde b(\tilde q)$ belong to $L^2(\diff m)$ by \eqref{force-norm}. This proves \eqref{monotone}.

\emph{The inequality of Lemma~\ref{lem:contraction}.} Let $d(y)=q(y,\cdot)-\tilde q(y,\cdot)$, an element of $L^2(\diff m)$. By \eqref{integral-eq}, $d(y)=\int_{y_1}^y(b-\tilde b+u-\tilde u)\diff y'$ with an integrand in $\Ltwo$, so $y\mapsto d(y)$ is absolutely continuous in $L^2(\diff m)$, with $d(y_1)=0$ and derivative $b-\tilde b+u-\tilde u$ for almost every $y$.
For $\eta>0$ the function $(\eta^2+\|d(y)\|^2_{L^2(\diff m)})^{1/2}$ is therefore absolutely continuous, and by \eqref{monotone} and the Cauchy--Schwarz inequality its derivative is at most $\|(u-\tilde u)(y,\cdot)\|_{L^2(\diff m)}$ for almost every $y$. Integrating from $y_1$ to $y$ and letting $\eta\downarrow0$ proves the lemma.
\end{proof}

\begin{proposition}\label{DKatoms}
Let $\nu_y$ be a vaguely continuous process of positive locally finite measures. Suppose that for real $f\in C_c^\infty(\R)$, $\langle f,\nu_y\rangle$ has drift $\hat b_{\nu_y}(f')$ of \eqref{force} and continuous local martingale part with bracket $2\varepsilon^2\langle(f')^2,\nu_y\rangle\diff y$. For each compact test support assume that the drift minus the divided-difference integral over a larger compact square is bounded in absolute value by $C_y\|f'\|_\infty$, with $C_y$ locally integrable in time almost surely. Then almost surely $\nu_y$ is purely atomic with masses $\varepsilon$ for almost every $y$ and masses in $\varepsilon\mathbb N$ at every $y$.
\end{proposition}
\begin{proof}
Take real smooth $\chi$ supported in an interval of length less than $2\pi$, $f_n(z)=\chi(z)e^{inz}$ and $X_n=\langle f_n,\nu_y\rangle$. Let $\eta\in C_c^\infty(\R)$ be nonnegative and equal to one on the coordinate interval of the larger square. On a bounded time interval $J$ stop at the first $y$ with $\langle\eta,\nu_y\rangle\ge M$. Apply It\^o's formula to $|X_n|^2/(2n^2)$ up to this stopping time. If the initial mass already reaches $M$ the increment is zero. Otherwise the endpoint terms are $O_{\chi,M}(n^{-2})$ and the martingale increment is $O_{\chi,M,J}(n^{-1})$ in $L^2$ by the bracket bound. The contribution from outside the square is bounded pathwise by $C_{\chi,M}n^{-1}\int_J C_y\diff y$, which tends to zero. The bracket density tends to $\varepsilon^2\langle\chi^2,\nu_y\rangle$.
The divided difference of $f_n'$ divided by $n^2$ is bounded uniformly by $\|f_n''\|_\infty/n^2$, tends to zero off the diagonal and equals $-f_n+O(n^{-1})$ on it. Multiplying by $\overline X_n$ and taking real parts, the Ces\`aro mean of the phase $\cos(n(z-w))$ on the support of $\chi(z)\chi(w)$ tends to $\mathbf1_{\{z=w\}}$. Dominated convergence therefore gives, after removing the stops and using rational intervals,
\[
 \sum_z\chi(z)^2\nu_y(\{z\})^3=\varepsilon^2\int\chi^2\diff\nu_y
\]
almost everywhere in time. A countable dense family of tests on short rational intervals gives equality of measures, hence the first conclusion. At every other time take a vague limit along good times: bounded intervals with boundary of zero limiting mass have masses in $\varepsilon\mathbb N_0$, which gives the assertion by subdivision.
\end{proof}
\section{Proof of the trajectory principle}\label{P:app:lda-trajectory}

In this appendix we prove three facts that the proof of Theorem~\ref{thm:traj} in Section~\ref{ss:traj} uses: the Airy lines conditioned on an event are controlled lines, with the bound \eqref{cond-budget} (Lemma~\ref{P:lem:traj-conditioned}); the relative entropy of the starting configurations is bounded below in the limit by the mean of $I$ (Lemma~\ref{P:lem:traj-entropy}); and the trajectory measure of the solution of \eqref{controlled} depends continuously on the starting measure and the control (Lemma~\ref{P:lem:traj-continuity}). The first two are used in the upper bound, the third for the compactness of the sublevel sets of $J$.

\begin{lemma}\label{P:lem:traj-conditioned}
Let $G$ be a measurable set of sequences of continuous functions on $[y_1,y_2]$ with $\PP\{\Aib^\varepsilon\in G\}>0$, and let $Z^\varepsilon$ have the law of the Airy lines on $[y_1,y_2]$ conditioned on $\{\Aib^\varepsilon\in G\}$. Then there are independent standard Brownian motions $\beta_i$ and predictable processes $u_i$, $i\ge1$, for the filtration generated by $Z^\varepsilon(y')$, $y_1\le y'\le y$, such that $Z^\varepsilon$ are the Airy lines started from $\zeta_\varepsilon=Z^\varepsilon(y_1)$ with the control $u_\varepsilon(y,m)=u_i(y)$, $(i-1)\varepsilon\le m<i\varepsilon$, in the sense of \eqref{controlled-lines}, and
\begin{equation}\label{P:eq:traj-conditioned}
 \varepsilon^2\Ent\bigl(\zeta_\varepsilon\,\big|\,\Aib^\varepsilon(y_1)\bigr)+\frac14\E\|u_\varepsilon\|^2\le-\varepsilon^2\log\PP\{\Aib^\varepsilon\in G\}.
\end{equation}
\end{lemma}

For the set $G$ of the sequences $\gamma$ with $\varepsilon\sum_i\delta_{\gamma_i}\in\mathcal C$, where $\mathcal C$ is a closed set of trajectory measures, \eqref{P:eq:traj-conditioned} is \eqref{cond-budget}.

\begin{proof}
We work on the space of sequences $\gamma=(\gamma_i)_{i\ge1}$ of continuous functions on $[y_1,y_2]$, with the filtration $\mathcal F_y$ generated by $\gamma(y')$, $y_1\le y'\le y$. Let $\PP_0$ be the law of the Airy lines on this space, and $\PP'$ the law of $Z^\varepsilon$, that is, $\PP_0$ conditioned on $G$; then $\Ent(\PP'\mid\PP_0)=-\log\PP\{\Aib^\varepsilon\in G\}$. By Proposition~\ref{thm:diffusion}, under $\PP_0$ the processes
\[
 B_i(y)=\frac1{\sqrt{2\varepsilon}}\Bigl\{\gamma_i(y)-\gamma_i(y_1)-\int_{y_1}^yb_i(\gamma(y'))\diff y'\Bigr\},\qquad i\ge1,
\]
are independent standard Brownian motions for $(\mathcal F_y)$, and they are independent of $\mathcal F_{y_1}$.

We first remove the starting configuration from the relative entropy.
Let $D$ be the density of the law of $\gamma(y_1)$ under $\PP'$ with respect to its law under $\PP_0$, and let $\PP''$ be the probability measure with density $D(\gamma(y_1))$ with respect to $\PP_0$: under $\PP''$, $\gamma(y_1)$ has the law of $\zeta_\varepsilon$, and given $\gamma(y_1)$ the path has the same law as under $\PP_0$. Since this density is $\mathcal F_{y_1}$-measurable and the processes $B_i$ are independent of $\mathcal F_{y_1}$ under $\PP_0$, they are also independent standard Brownian motions for $(\mathcal F_y)$ under $\PP''$. The density of $\PP'$ with respect to $\PP_0$ is $D(\gamma(y_1))$ times its density with respect to $\PP''$, so that
\[
 \Ent(\PP'\mid\PP_0)=\Ent\bigl(\zeta_\varepsilon\,\big|\,\Aib^\varepsilon(y_1)\bigr)+\Ent(\PP'\mid\PP'').
\]
Next we apply Lemma~\ref{lem:follmer} on the interval $[y_1,y_2]$, with the filtration $(\mathcal F_y)$, $\PP''$ in place of $\PP$, and $\PP'$. It gives predictable processes $h_i$ such that, under $\PP'$, the processes $\beta_i=B_i-\int_{y_1}^{\,\cdot}h_i\diff y$ are independent standard Brownian motions for $(\mathcal F_y)$, and $\frac12\E'\sum_i\int_{y_1}^{y_2}h_i^2\diff y\le\Ent(\PP'\mid\PP'')$. Let $u_i=\sqrt{2\varepsilon}\,h_i$. Then $B_i=\beta_i+(2\varepsilon)^{-1/2}\int_{y_1}^{\,\cdot}u_i\diff y$, and
\[
 \frac14\E'\|u_\varepsilon\|^2=\frac\varepsilon4\,\E'\sum_i\int_{y_1}^{y_2}u_i^2\diff y=\frac{\varepsilon^2}2\,\E'\sum_i\int_{y_1}^{y_2}h_i^2\diff y\le\varepsilon^2\Ent(\PP'\mid\PP'').
\]
With the identity above this gives \eqref{P:eq:traj-conditioned}. Finally, $\gamma=\Phi(\gamma(y_1),B)$ $\PP_0$-almost surely, by Lemma~\ref{lem:strong}, and therefore $\PP'$-almost surely. Under $\PP'$ this is \eqref{controlled-lines}, with $\zeta_\varepsilon=\gamma(y_1)$ and the control $u_\varepsilon$; both terms on the left of \eqref{P:eq:traj-conditioned} are finite.
\end{proof}

\begin{lemma}\label{P:lem:traj-entropy}
Let $\varepsilon$ run through a sequence that tends to $0$, and let $\zeta_\varepsilon$ be random configurations whose measures $\nu^\varepsilon=\varepsilon\sum_i\delta_{\zeta_{\varepsilon,i}}$ converge in law in $\Mp(\R)$ to a random measure $\nu$. Then
\begin{equation}\label{P:eq:rank-static-entropy-liminf}
 \liminf_{\varepsilon\to0}\varepsilon^2\Ent\bigl(\zeta_\varepsilon\,\big|\,\Aib^\varepsilon(y_1)\bigr)\ge\E I(\nu).
\end{equation}
\end{lemma}

\begin{proof}
By the variational formula for the relative entropy, for random variables $X$ and $Y$ with values in the same space and every bounded measurable function $F$ on it,
\[
 \Ent(X\mid Y)\ge\E F(X)-\log\E e^{F(Y)}.
\]
Let $f$ be a bounded continuous function on $\Mp(\R)$ with $f\le I$. We apply the formula with $X=\zeta_\varepsilon$, $Y=\Aib^\varepsilon(y_1)$, and $F$ the function $\varepsilon^{-2}f$ of the measure of a configuration; the measure of $\Aib^\varepsilon(y_1)$ is $\rho_\varepsilon(y_1,\diff z)$. This gives
\[
 \varepsilon^2\Ent\bigl(\zeta_\varepsilon\,\big|\,\Aib^\varepsilon(y_1)\bigr)\ge\E f(\nu^\varepsilon)-\varepsilon^2\log\E\exp\bigl\{\varepsilon^{-2}f\bigl(\rho_\varepsilon(y_1,\diff z)\bigr)\bigr\}.
\]
As $\varepsilon\to0$, the first term on the right tends to $\E f(\nu)$, because $\nu^\varepsilon\to\nu$ in law. By Varadhan's lemma \cite[Theorem~4.3.1]{DemboZeitouni} for the principle of Proposition~\ref{prop:static}, the second term tends to $-\sup_{\nu'}\{f(\nu')-I(\nu')\}$, which is nonnegative because $f\le I$. Hence the limit inferior in \eqref{P:eq:rank-static-entropy-liminf} is at least $\E f(\nu)$. The function $I$ is nonnegative and lower semicontinuous, since its sublevel sets are compact (Proposition~\ref{prop:static}), and the vague topology on $\Mp(\R)$ is metrizable. Therefore $I$ is the increasing limit of bounded continuous functions $f_k\ge0$ with $f_k\le I$, and $\E f_k(\nu)\to\E I(\nu)$ by monotone convergence.
\end{proof}

\begin{lemma}\label{P:lem:traj-continuity}
 Suppose $\nu_n\to\nu$ vaguely, $u_n\rightharpoonup u$ in $\Ltwo$, and $\sup_n\{I(\nu_n)+\tfrac14\|u_n\|^2\}<\infty$. Then the trajectory measures of the solutions of \eqref{controlled} for $(\nu_n,u_n)$ converge to the trajectory measure of the solution for $(\nu,u)$.
\end{lemma}

\begin{proof}
Write $S(\nu,u)$ for the trajectory measure of the unique solution given by Proposition~\ref{prop:exist}, and let $K_a=\{(\nu,u):I(\nu)+\frac14\|u\|^2\le a\}$ with the vague topology on measures and the weak topology on controls. The set $K_a$ is compact, by Proposition~\ref{prop:static} and the weak compactness of the balls of $\Ltwo$, and it is metrizable, because the weak topology is metrizable on the balls of $\Ltwo$, and the vague topology on $\Mp(\R)$ is metrizable. It therefore suffices to show that $S(\nu_n,u_n)\to S(\nu,u)$ whenever $(\nu_n,u_n)\to(\nu,u)$ in $K_a$. Let $d$ be a metric for the vague topology on $\Mp(\R)$, and $d'$ a metric for the topology of trajectory measures.

For each $n$, let $Z^{n,\varepsilon}$ be the controlled lines constructed in the proof of Proposition~\ref{prop:exist} for the pair $(\nu_n,u_n)$, with the starting configuration $\zeta^n_\varepsilon$, the measure $\nu^{n,\varepsilon}$ at $y_1$, the control $u_{n,\varepsilon}$ (the averages of $u_n$ over the intervals $[(i-1)\varepsilon,i\varepsilon)$) and the trajectory measure $\Pi^{n,\varepsilon}$. As $\varepsilon\to0$ with $n$ fixed: $\nu^{n,\varepsilon}\to\nu_n$ in probability; $u_{n,\varepsilon}\to u_n$ in $\Ltwo$ and $\|u_{n,\varepsilon}\|\le\|u_n\|$; $\limsup\varepsilon^2\Ent(\zeta^n_\varepsilon\mid\Aib^\varepsilon(y_1))\le I(\nu_n)$, by \eqref{recovery}; and $\Pi^{n,\varepsilon}\to S(\nu_n,u_n)$ in probability, by Theorem~\ref{thm:hydro}\textup{(ii)}, since the limit is deterministic and the same along every subsequence. We can therefore choose $\varepsilon_n<\min(\varepsilon_{n-1},1/n)$ such that, for $\varepsilon=\varepsilon_n$,
\begin{equation}\label{P:eq:traj-diagonal}
\begin{gathered}
 \|u_{n,\varepsilon}-u_n\|\le\tfrac1n,\qquad
 \varepsilon^2\Ent\bigl(\zeta^n_\varepsilon\,\big|\,\Aib^\varepsilon(y_1)\bigr)\le I(\nu_n)+\tfrac1n,\\
 \PP\bigl\{d(\nu^{n,\varepsilon},\nu_n)>\tfrac1n\bigr\}\le\tfrac1n,\qquad
 \PP\bigl\{d'\bigl(\Pi^{n,\varepsilon},S(\nu_n,u_n)\bigr)>\tfrac1n\bigr\}\le\tfrac1n.
\end{gathered}
\end{equation}

Now consider the controlled lines $Z^{n,\varepsilon_n}$ along the sequence $\varepsilon_n\to0$. They satisfy \eqref{budget}, since by \eqref{P:eq:traj-diagonal} the expression in braces in \eqref{budget} is at most $I(\nu_n)+\frac1n+\frac14\|u_n\|^2\le a+1$. Their measures at $y_1$ converge to $\nu$ in probability, because $\nu_n\to\nu$, and their controls converge weakly to $u$, because $u_n\to u$ weakly and $u_{n,\varepsilon_n}-u_n\to0$ in $\Ltwo$. By Theorem~\ref{thm:hydro}\textup{(ii)}, $\Pi^{n,\varepsilon_n}\to S(\nu,u)$ in law, hence in probability. With the last bound in \eqref{P:eq:traj-diagonal}, $d'(S(\nu_n,u_n),S(\nu,u))\to0$ in probability, and this sequence of numbers therefore tends to $0$.
\end{proof}

Consequently $S$ is continuous on each compact metrizable set $K_a$ defined above and Borel measurable on $\bigcup_{n\ge1}K_n$. The proof of Theorem~\ref{thm:hydro} did not require this measurability in advance.

\section{Endpoint energies}\label{P:app:lda-endpoint}

In this appendix we prove the first assertion of Proposition~\ref{thm:halfplane}. Section~\ref{ss:plane} derives \eqref{halfplane-ineq} for a pair of finite action on $\R^2$ with $y\mapsto(\rho(y,\cdot)-\rho_*,j(y,\cdot))$ smooth from $\R$ to $L^3(\R)\times L^{3/2}(\R)$ and with $(\rho,j)=(\rho_*,0)$ outside a compact set, from the identity for $\frac{\diff}{\diff y}I(\nu_y)$. We first give the facts about the logarithmic energy that this derivation uses, and then extend \eqref{halfplane-ineq} to all pairs of finite action on $\R^2$ by approximation.

\emph{The logarithmic energy.} For a signed measure $\sigma$ with compact support, total mass zero and a density in $L^2(\R)$, the variational form \eqref{log-energy} of $\lE(\sigma)$ agrees with the two expressions following \eqref{log-energy}. Indeed, by Plancherel's identity $\langle\sigma,\varphi\rangle=\frac1{2\pi}\int\hat\sigma\,\overline{\hat\varphi}\diff\omega$, the expression in braces in \eqref{log-energy} is maximized pointwise in $\omega$ by $\hat\varphi=\pi\hat\sigma/\lvert\omega\rvert$, which gives the last expression following \eqref{log-energy}; and the Fourier transform of $-\log\lvert z\rvert$ is $\pi/\lvert\omega\rvert$ on functions of mass zero, which gives the double integral. By \eqref{log-energy}, $\lE$ is nonnegative, convex and lower semicontinuous for vague convergence, as a supremum of vaguely continuous affine functions of $\sigma$. So is $I$, since the second term in \eqref{static-rate} is a supremum of vaguely continuous linear functions of $\nu$; and $I(\rho_*\diff z)=0$.

\emph{Pairs equal to $(\rho_*,0)$ outside a compact set.} Let $(\rho,j)$ be a pair of finite action on $\R^2$ with $y\mapsto(\rho(y,\cdot)-\rho_*,j(y,\cdot))$ smooth from $\R$ to $L^3(\R)\times L^{3/2}(\R)$ and with $(\rho,j)=(\rho_*,0)$ outside $[-Y,Y]^2$, and let $\bar{\rho}_y=\rho(y,\cdot)-\rho_*$. For each $y$, $\bar{\rho}_y$ and $j(y,\cdot)$ vanish outside $[-Y,Y]$, and $\bar{\rho}_y$ lies in $L^2(\R)\cap L^3(\R)$.
Moreover $\int\bar{\rho}_y\diff z=0$, since $\frac{\diff}{\diff y}\int\bar{\rho}_y\diff z=-\int\partial_zj\diff z=0$ and $\bar{\rho}_y=0$ for $\lvert y\rvert>Y$. On functions of mass zero supported in $[-Y,Y]$ we have $\lvert\widehat{\bar{\rho}}_y(\omega)\rvert\le C\lvert\omega\rvert\,\|\bar{\rho}_y\|_2$ near $\omega=0$, and Plancherel's theorem controls the high frequencies, so $\lE(\bar{\rho}_y)$ is finite and differentiable in $y$, and it is given by the double integral following \eqref{log-energy}. In the derivative of this double integral, the integration by parts in $z$ of Section~\ref{ss:plane} is carried out first with $\log\lvert z-z'\rvert$ replaced by $\frac12\log((z-z')^2+\eta^2)$, and then $\eta\to0$.

\begin{proof}[Proof of the first assertion of Proposition~\ref{thm:halfplane}]
Let $(\rho,j)$ be a pair of finite action on $\R^2$, with slices $\nu_y$. By Lemma~\ref{P:lem:lda-localization}, followed by convolution in $y$ with mollifiers whose width tends to $0$, there are pairs $(\rho_n,j_n)$ of finite action, smooth in $y$ and equal to $(\rho_*,0)$ outside a compact set, such that $\Bulk(\rho_n,j_n)\to\Bulk(\rho,j)$, $\rho_n\to\rho$ weakly in $L^3_{\rm loc}$, $j_n\to j$ weakly in $L^{3/2}_{\rm loc}$, and the slices $\nu^n_y$ of $(\rho_n,j_n)$ converge vaguely to $\nu_y$ for every $y$. Convolution in $y$ makes $y\mapsto(\rho_n(y,\cdot)-\rho_*,j_n(y,\cdot))$ smooth in $L^3(\R)\times L^{3/2}(\R)$, since the compactly supported perturbations before convolution belong to $L^3(\R^2)\times L^{3/2}(\R^2)$. It does not increase the action, by Jensen's inequality, as in the proof of Lemma~\ref{P:lem:lda-localization}. By the argument of Section~\ref{ss:plane}, \eqref{halfplane-ineq} holds for each pair $(\rho_n,j_n)$.

Fix $y$. We show that $\Bulk_{(-\infty,y]}(\rho_n,j_n)\to\Bulk_{(-\infty,y]}(\rho,j)$ and $\Bulk_{[y,\infty)}(\rho_n,j_n)\to\Bulk_{[y,\infty)}(\rho,j)$. By Lemma~\ref{lem:compact} with $A=(-\infty,y]$, every subsequence has a further subsequence along which the restrictions of $(\rho_n,j_n)$ to $A\times\R$ converge to a pair $(\rho',j')$ of finite action on $A\times\R$, with $\Bulk_A(\rho',j')\le\liminf\Bulk_A(\rho_n,j_n)$. Then $\rho'=\rho$ on $A\times\R$, because $\rho_n\to\rho$ weakly in $L^3_{\rm loc}$, and $j'=j$ there, by Lemma~\ref{lem:pairs}\textup{(ii)}. Hence $\Bulk_{(-\infty,y]}(\rho,j)\le\liminf\Bulk_{(-\infty,y]}(\rho_n,j_n)$, and in the same way $\Bulk_{[y,\infty)}(\rho,j)\le\liminf\Bulk_{[y,\infty)}(\rho_n,j_n)$. The sum of the two actions is $\Bulk$, which converges, so each of them converges.

Since $I$ is lower semicontinuous and $\nu^n_y\to\nu_y$ vaguely, \eqref{halfplane-ineq} for $(\rho_n,j_n)$ gives
\[
 \frac12I(\nu_y)\le\liminf_{n\to\infty}\frac12I(\nu^n_y)\le\lim_{n\to\infty}\Bulk_{(-\infty,y]}(\rho_n,j_n)=\Bulk_{(-\infty,y]}(\rho,j),
\]
and in the same way $\frac12I(\nu_y)\le\Bulk_{[y,\infty)}(\rho,j)$.
\end{proof}
\section{The Laplace principle}\label{P:app:lda-laplace}

In this appendix we prove Lemma~\ref{lem:weighted}, the rest of Theorem~\ref{thm:laplace-full}, Corollary~\ref{cor:tilt} and Lemma~\ref{lem:stability}.

\begin{proof}[Proof of Lemma~\ref{lem:weighted}]
\emph{The bound \eqref{weighted-action}.} We first show that, for $\rho\ge0$,
\begin{equation}\label{P:eq:lda-weighted-pointwise}
 \kappa U\rho-g_t(z,\rho)\le\frac\kappa{\sqrt{4\pi s}}e^{s\kappa M}e^{-sz/t}U.
\end{equation}
By \eqref{fp}, $(u+\kappa U)\rho-\frac{\pi^2}3\rho^3\le\fp(u+\kappa U)$ for $u\in\R$, and $g_t(z,\rho)=\frac{\pi^2}3\rho^3+\frac zt\rho+\fp(-z/t)$ by the second form of the pressure in \eqref{pressure}. With $u=-z/t$ this gives
\[
 \kappa U\rho-g_t(z,\rho)\le\fp(-z/t+\kappa U)-\fp(-z/t)\le\kappa U\,\fp'(-z/t+\kappa U),
\]
since $\fp'(u)=\pi^{-1}\sqrt{u_+}$ is nondecreasing. Since also $\fp'(u)\le(4\pi s)^{-1/2}e^{su}$ and $U\le M$, this proves \eqref{P:eq:lda-weighted-pointwise}. Integrating \eqref{P:eq:lda-weighted-pointwise} over $\R^2$, and using $j^2/(4\rho)\ge0$ in \eqref{action}, gives \eqref{weighted-action}.

\emph{Finitely many lines.} We now prove \eqref{weighted} with the Airy lines replaced by $N$ lines, for $U\ge0$ smooth with compact support in $(y_1,y_2)\times\R$. Let $-a_1>-a_2>\cdots$ be the zeros of $\Ai$, and let $H_N$ be the operator
\[
 H_N=-\varepsilon^2\partial_z^2+z/t
\]
on $(-\varepsilon^{2/3}t^{1/3}a_N,\infty)$ with the Dirichlet condition at the left end. Its eigenvalues are $\varepsilon^{2/3}t^{-2/3}(a_j-a_N)$, $j\ge1$, with eigenfunctions proportional to $\Ai(\varepsilon^{-2/3}t^{-1/3}z+a_N-a_j)$; in particular its $N$th eigenvalue is $0$. For a self-adjoint operator $A$ that is bounded below and has a discrete spectrum, write $E_N(A)$ for the sum of its $N$ lowest eigenvalues. Let $\Psi_N$ be the normalized Slater determinant of the first $N$ eigenfunctions of $H_N$, on the chamber $z_1>\cdots>z_N$, and let $L_1>\cdots>L_N$ be the stationary diffusion obtained by the ground-state transform with $\Psi_N$ from the evolution in $y$ generated by $-\varepsilon^{-1}\bigl(\sum_{i=1}^NH_N^{(i)}-E_N(H_N)\bigr)$, where $H_N^{(i)}$ acts on $z_i$. Its occupation measure is $\rho_{\varepsilon,N}=\varepsilon\sum_{i\le N}\diff y\,\delta_{L_i(y)}(\diff z)$.

By the Feynman--Kac formula and conjugation by $\Psi_N$, $\E\exp\{\kappa\varepsilon^{-2}\langle U,\rho_{\varepsilon,N}\rangle\}$ is the matrix element between $\Psi_N$ and itself of the evolution from $y_1$ to $y_2$ generated by
\[
 -\varepsilon^{-1}\Bigl[\sum_{i=1}^N(H_N-\kappa U_y)^{(i)}-E_N(H_N)\Bigr],\qquad U_y=U(y,\cdot).
\]
On antisymmetric functions the sum $\sum_i(H_N-\kappa U_y)^{(i)}$ is bounded below by $E_N(H_N-\kappa U_y)$. The matrix element is at most the norm of the evolved state, and differentiating the squared norm of the evolved state in $y$ therefore gives
\[
 \varepsilon^2\log\E\exp\bigl\{\kappa\varepsilon^{-2}\langle U,\rho_{\varepsilon,N}\rangle\bigr\}
 \le\varepsilon\int_{y_1}^{y_2}\bigl[E_N(H_N)-E_N(H_N-\kappa U_y)\bigr]\diff y.
\]
Next we bound the integrand. Let $A=H_N-\kappa U_y$. Since $A\le H_N$, the $N$ lowest eigenvalues of $A$ are nonpositive, by the min--max principle, so the orthogonal projection $P$ on their eigenfunctions satisfies $P\le e^{-sA}$.
Using the range of $P$ as a trial space for $H_N$ gives $E_N(H_N)\le\operatorname{Tr}(PH_N)=E_N(A)+\kappa\operatorname{Tr}(PU_y)$, and therefore
\[
 E_N(H_N)-E_N(H_N-\kappa U_y)\le\kappa\int_\R U_y(z)\,e^{-sA}(z,z)\diff z.
\]
By the Feynman--Kac formula, $e^{-sA}(z,z)$ is $(4\pi\varepsilon^2s)^{-1/2}$ times an expectation over a Brownian bridge from $z$ to $z$ of duration $s$ and diffusion coefficient $2\varepsilon^2$, killed at the Dirichlet boundary. Dropping the killing and using $U_y\le M$ gives
\[
 e^{-sA}(z,z)\le(4\pi\varepsilon^2s)^{-1/2}\exp\Bigl\{s\kappa M-\frac{sz}t+\frac{\varepsilon^2s^3}{12t^2}\Bigr\},
\]
because the integral of a standard Brownian bridge of duration $s$ has variance $s^3/12$. The last two bounds and the bound for the logarithm prove \eqref{weighted} for $\rho_{\varepsilon,N}$, uniformly in $N$.

\emph{The Airy lines.} In the notation of Dimitrov and Serio \cite{DimitrovSerio}, the lines $L_i$ have the law of $\varepsilon^{2/3}t^{1/3}[X_i^N(2\varepsilon^{-1/3}t^{-2/3}y)-a_N]$, since under $z=\varepsilon^{2/3}t^{1/3}(x-a_N)$ the operator $\varepsilon^{-1}H_N$ is $\varepsilon^{-1/3}t^{-2/3}(-\partial_x^2+x-a_N)$. By their Theorem~1, and since $a_N-(3\pi N/2)^{2/3}\to0$ \cite[Sec.~9.9]{DLMF}, for each $k$ the lines $L_1,\dots,L_k$ converge in distribution as $N\to\infty$, uniformly on compact intervals, to the Airy lines $\Aib^\varepsilon_1,\dots,\Aib^\varepsilon_k$. For $N\ge k$,
\[
 \exp\Bigl\{\kappa\varepsilon^{-1}\sum_{i\le k}\int_\R U\bigl(y,L_i(y)\bigr)\diff y\Bigr\}\le\exp\bigl\{\kappa\varepsilon^{-2}\langle U,\rho_{\varepsilon,N}\rangle\bigr\},
\]
because $U\ge0$, and the left side is a bounded continuous function of the paths $L_1,\dots,L_k$. Letting $N\to\infty$ shows that $\varepsilon^2$ times the logarithm of the same exponential moment for the first $k$ Airy lines is at most the right side of \eqref{weighted}, and letting $k\to\infty$ gives \eqref{weighted}, by monotone convergence.

\emph{Measurable $U$.} Let $U$ be measurable with $0\le U\le M$, and suppose first that $U$ vanishes outside a compact set. Mollifying $U$ gives functions $U_n\in C_c^\infty(\R^2)$ with $0\le U_n\le M$ that vanish outside one compact set $K$ and converge to $U$ in $L^1(\R^2)$ and almost everywhere. The mean of $\rho_\varepsilon$ has a locally bounded density, since at each $y$ the points $\Aib_i(y)$ form the Airy point process, which has a continuous one-point density. Hence, almost surely, $\rho_\varepsilon(K)<\infty$ and $U_n\to U$ $\rho_\varepsilon$-almost everywhere, so that $\langle U_n,\rho_\varepsilon\rangle\to\langle U,\rho_\varepsilon\rangle$ by dominated convergence. Fatou's lemma and \eqref{weighted} for the $U_n$ then give \eqref{weighted} for $U$. For general $U$, apply this to $U\mathbf 1_{[-n,n]^2}$ and let $n\to\infty$, by monotone convergence.
\end{proof}

 To extend Theorem~\ref{thm:laplace-full} from $U\in C_c(\R^2)$ to measurable potentials, we approximate in $L^1(e^{-z/t}\diff y\,\diff z)$. Under a common bound and a common parabolic support restriction, the following estimate makes this approximation uniform in $0\le\varepsilon\le1$.

\begin{lemma}\label{P:lem:lda-equicontinuity}
Let $c_0>0$ and $C_0,M<\infty$. There is a constant $C$, which depends only on $t$, $c_0$, $C_0$ and $M$, such that
\begin{equation}\label{P:eq:lda-equicontinuity}
 \lvert F_\varepsilon(U)-F_\varepsilon(\tilde U)\rvert\le C\delta+e^{2M/\delta+1/(12t^2)}\int_{\R^2}e^{-z/t}\lvert U-\tilde U\rvert\diff y\,\diff z
\end{equation}
for $0\le\varepsilon\le1$, $0<\delta\le\frac12$ and all measurable functions $U$, $\tilde U$ on $\R^2$ that are bounded by $M$ and vanish outside $\{z\ge c_0y^2-C_0\}$.
\end{lemma}

\begin{proof}
We first show that $F_\varepsilon(U)$ is finite, for $U$ as in the lemma and $\varepsilon>0$; this is the first assertion of Theorem~\ref{thm:laplace-full}. By \eqref{weighted} applied to $\lvert U\rvert$ with $\kappa=1$ and $s=1$, $\E\exp\{\varepsilon^{-2}\langle\lvert U\rvert,\rho_\varepsilon\rangle\}<\infty$, because $e^{-z/t}$ is integrable on $\{z\ge c_0y^2-C_0\}$. Hence $\langle\lvert U\rvert,\rho_\varepsilon\rangle$ is finite almost surely, and $0<\E\exp\{-\varepsilon^{-2}\langle U,\rho_\varepsilon\rangle\}<\infty$. For $\varepsilon=0$, $F_0(U)$ is finite by Lemma~\ref{lem:minimizer}.

Next we bound $F_\varepsilon$ from below at nonpositive potentials. Let $D$ be measurable, with $0\le D\le2M$, and $D=0$ outside $\{z\ge c_0y^2-C_0\}$. For $0\le\varepsilon\le1$ and $\kappa>0$,
\begin{equation}\label{P:eq:lda-weighted-F}
 -F_\varepsilon(-\kappa D)\le\kappa e^{2\kappa M+1/(12t^2)}\int_{\R^2}e^{-z/t}D\,\diff y\,\diff z.
\end{equation}
For $\varepsilon>0$ the left side is $\varepsilon^2\log\E\exp\{\kappa\varepsilon^{-2}\langle D,\rho_\varepsilon\rangle\}$, and \eqref{P:eq:lda-weighted-F} is \eqref{weighted} with $s=1$ and $2M$ in place of $M$. For $\varepsilon=0$ it is \eqref{weighted-action} with the same choices, since $-F_0(-\kappa D)$ is the supremum of $\kappa\int D\rho-\Bulk(\rho,j)$ over the pairs of finite action.

The functions $F_\varepsilon$, $0\le\varepsilon\le1$, are concave and nondecreasing in the potential, and vanish at $0$: for $\varepsilon>0$ by H\"older's inequality, and for $\varepsilon=0$ because $F_0$ is an infimum of affine nondecreasing functions of the potential and $F_0(0)=\Bulk(\rho_*,0)=0$. Write $\tilde U=(1-\delta)\frac U{1-\delta}+\delta\frac{\tilde U-U}\delta$. Concavity, then monotonicity and \eqref{P:eq:lda-weighted-F} with $\kappa=1/\delta$ and $D=\lvert\tilde U-U\rvert$, give
\begin{align*}
 F_\varepsilon(\tilde U)&\ge(1-\delta)F_\varepsilon\Bigl(\frac U{1-\delta}\Bigr)+\delta F_\varepsilon\Bigl(-\frac{\lvert\tilde U-U\rvert}\delta\Bigr)\\
 &\ge(1-\delta)F_\varepsilon\Bigl(\frac U{1-\delta}\Bigr)-e^{2M/\delta+1/(12t^2)}\int_{\R^2}e^{-z/t}\lvert\tilde U-U\rvert\diff y\,\diff z.
\end{align*}

It remains to compare $(1-\delta)F_\varepsilon(U/(1-\delta))$ with $F_\varepsilon(U)$. Let $C_1$ be $3Me^{6M+1/(12t^2)}$ times the integral of $e^{-z/t}$ over $\{z\ge c_0y^2-C_0\}$. For $\lvert\lambda\rvert\le3$, monotonicity and \eqref{P:eq:lda-weighted-F} with $\kappa=3$ and $D=M\mathbf 1_{\{z\ge c_0y^2-C_0\}}$ give $F_\varepsilon(\lambda U)\ge-C_1$, and concavity gives $F_\varepsilon(\lambda U)\le-F_\varepsilon(-\lambda U)\le C_1$. The concave function $\lambda\mapsto F_\varepsilon(\lambda U)$ is therefore bounded by $C_1$ on $[-3,3]$, and its difference quotients on $[1,2]$ lie in $[-2C_1,2C_1]$. Since $1/(1-\delta)-1\le2\delta$, it follows that $(1-\delta)F_\varepsilon(U/(1-\delta))\ge F_\varepsilon(U)-5C_1\delta$. Inserting this bound in the last display, and exchanging $U$ and $\tilde U$, proves \eqref{P:eq:lda-equicontinuity} with $C=5C_1$.
\end{proof}

\begin{proof}[Proof of Theorem~\ref{thm:laplace-full}]
Let $c_0$, $C_0$ and $M$ be as in the theorem. That $F_\varepsilon(U)$ is finite was shown at the start of the proof of Lemma~\ref{P:lem:lda-equicontinuity}.

\emph{Continuity of $F_0$.} For functions bounded by $M$ that vanish outside $\{z\ge c_0y^2-C_0\}$, convergence in $L^1_{\rm loc}(\R^2)$ implies convergence in the distance $\int e^{-z/t}\lvert U-\tilde U\rvert\diff y\,\diff z$, since $e^{-z/t}$ is integrable on that set. Hence \eqref{P:eq:lda-equicontinuity} with $\varepsilon=0$, and then $\delta\to0$, shows that $F_0$ is continuous for the convergence in $L^1_{\rm loc}(\R^2)$.

\emph{Convergence.} Next we show that $F_\varepsilon(U)\to F_0(U)$. Mollifying $U\mathbf 1_{[-n,n]^2}$ at scale at most $1$ gives functions $U_n\in C_c^\infty(\R^2)$, bounded by $M$, that converge to $U$ in $L^1_{\rm loc}(\R^2)$ and vanish outside $\{z\ge c_0y^2/2-C_0-c_0-1\}$, as does $U$. Lemma~\ref{P:lem:lda-equicontinuity} with $c_0/2$ and $C_0+c_0+1$ in place of $c_0$ and $C_0$, and with its constant $C'$, gives, for $0<\varepsilon\le1$,
\[
 \lvert F_\varepsilon(U)-F_0(U)\rvert\le2C'\delta+2e^{2M/\delta+1/(12t^2)}\int_{\R^2}e^{-z/t}\lvert U_n-U\rvert\diff y\,\diff z+\lvert F_\varepsilon(U_n)-F_0(U_n)\rvert.
\]
The last term tends to $0$ as $\varepsilon\to0$, by the case $U_n\in C_c(\R^2)$ proved in Section~\ref{ss:laplace}. Letting then $n\to\infty$ and $\delta\to0$ proves $F_\varepsilon(U)\to F_0(U)$.

\emph{Uniformity in $U$.} Let $\mathcal U$ be a set of functions as in the theorem that is compact in $L^1_{\rm loc}(\R^2)$, let $\eta>0$, and choose $\delta\le\frac12$ with $C\delta\le\eta$, where $C$ is the constant of Lemma~\ref{P:lem:lda-equicontinuity}. Since $\mathcal U$ is compact also for the distance $\int e^{-z/t}\lvert U-\tilde U\rvert\diff y\,\diff z$, there are $U_1,\dots,U_m\in\mathcal U$ such that every $U\in\mathcal U$ satisfies $e^{2M/\delta+1/(12t^2)}\int e^{-z/t}\lvert U-U_i\rvert\diff y\,\diff z\le\eta$ for some $i$. For $0<\varepsilon\le1$, \eqref{P:eq:lda-equicontinuity} at $\varepsilon$ and at $0$ then gives $\lvert F_\varepsilon(U)-F_0(U)\rvert\le4\eta+\max_{1\le i\le m}\lvert F_\varepsilon(U_i)-F_0(U_i)\rvert$, and the maximum tends to $0$.

\emph{Uniformity in $t$.} Let $\Theta\subset(0,\infty)$ be compact, with $t_1=\min\Theta$. Write $F^{(1)}_\varepsilon$ for $F_\varepsilon$ at the parameter $1$ in place of $t$, and let $U^{(1)}_t(y,z)=t^{2/3}U(t^{2/3}y,t^{1/3}z)$. By \eqref{scaled}, $\Aib_i^\varepsilon(t^{2/3}y)$ at the parameter $t$ equals $t^{1/3}\Aib_i^\varepsilon(y)$ at the parameter $1$, so the substitution $y\mapsto t^{2/3}y$ in \eqref{free-energy} gives $F_\varepsilon(U)=F^{(1)}_\varepsilon(U^{(1)}_t)$ for $\varepsilon>0$; the convergence at the parameters $t$ and $1$ gives the same identity for $\varepsilon=0$. For $t\in\Theta$ and $U\in\mathcal U$ the functions $U^{(1)}_t$ are bounded by $M\max_\Theta t^{2/3}$, vanish outside $\{z\ge c_0t_1y^2-\lvert C_0\rvert t_1^{-1/3}\}$, and depend continuously on $(t,U)\in\Theta\times\mathcal U$ in $L^1_{\rm loc}(\R^2)$, so they form a set that is compact in $L^1_{\rm loc}(\R^2)$. The uniformity in $U$ at the parameter $1$ therefore gives the uniformity for $t\in\Theta$ and $U\in\mathcal U$.
\end{proof}

\begin{proof}[Proof of Corollary~\ref{cor:tilt}]
Let $\mathcal F$ be the complement of the interior of $O$, a closed set that does not contain $\rho_U\,\diff y\,\diff z$. By the definition of $\PP^U_\varepsilon$ and of $F_\varepsilon$,
\[
 \varepsilon^2\log\PP^U_\varepsilon\{\rho_\varepsilon\in\mathcal F\}
 =\varepsilon^2\log\E\bigl[\exp\{-\varepsilon^{-2}\langle U,\rho_\varepsilon\rangle\};\ \rho_\varepsilon\in\mathcal F\bigr]+F_\varepsilon(U).
\]
The upper bound of Varadhan's lemma, for the large deviation principle of Theorem~\ref{thm:ldp} and the closed set $\mathcal F$, bounds the limsup of the first term on the right by $-\inf_{\mathcal F}\{\Bulk(\mu)+\langle U,\mu\rangle\}$; the moment bound that it requires is \eqref{weighted} applied to $\lvert U\rvert$ with $\kappa>1$. Since $F_\varepsilon(U)\to F_0(U)$, and since $\rho_\varepsilon\notin O$ implies $\rho_\varepsilon\in\mathcal F$,
\[
 \limsup_{\varepsilon\to0}\varepsilon^2\log\PP^U_\varepsilon\{\rho_\varepsilon\notin O\}\le-\inf_{\mu\in\mathcal F}\bigl\{\Bulk(\mu)+\langle U,\mu\rangle-F_0(U)\bigr\}.
\]
The function $\Bulk(\mu)+\langle U,\mu\rangle-F_0(U)$ is nonnegative, its sublevel sets are compact, because those of $\Bulk$ are and $\lvert\langle U,\mu\rangle\rvert\le\frac12\Bulk(\mu)+C_U$ by \eqref{coercive}, and its only zero is $\rho_U\,\diff y\,\diff z$, by Lemma~\ref{lem:minimizer}. Its infimum on $\mathcal F$ is therefore attained, and strictly positive.
\end{proof}

\begin{proof}[Proof of the first assertion of Lemma~\ref{lem:stability}]
Let $(\rho,j)=(\rho_U,j_U)$ and $(\tilde\rho,\tilde j)=(\rho_{\tilde U},j_{\tilde U})$ be the minimizers, and let $0<s<1$. The pair $(1-s)(\rho,j)+s(\tilde\rho,\tilde j)$ satisfies \eqref{continuity}. By the second form of the pressure in \eqref{pressure}, $g_t(z,\rho)$ is $\frac{\pi^2}3\rho^3$ plus a function affine in $\rho$, and
\[
 (1-s)\rho^3+s\tilde\rho^3-\bigl((1-s)\rho+s\tilde\rho\bigr)^3=s(1-s)(\rho-\tilde\rho)^2\bigl((2-s)\rho+(1+s)\tilde\rho\bigr).
\]
Since $j^2/(4\rho)$ is convex in $(\rho,j)$, the action of this pair is therefore at most
\[
 (1-s)\Bulk(\rho,j)+s\Bulk(\tilde\rho,\tilde j)-\frac{\pi^2}3s(1-s)\int_{\R^2}(\rho-\tilde\rho)^2\bigl((2-s)\rho+(1+s)\tilde\rho\bigr)\diff y\,\diff z.
\]
The value $F_0(U)=\Bulk(\rho,j)+\int U\rho$ is at most the value of this pair in \eqref{F0}. Subtracting $(1-s)F_0(U)$, dividing by $s$ and letting $s\to0$ gives, by Fatou's lemma,
\[
 F_0(U)+\frac{\pi^2}3\int_{\R^2}(\rho-\tilde\rho)^2(2\rho+\tilde\rho)\diff y\,\diff z\le\Bulk(\tilde\rho,\tilde j)+\int_{\R^2}U\tilde\rho\,\diff y\,\diff z.
\]
Adding this inequality to the one with $(U,\rho,j)$ and $(\tilde U,\tilde\rho,\tilde j)$ exchanged gives the first inequality in \eqref{stability}. The second follows from the first by H\"older's inequality, since $(\rho+\tilde\rho)(\rho-\tilde\rho)^2\ge\lvert\rho-\tilde\rho\rvert^3$.
\end{proof}

\begin{proof}[Proof of the second assertion of Lemma~\ref{lem:stability}]
For $\lambda\in\R$ let $(\rho_\lambda,j_\lambda)$ be the minimizer for $U+\lambda U_1$ (Lemma~\ref{lem:minimizer}).

We first show that $\lambda\mapsto\int U_1\rho_\lambda$ is continuous.
The second inequality in \eqref{stability}, with $U+\lambda U_1$ and $U+\lambda'U_1$ in place of $U$ and $\tilde U$, and H\"older's inequality give
\[
 \Bigl\lvert\int_{\R^2}U_1\rho_\lambda\diff y\,\diff z-\int_{\R^2}U_1\rho_{\lambda'}\diff y\,\diff z\Bigr\rvert\le\pi^{-1}\|U_1\|_{3/2}\|(\lambda-\lambda')U_1\|_{3/2}^{1/2},
\]
which tends to $0$ as $\lambda'\to\lambda$.

Next we show that $\lambda\mapsto F_0(U+\lambda U_1)$ is differentiable, with the derivative \eqref{F0-derivative}.
By \eqref{F0}, $F_0(U+\lambda U_1)$ is the minimum of $\Bulk(\rho,j)+\int U\rho+\lambda\int U_1\rho$ over the pairs of finite action, attained at $(\rho_\lambda,j_\lambda)$.
Testing the minimum at $\lambda'$ with $(\rho_\lambda,j_\lambda)$, and the minimum at $\lambda$ with $(\rho_{\lambda'},j_{\lambda'})$, gives
\[
 (\lambda'-\lambda)\int_{\R^2}U_1\rho_{\lambda'}\diff y\,\diff z\le F_0(U+\lambda'U_1)-F_0(U+\lambda U_1)\le(\lambda'-\lambda)\int_{\R^2}U_1\rho_\lambda\diff y\,\diff z.
\]
By the continuity of $\lambda\mapsto\int U_1\rho_\lambda$, the two bounds differ by $o(\lvert\lambda'-\lambda\rvert)$ as $\lambda'\to\lambda$.
Therefore $\lambda\mapsto F_0(U+\lambda U_1)$ is differentiable, with the derivative $\int U_1\rho_\lambda$, which is continuous in $\lambda$.
\end{proof}
\section{Identification of the variational problems for KdV with signed initial data}\label{A:app:signed}
\begingroup\setlength{\emergencystretch}{4em}

Theorem~\ref{A:thm:signed-value} identifies the Airy free energy $F_0(t,r;V)$ in \eqref{F0} with $-\cJ(t,r;V)$ in \eqref{A:cJ} for bounded, compactly supported real $V$. Its proof at the end of Section~\ref{A:ss:signed} uses the two comparisons proved here. Each compares the potential $V-B\chi_R$ with the plateau $-B\chi_R$.

Let $V$ be supported in $I=[s_-,s_+]$, take $B>0$ with $V\le B$ almost everywhere, and fix $t>0$ and $r\in\R$. For the smooth cutoff $\chi_R$ chosen in the proof of Theorem~\ref{A:thm:signed-value}, we show that $F_0(t,r+Bt/2;V-B\chi_R)-F_0(t,r+Bt/2;-B\chi_R)$ tends to $F_0(t,r;V)$ as $R\to\infty$. For every cutoff family in Theorem~\ref{thm:signed}, Proposition~\ref{A:prop:reservoirs} identifies the spectral difference in \eqref{A:exact} for sufficiently large $R$ with the supremum of $\Phi_{t,r}(p)$ over $p\in\cD$ satisfying \eqref{A:bounds}. This supremum tends to $\cJ(t,r;V)$. These spectral assertions also hold at $t=0$. For each of the two nonpositive potentials $U$, Theorem~\ref{thm:ll} gives $F_0(t,r+Bt/2;U)=-\Jspec(t,r+Bt/2;U)$. Subtracting and taking the smooth-cutoff limit yields $F_0(t,r;V)=-\cJ(t,r;V)$.

\subsection{The two potentials in the spectral objective}\label{A:app:energy}

Let $\eta$ be a population of $V-B\chi_R$ with relative density $p$ (Definition~\ref{def:relative-density}). By \eqref{A:relative-density}, its marginal in the shifted energy $E=B-k^2$ is
\[
 \eta(\diff E,\R)=(c_R(E)+p(E))\,\diff E,
 \qquad c_R(E)=\sigma_{V-B\chi_R}^{E-B}((s_+,\infty)).
\]
The quadratic term of $\cL_{t,r+Bt/2}(\eta)$ in \eqref{Jspec} is $-\lEB(c_R+p)$ by \eqref{A:energy-B}. Since $V=0$ for $s>s_+$ and $\chi_R\le1$, \eqref{sigma-energy} gives $c_R(E)=0$ for $E\le0$. Thus the cross term in $-\lEB(c_R+p)$ is
\[
 -2\int_{-\infty}^B p(E)\left(\int_0^B G_B(E,E')\,c_R(E')\diff E'\right)\diff E.
\]
For $E<B$ put $k=\sqrt{B-E}$. Writing $\theta_R^0$ for the phase \eqref{phase} of $V-B\chi_R$, we use the identity
\begin{equation}\label{A:phase-plus}
 \theta_R^0(k,s_+)=ks_++\int_0^BG_B(E,E')\,c_R(E')\diff E',\qquad E<B,
\end{equation}
which we prove immediately after Lemma~\ref{A:lem:available}. At $\eta$-almost every $(E,s)$, Section~\ref{A:ss:signed} gives $\theta_R^0(k,s)=\theta_R^0(k,s_+)-\hyperlink{spectral-barrier-definition}{\beta_V(E,s)}$. Substitute this identity into the phase term of $\cL_{t,r+Bt/2}(\eta)$ in \eqref{Jspec}. Integrating the first term over $s$ gives $2\int_{-\infty}^B\theta_R^0(k,s_+)(c_R+p)(E)\diff E$. By \eqref{A:phase-plus}, its contribution $2\int_{-\infty}^B p(E)(\theta_R^0(k,s_+)-ks_+)\diff E$ cancels the displayed cross term. The coefficient of $2p(E)$ from the phase at $s_+$ and the terms $-(r+Bt/2)k+tk^3/3$ is therefore $(s_+-r-Bt/2)k+tk^3/3$. Lemma~\ref{A:lem:flat} proves the following identity for the functions $p^0_{t,r}$ and $\omega_{t,r}$ of \eqref{A:free}, with $\omega_{t,r}=0$ on $[0,B)$.
\begin{equation}\label{A:free-main}
 \int_0^BG_B(E,E')\,p^0_{t,r}(E')\diff E'=(s_+-r-Bt/2)k+\frac t3k^3-\omega_{t,r}(E)\,\mathbf 1\{E<0\},\qquad E<B.
\end{equation}

For $k,\lambda>0$ let $G(k,\lambda)=\log((k+\lambda)/|k-\lambda|)$, as in \eqref{tau-subsets}. Write $\lEG(\mu,\nu)=\iint G(k,\lambda)\,\mu(\diff k)\nu(\diff\lambda)$ and $\lEG(\mu)=\lEG(\mu,\mu)$. For positive measures the integrals take values in $[0,\infty]$. Define the transform
\begin{equation}\label{A:T}
 \cT\mu(u)=\int_{(\sqrt u,\infty)}\frac{\mu(\diff k)}{\sqrt{k^2-u}},\qquad u>0 .
\end{equation}
\begin{lemma}[Energy and potential]\label{A:lem:energy}
For locally finite signed measures $\mu,\nu$ on $(0,\infty)$ with $\lEG(|\mu|),\lEG(|\nu|)<\infty$, $\cT\mu$ and $\cT\nu$ exist almost everywhere and belong to $L^2(0,\infty)$, with
\begin{equation}\label{A:energy-CS}
 \lEG(\mu,\nu)=\int_0^\infty \cT\mu(u)\,\cT\nu(u)\diff u,\qquad
 |\lEG(\mu,\nu)|\le\lEG(\mu)^{1/2}\lEG(\nu)^{1/2}.
\end{equation}
For positive $\mu$ and every $k>0$,
\begin{equation}\label{A:potential}
 \int G(k,\lambda)\,\mu(\diff\lambda)
 =\int_0^{k^2}\frac{\cT\mu(u)}{\sqrt{k^2-u}}\diff u .
\end{equation}
For signed $\mu$, \eqref{A:potential} holds at every $k$ with $\int G(k,\lambda)\,|\mu|(\diff\lambda)<\infty$. If $\nu$ is supported in $(0,K]$ for some finite $K$ and $\lEG(\nu)=0$, then $\nu=0$.
\end{lemma}
\begin{proof}
Direct integration gives
\begin{equation}\label{A:abel-kernel}
 G(k,\lambda)=\int_0^{\min(k,\lambda)^2}
 \frac{\diff u}{\sqrt{k^2-u}\sqrt{\lambda^2-u}} .
\end{equation}
For positive measures Tonelli's theorem gives both identities. Applied to the total variations, the energy identity gives two square-integrable transforms. Cauchy--Schwarz and Fubini then give the signed identities and the inequality. If $\lEG(\nu)=0$, its transform is zero almost everywhere. For $w>0$, integrate this transform against $(u-w)^{-1/2}$ over $u>w$. Since $\int_w^{k^2}[(u-w)(k^2-u)]^{-1/2}\diff u=\pi$ for $k^2>w$, the result is $\pi\nu((\sqrt w,\infty))=0$. Fubini applies because $|\nu|((\sqrt w,K])<\infty$. These tails determine $\nu$.
\end{proof}

In particular for positive measures $\mu,\nu$,
\begin{equation}\label{A:triangle}
 \lEG(\mu)\le\lEG(\mu+\nu)\le
 \big(\lEG(\mu)^{1/2}+\lEG(\nu)^{1/2}\big)^2 .
\end{equation}
To apply $\cT$ from \eqref{A:T} to a measure in the energy variable $E$, first push the measure forward under $k=\sqrt{B-E}$, then apply $\cT$ to the resulting measure in $k$. A density $p(E)\diff E$ becomes $2k\,p(B-k^2)\diff k$. For signed densities $p$ and $q$ of finite absolute energy, define the mixed energy by polarization of \eqref{A:energy-B}, $\lEB(p,q)=\tfrac14\bigl(\lEB(p+q)-\lEB(p-q)\bigr)$. Since $G_B(E,E')=G(\sqrt{B-E},\sqrt{B-E'})$, the energy is preserved and
\begin{equation}\label{A:T-energy}
 \cT p(u)=\int_{-\infty}^{B-u}\frac{p(E)}{\sqrt{B-u-E}}\diff E .
\end{equation}

We apply the following lemma to the two potentials $-B\chi_R\mathbf 1_{(s_+,\infty)}$ and $V-B\chi_R$, where $-B\chi_R$ is the plateau of Theorem~\ref{thm:signed}.

\begin{lemma}[Potential of the available states]\label{A:lem:available}
Let $V\le0$ be bounded, measurable and supported in a bounded interval $I_V$. The $k$-marginal $\bar\sigma_V$ of \eqref{sigma} has potential
\begin{equation}\label{A:capacity-potential}
 \int G(k,\lambda)\,\bar\sigma_V(\diff\lambda)
 =\int_{I_V}\big(k-\sqrt{(k^2+V(s))_+}\big)\diff s\le |I_V|k .
\end{equation}
Its mass and its moments of orders one and three are
\begin{equation}\label{A:moments}
 \int\bar\sigma_V=\pi^{-1}\int\sqrt{-V},\qquad
 \int k\,\bar\sigma_V(\diff k)=-\tfrac14\int V,\qquad
 \int k^3\,\bar\sigma_V(\diff k)=\tfrac3{16}\int V^2 ,
\end{equation}
where the integrals on the right are over position $s$. In particular $\lEG(\bar\sigma_V)\le -|I_V|\int V/4$.
\end{lemma}
\begin{proof}
For depth $v>0$, let $d_v(k)=k/(\pi\sqrt{v-k^2})$ for $0<k<\sqrt v$ and zero elsewhere, and put $d_0=0$. Equation~\eqref{sigma} gives $\bar\sigma_V(\diff k)=(\int_{I_V}d_{-V(s)}(k)\diff s)\diff k$. Identify $d_v$ with the measure $d_v(k)\diff k$. In \eqref{A:T}, substituting $k^2=u+(v-u)\sin^2\theta$ gives $\cT d_v$; hence \eqref{A:potential} and \eqref{A:energy-CS} give, for $v,w>0$,
\begin{equation}\label{A:slice}
 \cT d_v=\tfrac12\mathbf1_{(0,v)},\qquad
 \int G(k,\lambda)d_v(\lambda)\diff\lambda=k-\sqrt{(k^2-v)_+},
 \qquad \lEG(d_v,d_w)=\tfrac14\min(v,w).
\end{equation}
Set $v=-V(s)$ in the second identity of \eqref{A:slice} and integrate over $I_V$. Tonelli gives \eqref{A:capacity-potential}. Substituting $k=\sqrt v\sin\theta$ in $\int_0^{\sqrt v}k^j d_v(k)\diff k$ for $j=0,1,3$ gives $\sqrt v/\pi$, $v/4$ and $3v^2/16$. Integration over $s$ gives \eqref{A:moments}, and integrating the potential bound against $\bar\sigma_V$ gives the energy bound.
\end{proof}

\begin{proof}[Proof of \eqref{A:phase-plus}]
Apply \eqref{A:capacity-potential} to $U(s)=-B\chi_R(s)\mathbf1_{\{s>s_+\}}$. Under $\lambda\mapsto E'=B-\lambda^2$, \eqref{sigma-energy} gives $\bar\sigma_U$ the density $c_R(E')$, since its states have $s>s_+$ and $U=V-B\chi_R$ there. Thus the left side is the $G_B$-integral in \eqref{A:phase-plus}. The right side is $\int_{s_+}^\infty(k-\sqrt{(k^2-B\chi_R(s))_+})\diff s=\theta_R^0(k,s_+)-ks_+$ by \eqref{phase}.
\end{proof}

\begin{lemma}[Potential of the flat reference density]\label{A:lem:flat}
For the density $p^0_{t,r}$ and function $\omega_{t,r}$ in \eqref{A:free}, the potential identity \eqref{A:free-main} holds for every $r,t\in\R$. More precisely, put $\ell_{t,r}(u)=(s_+-r)/2+t(u-B)/4$ for $u>0$. Then
\begin{align}
 \cT p^0_{t,r}(u)&=\ell_{t,r}(u)\mathbf1_{(0,B)}(u),\label{A:free-T}\\
 \int_B^{k^2}\frac{\ell_{t,r}(u)}{\sqrt{k^2-u}}\diff u
 &=\omega_{t,r}(B-k^2),\qquad k^2>B,\label{A:free-omega}\\
 \lEB(|p^0_{t,r}|)&\le\tfrac B4\big(|s_+-r-tB|+|t|B\big)^2.\label{A:free-energy}
\end{align}
\end{lemma}
\begin{proof}
By \eqref{A:free}, $2k\,p^0_{t,r}(B-k^2)=(s_+-r-tB+tk^2)d_B(k)$. For $0<u<B$, put $k^2=u+(B-u)\sin^2\theta$ in \eqref{A:T} to obtain $\cT(k^2d_B)(u)=\pi^{-1}\int_0^{\pi/2}(u+(B-u)\sin^2\theta)\diff\theta=(u+B)/4$. For $u\ge B$, $\cT(k^2d_B)(u)=\cT d_B(u)=0$. Linearity and \eqref{A:slice} now give \eqref{A:free-T}. The absolute value of the density in $k$ is bounded by $(|s_+-r-tB|+|t|B)d_B(k)$. Since $G\ge0$ and $\lEG(d_B)=B/4$ by \eqref{A:slice}, this gives \eqref{A:free-energy}. The same domination and $\int G(k,\lambda)d_B(\lambda)\diff\lambda\le k$ from \eqref{A:slice} give a finite potential for $|p^0_{t,r}|$ at every $k>0$. Integrating the affine function $\ell_{t,r}$ against $(k^2-u)^{-1/2}$ over $(0,k^2)$ gives $(s_+-r-Bt/2)k+tk^3/3$. When $k^2>B$, the part over $(B,k^2)$ equals $(s_+-r)\sqrt{k^2-B}+t(k^2-B)^{3/2}/3$, exactly \eqref{A:free-omega}. By \eqref{A:potential} the integral over $(0,\min(B,k^2))$ is the potential of $p^0_{t,r}$. This proves \eqref{A:free-main}.
\end{proof}

\subsection{Comparing a plateau with its perturbation}\label{A:app:plateau}

Fix $t>0$, $r\in\R$, $B>0$ and a real $V\in L^\infty(\R)$ supported in $I=[s_-,s_+]$. We use the smooth cutoff of the proof of Theorem~\ref{A:thm:signed-value}. Here $R$ denotes its dilation length (called $R+\max(|s_-|,|s_+|)$ there), so $\chi_R(x)=\chi(x/R)$. The function $\chi$ equals $1$ on $[-1,1]$ and $0$ outside $[-2,2]$, is nondecreasing on $[-2,-1]$ and nonincreasing on $[1,2]$. We prove the following limit at the end of this subsection.
\begin{equation}\label{A:plateau}
 \lim_{R\to\infty}
 \bigl[F_0(t,r+Bt/2;V-B\chi_R)-F_0(t,r+Bt/2;-B\chi_R)\bigr]=F_0(t,r;V).
\end{equation}
For bounded measurable $U$ vanishing below a parabola $z=c_0y^2-C_0$, $c_0>0$, the primal formula \eqref{F0} minimizes $\Bulk(\rho,j)+\int_{\R^2}U\rho\,\diff y\diff z$ over measurable pairs $(\rho,j)$ with $\rho\ge0$, $\partial_y\rho+\partial_z j=0$ in distributions and finite action \eqref{action}. The dual formula \eqref{dual} takes the supremum over
$h\in C_c^\infty(\R^2)$ of the functional in \eqref{dual-def},
\[
 \Xi_{U,h}=\partial_y h+(\partial_z h)^2-z/t-U,\qquad
 \cP_U(h)=\int_{\R^2}\{\fp(-z/t)-\fp(\Xi_{U,h})\}\diff y\diff z,
\]
where $\fp(u)=2(u_+)^{3/2}/(3\pi)$ by \eqref{fp}. At any point where $U=-B$ and $h$ agrees locally with $-By/2$, substitution in $\Xi_{U,h}$ gives $-B/2-z/t+B=-(z-Bt/2)/t$. Only the values $U=-B$, $\partial_y h=-B/2$ and $\partial_z h=0$ at the point enter this identity. If these conditions hold at $(y,z+Bt/2)$, then $\Xi_{U,h}(y,z+Bt/2)=-z/t$. At that point the integrand of \eqref{gap} for density $\rho$ and current $j$ is $j^2/(4\rho)+g_t(z,\rho)$, where $g_t(z,\rho)=\pi^2\rho^3/3+(z/t)\rho+\fp(-z/t)$ by \eqref{pressure}. It vanishes for $\rho=\rho_*(z)$ and $j=0$, where
$\rho_*(z)=\sqrt{(-z/t)_+}/\pi$ by \eqref{rhostar}.

Put $s=y^2/t-z$. The plateau in the variables of the action is
\[
 U_R(y,z)=-B\chi_R(r+Bt/2+s).
\]
Recall that $V_{t,r}(y,z)=V(r+s)$ and $F_0(t,r;V)=F_0(V_{t,r})$.
The perturbed plateau is $U_R+V_{t,r+Bt/2}$, where
\[
 V_{t,r+Bt/2}(y,z+Bt/2)=V_{t,r}(y,z).
\]
The supports of $\chi_R$ and $V$ lie in $[-2R,2R]$ and $I$, respectively. Thus $U_R$ and $U_R+V_{t,r+Bt/2}$ both vanish below $z=y^2/t+r+Bt/2-\max(2R,s_+)$, as required by \eqref{F0} and \eqref{dual}. In this subsection $C$ denotes a finite constant
independent of $R$, whose value may change between inequalities.

\begin{lemma}[Comparison by local translation]\label{A:local-comparison}
Suppose that $h_R\in C_c^\infty(\R^2)$ and finite-action pairs $(\hat\rho_R,\hat j_R)$, defined for all sufficiently large $R$, satisfy the following conditions.
\begin{enumerate}[label=\textup{(\roman*)}]
\item For each compact $D\subset\R^2$ there is a neighbourhood of $D$ on which, for all sufficiently large $R$, $U_R=-B$, $h_R=-By/2$ and
$(\hat\rho_R,\hat j_R)=(\rho_*(z-Bt/2),0)$.
\item For $z\ge Bt/2$, $(\hat\rho_R,\hat j_R)=(0,0)$. There is a constant $K\ge0$ independent of $R$ such that
$\Xi_{U_R,h_R}(y,z+Bt/2)\le K-z/t$ for all $(y,z)$.
\item The integrated gap satisfies
$\Bulk(\hat\rho_R,\hat j_R)+\int U_R\hat\rho_R-\cP_{U_R}(h_R)\le C/R$.
\end{enumerate}
Then the plateau comparison \eqref{A:plateau} holds.
\end{lemma}
\begin{proof}
Write $T(y,z)=(y,z+Bt/2)$. For a fixed compact $D$ and all large $R$, condition \textup{(i)} on $T(D)$ gives $(\partial_z h_R)\circ T=0$ and $\Xi_{U_R,h_R}\circ T=-z/t$ for $(y,z)\in D$. The integrand of \eqref{gap} there is $j^2/(4\rho)+g_t(z,\rho)$. Evaluating \eqref{dual} at $h_R$ and \eqref{F0} at $(\hat\rho_R,\hat j_R)$, then applying \textup{(iii)}, gives
$\cP_{U_R}(h_R)\le F_0(U_R)\le\cP_{U_R}(h_R)+C/R$.

\emph{Lower bound.}
Fix $h\in C_c^\infty(\R^2)$. Using $K$ from \textup{(ii)}, set $L=t(K+\|V\|_\infty+1)$ and take a compact rectangle $D$ containing
the support of $h$ and the set
$\{(y,z): y^2/t+r-s_+\le z\le L\}$. This latter set is bounded and
contains every point with $V_{t,r}\ne0$ and $z\le L$, up to a null set.
For $R$ large define $h^{\rm trial}(y,z)=h_R(y,z)+h(y,z-Bt/2)$.
On $D$, $\Xi_{U_R,h_R}\circ T=-z/t$. Substituting $h^{\rm trial}$ gives $\Xi_{U_R+V_{t,r+Bt/2},h^{\rm trial}}\circ T=\Xi_{V_{t,r},h}$ there, since $(\partial_z h_R)\circ T=0$ and $V_{t,r+Bt/2}\circ T=V_{t,r}$. Outside $D$ the derivatives of $h$ vanish. Where also $V_{t,r}=0$, $\Xi_{U_R+V_{t,r+Bt/2},h^{\rm trial}}\circ T=\Xi_{U_R,h_R}\circ T$, and $\Xi_{V_{t,r},h}=-z/t$. At the remaining points $z>L$, so
$K-z/t+\|V\|_\infty<0$ and $-z/t+\|V\|_\infty<0$.
It follows that $\fp$ vanishes at all four arguments in the identity
\[
 \fp(\Xi_{U_R,h_R}(y,z+Bt/2))-
 \fp(\Xi_{U_R+V_{t,r+Bt/2},h^{\rm trial}}(y,z+Bt/2))
 =\fp(-z/t)-\fp(\Xi_{V_{t,r},h}(y,z))
\]
at these remaining points. The preceding cases prove the identity almost
everywhere. In the difference of the two functionals \eqref{dual-def}, the two terms $\fp(-z/t)$ cancel pointwise. Translating the integration variable by $Bt/2$ and integrating the displayed identity therefore gives
$\cP_{U_R+V_{t,r+Bt/2}}(h^{\rm trial})-\cP_{U_R}(h_R)=\cP_{V_{t,r}}(h)$.
The dual bound for $U_R+V_{t,r+Bt/2}$ and the upper bound for $F_0(U_R)$ yield
$F_0(U_R+V_{t,r+Bt/2})-F_0(U_R)\ge\cP_{V_{t,r}}(h)-C/R$.

\emph{Upper bound.}
Fix a pair $(\rho_c,j_c)$ of finite action equal to $(\rho_*,0)$ off a
rectangle. Choose a compact rectangle $D$ containing that rectangle and
$\{(y,z):y^2/t+r-s_+\le z\le0\}$. For large $R$ put
\[
 (\rho^{\rm trial},j^{\rm trial})(y,z)
 =(\hat\rho_R,\hat j_R)(y,z)+(\rho_c-\rho_*,j_c)(y,z-Bt/2).
\]
Both summands satisfy \eqref{continuity}, since $(\rho_*,0)$ satisfies it and translating in $z$ preserves it. At $(y,z+Bt/2)$ with
$(y,z)\in D$, the trial pair equals $(\rho_c,j_c)(y,z)$, hence has nonnegative
density.
Outside $T(D)$ the trial pair equals $(\hat\rho_R,\hat j_R)$. On $T(D)$ its kinetic term pulls back to $j_c^2/(4\rho_c)$ on $D$. In \eqref{pressure}, increasing $z$ by $Bt/2$ adds $B\rho/2$ to $(z/t)\rho$, while $\fp(-(z+Bt/2)/t)\le\fp(-z/t)$. Hence $g_t(z+Bt/2,\rho)\le g_t(z,\rho)+B\rho/2$ for $\rho\ge0$. The extra term $B\rho_c/2$ is integrable on $D$ by H\"older's inequality and the local $L^3$ bound \eqref{P:eq:lda-local-cubic}. Off the translated rectangle the trial pair agrees with the finite-action pair $(\hat\rho_R,\hat j_R)$, so its action on the plane is finite.

On the translated rectangle the integrand of \eqref{gap} for $(U_R,h_R)$ at the trial pair pulls back under $T$ to $j_c^2/(4\rho_c)+g_t(z,\rho_c)$ on $D$. Its integral is $\Bulk(\rho_c,j_c)$ because $(\rho_c,j_c)=(\rho_*,0)$ outside $D$. Off that rectangle
the gap integrand is that of $(\hat\rho_R,\hat j_R)$, which is nonnegative by \eqref{gap} and has integral at most $C/R$ by \textup{(iii)}. Moreover
\[
 \int_{\R^2} V_{t,r}(y,z)\rho^{\rm trial}(y,z+Bt/2)\diff y\diff z
 =\int_{\R^2} V_{t,r}(y,z)\rho_c(y,z)\diff y\diff z .
\]
Indeed the densities agree on $D$. Off $D$ with $z\le0$ one has $V_{t,r}=0$
almost everywhere, while off $D$ with $z>0$ the densities are
$\hat\rho_R(y,z+Bt/2)=0$ and $\rho_*(z)=0$.
Applying \eqref{F0} to $U_R+V_{t,r+Bt/2}$ at the trial pair, subtracting the dual lower
bound $\cP_{U_R}(h_R)$ for $F_0(U_R)$ and using \eqref{gap} gives
\[
 F_0(U_R+V_{t,r+Bt/2})-F_0(U_R)\le
 \Bulk(\rho_c,j_c)+\int_{\R^2}V_{t,r}\rho_c\diff y\diff z+C/R .
\]
Take the $\liminf_{R\to\infty}$ in the lower bound with $h$ fixed, then take the supremum over $h\in C_c^\infty(\R^2)$. By \eqref{dual} the lower limit is at least $F_0(t,r;V)$. In the upper bound take the $\limsup_{R\to\infty}$ with $(\rho_c,j_c)$ fixed, then take the infimum over finite-action pairs equal to $(\rho_*,0)$ off a rectangle. Lemma~\ref{P:lem:lda-localization} identifies this infimum with $F_0(t,r;V)$. This proves \eqref{A:plateau} under \textup{(i)}--\textup{(iii)}.
\end{proof}

\begin{lemma}[Cutoffs for the plateau]\label{A:cutoffs}
For sufficiently large $R$, define
\[
 \alpha(s)=
 \begin{cases}
 -B/2, & s\le R/2,\\[3pt]
 \displaystyle -\frac{B}{2s}\,\chi(s/R^4)
       \int_0^s \chi\!\left(\frac{r+Bt/2+u}{R}\right)\diff u, & s>R/2 .
 \end{cases}
\]
Then $\alpha$ is smooth and nondecreasing, takes values in $[-B/2,0]$,
and vanishes for $s\ge2R^4$. For $s\ge R/2$,
\[
 |\alpha(s)|\le CR/s,\qquad 0\le\alpha'(s)\le CR/s^2,\qquad
 \int_{R/2}^\infty
 \big|2(s\alpha(s))'+B\chi_R(r+Bt/2+s)\big|^2\diff s\le CR^{-2}.
\]
\end{lemma}
\begin{proof}
For $R>4|r+Bt/2|+4$, the function $u\mapsto\chi_R(r+Bt/2+u)$ equals $1$ on $[0,3R/4]$,
is nonincreasing on $[0,\infty)$ and vanishes for $u\ge3R$.
For $s>R/2$ sufficiently close to $R/2$, the integral $\int_0^s\chi_R(r+Bt/2+u)\diff u$ equals $s$ and $\chi(s/R^4)=1$. Hence the formula defining $\alpha(s)$ for $s>R/2$ gives $-B/2$ near $R/2$, and $\alpha$ is smooth at $R/2$. For $s>R/2$, the average $s^{-1}\int_0^s\chi_R(r+Bt/2+u)\diff u$ is nonincreasing and lies between zero and $\min(1,3R/s)$. Multiplication by the nonincreasing cutoff $\chi(s/R^4)\in[0,1]$ and by $-B/2$ gives $\alpha'\ge0$, $|\alpha|\le\min(B/2,3BR/(2s))$, and $\alpha=0$ for $s\ge2R^4$.

For $R/2<s<R^4$, $\chi(s/R^4)=1$. Differentiate $2s\alpha(s)=-B\int_0^s\chi_R(r+Bt/2+u)\diff u$ with respect to $s$ to obtain
\[
 2(s\alpha(s))'=-B\chi_R(r+Bt/2+s),\qquad
 0\le s\alpha'(s)=-\tfrac B2\chi_R(r+Bt/2+s)-\alpha(s)\le|\alpha(s)|.
\]
On $R^4\le s\le2R^4$, the integral defining $\alpha$ equals $\int_0^{3R}\chi_R(r+Bt/2+u)\diff u\le3R$.
Differentiating $\chi(s/R^4)/s$ therefore gives
$\alpha'(s)\le CR(s^{-2}+R^{-4}s^{-1})\le CR/s^2$.
On this interval $|2(s\alpha(s))'|\le CR/R^4$ and
$\chi_R(r+Bt/2+s)=0$. The integrand in the last bound of the lemma
vanishes elsewhere on $[R/2,\infty)$, giving $CR^4(R/R^4)^2=CR^{-2}$.
\end{proof}

With $s=y^2/t-z$, $z_+=\max\{z,0\}$ and $\alpha$ from Lemma~\ref{A:cutoffs}, set
\[
 h_R(y,z)=y\alpha(s)\chi(z_+/\sqrt R),\qquad
 Z(y,z)=z+t\alpha(s)\chi(z_+/\sqrt R).
\]
\begin{lemma}[The translated pair]\label{A:pair}
For sufficiently large $R$, $h_R\in C_c^\infty(\R^2)$ and
$|\partial_y h_R|+|\partial_z h_R|^2\le C$. The pair
\[
 \hat\rho_R=(\partial_z Z)\rho_*(Z),\qquad
 \hat j_R=-(\partial_y Z)\rho_*(Z)
\]
has finite action and vanishes for $z\ge Bt/2$. Its integrated density above height $z$ satisfies
\[
 \int_z^\infty\hat\rho_R(y,v)\diff v=\int_{Z(y,z)}^\infty\rho_*(u)\diff u.
\]
For $s<R/2$ the pair $(\hat\rho_R,\hat j_R)$ equals
$(\rho_*(z-Bt/2),0)$, and for $s<R/2$, $z<\sqrt R$ one has $h_R=-By/2$.
\end{lemma}
\begin{proof}
The supports of $h_R$ and $Z-z$ are contained in
$\{s\le2R^4,\ z\le2\sqrt R\}$. There $z\ge-2R^4$ and
$y^2/t=s+z\le2R^4+2\sqrt R$, so both supports are compact. The factor $\chi(z_+/\sqrt R)$ is constant near $z=0$, hence smooth there. Using $\partial_y s=2y/t$ and $\partial_z s=-1$ gives
\[
 \partial_yh_R=(\alpha+2y^2\alpha'/t)\chi(z_+/\sqrt R),\qquad
 \partial_zh_R=-y\alpha'\chi(z_+/\sqrt R)+y\alpha\chi'(z_+/\sqrt R)/\sqrt R.
\]
For $s\le R/2$ one has $\alpha'=0$ and where $\chi'(z_+/\sqrt R)\ne0$,
$y^2/t\le R/2+2\sqrt R\le CR$. For $s\ge R/2$ in the supports,
$y^2/t\le s+2\sqrt R\le3s$ for large $R$. The bounds of
Lemma~\ref{A:cutoffs} then give
$y^2\alpha'\le CR/s$, $|y|\alpha'\le CR/s^{3/2}$ and
$|y\alpha|/\sqrt R\le CR/(\sqrt{Rs})$. All three are bounded independently of $R$.

The same lemma gives $0\le t\alpha'\le C/R$. Since $\alpha\le0$ and $\chi'\le0$ on $[0,\infty)$,
\[
 \partial_z Z=1-t\alpha'\chi(z_+/\sqrt R)+(t/\sqrt R)\alpha\chi'(z_+/\sqrt R)\ge1/2
\]
for large $R$. For each $y$, $Z(y,z)=z$ for all sufficiently large $|z|$. Thus $z\mapsto Z(y,z)$ is a smooth increasing bijection of $\R$ with smooth inverse. Substitution $u=Z(y,v)$ in $\int_z^\infty\hat\rho_R(y,v)\diff v$, using $\hat\rho_R(y,v)=\partial_v Z(y,v)\rho_*(Z(y,v))$, gives $\int_{Z(y,z)}^\infty\rho_*(u)\diff u$. This proves the displayed identity. Differentiating $\int_{Z(y,z)}^\infty\rho_*(u)\diff u$ in $z$ gives $-\hat\rho_R$, and differentiating in $y$ gives $\hat j_R$. Commuting the distributional mixed derivatives yields $-\partial_y\hat\rho_R=\partial_z\hat j_R$, as required in \eqref{continuity}. Off the compact
support of $Z-z$ the pair equals $(\rho_*,0)$. On that compact set
$\hat\rho_R$ and $g_t(z,\hat\rho_R)$ in \eqref{pressure} are bounded, as is
$\hat j_R^2/\hat\rho_R=(\partial_y Z)^2\rho_*(Z)/\partial_z Z$ on
$\{\hat\rho_R>0\}$. Where $\hat\rho_R=0$, the bound $\partial_z Z\ge1/2$ gives $\rho_*(Z)=0$ and hence $\hat j_R=0$. This proves
finite action under the convention in \eqref{action}.
The inequality $Z\ge z-Bt/2$ proves vanishing for $z\ge Bt/2$.
Where $s<R/2$ and $z<\sqrt R$, $Z=z-Bt/2$ and $h_R=-By/2$ on an open
neighbourhood. Where $s<R/2$ and $z\ge\sqrt R>Bt/2$, $(\hat\rho_R,\hat j_R)=(0,0)=(\rho_*(z-Bt/2),0)$.
\end{proof}

On $z<\sqrt R$, fixing $s=y^2/t-z$ gives $z=y^2/t-s$. To estimate the integral in \eqref{gap} along this parabola we need the Taylor remainder for $\int_\R\fp(a-by^2/t^2)\diff y$ when both $a$ and $b$ vary.

\begin{lemma}[Pressure on a parabolic slice]\label{A:pressure-slice}
Let $M>0$, $0<a_i\le M$ and $1/2\le b_i\le2$ for $i=0,1$. Put
$q_i(y)=a_i-b_i y^2/t^2$. For the function $\fp$ in \eqref{fp},
\[
 0\le\int_\R\bigl[\fp(q_1)-\fp(q_0)-\fp'(q_0)(q_1-q_0)\bigr]\diff y
 \le C_t\bigl(|a_1-a_0|+M|b_1-b_0|\bigr)^2,
\]
where $C_t$ depends only on $t$. Moreover, for every $a>0$,
$\int_\R y^2\fp'(a-y^2/t^2)\diff y=t^3a^2/8$.
\end{lemma}
\begin{proof}
For $a,b>0$ define
$J(a,b)=\int_\R\fp(a-by^2/t^2)\diff y$. Substituting
$y=t\sqrt{a/b}\,v$ and using
$\int_{-1}^1(1-v^2)^{3/2}\diff v=3\pi/8$ gives
$J(a,b)=ta^2/(4\sqrt b)$. Putting $v=\sin\theta$ evaluates the integral of $(1-v^2)^{3/2}$ and also gives $\int_{-1}^1v^2\sqrt{1-v^2}\diff v=\pi/8$.
With $y=t\sqrt a\,v$ and $\fp'(u)=\sqrt{u_+}/\pi$, the second moment is $(t^3a^2/\pi)\int_{-1}^1v^2\sqrt{1-v^2}\diff v=t^3a^2/8$. On a compact neighbourhood of each $(a,b)$ in $(0,\infty)^2$,
the integrands and their first derivatives are bounded on a common compact
interval of $y$ and vanish outside it. Thus $J_a=\int_\R\fp'(a-by^2/t^2)\diff y$ and $J_b=-\int_\R(y^2/t^2)\fp'(a-by^2/t^2)\diff y$. Since $q_1-q_0=(a_1-a_0)-(b_1-b_0)y^2/t^2$, the first integral in the statement is the first-order Taylor remainder of $J$ from $(a_0,b_0)$ to $(a_1,b_1)$. On the segment between these points,
\[
 |J_{aa}|=\frac{t}{2\sqrt b},\qquad
 |J_{ab}|=\frac{ta}{4b^{3/2}},\qquad
 |J_{bb}|=\frac{3ta^2}{16b^{5/2}}.
\]
Taylor's formula with integral remainder gives the upper bound, and
convexity of $\fp$ gives the pointwise lower bound.
\end{proof}

\begin{lemma}[Variational error of the plateau]\label{A:gap}
The function $h_R$ and the pair $(\hat\rho_R,\hat j_R)$ of Lemma~\ref{A:pair} satisfy
\[
 0\le \Bulk(\hat\rho_R,\hat j_R)+\int_{\R^2}U_R\hat\rho_R\diff y\diff z
           -\cP_{U_R}(h_R)\le C/R.
\]
In particular $\cP_{U_R}(h_R)\le F_0(U_R)\le\cP_{U_R}(h_R)+C/R$.
\end{lemma}
\begin{proof}
The potential $U_R$ is bounded and vanishes below $z=y^2/t-3R$, so
Lemma~\ref{lem:dual} applies. Write $\Xi=\Xi_{U_R,h_R}$.
The gap \eqref{gap} is the integral of a nonnegative function. For
$z\ge \sqrt R$, Lemma~\ref{A:pair} gives $(\hat\rho_R,\hat j_R)=(0,0)$, and its derivative bound gives
$\Xi\le C+B-z/t<0$ for large $R$. Hence the integrand vanishes there.
For $z<\sqrt R$ and $s\le R/2$ one also has $s\ge-z>-\sqrt R\ge-R/2$.
Here $U_R=-B$, $h_R=-By/2$ and $\Xi=-(z-Bt/2)/t$. Since $\hat j_R=\partial_zh_R=0$ and $\hat\rho_R=\rho_*(z-Bt/2)=\fp'(\Xi)$, both the square and $\pi^2\hat\rho_R^3/3-\Xi\hat\rho_R+\fp(\Xi)$ vanish in \eqref{gap}.

Consider $s\ge R/2$ and $z<\sqrt R$. In this region $Z=z+t\alpha$,
$\partial_yh_R=\alpha+2y^2\alpha'/t$, $\partial_zh_R=-y\alpha'$.
Put $d=t\alpha'(s)$. Then $\partial_zZ=1-d$, $\partial_yZ=2y\alpha'$,
and $\rho_*(Z)=\fp'(-z/t-\alpha)$. Since $1-d>0$, $\hat\rho_R=(1-d)\fp'(-z/t-\alpha)=\fp'(\xi)$ with $\xi=(1-d)^2(-z/t-\alpha)$, by $\fp'(u)=\sqrt{u_+}/\pi$.
Since $\hat j_R-2\hat\rho_R\partial_zh_R=[-2y\alpha'+2(1-d)y\alpha']\rho_*(Z)=-2ty(\alpha')^2\rho_*(Z)$
and $\pi^2\fp'(\xi)^3/3=\xi\fp'(\xi)-\fp(\xi)$ by \eqref{fp}, the
integrand in \eqref{gap} is
\[
 \frac{t^2(\alpha')^4}{1-d}\,y^2\rho_*(Z)
       +\fp(\Xi)-\fp(\xi)-\fp'(\xi)(\Xi-\xi).
\]
At fixed $s$, put $z=y^2/t-s$. The region $z<\sqrt R$ becomes $|y|<\sqrt{t(s+\sqrt R)}$. Put $a=s/t-\alpha$, so that $\rho_*(Z)=\fp'(a-y^2/t^2)$ on this interval. The integral of the first term is at most $[t^2(\alpha')^4/(1-d)]\int_\R y^2\fp'(a-y^2/t^2)\diff y$ by nonnegativity. Using the second-moment identity in Lemma~\ref{A:pressure-slice} and $1-d\ge1/2$ bounds it by
$C(\alpha')^4(s/t-\alpha)^2\le C/s^2$, since
$\alpha'\le CR/s^2\le C/s$ and $s\ge R/2$.

For the term $\fp(\Xi)-\fp(\xi)-\fp'(\xi)(\Xi-\xi)$, define $q_i(y)=a_i-b_i y^2/t^2$ on $\R$ so that $q_0=\xi$ and $q_1=\Xi$ for $|y|<\sqrt{t(s+\sqrt R)}$. Substitution of $z=y^2/t-s$ gives
\[
 \begin{array}{ll}
 a_0=(1-d)^2(s/t-\alpha), & b_0=(1-d)^2,\\
 a_1=s/t+\alpha+B\chi_R(r+Bt/2+s), & b_1=1-2d-d^2 .
 \end{array}
\]
Indeed the coefficient $-b_1$ in $\Xi$ is the sum of $2d$ from
$\partial_yh_R$, $d^2$ from $(\partial_zh_R)^2$ and $-1$ from $-z/t$.
For large $R$ both $a_i$ belong to $(0,Cs]$ and both $b_i$ to $[1/2,2]$,
since $|\alpha|\le B/2$, $0\le\chi_R\le1$ and $0\le d\le C/s$.
Writing $e=2(s\alpha)' + B\chi_R(r+Bt/2+s)$, subtraction gives
\[
 a_1-a_0=e-d^2s/t+(-2d+d^2)\alpha,\qquad b_1-b_0=-2d^2.
\]
Consequently $|a_1-a_0|+s|b_1-b_0|\le |e|+C/s$.
Convexity of $\fp$ gives $\fp(q_1)-\fp(q_0)-\fp'(q_0)(q_1-q_0)\ge0$ for all $y$. Its integral on $|y|<\sqrt{t(s+\sqrt R)}$ is therefore bounded by its integral on $\R$, which is at most $C(e^2+s^{-2})$ by Lemma~\ref{A:pressure-slice} with $M=Cs$. Since $|\partial z/\partial s|=1$ at fixed $y$, the total gap is at most $C\int_{R/2}^\infty(e^2+s^{-2})\diff s$. Lemma~\ref{A:cutoffs} bounds $\int_{R/2}^\infty e^2\diff s$ by $CR^{-2}$, and $\int_{R/2}^\infty s^{-2}\diff s=2/R$.
The assertion for $F_0$ follows from the primal minimum \eqref{F0}
and the dual supremum \eqref{dual}.
\end{proof}

For every fixed compact set and all sufficiently large $R$ one has
$|s|<R/2$ and $z<\sqrt R$ in a neighbourhood of that set. There $\chi_R(r+Bt/2+s)=1$, hence $U_R=-B$. Lemma~\ref{A:pair} gives $h_R=-By/2$ and $(\hat\rho_R,\hat j_R)=(\rho_*(z-Bt/2),0)$, as required in Lemma~\ref{A:local-comparison}\textup{(i)}.
For \textup{(ii)}, the same lemma gives $(\hat\rho_R,\hat j_R)=(0,0)$ on $z\ge Bt/2$. Its bound $|\partial_yh_R|+|\partial_zh_R|^2\le C$ and $U_R\ge-B$ give $\Xi_{U_R,h_R}(y,z+Bt/2)\le C+B/2-z/t$.
Lemma~\ref{A:gap} gives \textup{(iii)}. The comparison lemma now proves
\eqref{A:plateau}.

\subsection{Maximizing \texorpdfstring{$\cL_{t,r+Bt/2}$}{L} at fixed relative density}\label{A:app:reservoirs}

We prove Proposition~\ref{A:prop:reservoirs}. Take any cutoff $\chi_R$ satisfying Theorem~\ref{thm:signed} and fix $p$ satisfying \eqref{A:bounds}. We maximize the spectral objective $\cL_{t,r+Bt/2}(\eta)$ of \eqref{Jspec} over populations $0\le\eta\le\sigma_{V-B\chi_R}$ with relative density $p$ (Definition~\ref{def:relative-density}). The quadratic term is $-\lEB(c_R+p)$, as in Appendix~\ref{A:app:energy}. In the linear term, $\theta_R^0(k,s)=\theta_R^0(k,s_+)-\beta_V(E,s)$ by Section~\ref{A:ss:signed}. Equation~\eqref{A:relative-density} fixes the occupied mass per unit energy at $\sigma_{V-B\chi_R}^{E-B}((s_+,\infty))+p(E)$. The remaining choice of positions minimizes the total cost $\int\hyperlink{spectral-barrier-definition}{\beta_V}\,\diff\eta$ among populations with this energy marginal.

Here $\chi_R=1$ on $[s_--R,s_++R]$. Write $k=\sqrt{B-E}$ for $E<B$. By \eqref{sigma-energy}, the measure of states for $V-B\chi_R$ is $\sigma_{V-B\chi_R}^{E-B}(\diff s)\,\diff E$ in these coordinates. For almost every $E$, $\sigma_{V-B\chi_R}^{E-B}$ is finite and atomless by \eqref{sigma-energy} and \eqref{A:moments}. Write
\[
 d_R(E)=\sigma_{V-B\chi_R}^{E-B}(\R),\qquad c_R(E)=\sigma_{V-B\chi_R}^{E-B}((s_+,\infty)).
\]
In the coordinates of Definition~\ref{def:relative-density}, a population has occupation fraction $n(E,s)\in[0,1]$, energy marginal $q(E)\,\diff E$ with $q(E)=\int n(E,s)\,\sigma_{V-B\chi_R}^{E-B}(\diff s)$, and relative density $p=q-c_R$. Thus \eqref{A:bounds} reads $-c_R\le p\le d_R-c_R$.

\begin{lemma}[Least cost at prescribed mass]\label{A:lem:filling}
Let $p$ be measurable and satisfy \eqref{A:bounds}. For the state cost $\beta_V$ of Section~\ref{A:ss:signed} and the minimum cost per unit energy $\Psi_E$ in \eqref{A:cost}, the least total cost over $0\le\eta\le\sigma_{V-B\chi_R}$ with energy marginal $(c_R+p)\,\diff E$ is
\begin{equation}\label{A:filling}
 \min_{\eta:\,q=c_R+p}\int\beta_V(E,s)\,\eta(\diff E,\diff s)
 =\int_{-\infty}^B\Psi_E(p(E))\diff E.
\end{equation}
A minimizing occupation fraction is
$n(E,s)=\mathbf 1\{\sigma_{V-B\chi_R}^{E-B}((s,\infty))<c_R(E)+p(E)\}$.
\end{lemma}
\begin{proof}
Fix $E<B$ with $d_R(E)<\infty$ and $-c_R(E)\le p(E)\le d_R(E)-c_R(E)$. Put $x=c_R(E)+p(E)$. The tail $T(s)=\sigma_{V-B\chi_R}^{E-B}((s,\infty))$ is continuous and decreases from $d_R(E)$ to $0$. For $0<x<d_R(E)$ choose $a$ with $T(a)=x$. The set $\{T<x\}$ differs from $(a,\infty)$ only on a level interval of $T$, of $\sigma_{V-B\chi_R}^{E-B}$-measure zero. Thus $\{T<x\}$ has measure $x$. For $x=0$ it is empty, and for $x=d_R(E)>0$ its complement has measure zero. The selection is measurable in $(E,s)$ because $T(s)$ is the integral of $\mathbf1\{s'>s\}$ against the measurable kernel $\sigma_{V-B\chi_R}^{E-B}(\diff s')$.

Set $b_*=\beta_V(E,s_-)$. For $0\le b<b_*$, $\sigma_{V-B\chi_R}^{E-B}(\{s:\beta_V(E,s)\le b\})=c_R(E)+N_E(b)$ by \eqref{A:N}, since $\beta_V=0$ on the right of $I$ and $\beta_V=b_*$ on the left. At fixed $E$, the occupied mass of a set $A\subset\R$ of positions means $\int_A n(E,s)\,\sigma_{V-B\chi_R}^{E-B}(\diff s)$. For any occupation fraction $n(E,\cdot)$ with total occupied mass $x=\int_\R n(E,s)\,\sigma_{V-B\chi_R}^{E-B}(\diff s)$, we have
\[
 \int_{\{s:\beta_V(E,s)>b\}}n(E,s)\,\sigma_{V-B\chi_R}^{E-B}(\diff s)
 \ge (x-c_R(E)-N_E(b))_+=(p(E)-N_E(b))_+.
\]
Both $\{s:\beta_V(E,s)\le b\}$ and $\{T<x\}$ are right intervals. Their intersection has $\sigma_{V-B\chi_R}^{E-B}$-measure $\min\{c_R(E)+N_E(b),x\}$, so $n=\mathbf1_{\{T<x\}}$ attains the lower bound for every such $b$. Integrate the attained lower bound in $b$, using $\beta_V(E,s)=\int_0^{b_*}\mathbf1_{\{\beta_V(E,s)>b\}}\diff b$. By Tonelli and \eqref{A:cost}, the cost at energy $E$ is $\int_0^{b_*}(p(E)-N_E(b))_+\diff b=\Psi_E(p(E))$, also when $b_*=0$. Integration in $E$ proves \eqref{A:filling}.
\end{proof}

For $t\ge0$ and $r\in\R$ put $a(E)=(s_+-r-Bt/2)k+tk^3/3$. Write $p^0=p^0_{t,r}$ and $\omega=\omega_{t,r}$ for the two functions in \eqref{A:free}. For a density $h$ write $(G_B h)(E)=\int_{-\infty}^B G_B(E,E')h(E')\diff E'$ whenever the integral exists. Define
\begin{equation}\label{A:CR}
 C_R=\lEB(c_R)+2\int_0^B a(E)c_R(E)\diff E+\lEB(p^0).
\end{equation}
Since $V=0$ on $(s_+,\infty)$, \eqref{sigma-energy} gives $c_R(E)=\sigma_{-B\chi_R}^{E-B}((s_+,\infty))$. Thus $C_R$ has the same value for $V-B\chi_R$ and $-B\chi_R$.

\begin{lemma}[Phase and spectral objective $\cL_{t,r+Bt/2}$]\label{A:lem:objective}
Let $\theta_R^0$ be the phase \eqref{phase} of $V-B\chi_R$. For $E=B-k^2$ and $s$ satisfying $V(s)-B\chi_R(s)<E-B$,
\begin{equation}\label{A:phases}
 \theta_R^0(k,s)=ks_+ +(G_Bc_R)(E)-\beta_V(E,s).
\end{equation}
For every $0\le\eta\le\sigma_{V-B\chi_R}$ the relative density $p$ belongs to the class $\cD$ defined by \eqref{A:admissible-density}. Its spectral objective $\cL_{t,r+Bt/2}(\eta)$ from \eqref{Jspec} is
\begin{equation}\label{A:objective-main}
 \cL_{t,r+Bt/2}(\eta)
 =C_R+2\int_{-\infty}^0\omega(E)p(E)\diff E-\lEB(p-p^0)-2\int\beta_V\diff\eta .
\end{equation}
\end{lemma}
\begin{proof}
By \eqref{A:phase-plus}, $\theta_R^0(k,s_+)=ks_++(G_Bc_R)(E)$. For $s\in I$, integrate $\partial_s\theta_R^0(k,s)=\sqrt{(V(s)-E)_+}$ from $s$ to $s_+$ in \eqref{phase} to obtain $\theta_R^0(k,s_+)-\theta_R^0(k,s)=\beta_V(E,s)$. For a state outside $I$, monotonicity of $\chi_R$ gives $k^2-B\chi_R(u)\le0$ between $s$ and the nearer endpoint. By \eqref{phase} the phase derivative vanishes there. Thus the phase difference is $0$ for $s>s_+$ and $\beta_V(E,s_-)$ for $s<s_-$, as in the definition of $\beta_V$ in Section~\ref{A:ss:signed}.

The densities $q$ and $c_R$ lie between $0$ and $d_R$, so $|p|\le d_R$. By \eqref{A:capacity-potential} and \eqref{A:moments}, $d_R$ has finite energy and finite first and third moments in $k$. Hence $|a|$ is integrable against $q$, $c_R$ and $|p|$. The energies of $|p|$ and $|p^0|$ are finite by positivity of $G_B$ and \eqref{A:free-energy}. For $E<0$, \eqref{sigma-energy} and \eqref{A:N} give $c_R=0$ and $d_R=m_V$, so $0\le p\le m_V$. At almost every state, $E\ge-\|V_-\|_\infty$ and $\beta_V(E,s)\le(s_+-s_-)\sqrt{B+\|V_-\|_\infty}$. Since $\eta$ has finite mass by \eqref{A:moments}, \eqref{A:filling} gives $\int_{-\infty}^B\Psi_E(p(E))\diff E\le\int\beta_V\diff\eta<\infty$. This verifies the last condition on $p\in\cD$.

Substitute \eqref{A:phases} in \eqref{Jspec} and integrate over $s$ using the energy marginal $q(E)\diff E$ of $\eta$. Then, with $q=c_R+p$, the sum $\cL_{t,r+Bt/2}(\eta)+2\int\beta_V\diff\eta$ equals
\[
 2\lEB(c_R,q)-\lEB(q)+2\int_{-\infty}^B a q\diff E
 =\lEB(c_R)-\lEB(p)+2\int_0^B a c_R\diff E+2\int_{-\infty}^B a p\diff E.
\]
All pairings converge absolutely by \eqref{A:energy-CS}. The free-potential identity \eqref{A:free-main} writes $a=G_Bp^0$ on $(0,B)$ and $a=G_Bp^0+\omega$ on $(-\infty,0)$. Thus $2\int_{-\infty}^B ap\diff E=2\lEB(p^0,p)+2\int_{-\infty}^0\omega p\diff E$. Insert this in the preceding display and use $2\lEB(p^0,p)-\lEB(p)=\lEB(p^0)-\lEB(p-p^0)$. The terms independent of $p$ sum to $C_R$ in \eqref{A:CR}, giving \eqref{A:objective-main}.
\end{proof}

Write $\cJ_R(t,r;V)$ for the supremum of \eqref{A:Phi} over $p\in\cD$ satisfying \eqref{A:bounds}. By Lemmas~\ref{A:lem:filling} and~\ref{A:lem:objective}, the maximum of $\cL_{t,r+Bt/2}(\eta)$ over populations $\eta$ of relative density $p$ is $C_R+\Phi_{t,r}(p)$. Taking the supremum over $p\in\cD$ satisfying \eqref{A:bounds} gives
\begin{equation}\label{A:V-value}
 \Jspec(t,r+Bt/2;V-B\chi_R)=C_R+\cJ_R(t,r;V).
\end{equation}

\begin{lemma}[Approximation by feasible relative densities]\label{A:lem:truncation}
For each $p\in\cD$ there are $p_R\in\cD$ satisfying \eqref{A:bounds} with $\Phi_{t,r}(p_R)\to\Phi_{t,r}(p)$ as $R\to\infty$.
\end{lemma}
\begin{proof}
Put $p_R(E)=p(E)$ for $E<0$. For $0<E<B$, put
\[
 p_R(E)=\operatorname{sgn}(p(E))\min\{|p(E)|,R/(2\pi\sqrt E)\}.
\] On $(s_--R,s_-)$ and $(s_+,s_++R)$, $V=0$ and $\chi_R=1$, so \eqref{sigma-energy} gives $\sigma_{V-B\chi_R}^{E-B}(\diff s)=\diff s/(2\pi\sqrt E)$. The right flat interval of length $R$ contributes $R/(2\pi\sqrt E)$ to $c_R(E)$ and the left one contributes the same amount to $d_R(E)-c_R(E)$. Thus $-c_R(E)\le p_R(E)\le d_R(E)-c_R(E)$ for $0<E<B$. On $E<0$ the bounds hold because $0\le p_R=p\le m_V$. Pointwise almost everywhere $p_R\to p$ and $|p_R|\le |p|$. By \eqref{A:cost}, $\Psi_E$ is continuous, nondecreasing and zero on $(-\infty,0]$. Hence $0\le\Psi_E(p_R(E))\le\Psi_E(p(E))$. Since $G_B\ge0$, $\lEB(|p_R|)\le\lEB(|p|)$, giving $p_R\in\cD$. Dominated convergence gives $\int_{-\infty}^B\Psi_E(p_R(E))\diff E\to\int_{-\infty}^B\Psi_E(p(E))\diff E$. The linear term in \eqref{A:Phi} agrees for $p_R$ and $p$ because $p_R=p$ on $E<0$. For the quadratic term, $|p_R-p^0|\le|p|+|p^0|$ and $\lEB(|p|+|p^0|)<\infty$ by \eqref{A:triangle} and \eqref{A:free-energy}. Dominated convergence in the double integral \eqref{A:energy-B} gives $\lEB(p_R-p^0)\to\lEB(p-p^0)$.
\end{proof}

\begin{proof}[Proof of Proposition~\ref{A:prop:reservoirs}]
For $V=0$, admissible $p$ vanish on $E<0$, and the cost at $E>0$ vanishes because $\beta_0(E,s_-)=0$. Thus $\Phi_{t,r}(p)=-\lEB(p-p^0)\le0$, with equality at $p=p^0$. When $V=0$ and $0<E<B$, \eqref{sigma-energy} on $[s_--R,s_++R]$ gives $2\pi\sqrt E\,c_R(E)\ge R$ and $2\pi\sqrt E\,(d_R(E)-c_R(E))\ge R+s_+-s_-$. Since $2\pi\sqrt E\,p^0(E)=s_+-r-tE$ by \eqref{A:free}, \eqref{A:bounds} holds for $p^0$ whenever
\[
 -R\le s_+-r-tE\le R+s_+-s_- \qquad(0<E<B).
\]
These inequalities follow from $t\ge0$ and $R\ge\max\{r+tB-s_+,s_--r\}$. For such $R$, \eqref{A:V-value} at $V=0$ gives $\Jspec(t,r+Bt/2;-B\chi_R)=C_R$. Subtracting this value from \eqref{A:V-value} proves \eqref{A:exact}. For every $R$, $\cJ_R\le\cJ$ by inclusion of the admissible classes. Lemma~\ref{A:lem:truncation} gives $\liminf_{R\to\infty}\cJ_R(t,r;V)\ge\Phi_{t,r}(p)$ for each $p\in\cD$. Taking the supremum over $p\in\cD$ gives $\liminf_{R\to\infty}\cJ_R(t,r;V)\ge\cJ(t,r;V)$, proving \textup{(ii)}.
\end{proof}

\subsection{Regularity and the initial value}\label{A:app:regularity}

To prove the Lipschitz bound on $\nabla_{t,r}\cJ(t,r;V)$ in Proposition~\ref{A:prop:regularity}, we construct quadratic polynomials $P,Q$ for which $\cJ+P$ and $Q-\cJ$ are convex.

Use \eqref{A:free}, \eqref{A:Phi} and \eqref{A:cJ} to extend $p^0_{t,r}$, $\omega_{t,r}$, $\Phi_{t,r}$ and $\cJ(t,r;V)$ to all $(t,r)\in\R^2$. Put $M=B+\|V_-\|_\infty$ and, for $u>0$, let
\[
 \ell_{t,r}(u)=\frac{s_+-r}{2}+\frac{t}{4}(u-B),\qquad
 P(t,r)=\int_0^B\ell_{t,r}^2\diff u,\qquad Q(t,r)=\int_B^M\ell_{t,r}^2\diff u .
\]
Write $K(p)=\int_{-\infty}^B\Psi_E(p(E))\diff E$.

\begin{lemma}[Two convex functions of time and position]\label{A:lem:convex-pair}
The functions $\cJ+P$ and $Q-\cJ$ are finite and convex on $\R^2$.
\end{lemma}
\begin{proof}
Let $p\in\cD$. On $E<-\|V_-\|_\infty$, the bound $0\le p\le m_V$ and \eqref{A:N} give $p=0$ almost everywhere. If $u>M$, then $B-u<-\|V_-\|_\infty$, so $\cT p(u)=0$ by \eqref{A:T-energy}. By \eqref{A:energy-CS} and \eqref{A:free-T},
\[
 \lEB(p-p^0_{t,r})=\int_0^M\bigl(\cT p-\ell_{t,r}\mathbf1_{(0,B)}\bigr)^2\diff u .
\]
For $B<u<M$ the transform uses only $E<B-u<0$. Interchanging the integrals in \eqref{A:T-energy} and using \eqref{A:free-omega} gives
\[
 \int_B^M \ell_{t,r}(u)\cT p(u)\diff u
 =\int_{-\infty}^0 p(E)\int_B^{B-E}\frac{\ell_{t,r}(u)}{\sqrt{B-E-u}}\diff u\diff E
 =\int_{-\infty}^0 p(E)\omega_{t,r}(E)\diff E.
\]
Indeed, $p$ is nonnegative on negative energies and is bounded there by the integrable $m_V$. On its negative-energy support the inner integral with $|\ell_{t,r}|$ is bounded by $2\sup_{(0,M)}|\ell_{t,r}|\sqrt{-E}$. In \eqref{A:Phi} replace $\int_{-\infty}^0\omega_{t,r}p\diff E$ by $\int_B^M\ell_{t,r}\cT p\diff u$ and expand the square for $\lEB(p-p^0_{t,r})$ above. Using $P+Q=\int_0^M\ell_{t,r}^2\diff u$ to complete the second square gives
\begin{align}
 \Phi_{t,r}(p)+P(t,r)
 &=2\int_0^M\ell_{t,r}\cT p\diff u-\int_0^M(\cT p)^2\diff u-2K(p),\label{A:quadratic}\\
 Q(t,r)-\Phi_{t,r}(p)
 &=\int_0^M(\ell_{t,r}-\cT p)^2\diff u+2K(p).\nonumber
\end{align}
The first right side is affine in $(t,r)$ for fixed $p$. Its supremum $\cJ+P$ is convex. In the second line, the squared expression is jointly convex in $(t,r,p)$ because its argument is affine. The function $K$ is convex by \eqref{A:cost}, and $\cD$ is convex by the bounds in its definition and \eqref{A:triangle}. For $z_i=(t_i,r_i)$ choose $p_i\in\cD$ with $\Phi_{t_i,r_i}(p_i)\ge\cJ(t_i,r_i;V)-\varepsilon$, $i=1,2$. At $z=\lambda z_1+(1-\lambda)z_2$, use $p=\lambda p_1+(1-\lambda)p_2$ in the second line, $0\le\lambda\le1$. Joint convexity and $\varepsilon\downarrow0$ give convexity of $Q-\cJ$. Since $K\ge0$, the second line gives $\Phi_{t,r}(p)\le Q(t,r)$ for every $p\in\cD$. At $p=0$ the first line gives $\Phi_{t,r}(0)=-P(t,r)$. Thus $-P\le\cJ\le Q$.
\end{proof}

\begin{proof}[Proof of Proposition~\ref{A:prop:regularity}]
By Lemma~\ref{A:lem:convex-pair}, $\cJ+P$ and $Q-\cJ$ are convex and their sum $P+Q$ is quadratic. Choose $L>\|D^2(P+Q)\|_{\mathrm{op}}$ and write $z=(t,r)$. Then $L|z|^2/2-(\cJ+P)$ is convex, being the sum of the convex quadratic $L|z|^2/2-(P+Q)$ and $Q-\cJ$. A finite convex function $f\colon\R^2\to\R$ for which $z\mapsto L|z|^2/2-f(z)$ is convex for some $L>0$ has a gradient which is $L$-Lipschitz. See Bauschke and Combettes \cite[Theorem~2.1, \textup{(ii)}$\Rightarrow$\textup{(i)}]{BauschkeCombettes2010}. Applying this to $f=\cJ+P$ gives the $L$-Lipschitz bound for $\nabla(\cJ+P)$. Since $\nabla P$ is affine, $\nabla\cJ=\nabla(\cJ+P)-\nabla P$ is globally Lipschitz. Restriction to $t\ge0$ gives the asserted right derivative at $t=0$. At fixed $t$, the $r$-derivatives of $\cJ+P$ and $Q-\cJ$ are nondecreasing. Since $\partial_r\ell_{t,r}=-1/2$, we have $\partial_r^2P=B/2$ and $\partial_r^2Q=(M-B)/2$. Hence for $r<r'$
\[
 -\tfrac B2(r'-r)\le\partial_r\cJ(t,r';V)-\partial_r\cJ(t,r;V)
 \le\tfrac12\|V_-\|_\infty(r'-r),
\]
which proves \eqref{A:curvature}.
\end{proof}

\begin{lemma}[Relative density of the initial population]\label{A:lem:initial-population}
Fix $r\in\R$. If $R\ge\max\{r-s_+,s_--r\}$, the relative density of $\eta=\mathbf1_{\{s\ge r\}}\sigma_{V-B\chi_R}$ is given almost everywhere by
\[
 p_r(E)=\int_r^{s_+}\frac{\mathbf1\{V(s)<E\}}{2\pi\sqrt{E-V(s)}}\diff s,\qquad E<B,
\]
where the integrand is zero on $\{V\ge E\}$ and $\int_r^{s_+}=-\int_{s_+}^r$ when $r>s_+$. Moreover $\Phi_{0,r}(p_r)=\cJ_R(0,r;V)$.
\end{lemma}
\begin{proof}
Substituting $n(E,s)=\mathbf1_{\{s\ge r\}}$ in \eqref{A:relative-density} gives $p_r(E)=\sigma_{V-B\chi_R}^{E-B}([r,\infty))-\sigma_{V-B\chi_R}^{E-B}((s_+,\infty))$ for almost every $E<B$. Since $\sigma_{V-B\chi_R}^{E-B}$ has a density in $s$, this difference is its oriented integral from $r$ to $s_+$. On that interval $\chi_R=1$, so \eqref{sigma-energy} gives the stated density, including its sign for $r>s_+$. By Proposition~\ref{A:prop:ll}\textup{(iii)}, $\eta=\mathbf1_{\{s\ge r\}}\sigma_{V-B\chi_R}$ attains $\Jspec(0,r;V-B\chi_R)$. Hence the maximum of $\cL_{0,r}$ at its relative density $p_r$ equals this same value. Lemmas~\ref{A:lem:filling} and~\ref{A:lem:objective} give $C_R+\Phi_{0,r}(p_r)$ for this maximum, and \eqref{A:V-value} gives $C_R+\cJ_R(0,r;V)$.
\end{proof}

\begin{proof}[Proof of Corollary~\ref{A:cor:normalization}]
For $R\ge\max\{r-s_+,s_--r\}$ apply Proposition~\ref{A:prop:reservoirs}\textup{(i)} at $t=0$. Inserting $\Jspec(0,r;U)=-\tfrac12\partial_r^{-2}U(r)$ from Proposition~\ref{A:prop:ll}\textup{(iii)} for $U=V-B\chi_R$ and $U=-B\chi_R$ gives
\[
 \cJ_R(0,r;V)=\Jspec(0,r;V-B\chi_R)-\Jspec(0,r;-B\chi_R)
 =-\tfrac12\int_r^\infty (s-r) V(s)\diff s.
\]
Here $\partial_r^{-2}V(r)=\int_r^\infty(s-r)V(s)\diff s$ as in Section~\ref{A:sec:ll}. Letting $R\to\infty$ gives \eqref{A:initial} by Proposition~\ref{A:prop:reservoirs}\textup{(ii)}. The formula for $p_r$ in Lemma~\ref{A:lem:initial-population} is independent of $R$. Passing to the limit in $\Phi_{0,r}(p_r)=\cJ_R(0,r;V)$ yields $\Phi_{0,r}(p_r)=\cJ(0,r;V)$, proving \eqref{A:initial-maximizer}.

The initial-value formula depends only on $V$ and $r$. For $t>0$, Theorem~\ref{A:thm:signed-value} identifies $\cJ(t,r;V)$ with $-F_0(t,r;V)$, also independent of $I$ and $B$. Finally, when $V\le0$, Theorem~\ref{thm:ll} identifies $-F_0(t,r;V)$ with $\Jspec(t,r;V)$ for $t>0$, and at $t=0$ both $\cJ(0,r;V)$ and $\Jspec(0,r;V)$ equal $-\tfrac12\partial_r^{-2}V(r)$ by \eqref{A:initial} and Proposition~\ref{A:prop:ll}\textup{(iii)}.
\end{proof}

\subsection{Comparison with Venakides}\label{A:app:venakides}

We prove the variational identity \eqref{A:ven-identity} by finding the change of density that takes the functional $\Phi_{t,r}$ of \eqref{A:Phi} into $\pi^{-1}\mathcal Q_\rmV(\psi;r,t)$ of \eqref{A:ven-objective} minus the explicit quadratic term in \eqref{A:ven-identity}.

Let $V$ be the positive bump of Section~\ref{A:ss:venakides}, fix $t\ge0$ and $r\in\R$, and take $B=1$ by Corollary~\ref{A:cor:normalization}. For $0<E<1$, the state density \eqref{sigma-energy} is positive on $\{s\in[s_-,s_+]:V(s)<E\}$. This set consists of the intervals $[s_-,s_1(E))$ and $(s_2(E),s_+]$, where $s_1(E)<s_m<s_2(E)$ are the two roots of $V(s)=E$. For $s$ in either interval, the cost is
\[
 \beta_V(E,s)=\int_s^{s_+}\sqrt{(V(u)-E)_+}\diff u
 =\begin{cases}
 \Gamma_V(E),&s\in[s_-,s_1(E)),\\
 0,&s\in(s_2(E),s_+].
 \end{cases}
\]
Indeed, the integrand is positive precisely on $(s_1(E),s_2(E))$, and its integral over that interval is $\Gamma_V(E)$ by \eqref{A:beta}. For $0\le b<\Gamma_V(E)$, the set $\{s\in[s_-,s_+]:V(s)<E,\ \beta_V(E,s)\le b\}$ is exactly $(s_2(E),s_+]$. Thus the state count \eqref{A:N}, the density \eqref{sigma-energy} and the cost formula \eqref{A:cost} give
\begin{align*}
 N_E(b)=N_E(0)&=\frac1{2\pi}\int_{s_2(E)}^{s_+}\frac{\diff s}{\sqrt{E-V(s)}},\qquad 0\le b<\Gamma_V(E),\\
 \Psi_E(x)&=\int_0^{\Gamma_V(E)}(x-N_E(b))_+\diff b
           =\Gamma_V(E)(x-N_E(0))_+,\qquad x\in\R.
\end{align*}
For a real measurable $p$ on $(-\infty,1)$ that vanishes below zero, subtract $N_E(0)$, the mass per unit energy of $(s_2(E),s_+]$, from $p(E)$ on $0<E<1$. Set $E=1-k^2$. Multiplying $p(E)-N_E(0)$ by the Jacobian $2k$ and the normalization factor $\pi$ of \eqref{A:ven-objective} gives
\begin{equation}\label{A:ven-change}
 \psi_p(k)=2\pi k\bigl[p(1-k^2)-N_{1-k^2}(0)\bigr],\qquad 0<k<1.
\end{equation}
For a real function $\psi$ set $\psi_+(k)=\max\{\psi(k),0\}$. We extend densities in $k$ by zero outside $(0,1)$ and write $G\psi(k)=\int_0^1G(k,\lambda)\psi(\lambda)\diff\lambda$ whenever this integral converges absolutely. The phase $\alpha_\rmV$ and functional $\mathcal Q_\rmV$ are given by \eqref{A:ven-phase} and \eqref{A:ven-objective}.

\begin{lemma}[Change of variables in the population functional]\label{A:lem:ven-change}
The map \eqref{A:ven-change} carries the admissible class $\cD$ defined by \eqref{A:admissible-density} bijectively, up to equality almost everywhere, onto the real measurable functions $\psi$ on $(0,1)$ such that
\begin{equation}\label{A:ven-domain}
 \lEG(|\psi|)<\infty,\qquad \int_0^1\Gamma_V(1-k^2)\psi_+(k)\diff k<\infty.
\end{equation}
For $p\in\cD$ the three integrals in $\mathcal Q_\rmV(\psi_p;r,t)$ converge absolutely, and
\begin{equation}\label{A:ven-expansion}
 \Phi_{t,r}(p)=\frac1\pi\mathcal Q_\rmV(\psi_p;r,t)
 -\frac14\int_0^1\Bigl(r-s_2(E)+\frac t2E\Bigr)^2\diff E .
\end{equation}
\end{lemma}

\begin{proof}
For $E<0$, $V\ge0$ gives $m_V(E)=0$ by \eqref{A:N}, so each $p\in\cD$ satisfies $0\le p(E)\le m_V(E)=0$ almost everywhere there. For any measurable $p$ vanishing below zero, substitute $E=1-k^2$ on $0<E<1$ and $(p(E)-N_E(0))_+=(\psi_p)_+(k)/(2\pi k)$ in $\Psi_E(p(E))=\Gamma_V(E)(p(E)-N_E(0))_+$. Since $|\diff E|=2k\diff k$ and $\Psi_E(0)=0$, we get
\begin{equation}\label{A:ven-cost}
 \int_{-\infty}^1\Psi_E(p(E))\diff E
 =\frac1\pi\int_0^1\Gamma_V(1-k^2)(\psi_p)_+(k)\diff k .
\end{equation}

The density of $(p-p^0_{t,r})(E)\diff E$ in the $k$ variable is $\psi_p/\pi+\hat d$, where $p^0_{t,r}$ is defined in \eqref{A:free} and
\[
 \hat d(k)=2k\bigl[N_{1-k^2}(0)-p^0_{t,r}(1-k^2)\bigr].
\]
The kernel in \eqref{A:energy-B} satisfies $G_1(1-k^2,1-\lambda^2)=G(k,\lambda)$. To compute the mixed energy $\lEG(\psi_p,\hat d)$, first write
\[
 2k N_{1-k^2}(0)=\int_{s_m}^{s_+} d_{1-V(s)}(k)\diff s,
\]
where $d_v(k)=k/(\pi\sqrt{v-k^2})$ for $k^2<v$ and is zero for $k^2\ge v$, as in the proof of Lemma~\ref{A:lem:available}. Indeed, on the descending side of the bump, $1-V(s)>k^2$ exactly when $s>s_2(1-k^2)$. By \eqref{A:slice} and Tonelli's theorem the Abel transform \eqref{A:T} of $k\mapsto 2kN_{1-k^2}(0)$ at $0<u<1$ is $\tfrac12\int_{s_m}^{s_+}\mathbf1_{\{V(s)<1-u\}}\diff s=(s_+-s_2(1-u))/2$. This transform is bounded by $(s_+-s_m)/2$ on $(0,1)$ and vanishes for $u\ge1$. By \eqref{A:abel-kernel} and Tonelli's theorem, its squared $L^2$ norm is the energy of $k\mapsto2kN_{1-k^2}(0)$. The density $k\mapsto2k|p^0_{t,r}(1-k^2)|$ also has finite energy by \eqref{A:free-energy}, hence $\lEG(|\hat d|)<\infty$ by \eqref{A:triangle}. Since the density of $p(E)\diff E$ in $k$ differs from $\psi_p/\pi$ by $2k N_{1-k^2}(0)$, the same inequality gives $\lEB(|p|)<\infty$ if and only if $\lEG(|\psi_p|)<\infty$. Together with \eqref{A:ven-cost} and the inverse $p(E)=N_E(0)+\psi(\sqrt{1-E})/(2\pi\sqrt{1-E})$ for $0<E<1$, extended by $p(E)=0$ for $E<0$, this proves the bijection.

Subtracting $\cT p^0_{t,r}(u)=(s_+-r)/2+t(u-1)/4$ in \eqref{A:free-T} from $(s_+-s_2(1-u))/2$ on $0<u<1$ gives
\[
 \cT\hat d(u)=\frac{r-s_2(1-u)}2+\frac t4(1-u)\quad(0<u<1),\qquad \cT\hat d(u)=0\quad(u\ge1).
\]
Thus \eqref{A:energy-CS} and the substitution $E=1-u$ give
\[
 \lEG(\hat d)=\frac14\int_0^1\Bigl(r-s_2(E)+\frac t2 E\Bigr)^2\diff E .
\]
To compute $-G\hat d$, take $v=1-V(s)$ in the formula for $Gd_v$ in \eqref{A:slice}. Subtract its integral over $s_m<s<s_+$ from the potential of $p^0_{t,r}$ in \eqref{A:free-main}, with $B=1$ and $E=1-k^2$. For $0<k<1$ this gives
\begin{align*}
 -G\hat d(k)
 &= (s_+-r-t/2)k+tk^3/3
    -\int_{s_m}^{s_+}\bigl(k-\sqrt{(k^2-1+V(s))_+}\bigr)\diff s\\
 &= (s_m-r-t/2)k+tk^3/3+\int_{s_m}^{s_2(1-k^2)}\sqrt{k^2-1+V(s)}\diff s
 =\alpha_\rmV(k,r,t).
\end{align*}
Since $G\ge0$, the identity $\alpha_\rmV=-G\hat d$ gives $|\alpha_\rmV|\le G|\hat d|$. For $p\in\cD$, \eqref{A:energy-CS} applied to $|\hat d|$ and $|\psi_p|$ therefore bounds $\int_0^1|\alpha_\rmV(k,r,t)\psi_p(k)|\diff k$ by $\lEG(|\hat d|)^{1/2}\lEG(|\psi_p|)^{1/2}$. In \eqref{A:Phi}, the energy term is $-\lEG(\psi_p/\pi+\hat d)$. Substituting $G\hat d=-\alpha_\rmV$ in its mixed term gives
\[
 -\lEG(\psi_p/\pi+\hat d)
 =-\pi^{-2}\lEG(\psi_p)+\frac2\pi\int_0^1\alpha_\rmV(k,r,t)\psi_p(k)\diff k-\lEG(\hat d).
\]
The integral over $E<0$ in \eqref{A:Phi} vanishes. Subtracting twice \eqref{A:ven-cost} and inserting the computed value of $\lEG(\hat d)$ gives \eqref{A:ven-expansion} by \eqref{A:ven-objective}.
\end{proof}

\begin{lemma}[Equality of the population and density suprema]\label{A:lem:ven-suprema}
Let $L^\infty_c(0,1)$ be the class of real bounded measurable functions on $(0,1)$ with compact support in that interval. Then
\[
 \sup_{p\in\cD}\mathcal Q_\rmV(\psi_p;r,t)
 =\sup_{\psi\in L^\infty_c(0,1)}\mathcal Q_\rmV(\psi;r,t)=M_\rmV(r,t;V).
\]
\end{lemma}

\begin{proof}
For $\psi\in L^\infty_c(0,1)$ the absolute energy is finite, since $0\le G(k,\lambda)\le\log(2/|k-\lambda|)$ on $(0,1)^2$ and the upper bound is integrable. Thus $L^\infty_c(0,1)$ lies in the class of \eqref{A:ven-value}. For each real $\psi\in L^1(0,1)$ with $\lEG(|\psi|)<\infty$, the other condition in \eqref{A:ven-domain} follows from $\int_0^1\Gamma_V(1-k^2)\psi_+(k)\diff k\le(s_+-s_-)\|\psi\|_1$ by \eqref{A:beta}. By Lemma~\ref{A:lem:ven-change},
\[
 \sup_{\psi\in L^\infty_c(0,1)}\mathcal Q_\rmV(\psi;r,t)
 \le M_\rmV(r,t;V)\le\sup_{p\in\cD}\mathcal Q_\rmV(\psi_p;r,t).
\]
Conversely, given $p\in\cD$, put $\psi=\psi_p$ and let
\[
 \psi_n(k)=\mathbf 1_{(1/n,1-1/n)}(k)\max\{-n,\min\{\psi(k),n\}\},\qquad n\ge3 .
\]
Then $\psi_n\in L^\infty_c(0,1)$, $|\psi_n|\le|\psi|$, $(\psi_n)_+\le\psi_+$, and $\psi_n\to\psi$ almost everywhere. The integrands in \eqref{A:ven-objective} for $\psi_n$ are bounded in absolute value, before their constant factors, by $|\alpha_\rmV(k,r,t)\psi(k)|$, $\Gamma_V(1-k^2)\psi_+(k)$ and $G(k,\lambda)|\psi(k)\psi(\lambda)|$. All three are integrable by Lemma~\ref{A:lem:ven-change}. Dominated convergence gives $\mathcal Q_\rmV(\psi_n;r,t)\to\mathcal Q_\rmV(\psi;r,t)$ and proves the reverse inequality.
\end{proof}

\begin{proof}[Proof of Proposition~\ref{A:prop:venakides}]
Take $\sup_{p\in\cD}$ in \eqref{A:ven-expansion}. By \eqref{A:cJ} its left side gives $\cJ(t,r;V)$, and the subtracted integral is independent of $p$. Lemma~\ref{A:lem:ven-suprema} identifies the supremum of $\mathcal Q_\rmV(\psi_p;r,t)$ with $M_\rmV(r,t;V)$ and with the supremum over $\psi\in L^\infty_c(0,1)$. For every $t\ge0$, Theorem~\ref{thm:kdv}\textup{(i)}, \eqref{A:signed-value} and \eqref{A:initial} identify the weak $L^2(\R)$ limit of the KdV solutions $\phi_\varepsilon(t)$ as $\varepsilon\to0$ with $-2\partial_r^2\cJ(t,\cdot\,;V)$. The quadratic integral subtracted in \eqref{A:ven-identity}, including its factor $1/4$, has second derivative $1/2$ in $r$. Applying $-2\partial_r^2$ to \eqref{A:ven-identity} in distributions therefore identifies the weak limit in \eqref{A:ven-limit}.
\end{proof}

\begin{lemma}[Extension of the energy to $L^1(0,1)$]\label{A:lem:ven-L1}
For real $\psi\in L^1(0,1)$ let $g(v)=\psi(\sqrt v)/(2\sqrt v)$ for $0<v<1$, the density in the variable $v=k^2$. Define
\begin{equation}\label{A:closed-energy}
 Ag(u)=\int_u^1\frac{g(v)}{\sqrt{v-u}}\diff v,\qquad
 \lE_{\rm cl}(\psi)=\int_0^1|Ag(u)|^2\diff u\in[0,\infty].
\end{equation}
Then $Ag$ exists almost everywhere, $\lE_{\rm cl}$ is lower semicontinuous on $L^1(0,1)$, and $\lE_{\rm cl}(\psi)=\lEG(\psi)$ whenever $\lEG(|\psi|)<\infty$. Moreover,
\[
 \sup_{\substack{\psi\in L^1(0,1)\\ \psi\ {\rm real}}}
 \left\{2\int_0^1\alpha_\rmV(k,r,t)\psi(k)\diff k
 -2\int_0^1\Gamma_V(1-k^2)\psi_+(k)\diff k
 -\frac1\pi\lE_{\rm cl}(\psi)\right\}=M_\rmV(r,t;V).
\]
\end{lemma}

\begin{proof}
The substitution $v=k^2$ gives $\|g\|_1=\|\psi\|_1$. By Tonelli's theorem, $\|A|g|\|_1=2\int_0^1\sqrt v\,|g(v)|\diff v\le2\|g\|_1$, so the defining integral converges absolutely almost everywhere and $A$ is bounded on $L^1(0,1)$. If $\psi_n\to\psi$ in $L^1(0,1)$, the same substitution and bound give $\|Ag_n-Ag\|_1\le2\|\psi_n-\psi\|_1$, where $g_n(v)=\psi_n(\sqrt v)/(2\sqrt v)$. Choose a subsequence realizing $\liminf_n\|Ag_n\|_2^2$, then a further subsequence on which $Ag_n\to Ag$ almost everywhere. Fatou's lemma gives $\|Ag\|_2^2\le\liminf_n\|Ag_n\|_2^2$. The substitution in \eqref{A:T} gives $\cT\psi=Ag$ on $(0,1)$ and $\cT\psi=0$ above $1$. Thus \eqref{A:energy-CS} gives agreement of the two energies for $\lEG(|\psi|)<\infty$. Consequently each $\psi$ admitted in \eqref{A:ven-value} has the same value of the functional in the displayed supremum as in \eqref{A:ven-objective}. Taking the supremum over these $\psi$ gives the lower bound $M_\rmV(r,t;V)$.

To prove the other inequality, take $\psi$ with $Ag\in L^2(0,1)$. Extend $g$ and $Ag$ by zero outside $(0,1)$. For $\delta>0$ let $g_\delta(v)=\delta^{-1}\int_0^\delta g(v+h)\diff h$ on $(0,1)$. By Fubini's theorem and the substitution $w=v+h$,
\[
 Ag_\delta(u)=\frac1\delta\int_0^\delta Ag(u+h)\diff h\qquad\text{for almost every }0<u<1 .
\]
Indeed, Tonelli's theorem gives the same identity for $|g|$, and its right side is integrable in $u$. The bound $\|g_\delta\|_\infty\le\delta^{-1}\|g\|_1$ gives $A|g_\delta|(u)\le2\|g_\delta\|_\infty\sqrt{1-u}$. Consequently $\psi_\delta(k)=2k g_\delta(k^2)$ has finite absolute energy by Tonelli's theorem and \eqref{A:abel-kernel}. Continuity of translations in $L^1(\R)$ and $L^2(\R)$ gives $g_\delta\to g$ in $L^1(0,1)$ and $Ag_\delta\to Ag$ in $L^2(0,1)$. Hence $\psi_\delta\to\psi$ in $L^1(0,1)$ and $\lEG(\psi_\delta)\to\lE_{\rm cl}(\psi)$. For fixed $(r,t)$, $\alpha_\rmV(\cdot,r,t)$ and $\Gamma_V(1-\cdot^2)$ are bounded by \eqref{A:ven-phase} and \eqref{A:beta}. Since $\|(\psi_\delta)_+-\psi_+\|_1\le\|\psi_\delta-\psi\|_1$, both single integrals in \eqref{A:ven-objective} converge to their values at $\psi$. The value of $\mathcal Q_\rmV(\psi;r,t)$ with $\lEG$ replaced by $\lE_{\rm cl}$ is therefore the limit of $\mathcal Q_\rmV(\psi_\delta;r,t)\le M_\rmV(r,t;V)$. When $\lE_{\rm cl}(\psi)=\infty$ this value is $-\infty$, which completes the proof.
\end{proof}
\par\endgroup
\section{The parabolic shock}\label{B:app:shock}
\begingroup\setlength{\emergencystretch}{4em}

This appendix proves Theorem~\ref{thm:shock}. For $t>0$ write $L(t)=\sqrt{1+t}-(1+t)$ and $R(t)=(\sqrt{1+4t/3}-1)/2$ as in \eqref{edges}, and set
\[
 k=(1+t)^{-1/2},\qquad c=1+\frac1t,
\]
so that $ck^2=1/t$ and $c(1-k^2)=1$. For $\zeta\in\R$ let
\begin{equation}\label{B:sh:U}
 U_{t,\zeta}(y,z)=-\mathbf 1_{\{z>\zeta+cy^2\}},\qquad
 F_\varepsilon(t,\zeta)=F_\varepsilon(U_{t,\zeta})\quad(\varepsilon>0),\qquad
 F(t,\zeta)=F_0(U_{t,\zeta}),
\end{equation}
where $F_\varepsilon(U_{t,\zeta})$ is the free energy (\ref{free-energy}) for the measure $\rho_\varepsilon$ of the same $t$, and $F_0$ is defined in \eqref{F0}. Since $|U_{t,\zeta}|\le1$ and $U_{t,\zeta}$ vanishes below $z=\zeta+cy^2$, Theorem~\ref{thm:laplace} gives
\begin{equation}\label{B:sh:min}
 F(t,\zeta)=\min\Bigl\{\Bulk(\rho,j)-\int_{\{z>\zeta+cy^2\}}\rho\,\diff y\,\diff z\Bigr\},
\end{equation}
where the minimum is over the pairs of finite action, that is, measurable pairs $(\rho,j)$ with $\rho\ge0$, $\partial_y\rho+\partial_zj=0$ in distributions and $\Bulk(\rho,j)<\infty$, as in \eqref{continuity}--\eqref{action}. It is attained at exactly one pair.

The limits of $\phi_\varepsilon$ and of $\phi_\varepsilon^2$ are given by derivatives of $F$ (Section~\ref{B:ss:reduction}), and we compute these derivatives by finding the minimizer in \eqref{B:sh:min}. Section~\ref{B:ss:values} states the minimizer (Theorem~\ref{B:thm:minimizer}) and the derivatives of $F$ (Theorem~\ref{B:thm:values}), and deduces Theorem~\ref{thm:shock} from them. Section~\ref{B:ss:equations} derives the minimizer formally: in coordinates that follow the parabola, the equations for the minimizer are a complex Burgers equation, whose solution is given by one analytic function $B$. Section~\ref{B:ss:B} gives the properties of $B$. Section~\ref{B:ss:interior} proves Theorem~\ref{B:thm:minimizer} between the edges, and Section~\ref{B:ss:derivatives} deduces Theorem~\ref{B:thm:values}; the statements that these two proofs quote are proved in Section~\ref{B:ss:proofs}, and Theorem~\ref{B:thm:minimizer} outside the edges in Section~\ref{B:ss:exterior}. Section~\ref{B:ss:whitham} compares the result with the Whitham equations.

\subsection{Reduction to the variable \texorpdfstring{$\zeta$}{\unichar{950}}}\label{B:ss:reduction}

For $t>0$ and $x,r\in\R$ take $V(x,r)=-\mathbf 1_{\{r<-x^2\}}$ and set $F^-_\varepsilon(t,x,r)=F_\varepsilon(V_{t,x,r})$, with $V_{t,x,r}$ as in \eqref{formula}. Recall from Section~\ref{sec:intro-shock} that $\phi^-_\varepsilon=2\partial_r^2F^-_\varepsilon$ and $\phi_\varepsilon(t,x,r)=1+\phi^-_\varepsilon(t,x,r+t/2)$.

\begin{proposition}\label{B:prop:reduction}
For $\varepsilon>0$ the function $F_\varepsilon(t,\zeta)$ is smooth on $(0,\infty)\times\R$, and with $w_\varepsilon=2\partial_\zeta^2F_\varepsilon$,
\begin{align}
 \phi_\varepsilon(t,x,r)&=1+w_\varepsilon(t,\zeta),\qquad \zeta=r+\frac t2+\frac{x^2}{1+t},\label{B:sh:zeta}\\
 w_\varepsilon^2&=8\partial_\zeta\partial_tF_\varepsilon+\frac4{1+t}\partial_\zeta F_\varepsilon+\frac{2\varepsilon^2}3\partial_\zeta^4F_\varepsilon.\label{B:sh:square}
\end{align}
The function $w_\varepsilon$ solves the equation in (\ref{cyl}), and $w_\varepsilon(t)\to-\mathbf 1_{\{\zeta<0\}}$ in $\mathcal D'(\R)$ as $t\downarrow0$.
\end{proposition}

\begin{proof}
We first show that
\begin{equation}\label{B:sh:reduce}
 F^-_\varepsilon(t,x,r)=F_\varepsilon\Bigl(t,\ r+\frac{x^2}{1+t}\Bigr).
\end{equation}
Substituting $V$ into \eqref{formula} gives $V_{t,x,r}(y,z)=-\mathbf 1\{z>r+(y-x)^2/t+y^2\}$. Completing the square gives
\[
 \frac{(y-x)^2}t+y^2=c\Bigl(y-\frac x{1+t}\Bigr)^2+\frac{x^2}{1+t}.
\]
Thus $V_{t,x,r}(y,z)=U_{t,r+x^2/(1+t)}(y-x/(1+t),z)$. By stationarity of the lines in \eqref{scaled}, translating $y$ by $x/(1+t)$ leaves the expectation in \eqref{free-energy} unchanged. This proves \eqref{B:sh:reduce}.

The rescaled data $V^\varepsilon(x,r)=V(\varepsilon x,\varepsilon r)$ satisfy $|V^\varepsilon|\le1$ and vanish for $r>0$. By \cite[Theorem~3.1(ii)]{QuastelRodriguezAiryPI} and the scaling after \eqref{formula}, $\phi^-_\varepsilon$ solves \eqref{KP} and tends to $V$ in $\mathcal D'(\R^2)$ as $t\downarrow0$. By \cite[Propositions~3.3 and~2.6]{QuastelRodriguezAiryPI}, the free energy \eqref{free-energy} for $\varepsilon=1$ and the data $V^\varepsilon$ is $-\log\det(I-A)$, where the operator $A$ is analytic in trace norm and tends to zero with all its derivatives as $r\to+\infty$. With $A$ evaluated at $(t/\varepsilon,x/\varepsilon,r/\varepsilon)$, the scaling in the proof of Lemma~\ref{C:lem:square} gives $F^-_\varepsilon=-\varepsilon^2\log\det(I-A)$. Thus $F^-_\varepsilon$ is smooth and its derivatives vanish as $r\to+\infty$. This fixes the integration constant at zero when we integrate \eqref{KP} in $r$ as in that proof, giving
\begin{equation}\label{B:sh:square-KP}
 \bigl(2\partial_r^2F^-_\varepsilon\bigr)^2=8\partial_r\partial_tF^-_\varepsilon+2\partial_x^2F^-_\varepsilon+\frac{2\varepsilon^2}3\partial_r^4F^-_\varepsilon,
\end{equation}
which is \eqref{square} for $V$. By \eqref{B:sh:reduce}, $F_\varepsilon(t,\zeta)=F^-_\varepsilon(t,0,\zeta)$ is smooth and $\phi^-_\varepsilon(t,x,r)=w_\varepsilon(t,r+x^2/(1+t))$, which with $\phi_\varepsilon(t,x,r)=1+\phi^-_\varepsilon(t,x,r+t/2)$ gives \eqref{B:sh:zeta}. By \eqref{B:sh:reduce} and the chain rule, \eqref{B:sh:square-KP} becomes \eqref{B:sh:square}: the terms with $x^2$ cancel in $8\partial_r\partial_tF^-_\varepsilon+2\partial_x^2F^-_\varepsilon$.

Differentiating \eqref{B:sh:square} in $\zeta$ and dividing by $4$ gives the equation in (\ref{cyl}). For the initial condition, let $\varphi_0,\varphi\in C_c^\infty(\R)$ with $\int\varphi_0=1$. Substituting $r=\zeta-x^2/(1+t)$ in the pairing with $\phi^-_\varepsilon(t)$ gives
\[
 \langle w_\varepsilon(t),\varphi\rangle
 =\bigl\langle\phi^-_\varepsilon(t),\varphi_0(x)\varphi(r+x^2/(1+t))\bigr\rangle
 \longrightarrow -\int_{-\infty}^0\varphi(\zeta)\diff\zeta.
\]
Indeed, the test functions converge in $C_c^\infty(\R^2)$ as $t\downarrow0$, and $V(x,r)=-\mathbf1_{\{r+x^2<0\}}$.
\end{proof}

\paragraph{Uniqueness and limits at infinity at fixed dispersion.}
\begingroup
\def\eps{\varepsilon}\def\Ai{\operatorname{Ai}}\def\ds{\,ds}
\def\head#1{\par\medskip\noindent\textbf{#1}\enspace}
Fix $\eps>0$ and put $b=\eps^2/12$. For the upward step we use the equation
\begin{equation}\label{step:kp}
 \phi_t-\tfrac14\partial_r(\phi^2)+b\phi_{rrr}
 +\tfrac14\partial_x^2\partial_r^{-1}(\phi-1)=0,
 \qquad \phi(0,x,r)=\mathbf1_{\{r>-x^2\}},
\end{equation}
where $\partial_r^{-1}g(t,x,r)=-\int_r^\infty g(t,x,v)\,dv$.
Let $\phi_\eps^-$ be the Airy path-integral solution with initial data
$-\mathbf1_{\{r<-x^2\}}$ and primitive $\partial_r^{-1}\phi_\eps^-$, and set
$\phi_\eps(t,x,r)=1+\phi_\eps^-(t,x,r+t/2)$.

\begin{lemma}
For each $0<T<\infty$, $\phi_\eps$ is the unique real distributional solution of
\eqref{step:kp} on $(0,T)\times\R^2$ with the stated initial trace in $\mathcal D'(\R^2)$
and, for some $M,\delta>0$,
\begin{equation}\label{step:class}
 |\phi(t,x,r)-1|\le M e^{-\delta r_+}\quad\text{almost everywhere}.
\end{equation}
Uniqueness is up to equality almost everywhere. For $t>0$ and $x\in\R$,
\begin{equation}\label{step:limits}
 \lim_{r\to-\infty}\phi_\eps(t,x,r)=1-\frac1{\sqrt{1+t}},
 \qquad
 \lim_{r\to+\infty}\phi_\eps(t,x,r)=1.
\end{equation}
The limits are uniform for $0<t\le T$ and $x$ in compact sets. The constants in the
estimates may depend on $\eps$ and $T$.
\end{lemma}

\noindent\textit{Proof.}
We first show that any solution in this class agrees with the path integral. We then
construct one in this class by solving a one-dimensional equation.

If $\phi$ satisfies \eqref{step:kp} and \eqref{step:class}, then
$\psi(t,x,r)=\phi(t,x,r-t/2)-1$ solves KP with primitive $\partial_r^{-1}\psi$,
initial trace $-\mathbf1_{\{r<-x^2\}}$ and bound
$|\psi|\le M e^{\delta T/2}e^{-\delta r_+}$.
Indeed, the change of variables contributes $\psi_r/2$ to $\phi_t$,
which cancels $-\psi_r/2$ from $-\partial_r(1+\psi)^2/4$. The uniform bound
allows translation of the test function in the initial trace.
Apply \cite[Theorem~3.16]{QuastelRodriguezAiryPI} to $\psi(\eps t,\eps x,\eps r)$ on $0<t<T/\eps$.
It has dispersion one, initial data $-\mathbf1_{\{r<-\eps x^2\}}$ and a bound by
$M e^{\delta T/2}e^{-\eps\delta r_+}$. The theorem identifies it with the Airy path integral
for these data. Rescaling gives $\psi=\phi_\eps^-$ almost everywhere.
By \cite[Theorem~3.1(ii)]{QuastelRodriguezAiryPI} this path-integral solution is analytic at positive times.

\head{Reduction to one space variable.}
Put $k=(1+t)^{-1/2}$, $a=k/2$, $d=\sqrt{1+t}-1$, so $d'=a$. Write
\[
 \zeta=r+\tfrac t2+\frac{x^2}{1+t},\qquad
 \phi=1+w(t,\zeta),\qquad w(t,\zeta)=-k\,u(t,\zeta-d).
\]
The transverse term is
$\tfrac14\partial_x^2\partial_r^{-1}w=w/(2(1+t))+x^2w_\zeta/(1+t)^2$.
Its second term cancels $-x^2w_\zeta/(1+t)^2$ from $\phi_t$.
The translation by $t/2$ cancels the linear term from $\phi^2$, leaving
\[
 w_t-\tfrac12 w w_\zeta+b w_{\zeta\zeta\zeta}+\frac{w}{2(1+t)}=0,
 \qquad w(0,\zeta)=-\mathbf1_{\{\zeta<0\}}.
\]
Since $k'=-k/(2(1+t))$, substitution of $w=-k u(t,\zeta-d)$ gives, with $s=\zeta-d$,
\begin{equation}\label{step:u}
 u_t+b u_{sss}+a(u-1)u_s=0,\qquad u(0,s)=\mathbf1_{\{s<0\}} .
\end{equation}
These computations hold distributionally for bounded $u$ decaying exponentially on the right,
with $(u-1)u_s=\partial_s(u^2/2-u)$. We construct such a solution with left limit $1$.

\newpage
\noindent\textbf{Removing the oscillatory part of the forcing.}
To account for the jump in the initial data,
we start with the linear Airy evolution $L$ of the step. With $D=\partial_t+b\partial_s^3$,
$\ell=(3bt)^{1/3}$ and $q=s/\ell$, put
\[
 L(t,s)=\int_q^\infty\Ai(v)\,dv,\qquad
 P(t,s)=s(L(t,s)-1)+\ell\Ai'(q).
\]
The equation $\Ai''(q)=q\Ai(q)$ and $\ell'=b/\ell^2$ give
$DL=DP=0$, $P_s=L-1$. The Airy integral on $\R$ equals $1$ \cite[9.10.11]{DLMF}, so $L$ tends to
the initial step at every $s\ne0$ as $t\downarrow0$.

We give the bounds used below, uniformly for $0<t\le T+1$. Constants depend only on
$b,T$ and the fixed cutoffs. Put $m(s)=(1+s^2)^{1/2}$. For $s\le0$,
\begin{equation}\label{step:airy}
 |L-1|\le C m^{-3/4},\quad |P|\le C m^{-5/4},\quad
 |L_s|\le C t^{-1/3},\quad |L_{ss}|\le C t^{-3/4}m^{1/4}.
\end{equation}
Indeed, for $q<-1$, $|\Ai(q)|\le C|q|^{-1/4}$ and $|\Ai'(q)|\le C|q|^{1/4}$
\cite[9.7.9--10]{DLMF}. Integrating $\Ai(v)=\Ai''(v)/v$ twice gives
\[
 L-1=-\frac{\Ai'(q)}q-\int_{-\infty}^q\frac{\Ai'(v)}{v^2}\,dv,\qquad
 \int_{-\infty}^q\frac{\Ai'(v)}{v^2}\,dv
 =\frac{\Ai(q)}{q^2}+2\int_{-\infty}^q\frac{\Ai(v)}{v^3}\,dv=O(|q|^{-9/4}).
\]
Multiplication by $s=\ell q$ gives $-\ell\Ai'(q)$, cancelling the second term of $P$.
Thus $P=O(\ell |q|^{-5/4})$ there and
$P=\int_{-\infty}^s(L(t,v)-1)\,dv$ as an improper integral.
For the last two bounds of \eqref{step:airy} use $L_s=-\Ai(q)/\ell$ and $L_{ss}=-\Ai'(q)/\ell^2$.
For $s\ge0$, the positive-argument bounds \cite[9.7.5--6, 9.10.4]{DLMF} give
\[
 |L|+t^{1/3}|L_s|+t^{2/3}|L_{ss}|\le C e^{-2s}.
\]

For an $H^1$ estimate on $u-L$, differentiating the forcing $a(L-1)L_s$ produces
$a(L-1)L_{ss}$. On the left, \eqref{step:airy} bounds this product only by
$Ct^{-3/4}m^{-1/2}$, whose square is not integrable in $s$. We cancel the forcing
there using
\[
 D(P^2)=2P\,DP+6bP_s P_{ss}=6b(L-1)L_s .
\]
Take a smooth $\chi$ equal to $1$ on $s\le-2$ and $0$ on $s\ge-1$. Define
\[
 B=-\frac{a}{6b}\chi P^2,\qquad A=L+B,\qquad c=A-1,\qquad f=DA+a c A_s .
\]
Then $B$ tends to zero pointwise as $t\downarrow0$, and
\begin{align*}
 f={}&a(1-\chi)(L-1)L_s-\frac{a'}{6b}\chi P^2
 -\frac a6\bigl(\chi'''P^2+3\chi''(P^2)_s+3\chi'(P^2)_{ss}\bigr)\\
 &+a\,\partial_s\bigl((L-1)B+B^2/2\bigr).
\end{align*}
With $g(t)=1+t^{-3/4}$ we obtain
\begin{equation}\label{step:coeff}
 \|c\|_\infty\le C,\qquad
 \|c_s\|_\infty+\|m^{-1/4}c_{ss}\|_\infty+
 \|f\|_{H^1}+\|m^{1/2}f\|_2+\|e^s f\|_2\le Cg(t).
\end{equation}
In fact, on $s\le-2$, \eqref{step:airy} gives $|B|\le Cm^{-5/2}$,
$|B_s|\le Cm^{-2}$ and $|B_{ss}|\le C(1+t^{-1/3})m^{-5/4}$. In particular,
$|(L-1)B_{ss}|\le Cg(t)m^{-2}$ and $|L_{ss}B|\le Cg(t)m^{-9/4}$.
This gives $|f|+|f_s|\le Cg(t)m^{-2}$. On $[-2,0]$ only $P$ through $P_{sss}=L_{ss}$
and $L$ through $L_{ss}$ occur; $|L_s|^2\le Ct^{-2/3}$. On the right
$|f|+|f_s|\le Cg(t)e^{-2s}$.

\newpage
\noindent\textbf{Construction and energy estimates.}
Writing $u=A+h$ in \eqref{step:u}, we need
\begin{equation}\label{step:h}
 h_t+b h_{sss}+a\,\partial_s(ch+h^2/2)=-f,\qquad h(0)=0.
\end{equation}
We first add $\nu h_{ss}$ on the right, $\nu=1/n$, and replace $c,f$ by
\[
 c_n(t,s)=\theta(s/n)c(t+1/n,s),\qquad
 f_n(t,s)=\theta(s/n)f(t+1/n,s),
\]
where $n\ge1$ and $\theta\in C_c^\infty((-2,2))$ equals $1$ on $[-1,1]$.
These functions satisfy \eqref{step:coeff} uniformly in $n$.
Write $h_n$ for the solution of this regularized equation with initial value zero.
We omit the indices on $h_n,c_n,f_n$ in the estimates.

For fixed $n$, with $S(v)=\exp(v(\nu\partial_s^2-b\partial_s^3))$, the integral equation is
\[
 h(t)=-\int_0^t\left[a(y)\partial_s S(t-y)\bigl(ch+h^2/2\bigr)(y)
                  + S(t-y)f(y)\right]\,dy .
\]
The right side is a contraction on the unit ball in $C([0,\tau];H^1)$ for small $\tau$:
$H^1(\R)$ is an algebra and $\|\partial_s S(v)\|_{H^1\to H^1}\le C(\nu v)^{-1/2}$.
The solution continues while its $H^1$ norm stays bounded.
For fixed $\nu>0$, $\partial_s S(v)$ gains half a derivative with norm
$O_\nu(v^{-3/4})$ near zero. Iteration in the integral equation with smooth coefficients
and zero initial data justifies the integrations by parts below.

For any smooth bounded weight $p$ with bounded first three derivatives,
multiplication by $ph$ and integration on $\R$ give
\begin{align}
 \tfrac12\frac{d}{dt}\int p h^2
 &=-\int(\tfrac{3b}2p'+\nu p)h_s^2
 +\tfrac12\int\bigl(bp'''+\nu p''+a(p'c-p c_s)\bigr)h^2 \notag\\
 &\hspace{8mm}+\tfrac a3\int p' h^3-\int p h f. \label{step:moment}
\end{align}
All integrals here and below are in $s$. Taking $p=1$ gives
$\frac{d}{dt}\|h\|_2^2\le Cg(t)(1+\|h\|_2^2)$,
so $\|h\|_2\le C$ by Gronwall, since $g\in L^1(0,T)$.

For the derivative estimate use the KdV energy
\[
 E=\frac b2\int h_s^2-\frac a6\int h^3,\qquad
 E'=\int(-bh_{ss}-ah^2/2)h_t-\frac{a'}6\int h^3 .
\]
The terms $-bh_{sss}-ahh_s$ in $h_t$ contribute zero since they equal
$\partial_s(-bh_{ss}-ah^2/2)$. Substituting the other terms of $h_t$ and using
\[
 \int h_{ss}(ch)_s=-\tfrac32\int c_s h_s^2-\int c_{ss}h h_s,\qquad
 \int h^2(ch)_s=\tfrac23\int c_s h^3
\]
gives
\begin{align}
 E'={}&-\tfrac{3ab}2\int c_s h_s^2-ab\int c_{ss}h h_s
 +\int\bigl(\tfrac{a^2}3 c_s-\tfrac{a'}6\bigr)h^3 \notag\\
 &-b\int h_s f_s+\tfrac a2\int h^2 f
 -\nu b\int h_{ss}^2-\tfrac{\nu a}2\int h^2h_{ss}.\label{step:energy}
\end{align}
To bound the term with $c_{ss}$ we must also control a spatial moment of $h^2$.
For $N\ge3n$, put $p_N=Nm/(N+m)$ and $Y_N=\int p_Nh^2$.
Then $p_N\ge m/2$ on the support of $c$ and $p_N\le m$ everywhere. Thus
\[
 \left|\int c_{ss}h h_s\right|\le Cg(t)Y_N^{1/2}\|h_s\|_2 .
\]

\newpage
\noindent\textbf{Closing the two estimates.}
Since $\|h\|_\infty^2\le2\|h\|_2\|h_s\|_2$, the $L^2$ bound gives
$\int |h|^3\le C\|h_s\|_2^{1/2}$ and $\int h^4\le C\|h_s\|_2$.
The last term in \eqref{step:energy} is bounded in absolute value by
$\tfrac{\nu b}2\|h_{ss}\|_2^2+C\nu\int h^4$.
Using \eqref{step:coeff}, $\|f\|_\infty\le C\|f\|_{H^1}$ and the bounds on $p_N$ and
its first three derivatives ($|p_N^{(j)}|\le C$ for $1\le j\le3$),
\eqref{step:energy} and \eqref{step:moment} give
\[
 E'+Y_N'\le Cg(t)\bigl(1+\|h_s\|_2^2+Y_N\bigr).
\]
Here $|\int p_N h f|\le Y_N^{1/2}\|m^{1/2}f\|_2$.
Since $E\ge \tfrac b4\|h_s\|_2^2-C_0$ for some fixed $C_0$, Gronwall applied to $E+Y_N+C_0+1$
gives existence up to $T$ and a uniform bound. Let $N\to\infty$ to get
$\sup_{t\le T}(\|h(t)\|_{H^1}^2+\int m h(t)^2)\le C$.

For exponential decay take $p=Ne^{2s}/(N+e^{2s})$ in \eqref{step:moment}.
Now $p'\ge0$ and $|p^{(j)}|\le Cp$ for $1\le j\le3$. The term with $h_s^2$
is nonpositive, $\int p'|h|^3\le C\|h\|_\infty\int p h^2$, and
$\int p f^2\le\|e^s f\|_2^2$. Using Cauchy--Schwarz in the form
$|\int p h f|\le(\int p h^2)^{1/2}\|e^s f\|_2$ keeps the coefficient integrable
in time. Gronwall and monotone convergence therefore give
\begin{equation}\label{step:uniform}
 \sup_{n\ge1,\ 0\le t\le T}
 \left(\|h_n(t)\|_{H^1}^2+\int (m+e^{2s})h_n(t,s)^2\ds\right)<\infty .
\end{equation}

\head{Passage to the limit.}
The regularized equation and \eqref{step:uniform} give
$\|\partial_t h_n(t)\|_{H^{-2}}\le C g(t)$: the third derivative is bounded in $H^{-2}$
by $\|h_n\|_{H^1}$ and $c_nh_n+h_n^2/2$ is bounded in $L^2$.
Thus the family is equicontinuous
in $H^{-2}$, hence in $H^{3/4}$ by interpolation with $H^1$. The embedding
$H^{3/4}(\R)\subset C_b(\R)$ and
$|h_n(t,s)-h_n(t,s')|\le C|s-s'|^{1/2}$ give a subsequence converging locally
uniformly on $[0,T]\times\R$ to a continuous $h$ with $h(0)=0$.
The coefficients converge locally uniformly for $t>0$ and
$n^{-1}\partial_s^2 h_n\to0$ in distributions, so $h$ solves \eqref{step:h}.

For $s<0$, integrate $(h_n^2)_s$ from $-\infty$ to $s$; for $s>0$ integrate
from $s$ to $\infty$. By \eqref{step:uniform} and Cauchy--Schwarz on these half-lines,
\[
 |h_n(t,s)|^2\le
 \begin{cases}
 C m(s)^{-1/2}, &s<0,\\
 C e^{-s}, &s>0 .
 \end{cases}
\]
The bounds pass to $h$. Thus $u=A+h$ solves \eqref{step:u} and, uniformly for $0<t\le T$,
\[
 u(t,s)=1+O(|s|^{-1/4})\quad(s\to-\infty),\qquad
 u(t,s)=O(e^{-s/2})\quad(s\to+\infty).
\]
As $t\downarrow0$, $h$ and $B$ tend locally uniformly to zero, while $L$ converges
to the step uniformly on compact sets away from $s=0$. In the original variables,
$s=r+t/2+x^2/(1+t)-d(t)\ge r$ since $d(t)\le t/2$. Thus \eqref{step:class} holds,
and on bounded $x$-sets $s-r$ stays bounded, proving \eqref{step:limits}. The initial
trace follows by dominated convergence off the parabola $r=-x^2$.
The uniqueness argument at the start of the proof identifies this continuous solution
with $\phi_\eps$ everywhere at positive times.\hfill$\square$

\endgroup

\begin{proposition}\label{B:prop:limits}
As $\varepsilon\to0$, $F_\varepsilon\to F$ uniformly on compact subsets of $(0,\infty)\times\R$. The function $F$ is continuous, $\partial_\zeta^2F\in L^2_{\rm loc}$, and the distribution
\begin{equation}\label{B:sh:defect}
 \mathfrak D_0=8\partial_\zeta\partial_tF+\frac4{1+t}\partial_\zeta F-4\bigl(\partial_\zeta^2F\bigr)^2
\end{equation}
is a nonnegative measure on $(0,\infty)\times\R$. On $(0,\infty)\times\R^2$,
\[
 \phi_\varepsilon\rightharpoonup\bar\phi=1+2\partial_\zeta^2F(t,\zeta)\ \text{ weakly in }L^2_{\rm loc},\qquad
 \phi_\varepsilon^2\diff t\,\diff x\,\diff r\to\bar\phi^2\diff t\,\diff x\,\diff r+\mathfrak D\ \text{ vaguely},
\]
where $\zeta$ is as in \eqref{B:sh:zeta} and $\mathfrak D$ is the image of the measure $\mathfrak D_0(\diff t,\diff\zeta)\,\diff x$ under the map $(t,\zeta,x)\mapsto(t,x,\zeta-t/2-x^2/(1+t))$ obtained by solving \eqref{B:sh:zeta} for $r$. If $\mathfrak D_0$ vanishes on an open set $O\subset(0,\infty)\times\R$, then $\phi_\varepsilon\to\bar\phi$ in $L^2_{\rm loc}$ on the set of the $(t,x,r)$ with $(t,\zeta)\in O$.
\end{proposition}

\begin{proof}
Let $0<\tau<1$. For $\tau\le t\le1/\tau$ and $\lvert\zeta\rvert\le1/\tau$ the functions $U_{t,\zeta}$ are bounded by $1$, vanish outside $\{z\ge(1+\tau)y^2-1/\tau\}$, and depend continuously on $(t,\zeta)$ in $L^1_{\rm loc}(\R^2)$. This family is therefore compact in $L^1_{\rm loc}$. Theorem~\ref{thm:laplace-full} gives uniform convergence on the indicated rectangle, so $F$ is continuous there as a uniform limit of continuous functions.

By \eqref{B:sh:square}, Lemma~\ref{C:lem:limits} applies on $(0,\infty)\times\R$ to the functions $F_\varepsilon(t,\zeta)$, with $r$ replaced by $\zeta$, $\mathsf L=8\partial_\zeta\partial_t+\frac4{1+t}\partial_\zeta$ and $\mathsf P=\frac23\partial_\zeta^4$ in \eqref{C:eq:square-form}. It gives that $\mathfrak D_0=\mathsf LF-(2\partial_\zeta^2F)^2$ is a nonnegative measure, that $w_\varepsilon\rightharpoonup2\partial_\zeta^2F$ weakly in $L^2_{\rm loc}$ and $w_\varepsilon^2\diff t\,\diff\zeta\to\mathsf LF$ vaguely, and that $w_\varepsilon\to2\partial_\zeta^2F$ in $L^2_{\rm loc}(O)$ if $\mathfrak D_0$ vanishes on $O$. These limits pass to the variables $(t,x,r)$, because $\phi_\varepsilon=1+w_\varepsilon(t,\zeta)$ depends on $(x,r)$ only through $\zeta$, and the map $(t,\zeta,x)\mapsto(t,x,r)$ given by \eqref{B:sh:zeta} preserves Lebesgue measure. In $\phi_\varepsilon^2=1+2w_\varepsilon+w_\varepsilon^2$, the first two terms converge weakly to $1+4\partial_\zeta^2F$. Subtracting $\bar\phi^2$ from the limit thus leaves precisely the image of $\mathfrak D_0(\diff t,\diff\zeta)\,\diff x$.
\end{proof}

\subsection{The minimizer and the limits}\label{B:ss:values}

For $\zeta\ge R(t)$ the minimizer in \eqref{B:sh:min} is the equilibrium $(\rho_*,0)$. For $\zeta<R(t)$, apart from $L(t)$ and one other value $\zeta_*(t)$, we show that the density of the minimizer is positive in a bounded region above the parabola (Figure~\ref{fig:minimizer}), and that the minimizer is given by an analytic function $B$ of a complex variable $E$, through the equation \eqref{B:sh:G} below. Section~\ref{B:ss:equations} explains where this equation and the function $B$ come from: the conditions for a minimizer are a complex Burgers equation for a function $p$ whose imaginary part is $\pi$ times the density, $E$ is a second complex function, which is constant along the characteristics, and the solution is a relation between $p$ and $E$, which below the parabola is $p=y+B(E)$.

\begin{figure}[!htbp]
\centering
\includegraphics[width=\linewidth]{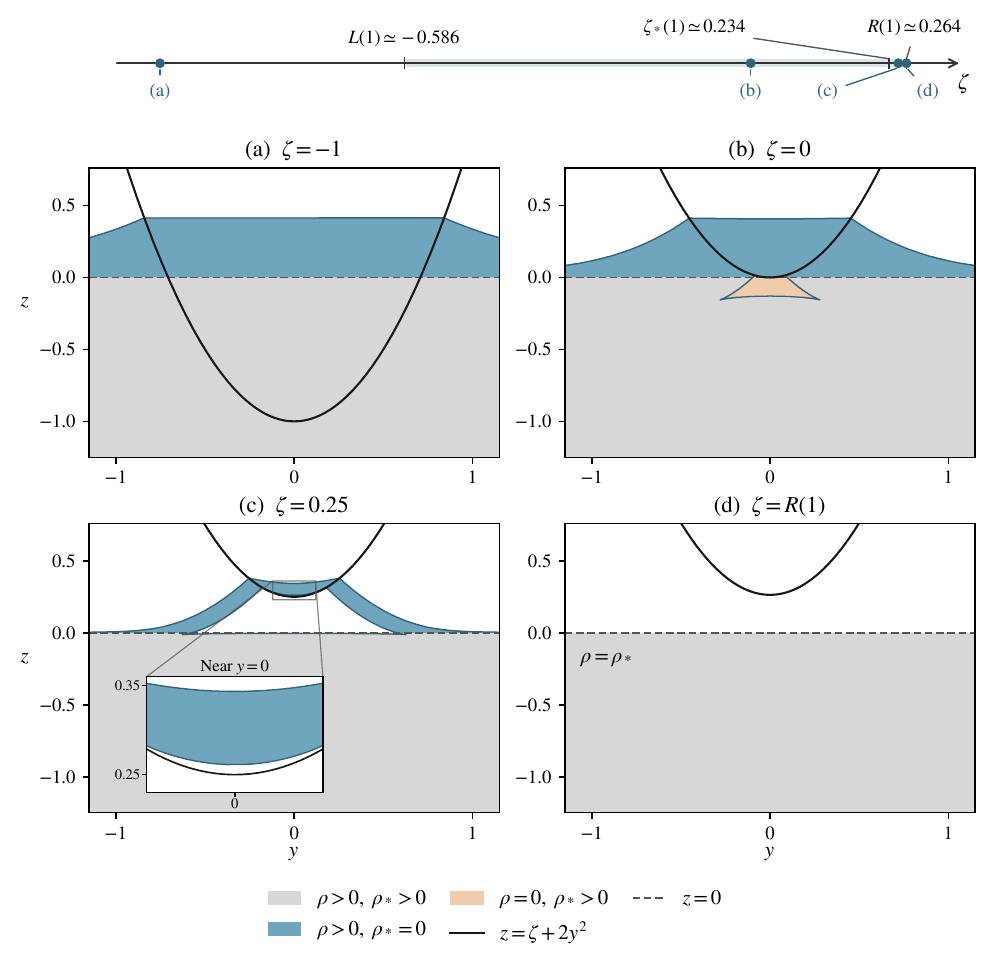}
\caption{The numerically computed support of the minimizing density $\rho$ in \eqref{B:sh:min} at $t=1$, compared with that of $\rho_*(z)=\pi^{-1}\sqrt{(-z)_+}$. The parameter axis gives $L(1)\simeq-0.586$, $\zeta_*(1)\simeq0.234$ and $R(1)\simeq0.264$. The dashed horizontal line is $z=0$ and the solid black curve is $z=\zeta+2y^2$. At $y=0$ the interval of positive density above the parabola starts at $z=\zeta$ in (b) and at $z=\zeta+e_2-1$ in (c) (Lemma~\ref{B:lem:midline} and inset). In (d), $\rho=\rho_*$ everywhere. The support is computed from Theorem~\ref{B:thm:minimizer}. For the two interior panels we solved \eqref{B:sh:spectral} by quadrature and root finding and located the zero-density regions by Lemma~\ref{B:lem:roots}\textup{(iii)}.}
\label{fig:minimizer}
\end{figure}\FloatBarrier

For $L(t)<\zeta<R(t)$ the analytic function $B$ used to recover $(\rho,j)$ depends on three branch points. We call $(e_1,e_2,e_3)$ a \emph{triple} if $e_1<0<e_2<e_3$ and $e_3>1$. For such a triple set
\[
 W(E)=\sqrt{E-e_1}\,\sqrt{E-e_2}\,\sqrt{E-e_3},\qquad\Delta(E)=\sqrt E-\sqrt{E-1},
\]
where, here and below, a square root of a complex variable is the branch that is positive on the positive half-line and continuous on the closed upper half-plane, and let
\begin{equation}\label{B:sh:B}
 B(E)=\frac{W(E)}\pi\int_{e_2}^{e_3}\frac{\Re\Delta(\lambda)}{\lvert W(\lambda)\rvert}\,\frac{\diff\lambda}{E-\lambda},\qquad\Im E>0.
\end{equation}
For real $E$ we also write $B(E)$ for the limit from $\Im E>0$ wherever it exists (Lemma~\ref{B:lem:B}). We call $(e_1,e_2)$ the \emph{gap} of the triple and $(e_2,e_3)$ its \emph{band}.

\begin{proposition}\label{B:prop:triple}
Let $L(t)<\zeta<R(t)$. There is exactly one triple $(e_1,e_2,e_3)$ for which the function $B$ in \eqref{B:sh:B} satisfies
\begin{equation}\label{B:sh:spectral}
 B(E)^2=k^2(E+\zeta)+O(E^{-1})\quad\text{as }E\to\infty,\qquad
 \int_{e_1}^{e_2}\bigl\{B(E)-\Re\Delta(E)\bigr\}\diff E=0.
\end{equation}
This triple is a continuous function of $(t,\zeta)$. It tends to $(0,0,1+t)$ as $\zeta\downarrow L(t)$ and to $(-R(t),e_*,e_*)$ as $\zeta\uparrow R(t)$, where $e_*=(1+R(t))^2/(1+2R(t))>1$, locally uniformly in $t$. For each $t$, $e_2$ is an increasing function of $\zeta$, and $e_2=1$ at exactly one point $\zeta=\zeta_*(t)$. The function $\zeta_*$ is continuously differentiable, and the triple is a continuously differentiable function of $(t,\zeta)$ on $\{(t,\zeta):t>0,\ L(t)<\zeta<R(t),\ \zeta\ne\zeta_*(t)\}$.
\end{proposition}

The edges $L(t)$ and $R(t)$ are thus the values of $\zeta$ at which the gap and the band close. Section~\ref{B:ss:triple} proves Proposition~\ref{B:prop:triple}, including the limits used here. At fixed $t$, as $\zeta\downarrow L(t)$ both endpoints $e_1,e_2$ of the gap tend to $0$ and $B(E)$ tends to $k\sqrt{E-1-t}+\Delta(E)$ near infinity. Since $\Delta(E)=\frac12E^{-1/2}+O(E^{-3/2})$, the square of this limit is $k^2E-1+k+O(E^{-1})$. Comparing constant terms in \eqref{B:sh:spectral} gives $\zeta=(k-1)/k^2=L(t)$. As $\zeta\uparrow R(t)$ the band closes at a point $e_*$. The measure $\frac1\pi\lvert(\lambda-e_2)(\lambda-e_3)\rvert^{-1/2}\diff\lambda$ on the band then tends to the unit mass at $e_*$, and by \eqref{B:sh:B} the function $B(E)$ tends to $\sqrt{E-e_1}\,\Delta(e_*)/\sqrt{e_*-e_1}$. The first condition in \eqref{B:sh:spectral} says that this limit is $k\sqrt{E+\zeta}$, which is the function $B$ of the equilibrium (Section~\ref{B:ss:equations}): thus $e_1=-\zeta$, and with the second condition,
\begin{equation}\label{B:sh:right-edge}
 k\sqrt{e_*+\zeta}=\sqrt{e_*}-\sqrt{e_*-1},\qquad k\,(e_*+\zeta)^{3/2}=e_*^{3/2}-(e_*-1)^{3/2}.
\end{equation}
Dividing the second equation by the first gives $\zeta=e_*-1+\sqrt{e_*(e_*-1)}>0$. Hence $e_*=(1+\zeta)^2/(1+2\zeta)$, and the first equation squared gives $3\zeta(1+\zeta)=t$, so $\zeta=R(t)$. Section~\ref{B:ss:exterior} gives a second description of the right edge: for $\zeta\ge R(t)$ no single line gains by rising above the parabola, and so $\Bulk(\rho,j)\ge\int_{z>\zeta+cy^2}\rho\,\diff y\,\diff z$ for every pair of finite action.

We express the minimizing pair in terms of the signed depth below the parabola,
\begin{equation}\label{B:sh:s}
 s=\zeta+cy^2-z,
\end{equation}
so that $s<0$ above the parabola and $s>0$ below it. The proof of the following theorem is in Section~\ref{B:ss:interior} for $L(t)<\zeta<R(t)$ with $\zeta\ne\zeta_*(t)$ and in Section~\ref{B:ss:exterior} for $\zeta<L(t)$ and $\zeta\ge R(t)$.

\begin{theorem}\label{B:thm:minimizer}
Let $(\rho,j)$ be the minimizer in \eqref{B:sh:min}.
\begin{enumerate}[label=\textup{(\roman*)}]
\item If $\zeta\ge R(t)$, then $(\rho,j)=(\rho_*,0)$. For every $\zeta<R(t)$, $F(t,\zeta)<0$.
\item Let $\zeta<R(t)$ with $\zeta\notin\{L(t),\zeta_*(t)\}$. Let $B$ be the function \eqref{B:sh:B} of the triple of Proposition~\ref{B:prop:triple} if $\zeta>L(t)$, and let
\begin{equation}\label{B:sh:left-B}
 B(E)=k\sqrt{E-e_0}+\Delta(E),\qquad e_0=k^{-1}-\zeta,
\end{equation}
if $\zeta<L(t)$. For $y>0$ and $s\ne0$ the equation
\begin{equation}\label{B:sh:G}
 \bigl(y+B(E)\bigr)^2=E+s\quad\text{if }s>0,\qquad
 \bigl(y+B(E)-\Delta(E)\bigr)^2=E+s-1\quad\text{if }s<0,
\end{equation}
has at most one root with $\Im E>0$. The density $\rho$ is even and the current $j$ odd in $y$. For $y>0$ and $z=\zeta+cy^2-s$ with $s\ne0$,
\begin{equation}\label{B:sh:fields}
 \rho=\frac1\pi\,\Im\bigl(B(E)-\mathbf 1_{\{s<0\}}\Delta(E)\bigr),\qquad j=2cy\,\rho-\frac1\pi\,\Im E
\end{equation}
when \eqref{B:sh:G} has a root $E$ with $\Im E>0$. Otherwise $\rho=j=0$. If $\zeta<L(t)$ and $z>\zeta+cy^2$, then $\rho(y,z)=\rho_*(z-k^{-1}+1)$ and $j(y,z)=0$, so $\rho>0$ there precisely for $z<k^{-1}-1$.
\end{enumerate}
\end{theorem}

The set where $\rho>0$ in Figure~\ref{fig:minimizer} is computed from \eqref{B:sh:fields}. For $L(t)<\zeta<R(t)$ with $\zeta\ne\zeta_*(t)$, for $y=0$, $s\ne0$, the density is positive exactly at the depths $s>-e_1$ and $1-e_3<s<\min(0,1-e_2)$ (Lemma~\ref{B:lem:midline}): the bulk ends at the height $\zeta+e_1$, and above the parabola the density is positive between the heights $\zeta+(e_2-1)_+$ and $\zeta+e_3-1$. So at $y=0$ the occupied interval above the parabola begins at the parabola if $\zeta<\zeta_*(t)$, where $e_2<1$, and above it if $\zeta>\zeta_*(t)$. At $\zeta=L(t)$ the gap closes, and at $\zeta=\zeta_*(t)$ the branch point $e_2$ of $W$ coincides with the branch point $1$ of $\Delta$. At both values we obtain the formulas for the derivatives of $F$ by continuity in Section~\ref{B:ss:derivatives}.

For any triple $(e_1,e_2,e_3)$, define the probability measure $\gamma$ on $(e_1,e_2)$ by
\[
 \gamma(\diff E)=\frac{|W(E)|^{-1}\diff E}{\displaystyle\int_{e_1}^{e_2}|W(u)|^{-1}\diff u},\qquad e_1<E<e_2,
\]
and set
\begin{equation}\label{B:sh:gap-measure}
 \gamma_1=\int_{e_1}^{e_2}E\,\gamma(\diff E),\qquad\gamma_2=\int_{e_1}^{e_2}E^2\,\gamma(\diff E),\qquad\Sigma=e_1+e_2+e_3.
\end{equation}

\begin{theorem}\label{B:thm:values}
The function $\partial_\zeta F$ is continuously differentiable on $(0,\infty)\times\R$, so that the measure $\mathfrak D_0$ of \eqref{B:sh:defect} has a continuous density, which we denote by $\mathfrak D_0$ as well. For every $\zeta$,
\begin{equation}\label{B:sh:translation}
 B(E)^2=k^2(E+\zeta)-\frac{\partial_\zeta F(t,\zeta)}{E}+O(E^{-2})\qquad\text{as }E\to\infty,
\end{equation}
where $B$ is the function \eqref{B:sh:left-B} if $\zeta\le L(t)$, the function \eqref{B:sh:B} for the triple of Proposition~\ref{B:prop:triple} if $L(t)<\zeta<R(t)$, and $B(E)=k\sqrt{E+\zeta}$ if $\zeta\ge R(t)$. The function $1+2\partial_\zeta^2F$ and the density $\mathfrak D_0$ are
\begin{equation}\label{B:sh:interior-values}
\begin{aligned}
 1+2\partial_\zeta^2F&=\begin{cases}1-k,&\zeta\le L(t),\\ 1-k^2(\zeta+\Sigma-2\gamma_1),&L(t)<\zeta<R(t),\\ 1,&\zeta\ge R(t),\end{cases}\\
 \mathfrak D_0&=\begin{cases}4k^4\bigl(\gamma_2-\gamma_1^2\bigr),&L(t)<\zeta<R(t),\\ 0,&\text{otherwise}.\end{cases}
\end{aligned}
\end{equation}
Moreover, $F(t,\zeta)=0$ for $\zeta\ge R(t)$, and
\begin{equation}\label{B:sh:left-value}
 F(t,\zeta)=-\frac k4\int_0^1\bigl(\zeta-(k^{-1}-1)\lambda\bigr)^2\diff\lambda\qquad\text{for }\zeta\le L(t).
\end{equation}
\end{theorem}

Section~\ref{B:ss:derivatives} proves Theorem~\ref{B:thm:values}. In \eqref{B:sh:interior-values} for $L(t)<\zeta<R(t)$, $1+2\partial_\zeta^2F$ and $\mathfrak D_0$ are the mean and the variance of $1-k^2(\zeta+\Sigma-2E)$ when $E$ has the law $\gamma$. In Section~\ref{B:ss:whitham} we show that $k^2(\zeta+\Sigma-2E)$ then has the law of a Korteweg--de Vries travelling wave evaluated at a phase chosen uniformly over one period, and we express $\gamma_1$ and $\gamma_2$ through complete elliptic integrals.

\begin{proof}[Proof of Theorem~\ref{thm:shock}]
By Theorem~\ref{B:thm:values}, the function $\bar\phi=1+2\partial_\zeta^2F$ of Proposition~\ref{B:prop:limits} is continuous and the measure $\mathfrak D_0$ has a continuous density, both given by \eqref{B:sh:interior-values}. Since the map $(t,\zeta,x)\mapsto(t,x,r)$ given by \eqref{B:sh:zeta} preserves Lebesgue measure, $\mathfrak D$ has the density $\mathfrak D_0$, evaluated at the $\zeta$ of \eqref{B:sh:zeta}. So $\bar\phi=1-k$ for $\zeta\le L(t)$ and $\bar\phi=1$ for $\zeta\ge R(t)$, the density of $\mathfrak D$ vanishes for these $\zeta$, and for $L(t)<\zeta<R(t)$ it is $4k^4(\gamma_2-\gamma_1^2)$, which is positive because $\gamma$ is not a point mass. The convergence in $L^2_{\rm loc}$ on $\{\zeta<L(t)\}$ and on $\{\zeta>R(t)\}$ is the last assertion of Proposition~\ref{B:prop:limits}.
\end{proof}

\subsection{The derivation of the minimizer}\label{B:ss:equations}

We now explain where the equation \eqref{B:sh:G}, the function \eqref{B:sh:B} and the conditions \eqref{B:sh:spectral} come from. The computation is formal. The proofs begin in Section~\ref{B:ss:B} and use only the notation and the identities of this subsection.

Write $U=U_{t,\zeta}$ as in \eqref{B:sh:U} and $\Xi_{U,h}=\partial_yh+(\partial_zh)^2-z/t-U$ as in \eqref{fp}. For $h\in C_c^\infty(\R^2)$, Lemma~\ref{lem:dual} shows that a pair $(\rho,j)$ of finite action \eqref{action} minimizes \eqref{B:sh:min} if the integrand on the right of \eqref{gap} vanishes almost everywhere. Equivalently, we require almost everywhere that
\begin{equation}\label{B:sh:EL}
 j=2\rho\,\partial_zh,\qquad \pi^2\rho^2=\Xi_{U,h}\ \text{ where }\rho>0,\qquad \Xi_{U,h}\le0\ \text{ where }\rho=0.
\end{equation}
The function $h$ is a multiplier for \eqref{continuity}. Lemma~\ref{B:lem:comparison} extends this criterion to the multiplier constructed here. Since \eqref{B:sh:min} is invariant under $(\rho,j)(y,z)\mapsto(\rho(-y,z),-j(-y,z))$, uniqueness makes $\rho$ even and $j$ odd in $y$. We seek $h$ odd in $y$ as well.

\textit{The variables $(y,s)$.} The conditions \eqref{B:sh:EL} simplify in the coordinates $(y,s)$, where $s$ is the depth \eqref{B:sh:s}. Let
\begin{equation}\label{B:sh:ys}
 J=2cy\,\rho-j,\qquad h=\psi-\psi_*,\qquad\psi_*(y,s)=cys-\frac{\zeta y}t-\frac{c(2c-1)}3y^3.
\end{equation}
In these coordinates $U=-\mathbf 1_{\{s<0\}}$, $\partial_y\big|_z=\partial_y\big|_s+2cy\,\partial_s$ and $\partial_z=-\partial_s$. Thus \eqref{continuity} becomes $\partial_y\rho+\partial_sJ=0$. Substituting \eqref{B:sh:ys} gives $\partial_zh=cy-\partial_s\psi$ and
\[
 \begin{aligned}
 \partial_yh+(\partial_zh)^2
 &=\partial_y\psi+(\partial_s\psi)^2-cs+\zeta/t+c(c-1)y^2\\
 &=\partial_y\psi+(\partial_s\psi)^2-s+z/t,
 \end{aligned}
\]
where $\partial_yh$ is taken at fixed $z$, $\partial_y\psi$ at fixed $s$, and $c-1=1/t$. Hence \eqref{B:sh:EL} becomes
\begin{equation}\label{B:sh:EL-s}
 J=2\rho\,\partial_s\psi,\qquad \partial_y\psi+(\partial_s\psi)^2-s-U\ \begin{cases}=\pi^2\rho^2&\text{where }\rho>0,\\ \le0&\text{where }\rho=0.\end{cases}
\end{equation}
The parameters $t$ and $\zeta$ enter only through $\psi_*$: where $z<0$ and $s>0$, the equilibrium $(\rho_*,0)$ satisfies \eqref{B:sh:EL} with $h=0$, that is, with $\psi=\psi_*$. We match equilibrium at infinity in the occupied region. In the vacuum $h$ may grow. For minimality we require the boundary bounds in Lemma~\ref{B:lem:comparison}\textup{(b),(c)}.

\textit{The complex Burgers equation.} Set $\Re\Psi=\psi$ and, for a real constant $C$, take
\[
 \Im\Psi(y,s)=C+\pi\int_{-\infty}^s\rho(y,u)\diff u.
\]
The integral counts the mass at heights above $z=\zeta+cy^2-s$ for fixed $y$. Only the derivatives of $\Im\Psi$ enter the equations. Integrating $\partial_y\rho=-\partial_sJ$ with $\lim_{u\to-\infty}J(y,u)=0$ gives $\partial_y\Im\Psi=-\pi J$, and $\partial_s\Im\Psi=\pi\rho$. Where $\rho>0$, the two equalities in \eqref{B:sh:EL-s} are the imaginary and real parts, respectively, of the Hamilton--Jacobi equation
\begin{equation}\label{B:sh:HJ}
 \partial_y\Psi+(\partial_s\Psi)^2=s+U,
\end{equation}
where we set
\[
 p=\partial_s\Psi=\partial_s\psi+i\pi\rho,\qquad E=-\partial_y\Psi=-\partial_y\psi+i\pi J,
\]
so that $E=p^2-s-U$. Differentiating \eqref{B:sh:HJ} in $s$ gives
\begin{equation}\label{B:sh:burgers}
 \partial_yp+2p\,\partial_sp=1
\end{equation}
where $\rho>0$ and $s\ne0$. This is a complex Burgers equation with constant force. A related equation for velocity and density appears in \cite{Matytsin1994}. Along a formal characteristic $\diff s/\diff y=2p$ of \eqref{B:sh:burgers}, $\diff p/\diff y=1$ and $\diff E/\diff y=2p-2p=0$. We therefore seek a relation between the constants $p-y$ and $E$ of the form
\begin{equation}\label{B:sh:root}
 p-y=B(E),\qquad\text{that is,}\qquad\bigl(y+B(E)\bigr)^2=E+s+U,
\end{equation}
with an analytic function $B$ on each side of the parabola. If $S$ is a primitive of $B$, the corresponding solution of \eqref{B:sh:HJ} is
\begin{equation}\label{B:sh:phase}
 \Psi=\tfrac23p^3-S(E)-yE,\qquad p=y+B(E).
\end{equation}
Indeed, \eqref{B:sh:phase} gives $\diff\Psi=2p^2\diff p-p\,\diff E-E\,\diff y$, and \eqref{B:sh:root} gives $2p\,\diff p=\diff E+\diff s$ on each side of the parabola, so that
\begin{equation}\label{B:sh:dPsi}
 \diff\Psi=p\,\diff s-E\,\diff y.
\end{equation}

For $y\ge0$, $z<0$ and $s>0$, the equilibrium has $p=cy+i\sqrt{-z/t}$ by \eqref{rhostar} and \eqref{B:sh:ys}. Substituting $s=\zeta+cy^2-z$ and $c-1=1/t$ gives $E+\zeta=p^2-cy^2+z=(1+t)(p-y)^2$. Since $p-y=y/t+i\sqrt{-z/t}$, the square root chosen in Section~\ref{B:ss:values} gives $B(E)=p-y=k\sqrt{E+\zeta}$.

\textit{The two sides of the parabola.} Let $B_+$ and $B_-$ be the functions $B$ in \eqref{B:sh:root} for $s>0$ and for $s<0$, with primitives $S_+$ and $S_-$. If $\Psi$ is continuous across an arc of the parabola, then on this arc $E=-\partial_y\Psi$ takes the same value on the two sides, with $p^2=E$ on the side $s>0$ and $p^2=E-1$ on the side $s<0$. With $p=\sqrt E$ and $p=\sqrt{E-1}$, \eqref{B:sh:root} at a point of the parabola is $y=\sqrt E-B_+(E)=\sqrt{E-1}-B_-(E)$. We therefore take
\begin{equation}\label{B:sh:pm}
 B_-=B_+-\Delta,\qquad S_-(E)=S_+(E)-\tfrac23\bigl\{E^{3/2}-(E-1)^{3/2}\bigr\},
\end{equation}
where $E^{3/2}$ and $(E-1)^{3/2}$ are the cubes of the square roots. Then $S_-'=B_-$, and the two values of $\Psi$ in \eqref{B:sh:phase} are equal at such a point. From now on we write $B$ for $B_+$; then \eqref{B:sh:root} is the equation \eqref{B:sh:G}.

\textit{The line $y=0$.} By the symmetry in $y$, $J=0$ on the line $y=0$. So $E$ is real there, and $p=B_\pm(E)$, by \eqref{B:sh:root}. We call a depth occupied when $\rho(0,s)>0$ and empty when $\rho(0,s)=0$. At an occupied depth, $J=2\rho\,\partial_s\psi=0$ gives $p=i\pi\rho$, while at an empty depth $p=\partial_s\psi$ is real. For the equilibrium, $B(E)=k\sqrt{E+\zeta}$ is imaginary for $E<-\zeta$, which corresponds to the heights $z<0$, and real for $E>-\zeta$.

For $L(t)<\zeta<R(t)$ with $\zeta\ne\zeta_*(t)$ we seek two intervals of positive density on $y=0$, one on each side of the parabola (Figure~\ref{fig:minimizer}). At an endpoint away from $s=0$, continuity from the occupied and empty intervals forces $p=0$, so \eqref{B:sh:root} gives $E=-s$ below the parabola and $E=1-s$ above it. For a triple $e_1<0<e_2<e_3$ with $e_3>1$, we propose the following locations of $E$ and boundary values of $B$. The last row follows from the square roots in $W$.
\begin{equation}\label{B:sh:axis}
\renewcommand{\arraystretch}{1.25}
\begin{array}{l|cccc}
 E&(-\infty,e_1)&(e_1,e_2)&(e_2,e_3)&(e_3,\infty)\\\hline
 \text{the line }y=0&\text{occupied}&\text{empty}&\text{occupied}&\text{empty}\\
 \text{depths}&s>-e_1&&1-e_3<s<\min(0,1-e_2)&s<1-e_3\\
 B&\text{imaginary}&\text{real}&\Re B=\Re\Delta&\text{real}\\
 W&-i\lvert W\rvert&-\lvert W\rvert&i\lvert W\rvert&\lvert W\rvert
\end{array}
\end{equation}
The empty part of the line between its two occupied parts, at the depths $0<s<-e_1$ and, if $e_2>1$, $1-e_2<s<0$, corresponds to points $E$ of the gap, with $E>1$ above the parabola. The line is occupied where $p$ is imaginary and empty where $p$ is real, with $p=B(E)$ at the depths below the parabola and $p=B(E)-\Delta(E)$ above it; this gives the row of $B$, since $\Delta$ is real on $(1,\infty)$. By the last two rows, $B/W$ is real on the real axis outside the band, and its imaginary part on the band is $-\Re\Delta/\lvert W\rvert$. The function with these boundary values that vanishes at infinity and is $O(\lvert E-e_i\rvert^{-1/2})$ at the points $e_i$ is the Cauchy integral of $\Re\Delta/\lvert W\rvert$ over the band, which gives \eqref{B:sh:B}.

\textit{The three conditions.} The first condition in \eqref{B:sh:spectral} fixes the coefficients of $E$ and $1$ in the expansion of $B^2$ at infinity to be $k^2$ and $k^2\zeta$, respectively, as for the equilibrium. Proposition~\ref{B:lem:far} uses this agreement to estimate $h$ and $\rho-\rho_*$. The integral condition in \eqref{B:sh:spectral} imposes $\psi(0+,s)=0$ where $\rho(0,s)>0$. Since $\psi_*(0,s)=0$, this also gives $h(0+,z)=0$ there, as required by Lemma~\ref{B:lem:comparison}\textup{(a)}. Indeed, let $S_+$ be the primitive of $B$ with $S_+(e_1)=0$, and let $S_-$ be given by \eqref{B:sh:pm}. Where $y=0$ and $p$ is imaginary, \eqref{B:sh:phase} gives $\psi(0+,s)=-\Re S_\pm(E)$. Now $\Re S_+=0$ on $(-\infty,e_1)$, where $B$ is imaginary. On the band $B_-$ is imaginary, so $\Re S_-$ is constant there, and its value is $\Re S_-(e_1)+\int_{e_1}^{e_2}\Re B_-(E)\diff E=\int_{e_1}^{e_2}\{B(E)-\Re\Delta(E)\}\diff E$, because $\Re S_-(e_1)=0$ by \eqref{B:sh:pm}, as $e_1<0$.

\subsection{The function \texorpdfstring{$B$}{B}}\label{B:ss:B}

Let $(e_1,e_2,e_3)$ be a triple, let $B$ be the function \eqref{B:sh:B}, and let $B_-=B-\Delta$ as in \eqref{B:sh:pm}. We write
\[
 Y(E)=\sqrt E-B(E),
\]
so that $B_-=\sqrt{E-1}-Y$. At a point of the parabola where $E$ is the same on both sides, $y=Y(E)$ (Section~\ref{B:ss:equations}).

\begin{lemma}\label{B:lem:B}
\begin{enumerate}[label=\textup{(\roman*)}]
\item The function $B$ is analytic on the upper half-plane and $O(\lvert E\rvert^{1/2})$ at infinity. It has continuous boundary values on the real axis outside $e_2$ and $e_3$ and is bounded near these two points. It is positive imaginary on $(-\infty,e_1)$, positive on the gap and on $(e_3,\infty)$, and $\Re B=\Re\Delta$ on the band.
\item For $E$ in the upper half-plane,
\begin{align}
 \frac{B_-(E)}{W(E)}&=\frac1\pi\int_{e_1}^{e_2}\frac{\sqrt{(1-\lambda)_+}-\sqrt{(-\lambda)_+}}{\lvert W(\lambda)\rvert}\,\frac{\diff\lambda}{E-\lambda},\label{B:sh:Bminus}\\
 \frac{Y(E)}{W(E)}&=\frac1\pi\int_{e_1}^0\frac{\sqrt{-\lambda}}{\lvert W(\lambda)\rvert}\,\frac{\diff\lambda}{E-\lambda}+\frac1\pi\int_{\max(1,e_2)}^{e_3}\frac{\sqrt{\lambda-1}}{\lvert W(\lambda)\rvert}\,\frac{\diff\lambda}{E-\lambda}.\label{B:sh:Y}
\end{align}
\end{enumerate}
\end{lemma}

\begin{proof}
The density $\Re\Delta/\lvert W\rvert$ in \eqref{B:sh:B} is locally H\"older continuous on $(e_2,e_3)$. The Sokhotski--Plemelj formula therefore gives continuous upper boundary values of $B/W$ there, with imaginary part $-\Re\Delta/\lvert W\rvert$ since $\Im(E-\lambda+i0)^{-1}=-\pi\delta_\lambda(E)$. Near either endpoint $e_i$ of the band, put $u=\lvert\lambda-e_i\rvert$. The density is $u^{-1/2}$ times a smooth function, plus a smooth term if $e_2=1$ and $i=2$. Integrating the leading $u^{-1/2}$ term by $u=v^2$ gives $O(\lvert E-e_i\rvert^{-1/2})$ for $B/W$, with at most a logarithmic contribution from the smooth term. Thus $B$ is bounded there. On the band $W=i\lvert W\rvert$ gives $\Re B=\Re\Delta$. To the left and right of the band the integral in \eqref{B:sh:B} is negative and positive, respectively. Multiplication by $W$ as in \eqref{B:sh:axis} gives the signs in \textup{(i)}, and $W=O(\lvert E\rvert^{3/2})$ gives the growth at infinity. For \textup{(ii)}, on the gap $W=-\lvert W\rvert$ and $\Im B=0$, so
\[
 -\Im(B_-/W)=\frac{-\Im\Delta}{\lvert W\rvert},\qquad
 -\Im(Y/W)=\frac{\sqrt{(-E)_+}}{\lvert W\rvert}.
\]
On the band $\Re B_-=0$ and $\Re Y=\sqrt{(E-1)_+}$, giving $-\Im(B_-/W)=0$ and $-\Im(Y/W)=\sqrt{(E-1)_+}/\lvert W\rvert$. Both quotients are real on $(-\infty,e_1)$ and $(e_3,\infty)$. Thus the boundary imaginary parts agree on the two sides of \eqref{B:sh:Bminus} and \eqref{B:sh:Y}, since $-\Im\Delta=\sqrt{(1-E)_+}-\sqrt{(-E)_+}$. In each identity the difference extends by Schwarz reflection across the real axis away from $e_i$. Its $O(\lvert E-e_i\rvert^{-1/2})$ singularities are removable, and it tends to zero at infinity, hence vanishes.
\end{proof}

The conditions \eqref{B:sh:spectral} make $B$ and $B_-$ map the upper half-plane into itself, and they give $B^2-k^2(E+\zeta)$ as a Cauchy integral.

\begin{lemma}\label{B:lem:B2}
Let the triple satisfy \eqref{B:sh:spectral}.
\begin{enumerate}[label=\textup{(\roman*)}]
\item On the band, $\Im B>0$. The function $B$ maps the upper half-plane into the open first quadrant, and $B_-$ maps it into the upper half-plane; $B_-$ is positive imaginary on $(-\infty,e_1)$ and on the band.
\item For $E$ in the upper half-plane,
\begin{equation}\label{B:sh:cauchy}
 B(E)^2=k^2(E+\zeta)+\mathcal C(E),\qquad\mathcal C(E)=\int_{e_2}^{e_3}\frac{\fm(\diff\lambda)}{\lambda-E},
\end{equation}
where $\fm(\diff\lambda)=\frac2\pi\,\Re\Delta(\lambda)\,\Im B(\lambda)\diff\lambda$ is a positive finite measure on the band.
\item Let $e_2\ne1$. The quotients $\beta_1=B/W$ and $\beta_3=B_-/W$ are analytic near $e_1$ and $e_3$, respectively. Put $\beta_2=B_-/W$ if $e_2>1$ and $\beta_2=-Y/W$ if $e_2<1$. In both cases $\beta_2$ is analytic near $e_2$. Moreover $\beta_1(e_1)<0$, $\beta_2(e_2)>0$ and $\beta_3(e_3)>0$.
\end{enumerate}
\end{lemma}

Write $\mass=\int_{e_2}^{e_3}\fm(\diff\lambda)$. Expanding $(\lambda-E)^{-1}=-E^{-1}+O(E^{-2})$ uniformly on the band in \eqref{B:sh:cauchy} gives $B(E)^2=k^2(E+\zeta)-\mass E^{-1}+O(E^{-2})$. Thus \eqref{B:sh:translation} amounts to $\partial_\zeta F(t,\zeta)=\mass$, proved in Section~\ref{B:ss:derivatives}.

\begin{proof}
\textup{(i)} We first show that $\Im B>0$ on the band. For $E\in(e_2,e_3)$ with $E\ge1$, \eqref{B:sh:Bminus} gives $B_-/W>0$, and $W=i\lvert W\rvert$ and $\Delta\in\R$ give $\Im B=\Im B_->0$. Let $e_2<1$; it remains to consider the interval $(e_2,1)$. On $(0,1)$ the function $Y/W$ is real and decreasing, by \eqref{B:sh:Y}. Since $W=-\lvert W\rvert$ on $(0,e_2)$ and $W=i\lvert W\rvert$ on $(e_2,1)$, the sign of $Y$ on $(0,e_2)$ and the sign of $\Im B=-\Im Y$ on $(e_2,1)$ are both opposite to the sign of $Y/W$. So it suffices to find a point of $(0,e_2)$ at which $Y\ge0$. Such a point exists by the second condition in \eqref{B:sh:spectral}: the integrand is $B>0$ on $(e_1,0)$, so it is negative at some point of $(0,e_2)$, where it is equal to $B-\sqrt E=-Y$.

Lemma~\ref{B:lem:B}\textup{(i)} and the preceding argument give nonnegative boundary values of $\Re B$ and $\Im B$ away from $e_2,e_3$. Also $\Im B_-=\Im B-\Im\Delta\ge\Im B$ there. Each of these three harmonic functions is bounded near the two exceptional points and grows as $O(\lvert E\rvert^{1/2})$ at infinity. The half-plane Phragm\'en--Lindel\"of principle therefore gives nonnegativity throughout, since the growth is sublinear. Each has positive boundary values on an interval, so the strong minimum principle gives strict positivity. Moreover $\Re B_-=0$ and $\Im B_-\ge\Im B>0$ on $(-\infty,e_1)$ and on the band.

\textup{(ii)} By Lemma~\ref{B:lem:B}\textup{(i)} and \textup{(i)}, $B^2$ is real on the real axis outside the band, with the imaginary part $2\,\Re\Delta\,\Im B$ on the band. So $B^2-k^2(E+\zeta)$, which is $O(E^{-1})$ at infinity by \eqref{B:sh:spectral}, is the Cauchy integral $\mathcal C$ of its jump across the band.

\textup{(iii)} The integrals in \eqref{B:sh:B}, \eqref{B:sh:Bminus} and \eqref{B:sh:Y} are analytic outside their intervals of integration, and the numerator in \eqref{B:sh:Bminus} vanishes on $(1,e_2)$ if $e_2>1$. For $e_2<1$ the integration intervals in \eqref{B:sh:Y} are $[e_1,0]$ and $[1,e_3]$, both separated from $e_2$. This proves analyticity at the respective $e_i$. The integral in \eqref{B:sh:B} is negative at $e_1$, and the integral in \eqref{B:sh:Bminus} is positive at $e_3$ and, if $e_2>1$, at $e_2$. If $e_2<1$, then $\beta_2=-Y/W$ is positive at $e_2$, by the proof of \textup{(i)}.
\end{proof}

For $\zeta<L(t)$ the function \eqref{B:sh:left-B} has the properties of $B$ in Lemma~\ref{B:lem:B2}\textup{(i)} and \textup{(ii)}.

\begin{lemma}\label{B:lem:left-B}
Let $\zeta<L(t)$, and let $B$ be the function \eqref{B:sh:left-B}. Then $B$ maps the upper half-plane into the open first quadrant, and
\begin{equation}\label{B:sh:left-cauchy}
 B(E)^2=k^2(E+\zeta)+\int_0^{e_0}\frac{\fm(\diff\lambda)}{\lambda-E},\qquad\fm(\diff\lambda)=\frac2\pi\,\Re\Delta(\lambda)\,\bigl\{k\sqrt{e_0-\lambda}-\sqrt{(1-\lambda)_+}\bigr\}\diff\lambda,
\end{equation}
where $\fm$ is a positive measure of total mass $\mass=\frac14(1-k-2k\zeta)$.
\end{lemma}

\begin{proof}
Since $L(t)=k^{-1}-k^{-2}$ and $e_0=k^{-1}-\zeta$, we have $k^2e_0>1$. On $0\le\lambda<1$,
$k^2(e_0-\lambda)-(1-\lambda)=k^2e_0-1+(1-k^2)\lambda>0$.
On $\lambda<0$ we have $k\sqrt{e_0-\lambda}>1\ge\sqrt{1-\lambda}-\sqrt{-\lambda}$. Thus $\Im B=k\sqrt{(e_0-\lambda)_+}+\Im\Delta$ is positive for $\lambda<e_0$ and zero for $\lambda\ge e_0$, while $\Re B=k\sqrt{(\lambda-e_0)_+}+\Re\Delta(\lambda)\ge0$. As in the proof of Lemma~\ref{B:lem:B2}\textup{(i)}, $B$ therefore maps the upper half-plane into the open first quadrant. Moreover $B^2$ is real on the real axis outside $[0,e_0]$, and on $(0,e_0)$ its imaginary part $2\,\Re B\,\Im B$ is $\pi$ times the density of $\fm$. Expanding the three square roots in \eqref{B:sh:left-B} at fixed $(t,\zeta)$ gives
\[
 B(E)=k\sqrt E+\tfrac12(1-ke_0)E^{-1/2}+\tfrac18(1-ke_0^2)E^{-3/2}+O(E^{-5/2}).
\]
Squaring as $E\to\infty$ gives
\[
 B(E)^2=k^2E+k(1-ke_0)-\tfrac14(1-k-2k\zeta)E^{-1}+O(E^{-2}),
\]
where $k(1-ke_0)=k^2\zeta$ by the choice of $e_0$. This gives \eqref{B:sh:left-cauchy}, as in the proof of Lemma~\ref{B:lem:B2}\textup{(ii)}. Comparing coefficients of $E^{-1}$ yields the stated $\mass$.
\end{proof}

The next lemma gives the derivative of $B$ when the triple varies with $k$ and $\zeta$. Recall $\gamma_1,\gamma_2,\Sigma$ from \eqref{B:sh:gap-measure}, and let $P(E)=(E-e_1)(E-e_2)(E-e_3)$, so that $W^2=P$.

\begin{lemma}\label{B:lem:variation}
Suppose $e_1,e_2,e_3,k,\zeta$ depend differentiably on a real parameter, with $e_2\ne1$ and \eqref{B:sh:spectral} satisfied throughout. Write $\partial$ for differentiation in this parameter at fixed $E$. Then
\begin{equation}\label{B:sh:variation}
 W\,\partial B=\partial k\,\Bigl\{E^2-\gamma_2+\frac{\zeta-\Sigma}2\,(E-\gamma_1)\Bigr\}+\frac k2\,\partial\zeta\,(E-\gamma_1),
\end{equation}
and, for $i=1,2,3$, the value of the right side at $E=e_i$ is $-\frac12\beta_i(e_i)P'(e_i)\,\partial e_i$.
\end{lemma}

\begin{proof}
We show that $W\,\partial B$ is a polynomial of degree at most $2$, and we find its coefficients. We first justify differentiation in \eqref{B:sh:B}, \eqref{B:sh:Bminus} and \eqref{B:sh:Y} for $E$ off the integration intervals. Near a moving endpoint $e_i$, the substitution $\lambda=e_i\pm u^2$ removes the inverse square root. Since $e_2\ne1$, each moving endpoint stays locally separated from the points $0,1$ where the square roots in the numerators change form. The transformed integrands near these endpoints are smooth in the triple. Away from them differentiation acts on smooth factors multiplying fixed integrable functions. This also justifies differentiation of the analytic quotients near their respective $e_i$ in Lemma~\ref{B:lem:B2}\textup{(iii)}. On each of the four intervals of the real axis outside the points $e_i$, one of $\Re B$ and $\Im B$ does not depend on the triple, by Lemma~\ref{B:lem:B}\textup{(i)}; so $W\,\partial B$ is real there. Near $e_i$, by Lemma~\ref{B:lem:B2}\textup{(iii)}, $B-W\beta_i$ is one of the functions $0$, $\Delta$ and $\sqrt E$, which do not depend on the triple, so $\partial B=W\,\partial\beta_i+\beta_i\,\partial W$, where $\partial W=-\frac12W\sum_j(E-e_j)^{-1}\partial e_j$. Hence $W\,\partial B$ is bounded near $e_i$ and tends to $-\frac12\beta_i(e_i)P'(e_i)\,\partial e_i$ at $e_i$. Since $\partial B$ is also continuous at $E=0$ and $E=1$, by \eqref{B:sh:B} or \eqref{B:sh:Bminus}, $W\,\partial B$ extends to an entire function.

Expand $(E-\lambda)^{-1}$ in \eqref{B:sh:B} for large $\lvert E\rvert$. The expansion is differentiable termwise by the endpoint substitutions above. By \eqref{B:sh:spectral} its first two terms give $B=k\sqrt E+\tfrac12k\zeta E^{-1/2}+O(E^{-3/2})$. Multiplying the derivative by $W=E^{3/2}(1-\Sigma/(2E)+O(E^{-2}))$ gives
\[
 W\,\partial B=\partial k\,\Bigl(E^2+\frac{\zeta-\Sigma}2E\Bigr)+\frac k2\,\partial\zeta\,E+O(1),
\]
and $W\,\partial B$ is a polynomial with these terms of degree $2$ and $1$. Its constant term is fixed by the derivative of the second condition in \eqref{B:sh:spectral}. This derivative is $\int_{e_1}^{e_2}\partial B\,\diff E=0$, because the integrand $B-\Re\Delta$ vanishes at $e_1$ and at $e_2$. Since $W=-\lvert W\rvert$ on the gap, this says that the integral of the polynomial against $\gamma$ is $0$, which gives \eqref{B:sh:variation}.
\end{proof}

\subsection{Proof of Theorem~\ref{B:thm:minimizer} between the edges}\label{B:ss:interior}

For $L(t)<\zeta<R(t)$ with $\zeta\ne\zeta_*(t)$ we verify that \eqref{B:sh:fields} minimizes \eqref{B:sh:min}. We extend the criterion following Lemma~\ref{lem:dual} to an odd multiplier $h$ satisfying \eqref{B:sh:EL}, allowing a jump at $y=0$ and controlling the boundary terms at infinity.

\begin{lemma}\label{B:lem:comparison}
Let $(\rho,j)$ be a pair of finite action on $\R^2$ with $\rho$ even and $j$ odd in $y$, and let $\nu_0$ be its slice at $y=0$ in the sense of Lemma~\ref{lem:pairs}\textup{(i)}. Let $h$ be a function on $\{y\ne0\}$ that is odd in $y$ and Lipschitz on the bounded subsets of $\{y>0\}$, with the limits $h(0+,z)=\lim_{y\downarrow0}h(y,z)$. Suppose that \eqref{B:sh:EL} holds almost everywhere, and that
\begin{enumerate}[label=\textup{(\alph*)}]
\item $h(0+,z)\le0$ for every $z$, and $h(0+,\cdot)=0$ almost everywhere with respect to $\nu_0$;
\item for every $y_0<\infty$ there is $z_1$ such that $\rho=0$ almost everywhere on $[-y_0,y_0]\times[z_1,\infty)$, and the essential supremum of $\lvert hj\rvert$ over $[-y_0,y_0]\times(-\infty,-z_0]$ tends to $0$ as $z_0\to\infty$;
\item the essential supremum over $\lvert y\rvert\ge y_0$ of $\int_\R\lvert h(y,z)\rvert\,\lvert\rho(y,z)-\rho_*(z)\rvert\diff z$ tends to $0$ as $y_0\to\infty$.
\end{enumerate}
Then $(\rho,j)$ is the minimizer in \eqref{B:sh:min}.
\end{lemma}

\paragraph{How to check the hypotheses.}
For the interior formula, the checks are as follows.
\begin{enumerate}[label=\textup{(\roman*)}]
\item Nonnegativity follows from Lemmas~\ref{B:lem:B2}\textup{(i)}, \ref{B:lem:roots}\textup{(iii)} and \eqref{B:sh:fields-def}. Extend $\rho$ evenly and $J,\psi$ oddly in $y$ and use \eqref{B:sh:pair}. Proposition~\ref{B:prop:local}\textup{(ii)} gives the continuity equation across both interfaces. Lemma~\ref{B:lem:roots}\textup{(ii)}, Proposition~\ref{B:prop:local}\textup{(iv)} and Proposition~\ref{B:lem:far} give local boundedness and integrability of the action, as detailed at the end of this subsection.
\item Proposition~\ref{B:prop:local}\textup{(iii)} gives the local Lipschitz bound and trace of $h$ in \eqref{B:sh:pair} and \eqref{B:sh:EL-s}, including the inequality in vacuum. Parts \textup{(i)} and \textup{(iii)} identify the slice and give both assertions in \textup{(a)}.
\item For \textup{(b)}, use Proposition~\ref{B:prop:local}\textup{(iv)} above the parabola and Proposition~\ref{B:lem:far}\textup{(ii)} as $z\to-\infty$. For \textup{(c)}, use Propositions~\ref{B:prop:local}\textup{(iii)--(iv)} and~\ref{B:lem:far}\textup{(i)}.
\end{enumerate}

By oddness, the jump $h(0+,z)-h(0-,z)=2h(0+,z)$ is nonpositive and vanishes $\nu_0$-almost everywhere by \textup{(a)}. Conditions \textup{(b)} and \textup{(c)} control the boundary terms in $z$ and $y$, respectively.

\begin{proof}
At fixed $(y,z)$ take $U=U_{t,\zeta}(y,z)$ from \eqref{B:sh:U} and $g_t$ from \eqref{pressure}. For $\tilde\rho\ge0$ and $\tilde j\in\R$ let $f(\tilde\rho,\tilde j)=\frac{\tilde j^2}{4\tilde\rho}+g_t(z,\tilde\rho)+U\tilde\rho$, so that the expression in braces in \eqref{B:sh:min} is $\int_{\R^2}f(\rho,j)\diff y\,\diff z$. Completing the square as in \eqref{gap}, we get
\[
 f(\tilde\rho,\tilde j)-\tilde\rho\,\partial_yh-\tilde j\,\partial_zh
 =\frac{(\tilde j-2\tilde\rho\,\partial_zh)^2}{4\tilde\rho}
   +\frac{\pi^2}3\tilde\rho^3-\Xi_{U,h}\tilde\rho+\fp(-z/t).
\]
At almost every $(y,z)$, \eqref{fp} and \eqref{B:sh:EL} show that $(\rho,j)$ minimizes this expression over $\tilde\rho\ge0$ and $\tilde j\in\R$, including the case $\rho=0$ with the convention in \eqref{action}. Thus
\begin{equation}\label{B:sh:support}
 f(\tilde\rho,\tilde j)-f(\rho,j)\ge\partial_yh\,(\tilde\rho-\rho)+\partial_zh\,(\tilde j-j).
\end{equation}
By Lemma~\ref{P:lem:lda-localization} and the uniqueness in Theorem~\ref{thm:laplace}, it suffices to prove that $\int_{\R^2}\{f(\tilde\rho,\tilde j)-f(\rho,j)\}\ge0$ for every pair $(\tilde\rho,\tilde j)$ of finite action that is equal to $(\rho_*,0)$ outside a rectangle. We integrate \eqref{B:sh:support} over a larger rectangle $[-y_0,y_0]\times[-z_0,z_1]$, with $z_1>0$ so large that $\rho=0$ on $[-y_0,y_0]\times[z_1,\infty)$, which is possible by \textup{(b)}. On the half with $y>0$, test \eqref{continuity} for $(\tilde\rho-\rho,\tilde j-j)$ against $h$ times cutoffs approaching the indicator of this half-rectangle. The Lipschitz test functions are admissible by smoothing. At $y=0$ use the continuity of the slices from Lemma~\ref{lem:pairs}\textup{(i)} and the trace $h(0+,z)$. At $z=z_1$ both currents vanish almost everywhere by finite action. For almost every $y_0,z_0,z_1$, the integral of the right side of \eqref{B:sh:support} on this half is
\[
 \int_{-z_0}^{z_1}h(y_0,z)\bigl(\rho_*(z)-\rho(y_0,z)\bigr)\diff z
 -\int_{[-z_0,z_1]}h(0+,z)\,(\tilde\nu_0-\nu_0)(\diff z)+\int_0^{y_0}h(y,-z_0)\,j(y,-z_0)\diff y,
\]
where $\tilde\nu_0$ is the slice of $(\tilde\rho,\tilde j)$ at $y=0$. The two halves have the same contributions since the competitor equals $(\rho_*,0)$ at the outer boundaries and has the same slice $\tilde\nu_0$ from both sides, while $h,j$ are odd and $\rho$ is even. By \textup{(a)} the middle term reduces to $-\int_{[-z_0,z_1]}h(0+,z)\,\tilde\nu_0(\diff z)\ge0$. For fixed $y_0$ the last term tends to $0$ as $z_0\to\infty$ by \textup{(b)}. The absolute value of the first term is bounded by the integral in \textup{(c)}, which tends to $0$ as $y_0\to\infty$ through a set of full measure. Since $f(\rho,j)$ and $f(\tilde\rho,\tilde j)$ are integrable on the plane, by (\ref{coercive}), and vanish on $[-y_0,y_0]\times[z_1,\infty)$, this proves the inequality.
\end{proof}

We now define the pair and the multiplier. For $\zeta<L(t)$ we use this construction only below the parabola, and complete the proof in Section~\ref{B:ss:exterior}. Let $\zeta<R(t)$, other than $L(t)$ and $\zeta_*(t)$, and let $B$ be as in Theorem~\ref{B:thm:minimizer}\textup{(ii)}, with $B_-=B-\Delta$. Let $S_+$ be the primitive of $B$ with $S_+(e_1)=0$ if $\zeta>L(t)$, let $S_+(E)=\frac{2k}3(E-e_0)^{3/2}+\frac23\{E^{3/2}-(E-1)^{3/2}\}$ if $\zeta<L(t)$, and let $S_-$ be given by \eqref{B:sh:pm}. In both cases $S_+'=B$ and $S_-'=B_-$. For $y\ge0$ and depth $s=\zeta+cy^2-z$ let
\begin{equation}\label{B:sh:Gdef}
 G_+(E)=\bigl(y+B(E)\bigr)^2-E-s,\qquad G_-(E)=\bigl(y+B_-(E)\bigr)^2-E-s+1,
\end{equation}
so that \eqref{B:sh:G} is the equation $G_+(E)=0$ if $s>0$ and $G_-(E)=0$ if $s<0$. We write $G_\pm$, $B_\pm$ and $S_\pm$ for these functions with the sign of $s$, where $B_+=B$.

The equation $G_\pm(E)=0$ can have several roots in the closed upper half-plane. The following lemma, which we prove in Section~\ref{B:ss:roots}, says which one we use. There the zeros of $G_\pm$ are fixed points of a map of the upper half-plane into itself, and $E(y,s)$ is the fixed point that is not repelling; for a real number, this is what the conditions in \textup{(iii)} say.

\begin{lemma}\label{B:lem:roots}
Let $\zeta<R(t)$, other than $L(t)$ and $\zeta_*(t)$, and let $y\ge0$ and $s\ne0$; if $\zeta<L(t)$, let $s>0$.
\begin{enumerate}[label=\textup{(\roman*)}]
\item The function $G_\pm$ has at most one zero in the upper half-plane.
\item There is a function $E(y,s)$ with values in the closed upper half-plane, continuous for $s\ne0$ in the stated domain and bounded on bounded sets, with continuous extensions to $s=0$ from $s>0$ and, when $\zeta>L(t)$, separately from $s<0$, such that $E(y,s)$ is a zero of $G_\pm$, and is the zero of \textup{(i)} if there is one.
\item Let $y>0$. A real number $E$ is $E(y,s)$ if and only if $G_\pm(E)=0$, $\partial_EG_\pm(E)\le0$, and
\[
 E\in\begin{cases}
 (e_1,e_2)\cup(e_3,\infty),&\zeta>L(t),\ s>0,\\
 (1,e_2)\cup(e_3,\infty),&\zeta>L(t),\ s<0,\\
 (e_0,\infty),&\zeta<L(t),\ s>0.
 \end{cases}
\]
Here $(1,e_2)$ is empty when $e_2<1$. The function $B_\pm$ is real on these intervals.
\end{enumerate}
\end{lemma}

From now on, the root at $(y,s)$ is the point $E(y,s)$. For $y\ge0$ and $s\ne0$, with $s>0$ if $\zeta<L(t)$, let $E=E(y,s)$ and
\begin{equation}\label{B:sh:fields-def}
 p=y+B_\pm(E),\qquad\rho=\tfrac1\pi\Im p,\qquad J=\tfrac1\pi\Im E,\qquad\Psi=\tfrac23p^3-S_\pm(E)-yE.
\end{equation}
Let $y>0$. If the root lies in the upper half-plane, then $\rho>0$, by Lemmas~\ref{B:lem:B2}\textup{(i)} and~\ref{B:lem:left-B}, and $\rho$ and $2cy\,\rho-J$ are the right sides of \eqref{B:sh:fields}. If the root is real, then $B_\pm$ is real there, by Lemma~\ref{B:lem:roots}\textup{(iii)}, and $\rho=J=0$. Section~\ref{B:ss:local} proves Proposition~\ref{B:prop:local} on regularity and the multiplier, and Section~\ref{B:ss:far} proves Proposition~\ref{B:lem:far} on decay.

\begin{proposition}\label{B:prop:local}
Let $L(t)<\zeta<R(t)$ with $\zeta\ne\zeta_*(t)$.
\begin{enumerate}[label=\textup{(\roman*)}]
\item The functions $\rho$ and $J$ are continuous on $\{y\ge0,\ s>0\}$ and on $\{y\ge0,\ s<0\}$, bounded on bounded sets, with limits at $s=0$ from both sides, and $J=0$ on the line $y=0$.
\item The function $\Im\Psi$ extends to a function on $\{y\ge0\}$ that is Lipschitz on bounded sets, with $\partial_s\Im\Psi=\pi\rho$ and $\partial_y\Im\Psi=-\pi J$ almost everywhere.
\item There is a function $\psi$ on $\{y>0\}$, Lipschitz on bounded sets and equal to $\Re\Psi$ where $\rho>0$, such that $\psi$, $\rho$ and $J$ satisfy \eqref{B:sh:EL-s} almost everywhere, $\psi(0+,s)\le0$ for every $s$, and $\psi(0+,s)=0$ wherever $s\ne0$ and $\rho(0,s)>0$.
\item If $s<0$ and $\rho(y,s)>0$, then $y^2\le e_3-1$ and $s\ge y^2+1-e_3$.
\end{enumerate}
\end{proposition}

For $0<y<y_c$, where $y_c=\max_{0\le E\le\min(e_2,1)}(\sqrt E-B(E))$ (Lemma~\ref{B:lem:interval}), $\Re\Psi(y,0-)>\Re\Psi(y,0+)$ by \eqref{B:sh:jump}. Below this arc of the parabola we take $\psi(y,s)=\max\{\Re\Psi(y,s),\Re\Psi(y,0-)\}$ for $s>0$. As proved in Section~\ref{B:ss:local}, this changes $\Re\Psi$ only where $0<y<y_c$, $s>0$ and $\rho(y,s)=0$. After this change we use $\partial_s\psi=\Re p$ only where $\rho>0$. In the vacuum \eqref{B:sh:EL-s} requires $J=0$ and $\partial_y\psi+(\partial_s\psi)^2\le s$.

\begin{proposition}\label{B:lem:far}
Let $\zeta<R(t)$, other than $L(t)$ and $\zeta_*(t)$, and let $\mass$ be the total mass of the measure $\fm$ in \eqref{B:sh:cauchy} for $\zeta>L(t)$ or \eqref{B:sh:left-cauchy} for $\zeta<L(t)$. On $\{y\ge0,\ z<\zeta+cy^2\}$ let $\rho$, $J$ and $\Psi$ be the functions \eqref{B:sh:fields-def}, as functions of $(y,z)$, and let $j=2cy\,\rho-J$ and $h=\Re\Psi-\psi_*$ with $\psi_*$ as in \eqref{B:sh:ys}. The estimates below are for fixed $(t,\zeta)$.
\begin{enumerate}[label=\textup{(\roman*)}]
\item There is $y_1$ such that, for $y\ge y_1$, $\rho(y,z)>0$ if and only if $z<z_e(y)$, where $z_e(y)=\mass\,t^2y^{-2}+O(y^{-4})$ is positive. As $y\to\infty$, the integrals over $z<\zeta+cy^2$ satisfy
\begin{gather*}
 \int\Bigl\{\frac{j^2}{4\rho}+g_t(z,\rho)\Bigr\}\diff z=O(y^{-3}),\qquad\int\lvert\rho-\rho_*\rvert\diff z=O(y^{-1}),\\
 \int\lvert h\rvert\,\lvert\rho-\rho_*\rvert\diff z=O(y^{-2}),\qquad\int j\,\diff z=-\mass+O(y^{-2}).
\end{gather*}
\item For every $y_0<\infty$ there are $z_1$ and $C$ such that, for $0\le y\le y_0$ and $z\le-z_1$,
\[
 \rho>0,\qquad\lvert\rho-\rho_*\rvert+\lvert j\rvert\le C\lvert z\rvert^{-3/2},\qquad\lvert h\rvert\le C\lvert z\rvert^{-1}.
\]
\end{enumerate}
\end{proposition}

\begin{proof}[Proof of Theorem~\ref{B:thm:minimizer}\textup{(ii)} for $L(t)<\zeta<R(t)$]
Take $\zeta\ne\zeta_*(t)$ as in part~\textup{(ii)}. Lemma~\ref{B:lem:roots}\textup{(i)} gives at most one root with $\Im E>0$ in \eqref{B:sh:G}. We extend the function $\rho$ of \eqref{B:sh:fields-def} evenly, and the functions $J$ and $\psi$ oddly, to $y<0$, where $\psi$ is the function of Proposition~\ref{B:prop:local}\textup{(iii)}, and we let
\begin{equation}\label{B:sh:pair}
 j=2cy\,\rho-J,\qquad h=\psi-\psi_*
\end{equation}
at $s=\zeta+cy^2-z$. For $y>0$ this gives \eqref{B:sh:fields}, with $\rho\ge0$. By Proposition~\ref{B:prop:local}\textup{(ii)} the even extension of $\Im\Psi$ is Lipschitz on bounded sets with $s$- and $y$-derivatives $\pi\rho$ and $-\pi J$. Commuting distributional derivatives gives $\partial_y\rho+\partial_sJ=0$ across both $s=0$ and $y=0$. In $(y,z)$ this is \eqref{continuity} by \eqref{B:sh:ys}. To check \eqref{action}, take $y>0$ and use symmetry. Since $p^2=E+s+U$, we have $J=2\rho\,\Re p$ and $j^2/(4\rho)=\rho(cy-\Re p)^2$, locally bounded by Lemma~\ref{B:lem:roots}\textup{(ii)}. The pressure \eqref{pressure} is locally bounded as well. For $s<0$, Proposition~\ref{B:prop:local}\textup{(iv)} gives $\rho=j=0$ outside a bounded set, where $z>0$ after enlarging the set. For $s>0$, Proposition~\ref{B:lem:far}\textup{(i)} bounds the action per $y$ by $O(y^{-3})$ as $y\to\infty$. For bounded $y$ and $z\to-\infty$, part~\textup{(ii)} gives $\rho\sim\rho_*(z)$, $j^2/\rho=O(\lvert z\rvert^{-7/2})$ and $g_t(z,\rho)=O(\lvert z\rvert^{-5/2})$ by \eqref{pressure}. Thus $\Bulk(\rho,j)<\infty$.

Lemma~\ref{B:lem:comparison} applies to $(\rho,j)$ and $h$. Indeed, $h$ is odd in $y$ and Lipschitz on the bounded subsets of $\{y>0\}$, and \eqref{B:sh:EL} is \eqref{B:sh:EL-s} for $y>0$ and follows by the symmetry for $y<0$. Since $\psi_*(0,s)=0$, we have $h(0+,z)=\psi(0+,\zeta-z)$. By Proposition~\ref{B:prop:local}\textup{(i)} and bounded convergence on compact intervals, $\nu_0(\diff z)=\rho(0,\zeta-z)\diff z$. Thus part~\textup{(iii)} gives \textup{(a)}. For $y>0$, $s>0$ and $\rho>0$, the identity $\psi=\Re\Psi$ gives the $h$ of Proposition~\ref{B:lem:far}, and $j=0$ wherever $\rho=0$. For $\lvert y\rvert\le y_0$, Proposition~\ref{B:prop:local}\textup{(iv)} gives $\rho=0$ for $z>\zeta+cy_0^2+e_3-1$, and Proposition~\ref{B:lem:far}\textup{(ii)} gives $hj=O(\lvert z\rvert^{-5/2})$ as $z\to-\infty$. This proves \textup{(b)}. For large $y>0$, both $\rho$ and $\rho_*$ vanish for $z\ge z_e(y)>0$ and $\rho>0$ below $z_e(y)$, so the third bound in Proposition~\ref{B:lem:far}\textup{(i)} gives \textup{(c)} by symmetry. Lemma~\ref{B:lem:comparison} now proves minimality in \eqref{B:sh:min}.
\end{proof}

\subsection{The derivatives of \texorpdfstring{$F$}{F}}\label{B:ss:derivatives}

We prove Theorem~\ref{B:thm:values}. First we identify $\partial_\zeta F$ with $\mass=\int\fm(\diff\lambda)$ by translating the minimizing density near $z=\zeta+cy^2$ (Lemma~\ref{B:lem:translation}) and using scaling. We then compute $\partial_\zeta\mass$ and $\partial_t\mass$ from the variation of $B$ in Lemma~\ref{B:lem:variation}.

For $\zeta<R(t)$, other than $L(t)$, let $\mass=\mass(t,\zeta)$ be the total mass of the measure $\fm$ of Lemma~\ref{B:lem:B2}\textup{(ii)} if $\zeta>L(t)$ and of Lemma~\ref{B:lem:left-B} if $\zeta<L(t)$, and let $\mass=0$ for $\zeta\ge R(t)$. This function extends continuously to $(0,\infty)\times\R$, and it is continuously differentiable outside the three curves $\zeta=L(t)$, $\zeta=\zeta_*(t)$ and $\zeta=R(t)$. Indeed, by \eqref{B:sh:cauchy} and \eqref{B:sh:left-cauchy}, $-\mass$ is the coefficient of $E^{-1}$ in the Laurent expansion of $B^2$ at infinity. Thus for $r$ sufficiently large,
\[
 -\mass=\frac{1}{2\pi i}\oint_{\lvert E\rvert=r} B(E)^2\diff E.
\]
Here $B^2$ extends by reflection across the real axis outside a large disc, and $B^2=k^2(E+\zeta)$ for $\zeta\ge R(t)$. By Proposition~\ref{B:prop:triple}, its proof and \eqref{B:sh:B}, we can use the same circle locally in $(t,\zeta)$. On it $B^2$ depends continuously on $(t,\zeta)$, with limits $(k\sqrt{E-1-t}+\Delta(E))^2$ at $\zeta=L(t)$ and $k^2(E+R(t))$ at $\zeta=R(t)$. Away from the three curves the dependence is continuously differentiable, by \eqref{B:sh:left-B} on the left and by \eqref{B:sh:B} between the edges.

\begin{lemma}\label{B:lem:translation}
Let $\zeta<R(t)$ with $\zeta\ne L(t)$ and $\zeta\ne\zeta_*(t)$. If $F(t,\cdot)$ is differentiable at $\zeta$, then $\partial_\zeta F(t,\zeta)=\mass$.
\end{lemma}

\begin{proof}
Let $(\rho,j)$ be the minimizer in \eqref{B:sh:min}. There is a bounded set $K$ containing $\{\rho>0,\ \lvert z-\zeta-cy^2\rvert\le1\}$ up to a set of Lebesgue measure zero. Above the parabola this follows from Theorem~\ref{B:thm:minimizer}\textup{(ii)} and Proposition~\ref{B:prop:local}\textup{(iv)}, and below it from $z_e(y)=O(y^{-2})$ in Proposition~\ref{B:lem:far}\textup{(i)} and reflection in $y$. Let $\vartheta$ be a smooth function with compact support and $0\le\vartheta\le1$ that is equal to $1$ on a neighbourhood of $K$, and take $\lvert\tau\rvert<1/2$ with $\lvert\tau\rvert\,\|\partial_z\vartheta\|_\infty<1$. Under the diffeomorphism $z'=z+\tau\vartheta(y,z)$ set
\[
 \rho_\tau(y,z')=\frac{\rho(y,z)}{1+\tau\partial_z\vartheta},
 \qquad j_\tau(y,z')=j(y,z)+\tau\rho_\tau(y,z')\,\partial_y\vartheta.
\]
Testing \eqref{continuity} with $\varphi(y,z')$ and changing variables gives \eqref{continuity} for $(\rho_\tau,j_\tau)$. Where $\rho>0$ the velocity $v=j/\rho$ becomes $v+\tau(\partial_y\vartheta+v\,\partial_z\vartheta)$. The Jacobian is bounded above and away from zero, so \eqref{action} stays finite by compact support of $\vartheta$. At almost every point where $\rho>0$, $z'-\zeta-\tau-cy^2=z-\zeta-cy^2+\tau(\vartheta-1)$ has the same sign as $z-\zeta-cy^2$ since $\vartheta=1$ at these points if $\lvert z-\zeta-cy^2\rvert\le1$ and $\lvert\tau(\vartheta-1)\rvert<1/2$ elsewhere. Thus $\int_{z'>\zeta+\tau+cy^2}\rho_\tau\diff y\,\diff z'=\int_{z>\zeta+cy^2}\rho\diff y\,\diff z$. So, by \eqref{B:sh:min},
\begin{multline}\label{B:sh:first-variation}
 F(t,\zeta+\tau)-F(t,\zeta)\le\Bulk(\rho_\tau,j_\tau)-\Bulk(\rho,j)\\
 =\tau\int_{\R^2}\Bigl\{\frac12\,j\,\partial_y\vartheta+\Bigl(\frac{j^2}{2\rho}-\frac{2\pi^2}3\bigl(\rho^3-\rho_*^3\bigr)\Bigr)\partial_z\vartheta+\frac{\rho-\rho_*}t\,\vartheta\Bigr\}\diff y\,\diff z+o(\tau),
\end{multline}
where the equality follows by multiplying the integrand in \eqref{action} at $(y,z')$ by $1+\tau\partial_z\vartheta$ and differentiating at $\tau=0$. The kinetic term gives $\tfrac12j(\partial_y\vartheta+v\,\partial_z\vartheta)$ where $\rho>0$ and zero elsewhere. For the pressure use $\partial_zg_t=(\rho-\rho_*)/t$ and $g_t-\rho\,\partial_\rho g_t=-\frac{2\pi^2}3(\rho^3-\rho_*^3)$ from \eqref{pressure}. Since $\tau$ may have either sign, $\partial_\zeta F(t,\zeta)$ is the integral in \eqref{B:sh:first-variation}, for every such $\vartheta$.

We compute this integral for $\vartheta(y,z)=\vartheta_1(y/y_0)\,\vartheta_1(z/z_0)$, where $\vartheta_1$ is a smooth even function with values in $[0,1]$, equal to $1$ on $[-1,1]$ and to $0$ outside $[-2,2]$, in the limit $z_0\to\infty$ and then $y_0\to\infty$. At fixed $y_0$ the coefficient of $\partial_z\vartheta$ vanishes for large positive $z$ and is $O(\lvert z\rvert^{-1/2})$ as $z\to-\infty$, since $\rho^3-\rho_*^3=(\rho-\rho_*)(\rho^2+\rho\rho_*+\rho_*^2)$ and Proposition~\ref{B:lem:far}\textup{(ii)} applies. Thus the integral of this term is $O(z_0^{-1/2})$. The term with $\vartheta$ vanishes in this limit, because $\int_\R(\rho-\rho_*)\diff z$ does not depend on $y$, by (\ref{continuity}) and the decay of $j$, and tends to $0$ as $y\to\infty$, by Proposition~\ref{B:lem:far}\textup{(i)}. In the term with $\partial_y\vartheta$, the integral $\int_\R j\,\diff z$ tends to $-\mass$ as $y\to+\infty$ and to $\mass$ as $y\to-\infty$, by Proposition~\ref{B:lem:far}\textup{(i)} and since $j$ is odd in $y$, so after $z_0\to\infty$ and the substitution $u=y/y_0$ the term with $\partial_y\vartheta$ tends as $y_0\to\infty$ to
\[
 \frac{\mass}{2}\Bigl(\int_{-2}^{-1}\vartheta_1'(u)\diff u-\int_1^2\vartheta_1'(u)\diff u\Bigr)=\mass.
\]
\end{proof}

\begin{proof}[Proof of Theorem~\ref{B:thm:values}]
For $\zeta\ge R(t)$ we have $F=0$, by Theorem~\ref{B:thm:minimizer}\textup{(i)}.

\textit{The derivative in $\zeta$.} For $\lambda>0$, the change of variables $(y,z)=(\sqrt\lambda\,y',\lambda z')$, $(\rho,j)=(\sqrt\lambda\,\rho',\lambda j')$ preserves \eqref{continuity}. Since $\rho_*(\lambda z')=\sqrt\lambda\,\rho_*(z')$, both the integrand in \eqref{action} and the area element gain a factor $\lambda^{3/2}$. This gives a bijection on pairs of finite action, with $\Bulk(\rho,j)=\lambda^3\Bulk(\rho',j')$. Moreover $z>\zeta+cy^2$ becomes $z'>\zeta/\lambda+cy'^2$ and $\rho\diff y\,\diff z=\lambda^2\rho'\diff y'\,\diff z'$. Thus \eqref{F0} gives
\begin{equation}\label{B:sh:scaling}
 F_0(\lambda U_{t,\zeta})=\lambda^3F(t,\zeta/\lambda).
\end{equation}
By \eqref{F0}, the left side is the finite infimum over pairs of finite action of $\Bulk(\rho,j)+\lambda\int U_{t,\zeta}\rho$. As an infimum of affine functions it is concave, hence locally Lipschitz for $\lambda>0$. Taking $\zeta=\pm1$ in \eqref{B:sh:scaling} gives local Lipschitz continuity of $F(t,\cdot)$ on each open half-line. By Lemma~\ref{B:lem:translation}, its derivative is therefore $\mass$ almost everywhere on $(-\infty,R(t))$, and it is $0$ on $(R(t),\infty)$. Since $F(t,\cdot)$ is continuous on $\R$, by Proposition~\ref{B:prop:limits}, and $\mass$ is continuous in $\zeta$, the function $F(t,\cdot)$ is continuously differentiable on $\R$, with $\partial_\zeta F=\mass$. This is \eqref{B:sh:translation}; at $\zeta=L(t)$ it holds because the expansion in the proof of Lemma~\ref{B:lem:left-B} is valid for $e_0=1+t$ as well. For $\zeta\le L(t)$ it gives $\partial_\zeta F=\frac14(1-k-2k\zeta)$.

\textit{The value for $\zeta\le L(t)$.} Let $\zeta<L(t)$, and let $\lambda$ be so near $1$ that $\zeta/\lambda<L(t)$. By \eqref{B:sh:scaling}, the minimizer for $\lambda U_{t,\zeta}$ is the image of the minimizer for $U_{t,\zeta/\lambda}$ under the change of variables above. By Theorem~\ref{B:thm:minimizer}\textup{(ii)} and \eqref{rhostar}, its density above the parabola is $\rho_*(z-(k^{-1}-1)\lambda)$. Set $a=(k^{-1}-1)\lambda-\zeta>0$. Integrating first in $z$ and then putting $y=\sqrt{a/c}\,u$ gives the integral of this density above the parabola as
\[
 \frac{2}{3\pi\sqrt t}\int_\R(a-cy^2)_+^{3/2}\diff y
 =\frac{2a^2}{3\pi\sqrt{tc}}\int_{-1}^1(1-u^2)^{3/2}\diff u
 =\frac k4 a^2.
\]
For $\lambda_1<\lambda_2$ near $1$, using each minimizer at the other parameter bounds the difference quotient of $F_0(\lambda U_{t,\zeta})$ below by $-\frac k4((k^{-1}-1)\lambda_2-\zeta)^2$ and above by the same expression with $\lambda_1$. Thus its derivative is $-ka^2/4$. By \eqref{B:sh:scaling} the derivative at $\lambda=1$ is $3F-\zeta\,\partial_\zeta F$. Equating this to $-\tfrac k4(\zeta-(k^{-1}-1))^2$ and inserting $\partial_\zeta F=\tfrac14(1-k-2k\zeta)$ gives $F=-\tfrac k4\{\zeta^2-(k^{-1}-1)\zeta+(k^{-1}-1)^2/3\}$, which is \eqref{B:sh:left-value} and extends to $\zeta=L(t)$ by continuity. For $\zeta<L(t)$ we have $2\partial_\zeta^2F=-k$ and $8\partial_t\partial_\zeta F=k^3(1+2\zeta)$ since $\partial_tk=-k^3/2$. Thus \eqref{B:sh:defect} gives $\mathfrak D_0=k^3(1+2\zeta)+k^2(1-k-2k\zeta)-k^2=0$.

\textit{The second derivatives between the edges.} In \eqref{B:sh:defect}, $\partial_\zeta\partial_tF$ is the distribution $\partial_t\partial_\zeta F=\partial_t\mass$. Let $L(t)<\zeta<R(t)$ and $\zeta\ne\zeta_*(t)$. By Proposition~\ref{B:prop:triple} the triple is continuously differentiable in $(t,\zeta)$, and taking $\partial=\partial_\zeta$ at fixed $t$ and $\partial=\partial_t$ at fixed $\zeta$ in \eqref{B:sh:variation} gives
\begin{equation}\label{B:sh:dB}
 \partial_\zeta B=\frac{k\,(E-\gamma_1)}{2W},\qquad
 \partial_tB=\frac{\partial_tk}W\Bigl\{E^2-\gamma_2+\frac{\zeta-\Sigma}2\,(E-\gamma_1)\Bigr\}.
\end{equation}
We compare the coefficients of $E^{-3/2}$ on the two sides of each identity. By \eqref{B:sh:cauchy}, as $E\to\infty$ at fixed $(t,\zeta)$,
\[
 B=k\sqrt E+\frac{k\zeta}2E^{-1/2}
  -\Bigl(\frac{k\zeta^2}8+\frac{\mass}{2k}\Bigr)E^{-3/2}+O(E^{-5/2}).
\]
Hence the two coefficients on the left are the derivatives of $-k\zeta^2/8-\mass/(2k)$, by coefficient extraction on a fixed large circle for $B/\sqrt E$. On the right, $W^{-1}=E^{-3/2}\{1+\frac\Sigma{2E}+(\frac{3\Sigma^2}8-\frac{P'(0)}2)E^{-2}+O(E^{-3})\}$. We eliminate $P'(0)$ with the identity
\begin{equation}\label{B:sh:Pprime}
 \int_{e_1}^{e_2}P'(E)\,\gamma(\diff E)=3\gamma_2-2\Sigma\gamma_1+P'(0)=0,
\end{equation}
since $W=-\lvert W\rvert$ on $(e_1,e_2)$ and $\int_{e_1}^{e_2}P'(E)\lvert W(E)\rvert^{-1}\diff E=-2[W]_{e_1}^{e_2}=0$. From \eqref{B:sh:dB}, the two coefficients on the right are
\[
 \frac k2\Bigl(\frac\Sigma2-\gamma_1\Bigr),\qquad
 \partial_tk\Bigl\{\frac{3\Sigma^2}8-\frac{P'(0)}2-\gamma_2+
 \frac{\zeta-\Sigma}2\Bigl(\frac\Sigma2-\gamma_1\Bigr)\Bigr\}.
\]
Substitution of $P'(0)=2\Sigma\gamma_1-3\gamma_2$ and $\partial_tk=-k^3/2$ then gives
\begin{equation}\label{B:sh:dmass}
 \partial_\zeta\mass=-\frac{k^2}2\,(\zeta+\Sigma-2\gamma_1),\qquad
 8\,\partial_t\mass+4k^2\mass=k^4\bigl\{(\zeta+\Sigma-2\gamma_1)^2+4\bigl(\gamma_2-\gamma_1^2\bigr)\bigr\}.
\end{equation}
Since $\partial_\zeta F=\mass$ and $k^2=(1+t)^{-1}$, the first identity gives the value of $1+2\partial_\zeta^2F$ in \eqref{B:sh:interior-values} for $L(t)<\zeta<R(t)$. In \eqref{B:sh:defect} the term $-4(\partial_\zeta\mass)^2$ cancels $k^4(\zeta+\Sigma-2\gamma_1)^2$ from the second identity, leaving $4k^4(\gamma_2-\gamma_1^2)$.

\textit{Continuity of the second derivatives.} The function $\mass=\partial_\zeta F$ is continuous, and continuously differentiable off the three disjoint $C^1$ curves $\zeta=L(t)$, $\zeta=\zeta_*(t)$ and $\zeta=R(t)$ by Proposition~\ref{B:prop:triple} and the coefficient formula above. So it is continuously differentiable on $(0,\infty)\times\R$ if its derivatives have the same limits on the two sides of each curve, and then \eqref{B:sh:interior-values} holds on the curves by continuity. To recover both derivatives it suffices to match $\partial_\zeta\mass$ and $\mathfrak D_0=8\partial_t\mass+4k^2\mass-4(\partial_\zeta\mass)^2$, since $\mass$ is continuous. Outside the edges they are $-\frac k2$ and $0$ for $\zeta<L(t)$, and both $0$ for $\zeta>R(t)$. Between the edges they are $-\frac{k^2}2(\zeta+\Sigma-2\gamma_1)$ and $4k^4(\gamma_2-\gamma_1^2)$, by \eqref{B:sh:dmass}, which are continuous across $\zeta=\zeta_*(t)$, because the triple is. For finite measures we write $\mu_j\to\mu$ weakly if $\int f\,\diff\mu_j\to\int f\,\diff\mu$ for every bounded continuous function $f$. As $\zeta\downarrow L(t)$ the triple tends to $(0,0,1+t)$ and $\gamma$ converges weakly to the unit mass at $0$, so $\partial_\zeta\mass$ and $\mathfrak D_0$ tend to $-\frac{k^2}2(L(t)+1+t)=-\frac k2$ and to $0$. As $\zeta\uparrow R(t)$ the triple tends to $(-R(t),e_*,e_*)$ and $\gamma$ to the unit mass at $e_*$, because the integral of $\lvert W\rvert^{-1}$ over the gap tends to infinity, while its part away from $e_2$ stays bounded; so both tend to $0$. These limits are locally uniform in $t$.
\end{proof}

\subsection{Proofs of Proposition~\ref{B:prop:triple}, Lemma~\ref{B:lem:roots} and Propositions~\ref{B:prop:local} and~\ref{B:lem:far}}\label{B:ss:proofs}

\subsubsection{The three branch points}\label{B:ss:triple}

In this subsubsection we prove Proposition~\ref{B:prop:triple}. For a triple $e_1<0<e_2<e_3$ with $e_3>1$, take $W,\Delta,B$ as in \eqref{B:sh:B} and set
\[
 M_0=\frac1\pi\int_{e_2}^{e_3}\frac{\Re\Delta(\lambda)}{\lvert W(\lambda)\rvert}\diff\lambda,\qquad
 M_1=\frac1\pi\int_{e_2}^{e_3}\frac{\lambda\,\Re\Delta(\lambda)}{\lvert W(\lambda)\rvert}\diff\lambda,\qquad
 \Pi=\int_{e_1}^{e_2}\bigl\{B(E)-\Re\Delta(E)\bigr\}\diff E.
\]
By \eqref{B:sh:B}, $B(E)=M_0\sqrt E+(M_1-\frac12\Sigma M_0)E^{-1/2}+O(E^{-3/2})$ at infinity. Squaring and using $M_0>0$, we see that the first condition in \eqref{B:sh:spectral} is $M_0=k$ together with $\zeta=2M_1/k-\Sigma$, and the second is $\Pi=0$. We show that the two conditions $M_0=k$ and $\Pi=0$ determine one triple for each value of the ratio $m=(e_2-e_1)/(e_3-e_1)$, and that the value of $\zeta$ for this triple increases from $L(t)$ to $R(t)$ as $m$ increases from $0$ to $1$.

\begin{lemma}\label{B:lem:ratio}
For $0<m<1$ there is exactly one triple with $(e_2-e_1)/(e_3-e_1)=m$, $M_0=k$ and $\Pi=0$. It is a continuous function of $(m,t)$.
\end{lemma}

\begin{proof}
Let $\ell=e_3-e_1$ and $E=e_1+\ell q$. In the variable $q$ the points $e_1,e_2,e_3$ are $0,m,1$, and the points $E=0$ and $E=1$ are $q_0=-e_1/\ell$ and $q_1=(1-e_1)/\ell$. Conversely, $0<q_0<q_1<1$ and $q_0<m$ determine the triple
\[
 \ell=(q_1-q_0)^{-1},\qquad (e_1,e_2,e_3)=\ell(-q_0,m-q_0,1-q_0).
\] Let $W_m(q)=\sqrt q\,\sqrt{q-m}\,\sqrt{q-1}$. Substituting
\[
 \Re\Delta(E)=\sqrt\ell\,\bigl\{\sqrt{(q-q_0)_+}-\sqrt{(q-q_1)_+}\bigr\}=\sqrt\ell\int_{q_0}^{q_1}\frac{\mathbf 1_{\{u<q\}}}{2\sqrt{q-u}}\diff u
\]
in $M_0$ and $\Pi$, we use $W(e_1+\ell q)=\ell^{3/2}W_m(q)$ in \eqref{B:sh:B} and set $E=e_1+\ell x$ in the gap integral. Integrating in $u$ last gives
\[
 M_0=\int_{q_0}^{q_1}\varphi_m(u)\diff u,\qquad\Pi=\ell^{3/2}\int_{q_0}^{q_1}\chi_m(u)\diff u,
\]
where
\begin{align*}
 \varphi_m(u)&=\frac1\pi\int_{\max(m,u)}^1\frac{\diff q}{2\,\lvert W_m(q)\rvert\sqrt{q-u}},\\
 \chi_m(u)&=\frac1\pi\int_{\max(m,u)}^1\biggl\{\int_0^m\frac{\lvert W_m(x)\rvert}{q-x}\diff x\biggr\}\frac{\diff q}{2\,\lvert W_m(q)\rvert\sqrt{q-u}}-\sqrt{(m-u)_+}.
\end{align*}
We use two properties of $\varphi_m$ and $\chi_m$. First, $\varphi_m$ is positive, with $\int_0^1\varphi_m=1$. Second, $\chi_m$ changes sign exactly once, from negative to positive, at a point of $(0,m)$: it is increasing on $(0,m)$, since both of its terms are, it is positive on $(m,1)$, and $\int_0^1\chi_m=0$. The integral term diverges as $u\uparrow m$ since the inner integral has a positive finite limit at $q=m$ and the outer integrand at $u=m$ is of order $(q-m)^{-1}$. The two integrals over $(0,1)$ are the values of $M_0$ and of $\ell^{-3/2}\Pi$ for $q_0=0$ and $q_1=1$, that is, with $\sqrt{E-e_1}$ in the place of $\Re\Delta(E)$ in \eqref{B:sh:B} and in $\Pi$. Then $M_0$ is the total mass of the probability measure $\omega(\diff\lambda)=\frac1\pi((\lambda-e_2)(e_3-\lambda))^{-1/2}\diff\lambda$ on the band, and \eqref{B:sh:B} is $B=\sqrt{E-e_1}$, so that $\Pi=0$.

Since $0<k<1$, the pairs with $\int_{q_0}^{q_1}\varphi_m=k$ are the points of the graph of a continuous increasing function $q_1$ of $q_0$, which begins at a point with $q_0=0$ and ends at a point with $q_1=1$. Since $\int_0^1\chi_m=0$ and $\chi_m$ changes sign once, $\int_0^v\chi_m<0<\int_v^1\chi_m$ for $0<v<1$. By continuity, $\int_{q_0}^{q_1}\chi_m$ vanishes somewhere along the graph. An interval $(q_0,q_1)$ at which it vanishes contains the zero of $\chi_m$, and for two such intervals with $q_0<q_0'$ the difference of the two integrals is $\int_{q_1}^{q_1'}\chi_m-\int_{q_0}^{q_0'}\chi_m>0$. So there is exactly one such pair, and it has $0<q_0<m$ and $q_1<1$. It is continuous in $(m,k)$, because the two integrals are continuous in $(q_0,q_1,m)$ and the pair is unique, also among the pairs with $0\le q_0<q_1\le1$.
\end{proof}

Write $e_i=e_i(m,t)$ for the three numbers in Lemma~\ref{B:lem:ratio} and $\zeta(m)=2M_1/k-\Sigma$, suppressing the dependence of $\zeta$ on $t$.

\begin{lemma}\label{B:lem:monotone}
For fixed $t>0$, $\zeta(m)$ and $e_2(m,t)$ are continuous and strictly increasing on $(0,1)$. Where $e_2\ne1$, the $e_i$ and $\zeta$ are continuously differentiable in $(m,t)$, with $\partial_m\zeta>0$. Along $M_0=k$, $\Pi=0$ and $e_2=1$, the $e_i$ are continuously differentiable functions of $t$.
\end{lemma}

\begin{proof}
\textit{Where $e_2\ne1$.} The integrals $\int_{q_0}^{q_1}\varphi_m$ and $\int_{q_0}^{q_1}\chi_m$ are continuously differentiable in $(q_0,q_1,m)$ where $q_1\ne m$, that is, where $e_2\ne1$, and their Jacobian determinant in $(q_0,q_1)$ is $\varphi_m(q_1)\chi_m(q_0)-\varphi_m(q_0)\chi_m(q_1)<0$. Indeed $\chi_m(q_0)<0<\chi_m(q_1)$. The implicit function theorem now gives continuous differentiability of the $e_i$ and $\zeta$ in $(m,t)$. We show that $\partial_m\zeta>0$ and $\partial_me_2>0$. Lemma~\ref{B:lem:variation}, with $\partial=\partial_m$ at fixed $t$, gives for $i=1,2,3$
\[
 -\beta_i(e_i)P'(e_i)\,\partial_me_i=k\,(e_i-\gamma_1)\,\partial_m\zeta.
\]
Since $e_1<\gamma_1<e_2$, the signs of the $\beta_i(e_i)$ in Lemma~\ref{B:lem:B2}\textup{(iii)} and of the $P'(e_i)$ show that $\partial_me_2$ is a positive multiple of $\partial_m\zeta$, and that $\partial_me_1$ and $\partial_me_3$ are negative multiples of it. Differentiating $m\ell=e_2-e_1$ in $m$, with $\ell=e_3-e_1$, gives
\[
 \ell=\partial_me_2-(1-m)\,\partial_me_1-m\,\partial_me_3,
\]
and the right side is a positive multiple of $\partial_m\zeta$. Since $\ell>0$, we get $\partial_m\zeta>0$, and then $\partial_me_2>0$.

\textit{Where $e_2=1$.} At $q_1=m$ the two integrals are not differentiable in $m$, and we use the implicit function theorem in the variables $(e_1,e_3)$ at fixed $e_2$ instead. Compare the first two coefficients at infinity in \eqref{B:sh:B} and in $B=B_-+\Delta$ using \eqref{B:sh:Bminus} and $\Delta(E)=\tfrac12 E^{-1/2}+O(E^{-3/2})$. This gives
\[
 M_0=\frac1\pi\int_{e_1}^{e_2}\frac{\sqrt{(1-\lambda)_+}-\sqrt{(-\lambda)_+}}{\lvert W(\lambda)\rvert}\diff\lambda,\qquad
 M_1=\frac12+\frac1\pi\int_{e_1}^{e_2}\lambda\,\frac{\sqrt{(1-\lambda)_+}-\sqrt{(-\lambda)_+}}{\lvert W(\lambda)\rvert}\diff\lambda.
\]
In the band integrals for $M_0,M_1,B/W$, only $(\lambda-e_1)^{-1/2}$ depends on $e_1$. In the gap integrals for $M_0,M_1$ above and for $B_-/W$ in \eqref{B:sh:Bminus}, only $(e_3-\lambda)^{-1/2}$ depends on $e_3$. This gives continuous partial derivatives in $e_1,e_3$ even at $e_2=1$, with $\partial_{e_1}M_0>0>\partial_{e_3}M_0$. Differentiate \eqref{B:sh:B} for $i=1$ and \eqref{B:sh:Bminus} for $i=3$, using $\partial_{e_i}\Delta=0$. In both formulas the derivative of the kernel is
\[
 \partial_{e_i}\frac{W(E)}{(E-\lambda)\lvert W(\lambda)\rvert}
 =\frac{W(E)}{2(E-e_i)(\lambda-e_i)\lvert W(\lambda)\rvert}.
\]
Thus $W\,\partial_{e_i}B=\partial_{e_i}M_0\prod_{j\ne i}(E-e_j)$. Taking boundary values on the gap gives an integrable derivative, and $B(e_1)-\Re\Delta(e_1)=0$. Hence
\[
 \partial_{e_i}\Pi=\partial_{e_i}M_0\int_{e_1}^{e_2}\frac{\prod_{j\ne i}(E-e_j)}{W(E)}\diff E,
\]
where the integral is negative for $i=1$ and positive for $i=3$. Since both derivatives of $M_0$ are nonzero and the two integrals have opposite signs, the Jacobian determinant of $(M_0,\Pi)$ in $(e_1,e_3)$ is nonzero. It varies continuously, as is seen by putting $E=e_1+\ell mx$ in the gap integral.

Suppose $e_2(m_0,t)=1$. At fixed $t$ the implicit function theorem with continuous parameter $e_2$ gives $e_1,e_3$ locally as continuous functions of $e_2$ under $M_0=k$ and $\Pi=0$. Since $m=(e_2-e_1)/(e_3-e_1)$, this makes $m\mapsto e_2$ locally injective. Thus every $m_0$ with $e_2=1$ is isolated. Continuity and the positive derivatives on either side give strict increase of $\zeta$ and $e_2$ throughout $(0,1)$. Finally fix $e_2=1$ and vary $k=(1+t)^{-1/2}$. The differentiable implicit function theorem gives the last assertion.
\end{proof}

\begin{proof}[Proof of Proposition~\ref{B:prop:triple}]
We show that $\zeta(m)$ tends to $L(t)$ as $m\to0$ and to $R(t)$ as $m\to1$. For $0\le u\le1$, the formula for $\Re\Delta$ in the proof of Lemma~\ref{B:lem:ratio} gives
\[
 \int_u^1\varphi_m=\frac1\pi\int_m^1\sqrt{\frac{(q-u)_+}{q}}\,
 \frac{\diff q}{\sqrt{(q-m)(1-q)}}.
\]

\textit{The limit $m\to0$.} The right side tends to $1-\sqrt u$, uniformly in $u$, and $q_0<m$ tends to $0$. So $k=\int_{q_0}^{q_1}\varphi_m$ gives $q_1\to k^2$ and $\ell\to1+t$, so $(e_1,e_2,e_3)\to(0,0,1+t)$. In the gap formula for $M_1$ the integral with the factor $\lambda$ tends to zero since its absolute value is at most $k\max(|e_1|,e_2)$. Hence $M_1\to1/2$ and $\zeta(m)=2M_1/k-\Sigma\to k^{-1}-(1+t)=L(t)$. Likewise \eqref{B:sh:Bminus} gives $B_-\to k\sqrt{E-1-t}$ near infinity, since its measure has mass $k$ and concentrates at $0$.

\textit{The limit $m\to1$.} The right side tends to $\sqrt{1-u}$, uniformly in $u$, so $\sqrt{1-q_0}-\sqrt{1-q_1}\to k$. Since $q_1-q_0\ge(\sqrt{1-q_0}-\sqrt{1-q_1})^2$, $\ell$ stays bounded, and along a subsequence $(e_1,e_2,e_3)\to(\bar e_1,e_*,e_*)$ with $\bar e_1\le0$ and $e_*\ge1$. In this limit $\omega$ converges to the unit mass at $e_*$, and $M_0$ and $M_1$ are the integrals of $\Re\Delta(\lambda)(\lambda-e_1)^{-1/2}$ and of $\lambda\,\Re\Delta(\lambda)(\lambda-e_1)^{-1/2}$ against $\omega$. So $M_0=k$ gives $\Re\Delta(e_*)=k\sqrt{e_*-\bar e_1}$ and $M_1\to ke_*$, hence $\zeta(m)\to\bar\zeta=-\bar e_1$, and \eqref{B:sh:B} gives $B(E)\to k\sqrt{E+\bar\zeta}$, uniformly on bounded sets at a positive distance from $e_*$. On the gap $0\le B(E)\le\sqrt{E-e_1}$, because $\Re\Delta(\lambda)\le\sqrt{\lambda-e_1}$ on the band; so, by dominated convergence, $\Pi=0$ gives $\int_{\bar e_1}^{e_*}\{k\sqrt{E-\bar e_1}-\Re\Delta(E)\}\diff E=0$. Together with the limit of $M_0=k$ this gives \eqref{B:sh:right-edge} with $\zeta=\bar\zeta$. Dividing the second equation by the first gives $e_*+\bar\zeta=2e_*-1+\sqrt{e_*(e_*-1)}$, that is, $e_*=(1+\bar\zeta)^2/(1+2\bar\zeta)$, and with this value the first equation becomes $3\bar\zeta(1+\bar\zeta)=t$. So $\bar\zeta=R(t)$, the limit does not depend on the subsequence, and $e_*>1$.

\textit{Conclusion.} Both limits are uniform on compact subsets of $0<t<\infty$ since the arguments apply unchanged to any sequence $t_n\to t>0$ with $m_n\to0$ or $m_n\to1$. So, by Lemma~\ref{B:lem:monotone}, for each $t$ the function $m\mapsto\zeta(m)$ is an increasing bijection from $(0,1)$ onto $(L(t),R(t))$, and the required triple is $(e_i(m,t))_{i=1}^3$ at the unique $m$ solving $\zeta(m)=\zeta$. The uniform limits keep this $m$ away from $0,1$ locally in $(t,\zeta)$. Uniqueness of its subsequential limits gives continuity, and $\partial_m\zeta>0$ gives continuous differentiability where $e_2\ne1$. Since $e_2$ increases with $m$, from the limit $0$ to the limit $e_*>1$, it takes the value $1$ at exactly one $m$. The point $\zeta_*(t)$ is the value of $2M_1/k-\Sigma$ at the triple with $e_2=1$, and it is continuously differentiable, because this triple is and $M_1$ has continuous derivatives in $e_1$ and $e_3$.
\end{proof}

\subsubsection{The root}\label{B:ss:roots}

We prove Lemma~\ref{B:lem:roots} by selecting a fixed point for each of the two equations $G_\pm(E)=0$ in \eqref{B:sh:Gdef}. First fix $L(t)<\zeta<R(t)$, $\zeta\ne\zeta_*(t)$ and $y\ge0$. For $s>0$, substituting \eqref{B:sh:cauchy} in $E+cG_+(E)$ cancels the term $(1+c(k^2-1))E$, giving
\begin{equation}\label{B:sh:Theta}
 \Theta_+(E):=E+c\,G_+(E)=c\,\bigl\{y^2+k^2\zeta-s+2yB(E)+\mathcal C(E)\bigr\},
\end{equation}
which maps the upper half-plane into itself for $y\ge0$, by Lemma~\ref{B:lem:B2}, and the zeros of $G_+$ are the fixed points of $\Theta_+$. The root $E(y,s)$ is the Denjoy--Wolff point of $\Theta_+$: its fixed point in the closed upper half-plane that is not repelling, in the sense of Lemma~\ref{B:lem:pick}\textup{(i)} below. For $s<0$ we use a similar function $\Theta_-$.

A \emph{Pick function} is an analytic function on the upper half-plane with nonnegative imaginary part. By the Herglotz representation theorem, if $\Theta$ is a Pick function with $\Theta(E)=o(\lvert E\rvert)$ uniformly in the upper half-plane at infinity, the coefficient $\lim_{v\to\infty}\Im\Theta(iv)/v$ of its linear term vanishes and
\[
 \Theta(E)=\theta_0+\int_\R\Bigl(\frac1{\lambda-E}-\frac\lambda{1+\lambda^2}\Bigr)\sigma(\diff\lambda),
\]
with $\theta_0$ real and $\sigma$ a positive measure satisfying $\int_\R(1+\lambda^2)^{-1}\sigma(\diff\lambda)<\infty$. We call $\sigma$ the measure of $\Theta$. By inversion it is the vague limit of $\frac1\pi\Im\Theta(\lambda+i\tau)\diff\lambda$ as $\tau\downarrow0$. For $E$ in the closed upper half-plane let $I_\Theta(E)=\int_\R\lvert\lambda-E\rvert^{-2}\sigma(\diff\lambda)\le\infty$, so that $\Im\Theta(E)=I_\Theta(E)\,\Im E$ if $\Im E>0$. If $E$ is real and $I_\Theta(E)<\infty$, then $\Theta(E+i\tau)$ has a limit as $\tau\downarrow0$, which we denote by $\Theta(E)$.

\begin{lemma}\label{B:lem:pick}
Let $\Theta$ be a Pick function with $\Theta(E)=o(\lvert E\rvert)$ at infinity, uniformly in the upper half-plane, whose measure $\sigma$ is not carried by a single point.
\begin{enumerate}[label=\textup{(\roman*)}]
\item There is exactly one point $E$ of the closed upper half-plane with $\Theta(E)=E$ and $I_\Theta(E)\le1$. We call it the \emph{Denjoy--Wolff point} of $\Theta$.
\item Every point $E$ of the upper half-plane with $\Theta(E)=E$ is the Denjoy--Wolff point.
\item For real $E$, $I_\Theta(E)=\lim_{\tau\downarrow0}\tau^{-1}\Im\Theta(E+i\tau)$. In particular, if $\Theta$ extends analytically across an interval about $E$ and is real on that interval, then $I_\Theta(E)=\Theta'(E)$, and $E$ is the Denjoy--Wolff point if and only if $\Theta(E)=E$ and $\Theta'(E)\le1$.
\item Let $\Theta$ and $\Theta_l$, $l\ge1$, satisfy the hypotheses of the lemma, with $\lvert\Theta_l(E)\rvert\le\frac12\lvert E\rvert$ for $\lvert E\rvert\ge r_0$, and suppose that $\Theta_l\to\Theta$ uniformly on compact subsets of the upper half-plane. Then the Denjoy--Wolff points of the $\Theta_l$ converge to the Denjoy--Wolff point of $\Theta$.
\end{enumerate}
\end{lemma}

The point in \textup{(i)} is the Denjoy--Wolff point in the usual sense. At a real fixed point $E$ with $I_\Theta(E)<\infty$, $I_\Theta(E)$ is the angular derivative of $\Theta$. We prove the lemma directly from the integral representation.

\begin{proof}
The proof rests on one inequality: for $E$ and $E'$ in the upper half-plane,
\begin{equation}\label{B:sh:lip}
\begin{gathered}
 \Theta(E)-\Theta(E')=(E-E')\int_\R\frac{\sigma(\diff\lambda)}{(\lambda-E)(\lambda-E')},\\
 \lvert\Theta(E)-\Theta(E')\rvert\le\lvert E-E'\rvert\sqrt{I_\Theta(E)I_\Theta(E')},
\end{gathered}
\end{equation}
where the second line follows by Cauchy--Schwarz. For real $E$, $\tau^{-1}\Im\Theta(E+i\tau)=I_\Theta(E+i\tau)\uparrow I_\Theta(E)$ as $\tau\downarrow0$. Where $\Theta$ extends analytically across an interval about $E$ and is real there, the quotient tends to $\Theta'(E)$, giving \textup{(iii)} by \textup{(i)}. If $I_\Theta(E)<\infty$, then \eqref{B:sh:lip} makes $\Theta(E+i\tau)$ Cauchy as $\tau\downarrow0$. The identity and inequality extend to such boundary points by dominated convergence and Cauchy--Schwarz. Part \textup{(ii)} holds because $I_\Theta(E)=\Im\Theta(E)/\Im E=1$ if $\Theta(E)=E$ and $\Im E>0$.

\textit{Existence.} For $0<\tau\le1$ the map $\Theta+i\tau$ sends $\{\Im E\ge\tau,\ \lvert E\rvert\le r\}$ into itself if $r$ is large, so it has a fixed point $E_\tau$ there, by Brouwer's theorem. The imaginary part of $E_\tau=\Theta(E_\tau)+i\tau$ gives $I_\Theta(E_\tau)<1$, and the $E_\tau$ are bounded, because $\Theta(E)=o(\lvert E\rvert)$. Let $E$ be a limit of $E_\tau$ along a sequence $\tau\to0$. If $\Im E>0$, then $\Theta(E)=E$ and $I_\Theta(E)=1$. If $E$ is real, then $I_\Theta(E)\le1$ by Fatou's lemma, and \eqref{B:sh:lip} for the points $E+i\tau'$ and $E_\tau$ gives $\lvert\Theta(E+i\tau')-E_\tau+i\tau\rvert\le\lvert E+i\tau'-E_\tau\rvert$; letting $\tau\to0$ and then $\tau'\to0$ gives $\Theta(E)=E$.

\textit{Uniqueness.} If $E\ne E'$ both have the two properties in \textup{(i)}, then $\lvert E-E'\rvert=\lvert\Theta(E)-\Theta(E')\rvert\le\lvert E-E'\rvert\sqrt{I_\Theta(E)I_\Theta(E')}\le\lvert E-E'\rvert$. So there is equality in the Cauchy--Schwarz inequality: the functions $(\lambda-E)^{-1}$ and $(\lambda-\overline{E'})^{-1}$ of $\lambda$ are proportional $\sigma$-almost everywhere. As $\sigma$ is not carried by a single point, $E=\overline{E'}$, which is impossible for two distinct points of the closed upper half-plane.

\textit{Proof of \textup{(iv)}.} The Denjoy--Wolff points $E_l$ of the $\Theta_l$ satisfy $\lvert E_l\rvert\le r_0$. Let $E$ be a limit of $E_l$ along a subsequence. If $\Im E>0$, then $\Theta(E)=E$, and $E$ is the Denjoy--Wolff point of $\Theta$ by \textup{(ii)}. Let $E$ be real. For $E'$ in the upper half-plane, \eqref{B:sh:lip} for $\Theta_l$ at $E'$ and $E_l$ gives, since $I_{\Theta_l}(E_l)\le1$ and $I_{\Theta_l}(E')=\Im\Theta_l(E')/\Im E'\to I_\Theta(E')$, the limiting inequality $\lvert\Theta(E')-E\rvert\le\lvert E'-E\rvert\sqrt{I_\Theta(E')}$. For $E'=E+i\tau$ the imaginary part of $\Theta(E')-E$ is $\tau\,I_\Theta(E+i\tau)$, so this inequality gives $I_\Theta(E+i\tau)\le1$ and $\lvert\Theta(E+i\tau)-E\rvert\le\tau$. Letting $\tau\to0$ gives $I_\Theta(E)\le1$ and $\Theta(E)=E$.
\end{proof}

For $s<0$ the function $E+c\,G_-(E)$ is a Pick function only for large $y$. The sign of $\Im G_-$ on $(0,\min(e_2,1))$ is the sign of $y-Y(E)$ since $B_-=\sqrt{E-1}-Y$, with $Y(E)=\sqrt E-B(E)$ as in Section~\ref{B:ss:B}. We locate the interval on which $Y(E)>y$.

\begin{lemma}\label{B:lem:interval}
Let $L(t)<\zeta<R(t)$ with $\zeta\ne\zeta_*(t)$, and let
\[
 y_c=\max_{0\le E\le e_2\wedge1}Y(E),
\]
where $e_2\wedge1=\min(e_2,1)$. Then $y_c>0$, and for $0\le y<y_c$ the set $\{E\in(0,e_2\wedge1):Y(E)>y\}$ is an interval $(a_1,a_2)$, whose endpoints are continuous functions of $y$, with $a_2-a_1\to0$ as $y\uparrow y_c$. Moreover $Y(a_1)=y$, and $Y(a_2)=y$ unless $a_2=e_2\wedge1$, which is possible only if $e_2>1$ or $y=0$.
\end{lemma}

\begin{proof}
First, $y_c>0$: if $e_2<1$, then $Y$ is positive at some point of $(0,e_2)$, by the proof of Lemma~\ref{B:lem:B2}\textup{(i)}, and if $e_2>1$, then $Y(1)=-B_-(1)>0$, by \eqref{B:sh:Bminus}, because $W(1)<0$.

Fix $0\le y<y_c$. Let $\bar G_+(E)=(y+B(E))^2-E$ for $E$ in the gap, which is the function $G_+$ with $s=0$. On $(0,e_2\wedge1)$ we have $\bar G_+=(y-Y)(y+B+\sqrt E)$, and the second factor is positive; so it suffices to show that $\{\bar G_+<0\}$ is an interval. By \eqref{B:sh:cauchy}, $\bar G_+=y^2+2yB+(k^2-1)E+k^2\zeta+\mathcal C$. The Pick function $2yB+\mathcal C$ is real analytic on the gap, so its measure $\sigma$ vanishes there by inversion. Differentiating its integral representation gives $\bar G_+^{(3)}(E)=6\int_\R(\lambda-E)^{-4}\sigma(\diff\lambda)>0$ on the gap. Thus $\bar G_+'$ is strictly convex. If $y>0$, then $\bar G_+'$ tends to $+\infty$ at $e_1$, by Lemma~\ref{B:lem:B2}\textup{(iii)}. So $\bar G_+$ increases, then possibly decreases, and then possibly increases, and since $\bar G_+(e_1)>0$, the set $\{\bar G_+<0\}$ is an interval. If $y=0$, then $\bar G_+=B^2-E$ is convex on the gap, by \eqref{B:sh:cauchy}, and $\{\bar G_+<0\}$ is again an interval.

On $(0,e_2\wedge1)$, $Y$ is real analytic and nonconstant since $Y(0)<0<y_c$. The intervals $(a_1,a_2)$ are nested as $y$ increases. A jump of either endpoint at $y$ would force $Y=y$ on an interval, and a positive limiting width as $y\uparrow y_c$ would force $Y=y_c$ on an interval. Analyticity therefore gives continuity of both endpoints and $a_2-a_1\to0$. Finally, $Y(a_1)=y$, because $Y(0)=-B(0)<0$, and either $Y(a_2)=y$ or $a_2=e_2\wedge1$; and $a_2=e_2\wedge1$ only if $e_2>1$ or $y=0$, because $Y(e_2)=0$ when $e_2<1$.
\end{proof}

\begin{proof}[Proof of Lemma~\ref{B:lem:roots}]
First let $L(t)<\zeta<R(t)$ and $\zeta\ne\zeta_*(t)$, so Proposition~\ref{B:prop:triple} gives a triple satisfying \eqref{B:sh:spectral} with $e_2\ne1$.

\textit{Below the parabola.} Let $s>0$. By Lemma~\ref{B:lem:B2}, $B$ and $\mathcal C$ are Pick functions, so $\Theta_+$ is one, and $\Theta_+(E)=O(\lvert E\rvert^{1/2})$. Its measure is $c\,\fm(\diff\lambda)+(2cy/\pi)\Im B(\lambda)\diff\lambda$, with $\fm$ from \eqref{B:sh:cauchy}, so its support contains $(e_2,e_3)$. Let $E(y,s)$ be the Denjoy--Wolff point of $\Theta_+$. It is a zero of $G_+$. Every zero in the open upper half-plane must equal this point by Lemma~\ref{B:lem:pick}\textup{(ii)}. For \textup{(iii)}, let $y>0$. The measure of $\Theta_+$ has a positive density on $(-\infty,e_1)$ and on the band, so $I_{\Theta_+}=\infty$ there, and also at the points $e_i$, near which $\Im B$ is $\lvert W\rvert\,\lvert\beta_i\rvert$ on one side, by Lemma~\ref{B:lem:B2}\textup{(iii)}. On the gap and on $(e_3,\infty)$ the function $\Theta_+$ is real analytic, with $\Theta_+'=1+c\,\partial_EG_+$, and \textup{(iii)} follows from Lemma~\ref{B:lem:pick}\textup{(iii)}.

\textit{Above the parabola.} Let $s<0$. To construct a map of the upper half-plane into itself, we first locate the negative boundary values of $\Im(E+cG_-)$. On the real axis $\Im G_-=2\,\Im B_-\,(y+\Re B_-)$, and Lemmas~\ref{B:lem:B} and~\ref{B:lem:B2} give the two factors:
\begin{equation}\label{B:sh:density}
 \Im G_-=\begin{cases}
 2y\,\Im B_-,\ \text{ with }\Im B_->0,&\text{on }(-\infty,e_1)\text{ and on the band},\\
 2\,(y+B)\,\Im B_->0&\text{on }(e_1,0),\\
 2\,(y-Y)\sqrt{1-E}&\text{on }(0,e_2\wedge1),\\
 0&\text{on }(e_3,\infty)\text{ and, if }e_2>1,\text{ on }(1,e_2).
 \end{cases}
\end{equation}
So $\Im G_-$ is negative on the real axis exactly at the points of $(0,e_2\wedge1)$ where $Y>y$. If $y\ge y_c$ there are none, and we let $\Theta_-=E+c\,G_-$. If $y<y_c$ these points form the interval $(a_1,a_2)$ of Lemma~\ref{B:lem:interval}, and we let
\[
 \Theta_-(E)=E+c\,\frac{E-a_2}{E-a_1}\,G_-(E),
\]
where the factor $(E-a_2)/(E-a_1)$ is negative on the real axis exactly on $(a_1,a_2)$.

We show that $\Theta_-$ is a Pick function. Its imaginary part is nonnegative on the real axis, apart from the point $a_1$ if $y<y_c$, where $\Theta_-$ has a pole. For $0<E<e_2\wedge1$ with $Y(E)=y$, $y+B_-(E)=i\sqrt{1-E}$. Substitution in \eqref{B:sh:Gdef}, with continuity at $e_2$ if $a_2=e_2<1$, gives the following values, the first two for $y<y_c$.
\begin{equation}\label{B:sh:Gab}
 G_-(a_1)=-s>0,\quad G_-(a_2)=-s\ \text{ if }a_2<1,\quad G_-(1)=\bigl(y-Y(1)\bigr)^2-s>0\ \text{ if }e_2>1.
\end{equation}
So the pole at $a_1$ is $c\,(a_2-a_1)\,G_-(a_1)\,(a_1-E)^{-1}$, with a positive coefficient. Since $\Theta_-(E)=O(\lvert E\rvert^{1/2})$ at infinity, the Phragm\'en--Lindel\"of principle shows that $\Theta_-$ is a Pick function. By the second line of \eqref{B:sh:density}, its measure is not carried by a single point.

The fixed points of $\Theta_-$ are the zeros of $G_-$ and, for $y<y_c$, the point $a_2$. The point $a_2$ is not the Denjoy--Wolff point: by \eqref{B:sh:Gab}, $G_-(a_2)$ is real and positive, so
\[
 \frac1\tau\,\Im\Theta_-(a_2+i\tau)=1+c\,\Re\frac{G_-(a_2+i\tau)}{a_2-a_1+i\tau}\longrightarrow1+\frac{c\,G_-(a_2)}{a_2-a_1}>1\qquad(\tau\downarrow0),
\]
and $I_{\Theta_-}(a_2)>1$ by Lemma~\ref{B:lem:pick}\textup{(iii)}. So the Denjoy--Wolff point of $\Theta_-$ is a zero of $G_-$. We let $E(y,s)$ be this point. Every zero of $G_-$ in the open upper half-plane must equal $E(y,s)$ by Lemma~\ref{B:lem:pick}\textup{(ii)}.

For \textup{(iii)}, let $y>0$. By \eqref{B:sh:density} and the sign of the factor $(E-a_2)/(E-a_1)$, the measure of $\Theta_-$ has a positive density on $(-\infty,e_1)$, on $(e_1,0)$, on the band, and on $(0,e_2\wedge1)$ outside the points where $Y=y$; so $I_{\Theta_-}=\infty$ on these sets, and also at $0$ and at the points $e_i$. The points of $(0,1)$ where $Y=y$ are not zeros of $G_-$, because $G_-=-s$ there, and if $e_2>1$ the point $1$ is not a zero of $G_-$, by \eqref{B:sh:Gab}. So a real Denjoy--Wolff point lies in $(1,e_2)$ or in $(e_3,\infty)$. There $\Theta_-$ is real analytic. At a zero of $G_-$ we have $\Theta_-'-1=c\,\partial_EG_-$ for $y\ge y_c$, and $\Theta_-'-1=c(E-a_2)\partial_EG_-/(E-a_1)$ otherwise. Both coefficients are positive, so $\Theta_-'\le1$ exactly when $\partial_EG_-\le0$, proving \textup{(iii)} by Lemma~\ref{B:lem:pick}\textup{(iii)}.

\textit{Continuity.} The functions $\Theta_+$ and $\Theta_-$ depend continuously on $(y,s)$, uniformly on compact subsets of the upper half-plane; for $\Theta_-$ this holds because $a_1$ and $a_2$ are continuous in $y$ and $a_2-a_1\to0$ as $y\uparrow y_c$. For $(y,s)$ in a bounded set they satisfy $\lvert\Theta_\pm(E)\rvert\le\frac12\lvert E\rvert$ outside a fixed disc. The fixed points lie in this disc, and Lemma~\ref{B:lem:pick}\textup{(iv)} gives continuity on each side of $s=0$. Each map extends to $s=0$ from its own side with the same estimates. For $y<y_c$ the coefficient of $(a_1-E)^{-1}$ is $-cs(a_2-a_1)\to0$ by \eqref{B:sh:Gab}. The limiting measures still have positive density on the band for $\Theta_+$ and on $(e_1,0)$ for $\Theta_-$. Thus the same lemma applies up to $s=0$. We write $E_+(y,0)$ and $E_-(y,0)$ for the limits of $E(y,s)$ as $s\downarrow0$ and as $s\uparrow0$; they are the Denjoy--Wolff points of $\Theta_+$ and $\Theta_-$ with $s=0$.

\textit{The case $\zeta<L(t)$.} For $s>0$ use \eqref{B:sh:left-B} in \eqref{B:sh:Theta} with $\mathcal C$ equal to the integral in \eqref{B:sh:left-cauchy}. By Lemma~\ref{B:lem:left-B}, the same fixed point and continuity arguments apply since $\fm$ has positive density on $(0,e_0)$. For $y>0$ the measure of $\Theta_+$ has positive density throughout $(-\infty,e_0)$, bounded below near $e_0$ by a positive multiple of $\sqrt{e_0-\lambda}$. Thus $I_{\Theta_+}=\infty$ on $(-\infty,e_0]$. On $(e_0,\infty)$, $\Theta_+$ is real analytic with $\Theta_+'=1+c\,\partial_EG_+$, giving \textup{(iii)}.
\end{proof}

\subsubsection{The minimizer near the parabola}\label{B:ss:local}

In this subsubsection we prove Proposition~\ref{B:prop:local}. Fix $L(t)<\zeta<R(t)$ with $\zeta\ne\zeta_*(t)$. We use $E(y,s)$ from Lemma~\ref{B:lem:roots} and $p,\rho,J,\Psi$ from \eqref{B:sh:fields-def}, with $s=\zeta+cy^2-z$. We first justify \eqref{B:sh:dPsi} even at multiple zeros of $G_\pm$ in \eqref{B:sh:Gdef}. We then determine $E(0,s)$ and the two limits $E_\pm(y,0)=\lim_{s\to0^\pm}E(y,s)$, and locate the depths $s>0$ where $\rho(y,s)=0$.

\begin{lemma}\label{B:lem:Psi}
The function $\Psi$ is continuously differentiable on $\{y>0,\ s>0\}$ and on $\{y>0,\ s<0\}$, with $\diff\Psi=p\,\diff s-E\,\diff y$. Consequently, on these two sets,
\begin{equation}\label{B:sh:real-imag}
 \partial_s\Im\Psi=\pi\rho,\quad\partial_y\Im\Psi=-\pi J,\qquad
 J=2\rho\,\partial_s\Re\Psi,\quad\partial_y\Re\Psi+(\partial_s\Re\Psi)^2-s-U=\pi^2\rho^2.
\end{equation}
\end{lemma}

\begin{proof}
Where the root is a simple zero of $G_\pm$, it is a differentiable function of $(y,s)$, and the first assertion is \eqref{B:sh:dPsi}. At a multiple zero the root is only continuous, and we use that $\Psi$ is a critical value. Fix a point $(\hat y,\hat s)$ of one of the two sets, with the root $E_0$. By Lemma~\ref{B:lem:roots}\textup{(iii)} a real root lies on an interval of analyticity of $B_\pm$. Thus $G_\pm$ is analytic near $E_0$ and has a zero there of finite order $n$, since $G_\pm(E)\sim(k^2-1)E$ at infinity. For $(y,s)$ near $(\hat y,\hat s)$ and $E$ near $E_0$ let $p=y+B_\pm(E)$ and
\[
 \tilde\Psi(y,s,E)=\tfrac23p^3-S_\pm(E)-yE-p\,G_\pm(E),
\]
so that $\tilde\Psi=\Psi$ at the root, $\partial_s\tilde\Psi=p$, $\partial_y\tilde\Psi=-E-G_\pm$ and $\partial_E\tilde\Psi=-G_\pm\,B_\pm'$. Let $E_1$ be the root at $(y,s)$, which tends to $E_0$ as $(y,s)\to(\hat y,\hat s)$, by Lemma~\ref{B:lem:roots}\textup{(ii)}, and let $r$ be the distance from $(y,s)$ to $(\hat y,\hat s)$. At $(\hat y,\hat s)$ we have $\lvert G_\pm(E_1)\rvert\le Cr$ since $G_\pm(E_1)=0$ at $(y,s)$ and $G_\pm$ is locally Lipschitz in these variables, while the order of the zero gives $\lvert G_\pm(E_1)\rvert\ge c_0\lvert E_1-E_0\rvert^n$ for some $c_0>0$. Thus $\lvert E_1-E_0\rvert\le Cr^{1/n}$. So $\tilde\Psi(\hat y,\hat s,E_1)-\tilde\Psi(\hat y,\hat s,E_0)$, the integral of $\partial_E\tilde\Psi$ from $E_0$ to $E_1$, is $O(\lvert E_1-E_0\rvert^{n+1})=o(r)$, and
\[
 \Psi(y,s)-\Psi(\hat y,\hat s)=\tilde\Psi(y,s,E_1)-\tilde\Psi(\hat y,\hat s,E_1)+o(r)=p(\hat y,\hat s)\,(s-\hat s)-E_0\,(y-\hat y)+o(r).
\]
Since $E$ and $p$ are continuous, this proves the first assertion. The identities \eqref{B:sh:real-imag} are the real and the imaginary part of $\diff\Psi=p\,\diff s-E\,\diff y$ and of $E=p^2-s-U$.
\end{proof}

\begin{lemma}\label{B:lem:midline}
On the line $y=0$, for $s\ne0$, the root $E(0,s)$ is real. The table gives its location and the values of $p=B_\pm(E)$ on each open interval.
\[
\renewcommand{\arraystretch}{1.25}
\begin{array}{l|ccccc}
 s&s>-e_1&0<s<-e_1&1-e_2<s<0&1-e_3<s<\min(0,1-e_2)&s<1-e_3\\\hline
 E(0,s)\in&(-\infty,e_1)&(e_1,a_1)&(1,e_2)&(e_2,e_3)&(e_3,\infty)\\
 p&p\in i\,(0,\infty)&p>0&p<0&p\in i\,(0,\infty)&p>0
\end{array}
\]
Here $a_1$ is the left endpoint of $\{E\in(0,e_2\wedge1):Y(E)>0\}$ in Lemma~\ref{B:lem:interval}, and the third column occurs only for $e_2>1$. At the nonzero depths separating columns, $p=0$ by continuity. Thus $J(0,s)=0$, and $\rho(0,s)>0$ exactly for $s>-e_1$ or $1-e_3<s<\min(0,1-e_2)$. We have $\Re\Psi(0,s)\le0$ with equality wherever $\rho(0,s)>0$.
\end{lemma}

\begin{proof}
For $y=0$ the measure of $\Theta_+$ is $c\,\fm$, which vanishes on $(-\infty,e_2)$, and the measure of $\Theta_-$ vanishes on the band, on $(1,e_2)$ and on $(e_3,\infty)$, by \eqref{B:sh:density}, where the factor $(E-a_2)/(E-a_1)$ is positive. On the indicated intervals, at a zero of $G_\pm$, we have $\Theta_+'-1=c\,\partial_E G_+$ for the plus sign and $\Theta_-'-1=c\frac{E-a_2}{E-a_1}\partial_E G_-$ for the minus sign. Thus $\partial_EG_\pm\le0$ selects the root by Lemma~\ref{B:lem:pick}\textup{(iii)}. In each column of the table the function $G_\pm$ is positive at the left end of the interval and negative at its right end, so that its largest zero in the interval is the root: $G_+\to+\infty$ at $-\infty$, $G_-\to-\infty$ at $+\infty$, and
\[
\begin{gathered}
 G_+(e_1)=-e_1-s,\quad G_+(a_1)=-s,\quad G_-(e_2)=\min(0,1-e_2)-s,\\ G_-(e_3)=1-e_3-s,\quad G_-(1)>0\ \text{ if }e_2>1.
\end{gathered}
\]
The signs of $p=B_\pm(E)$ follow from Lemmas~\ref{B:lem:B} and~\ref{B:lem:B2}\textup{(i)} and the sign of $W$ in \eqref{B:sh:Bminus}.

In the first and the fourth column $\Re\Psi(0,s)=0$, because $p^3$ is imaginary, and so is $S_\pm(E)$: for $S_-$ on the band this is the second condition in \eqref{B:sh:spectral}, as we saw at the end of Section~\ref{B:ss:equations}. Integrating $\partial_s\Re\Psi=\Re p$ at $y>0$ and passing to $y=0$ by continuity gives the same identity along each side of $s=0$. In columns two, three (when present) and five, integrate $\partial_s\Re\Psi=\Re p$ from $-e_1$, $1-e_2$ and $1-e_3$, respectively. At each of these nonzero depths $\Re\Psi(0,s)=0$ by continuity from the adjacent occupied interval. The signs of $p$ in the table give $\Re\Psi(0,s)\le0$.
\end{proof}

Recall $Y(E)=\sqrt E-B(E)$ and $B_-(E)=\sqrt{E-1}-Y(E)$. At $s=0$, \eqref{B:sh:Gdef} factors as
\begin{equation}\label{B:sh:factor}
 G_+=(y-Y)\bigl(y+B+\sqrt E\bigr),\qquad G_-=(y-Y)\bigl(y-Y+2\sqrt{E-1}\bigr),
\end{equation}
where $+$ corresponds to $s\downarrow0$ from below the parabola and $-$ to $s\uparrow0$ from above it. As in Lemma~\ref{B:lem:interval}, let $y_c=\max_{[0,e_2\wedge1]}Y$ and for $0\le y<y_c$ write $(a_1,a_2)=\{E\in(0,e_2\wedge1):Y(E)>y\}$.

\begin{lemma}\label{B:lem:parabola}
\begin{enumerate}[label=\textup{(\roman*)}]
\item For $y\ge y_c$,
\begin{equation}\label{B:sh:common}
 E_+(y,0)=E_-(y,0)=E\quad\text{with}\quad y=Y(E),
\end{equation}
so that $\lim_{s\downarrow0}p(y,s)=\sqrt E$, $\lim_{s\uparrow0}p(y,s)=\sqrt{E-1}$, and $\Psi$ is continuous across the parabola.
\item For $0<y<y_c$,
\begin{equation}\label{B:sh:split}
 E_+(y,0)=a_1<E_-(y,0),
\end{equation}
where $E_-(y,0)=a_2$ if $a_2<1$, and, if $a_2=1$, $E_-(y,0)$ is the zero in $[1,e_2)$ of $y-Y+2\sqrt{E-1}$. There $\Im\Psi$ is continuous across the parabola, and the limits of $\Re\Psi$ from above and from below the parabola satisfy
\begin{equation}\label{B:sh:jump}
 \Re\Psi(y,0-)-\Re\Psi(y,0+)=\int_y^{y_c}\bigl(E_-(y',0)-E_+(y',0)\bigr)\diff y'>0.
\end{equation}
\end{enumerate}
\end{lemma}

\begin{proof}
\textup{(i)} Let $y>y_c$. Continuity in $y$ will give the case $y=y_c$. By the continuity argument in Section~\ref{B:ss:roots}, $E_\pm(y,0)$ are the Denjoy--Wolff points of $\Theta_\pm=E+cG_\pm$ at $s=0$. The criterion of Lemma~\ref{B:lem:roots}\textup{(iii)} still applies at $s=0$, since $Y<y$ on $[0,e_2\wedge1]$ and the measures of $\Theta_\pm$ are independent of $s$. We show that both roots are solutions of $y=Y(E)$, and then that they are the same solution. Both are solutions because the second factors in \eqref{B:sh:factor} do not vanish at a root: $y+B+\sqrt E$ has positive real part, and $y-Y+2\sqrt{E-1}=y+B_-+\sqrt{E-1}$ has positive imaginary part in the upper half-plane and is positive on $(e_3,\infty)$ and on $(1,e_2)$, where it increases from $y-Y(1)>0$, since $B_-'\ge0$ there by Lemma~\ref{B:lem:pick}\textup{(iii)}. A solution of $y=Y(E)$ in the upper half-plane is both roots, by Lemma~\ref{B:lem:pick}\textup{(ii)}. A real root in the gap or in $(e_3,\infty)$ has $E>1$, since $\Im Y(E)=\sqrt{-E}>0$ on $(e_1,0)$ and $Y<y$ on $[0,e_2\wedge1]$. At such a root $\partial_EG_+=-2\sqrt E\,Y'$ and $\partial_EG_-=-2\sqrt{E-1}\,Y'$. Both criteria of Lemma~\ref{B:lem:roots}\textup{(iii)} thus reduce to $Y'(E)\ge0$. This proves \eqref{B:sh:common}, and $\Psi$ is continuous across the parabola by \eqref{B:sh:pm}.

\textup{(ii)} The point $a_1$ is a zero of $G_+$ in the gap with $\partial_EG_+(a_1)=-2\sqrt{a_1}\,Y'(a_1)\le0$, so $E_+(y,0)=a_1$, by Lemma~\ref{B:lem:pick}\textup{(iii)}. On the other side, $\Theta_-$ with $s=0$ is $E+c\,\frac{E-a_2}{E-a_1}G_-$. If $a_2<1$, then $G_-(a_2)=0$, by \eqref{B:sh:Gab} with $s=0$, and Lemma~\ref{B:lem:pick}\textup{(iii)} gives $I_{\Theta_-}(a_2)=1+c\,G_-(a_2)/(a_2-a_1)=1$; hence $E_-(y,0)=a_2$. If $a_2=1$, the function $y-Y+2\sqrt{E-1}$ increases on $(1,e_2)$ from $y-Y(1)\le0$ to $y+\sqrt{e_2-1}>0$, and at a zero $E>1$ the factor $y-Y=-2\sqrt{E-1}<0$ in \eqref{B:sh:factor} gives $\partial_EG_-\le0$. Hence this zero is $E_-(y,0)$ by Lemma~\ref{B:lem:pick}\textup{(iii)}, and by continuity in $y$ if the zero is $1$. This proves \eqref{B:sh:split}.

The two roots in \eqref{B:sh:split} are real, and $\Im\Psi=0$ on both sides of the parabola: below it $p=\sqrt{a_1}$ and $S_+(a_1)$ are real, and above it $p$ and $S_-$ are real at the root if $a_2=1$, while $\Im S_-(a_2)=\frac23\Im p^3$ if $a_2<1$, by \eqref{B:sh:pm}. Integrating $\partial_y\Re\Psi=-\Re E$ from $y$ to $y_c$ at fixed $s\ne0$, letting $s\to0^-$ and $s\to0^+$ and subtracting gives \eqref{B:sh:jump}, since the two limits agree at $y_c$ by \textup{(i)}.
\end{proof}

For $0<y<y_c$ we now locate the interval $0<s\le s^*(y)$ below the parabola where $\rho=0$.

\begin{lemma}\label{B:lem:fold}
Let $0<y<y_c$. There is $s^*(y)>0$ such that, for $s>0$, $\rho(y,s)>0$ if and only if $s>s^*(y)$. Moreover,
\begin{equation}\label{B:sh:fold}
 \Re\Psi(y,s)>0\quad\text{for }s>s^*(y).
\end{equation}
\end{lemma}

\begin{proof}
Let $\bar G_+(E)=(y+B(E))^2-E$ on $(e_1,e_2)\cup(e_3,\infty)$, so that $G_+=\bar G_+-s$. On the gap $\bar G_+'$ is strictly convex and tends to $+\infty$ at $e_1$ by the proof of Lemma~\ref{B:lem:interval}. Also $\bar G_+(e_1)=y^2-e_1>0=\bar G_+(a_1)$ and $\bar G_+<0$ on $(a_1,a_2)$. So $\bar G_+$ has exactly one critical point $E^*$ in $(e_1,a_1)$, a nondegenerate maximum, and $\bar G_+$ decreases on $(E^*,a_1)$. Let $s^*=\bar G_+(E^*)$. For $0<s\le s^*$ the zero of $\bar G_+-s$ in $[E^*,a_1)$ is the root, by Lemma~\ref{B:lem:roots}\textup{(iii)}, and $\rho=0$. For $s>s^*$ the root is not real. In the gap $\bar G_+'\le0$ only where $\bar G_+\le s^*$, so the gap contains no zero of $G_+$ with $\bar G_+'\le0$. If $\bar G_+(E)=s$ for some $E>e_3$, then $\bar G_+(u)\sim(k^2-1)u$ as $u\to\infty$ gives a largest zero of $\bar G_+$ beyond $E$, with derivative $\le0$. Lemma~\ref{B:lem:pick}\textup{(iii)} would identify it with $E_+(y,0)$, in contradiction with \eqref{B:sh:split}. Hence $\Im E(y,s)>0$ by Lemma~\ref{B:lem:roots}\textup{(iii)}, and $\rho>0$ by Lemma~\ref{B:lem:B2}\textup{(i)}.

Since $\partial_s\Re\Psi=\Re p\ge0$ for $s>0$, it remains to show that $\Re\Psi(y,s^*(y))>0$. Let $p^*=y+B(E^*)>0$. The nondegenerate maximum $E^*(y)$ depends smoothly on $y$. In differentiating $s^*=\bar G_+(E^*)$ the term $\bar G_+'(E^*)\partial_y E^*$ vanishes, so $\partial_y s^*=2p^*$. By Lemma~\ref{B:lem:Psi} and $(p^*)^2=E^*+s^*$,
\[
 \frac{\diff}{\diff y}\Re\Psi\bigl(y,s^*(y)\bigr)=-E^*+2(p^*)^2=(p^*)^2+s^*>0.
\]
As $y\to0$ we have $E^*\to e_1$, and therefore $s^*\to-e_1$. Indeed, $B^2-E$ is convex on the gap by \eqref{B:sh:cauchy}, positive at $e_1$ and zero at $a_1(0)$. At each fixed $E>e_1$ sufficiently close to $e_1$, $\bar G_+'(E)=(B^2-E)'(E)+2yB'(E)\to(B^2-E)'(E)<0$ as $y\downarrow0$. Thus $e_1<E^*(y)<E$ for all sufficiently small $y$. Since $\Re\Psi(0,-e_1)=0$, by Lemma~\ref{B:lem:midline}, it follows that $\Re\Psi(y,s^*(y))>0$.
\end{proof}

\begin{proof}[Proof of Proposition~\ref{B:prop:local}]
\textup{(i)} The root is continuous and bounded on bounded sets, with limits at $s=0$, by Lemma~\ref{B:lem:roots}\textup{(ii)}, and $B_\pm$ extend continuously to the endpoints $e_i$ by Lemma~\ref{B:lem:B2}\textup{(iii)}. Thus \eqref{B:sh:fields-def} gives the same continuity and bounds for $\rho,J$, and Lemma~\ref{B:lem:midline} gives $J(0,s)=0$.

\textup{(ii)} Since $p^2=E+s+U$ is bounded on bounded sets, Lemma~\ref{B:lem:Psi} shows that $\Psi$ is Lipschitz on the bounded subsets of $\{y>0,\ s>0\}$ and of $\{y>0,\ s<0\}$. By Lemma~\ref{B:lem:parabola}, $\Im\Psi$ is continuous across the parabola, so it is Lipschitz on the bounded subsets of $\{y\ge0\}$, with the derivatives \eqref{B:sh:real-imag}.

\textup{(iii)} For $0\le y\le y_c$ let $\psi_0(y)=\Re\Psi(y,0-)$, the limit from above the parabola. Let $\psi=\max\{\Re\Psi,\psi_0(y)\}$ on $\{0<y<y_c,\ s>0\}$ and $\psi=\Re\Psi$ at the other points with $s\ne0$, and $\psi(y,0)=\Re\Psi(y,0-)$. We first show that $\psi=\Re\Psi$ where $\rho>0$. Integrating $\partial_y\Re\Psi=-\Re E$ at fixed $s<0$ and taking $s\uparrow0$ gives $\psi_0'=-E_-(y,0)<0$ for $0<y<y_c$ by \eqref{B:sh:split}, and $\psi_0(0+)=\Re\Psi(0,0-)\le0$, by Lemma~\ref{B:lem:midline}; so $\psi_0<0$, while $\Re\Psi>0$ where $\rho>0$ below this arc of the parabola, by Lemma~\ref{B:lem:fold}. The two functions in the maximum are Lipschitz on bounded sets, so their gradients agree almost everywhere on their equality set. This gives \eqref{B:sh:EL-s} almost everywhere, since where $\psi=\Re\Psi$ it is \eqref{B:sh:real-imag}, and where $\psi=\psi_0(y)>\Re\Psi$ we have $\rho=J=0$ and $\partial_y\psi+(\partial_s\psi)^2-s-U=-E_-(y,0)-s<0$. The function $\psi$ is Lipschitz on bounded sets, because it is continuous across the parabola, by \eqref{B:sh:jump} and Lemma~\ref{B:lem:parabola}\textup{(i)}, and across the line $y=y_c$, where $\Re\Psi(y_c,s)\ge\psi_0(y_c)$ for $s>0$, because $\partial_s\Re\Psi=\Re p\ge0$. Finally, its limits at $y=0$ are $\max\{\Re\Psi(0,s),\psi_0(0+)\}$ for $s>0$ and $\Re\Psi(0,s)$ for $s<0$, so both are nonpositive and vanish where $\rho(0,s)>0$, by Lemma~\ref{B:lem:midline}. For $s=0$ the limit is $\psi_0(0+)\le0$.

\textup{(iv)} For $y=0$ this is contained in Lemma~\ref{B:lem:midline}. Let $y>0$ and $s<\min(0,y^2+1-e_3)$. Since $B_-(e_3)=0$, we have $G_-(e_3)=y^2-e_3+1-s>0$, and $G_-\to-\infty$ at $+\infty$. The largest zero of $G_-$ in $(e_3,\infty)$ has $\partial_EG_-\le0$. By Lemma~\ref{B:lem:roots}\textup{(iii)} it is $E(y,s)$ and $B_-$ is real there, giving $\rho=0$ by \eqref{B:sh:fields-def}.
\end{proof}

\subsubsection{The minimizer at infinity}\label{B:ss:far}

In this subsubsection we prove Proposition~\ref{B:lem:far}. The proof uses the following properties, which hold in both cases of Theorem~\ref{B:thm:minimizer}\textup{(ii)}. By Lemmas~\ref{B:lem:B2} and~\ref{B:lem:left-B}, $B$ maps the upper half-plane into the open first quadrant, and $B(E)^2=k^2(E+\zeta)+\mathcal C(E)$, where $\mathcal C(E)=\int\fm(\diff\lambda)/(\lambda-E)$ for a positive measure $\fm\ne0$ with compact support, of total mass $\mass$. By the proof of Lemma~\ref{B:lem:roots}, $E=E(y,s)$ is the Denjoy--Wolff point of the function $\Theta_+$ of \eqref{B:sh:Theta}. For $y\ge0$ and $s>0$ we write
\[
 w=B(E)=\alpha+i\pi\rho,\qquad z=\zeta+cy^2-s,
\]
with $\alpha$ real, so that $p=y+w$. Substituting $E=(y+w)^2-s$ in $w^2=k^2(E+\zeta)+\mathcal C(E)$, and using $ck^2=1/t$ and $c(1-k^2)=1$, we obtain
\begin{equation}\label{B:sh:zC}
 z=t\Bigl(w-\frac yt\Bigr)^2-k^{-2}\mathcal C(E).
\end{equation}
For $\mathcal C=0$ and $z<0$, the solution of \eqref{B:sh:zC} with $\Im w>0$ is $w=y/t+i\pi\rho_*(z)$, by \eqref{rhostar}. We show that $\mathcal C(E)$ is bounded at the root, so that $w$ is large where $y$ or $-z$ is large, and we solve \eqref{B:sh:zC} there as a perturbation of the equilibrium.

\textit{A bound for the root.} Let $I_{\mathcal C}(E)=\int\lvert\lambda-E\rvert^{-2}\fm(\diff\lambda)$ and $C_0=k^{-2}\sqrt{\mass(1-k^2)}$. We first show that, for $y>0$,
\begin{equation}\label{B:sh:escape}
 I_{\mathcal C}(E)\le\frac\alpha{y+\alpha}-k^2,\qquad\text{so that}\qquad\alpha\ge\frac yt\quad\text{and}\quad\lvert\mathcal C(E)\rvert\le k^2C_0.
\end{equation}
The two consequences follow from $I_{\mathcal C}\ge0$, and from $\lvert\mathcal C\rvert^2\le\mass I_{\mathcal C}$ and $I_{\mathcal C}\le1-k^2$. If $\Im E>0$, the imaginary parts of $(y+w)^2=E+s$ and of $w^2=k^2(E+\zeta)+\mathcal C(E)$ are $\Im E=2\pi(y+\alpha)\rho$ and $2\pi\alpha\rho=(k^2+I_{\mathcal C}(E))\,\Im E$, which gives equality in the first inequality of \eqref{B:sh:escape}. If $y>0$ and $E$ is real, Lemma~\ref{B:lem:pick}\textup{(i)} and \eqref{B:sh:Theta} give $I_{\Theta_+}(E)=c\,\{2y\,I_B(E)+I_{\mathcal C}(E)\}\le1$. Thus $I_B(E)<\infty$ since $y>0$, so $B(E)=\alpha$ is real, and the imaginary part of $B^2=k^2(E+\zeta)+\mathcal C$ at $E+i\tau$, divided by $\tau$, gives $2\alpha\,I_B(E)=k^2+I_{\mathcal C}(E)$ in the limit $\tau\downarrow0$, by Lemma~\ref{B:lem:pick}\textup{(iii)}. Hence $\alpha>0$, and substituting $2I_B=(k^2+I_{\mathcal C})/\alpha$ in $I_{\Theta_+}\le1$ gives $(y+\alpha)(k^2+I_{\mathcal C})\le\alpha$, which is the first inequality of \eqref{B:sh:escape}. By \eqref{B:sh:escape}, the real part of \eqref{B:sh:zC} gives $z+\pi^2t\rho^2=t(\alpha-y/t)^2-k^{-2}\Re\mathcal C(E)\ge-C_0$ for $y>0$, and by continuity also at $y=0$ for $s>0$. Consequently $z\ge-C_0$ wherever $\rho=0$, and
\begin{equation}\label{B:sh:w-large}
 \lvert w\rvert^2\ge\max\bigl\{(y/t)^2,\ (-z-C_0)/t\bigr\}.
\end{equation}

\textit{The expansion at infinity.} Since $\fm$ has compact support, $\mathcal C(E)=-\mass/E+O(E^{-2})$ as $\lvert E\rvert\to\infty$. The function $k^2(E+\zeta)+\mathcal C(E)$ therefore has a simple pole at infinity and a local inverse there. By \eqref{B:sh:escape}, $\lvert E\rvert\ge k^{-2}\lvert w\rvert^2-\lvert\zeta\rvert-C_0$ at a root. So there is $r_0$ such that every root with $\lvert w\rvert\ge r_0$ is
\begin{equation}\label{B:sh:inverse}
 E=k^{-2}w^2-\zeta+\tilde{\mathcal C}(w),\qquad \tilde{\mathcal C}(w)=\mass\,w^{-2}+O(w^{-4}),
\end{equation}
where $\tilde{\mathcal C}(w)=-k^{-2}\mathcal C(E)$ is even and analytic near infinity with real Laurent coefficients. Its leading term follows by substituting $E=k^{-2}w^2+O(1)$ into $-k^{-2}\mathcal C(E)$. By \eqref{B:sh:w-large} this applies when $y\ge tr_0$ or $z\le-C_0-tr_0^2$, and \eqref{B:sh:zC} becomes
\begin{equation}\label{B:sh:zb}
 z=t\Bigl(w-\frac yt\Bigr)^2+\tilde{\mathcal C}(w),\quad\text{that is,}\quad\alpha-\frac yt=-\frac{\Im \tilde{\mathcal C}(w)}{2\pi t\rho},\quad z=t\Bigl(\alpha-\frac yt\Bigr)^2-\pi^2t\rho^2+\Re \tilde{\mathcal C}(w),
\end{equation}
where the middle equation is for $\rho>0$. Each term of the even Laurent series in \eqref{B:sh:inverse} satisfies $\lvert\Im w^{-2n}\rvert\le n\lvert w\rvert^{-2n+2}\lvert\Im w^{-2}\rvert$, and $\Im w^{-2}=-2\pi\alpha\rho\lvert w\rvert^{-4}$. Thus $\lvert\Im\tilde{\mathcal C}(w)\rvert\le C\alpha\rho\lvert w\rvert^{-4}$ and $\lvert\Re\tilde{\mathcal C}(w)\rvert\le C\lvert w\rvert^{-2}$. Together with \eqref{B:sh:escape} these estimates give, for $\rho>0$ and $\lvert w\rvert\ge r_0$,
\begin{equation}\label{B:sh:far-bounds}
 0\le\alpha-\frac yt\le C\alpha\lvert w\rvert^{-4},\qquad\lvert z+\pi^2t\rho^2\rvert\le C\lvert w\rvert^{-2},\qquad j=-2\Bigl(\alpha-\frac yt\Bigr)\rho=\frac{\Im \tilde{\mathcal C}(w)}{\pi t},
\end{equation}
where $j=2cy\rho-J$ by \eqref{B:sh:ys} and $J=\pi^{-1}\Im E=2(y+\alpha)\rho$. For $h$ we write $S_+$ as a function of $w$. Let $A$ be the primitive of $\tilde{\mathcal C}$ that vanishes at infinity. Then $S_+(E)=wE-\frac13k^{-2}w^3+\zeta w-A(w)$ up to an imaginary constant. Indeed, both derivatives in $w$ equal $w\,\diff E/\diff w$ by \eqref{B:sh:inverse}. To fix the real part take $w=i\pi\rho$ as $\rho\to\infty$. Then $E$ is real and tends to $-\infty$. The left side is imaginary by the normalization of $S_+$ in Section~\ref{B:ss:interior}, and the right side is imaginary since $A$ has an odd Laurent series with real coefficients. Substituting this expression for $S_+$ and $E=(y+w)^2-s$ in \eqref{B:sh:fields-def}, subtracting the $\psi_*$ of \eqref{B:sh:ys} and using $s=\zeta+cy^2-z$ gives $h=\Re\{\tfrac t3(w-y/t)^3-z(w-y/t)+A(w)\}$. Thus by \eqref{B:sh:zb}, for $\rho>0$ and $\lvert w\rvert\ge r_0$,
\begin{equation}\label{B:sh:far-H}
 h=\Re\Bigl\{-\frac{2t}3\Bigl(w-\frac yt\Bigr)^3-\tilde{\mathcal C}(w)\Bigl(w-\frac yt\Bigr)+A(w)\Bigr\},\qquad\text{so that}\qquad\lvert h\rvert\le C\alpha\lvert w\rvert^{-2},
\end{equation}
since $\lvert\Re[(w-y/t)^3]\rvert\le C\lvert w\rvert^2(\alpha-y/t)$, $\lvert\Re A(w)\rvert\le C\alpha\lvert w\rvert^{-2}$ by its odd Laurent series, and \eqref{B:sh:far-bounds} bounds $\alpha-y/t$ and $\Im\tilde{\mathcal C}$. Finally, for every number $\rho>0$ and every real $z$,
\begin{equation}\label{B:sh:pressure-bound}
 \lvert\rho-\rho_*(z)\rvert\le\frac{\lvert z+\pi^2t\rho^2\rvert}{\pi^2t\rho},\qquad g_t(z,\rho)\le\frac{(z+\pi^2t\rho^2)^2}{\pi^2t^2\rho},
\end{equation}
by $\pi^2t\rho_*^2=(-z)_+$ and the first form of the pressure in (\ref{pressure}).

\textit{Proof of \textup{(ii)}.} Let $0<y\le y_0$ and $z\le-z_1$, with $z_1$ large. By $z+\pi^2t\rho^2\ge-C_0$, proved just before \eqref{B:sh:w-large}, $\pi^2t\rho^2\ge\lvert z\rvert-C_0$. Taking $z_1$ large enough to have $C\lvert w\rvert^{-4}\le1/2$ in \eqref{B:sh:far-bounds} gives $\alpha\le2y_0/t$. Thus $\lvert w\rvert,\rho\ge c_0\lvert z\rvert^{1/2}$ for some $c_0>0$. By \eqref{B:sh:far-bounds} and \eqref{B:sh:pressure-bound}, $\lvert j\rvert\le C\rho\lvert w\rvert^{-4}$ and $\lvert\rho-\rho_*\rvert\le C\lvert w\rvert^{-2}/\rho$, both $O(\lvert z\rvert^{-3/2})$. Equation \eqref{B:sh:far-H} gives $\lvert h\rvert=O(\lvert z\rvert^{-1})$. These bounds are uniform for $0<y\le y_0$ and extend to $y=0$ by continuity.

\textit{Proof of \textup{(i)}.} Let $y\ge y_1$, with $y_1$ large. We describe the roots with $\rho>0$ by the parameter $\rho$. For $w=\alpha+i\pi\rho$, the middle equation of \eqref{B:sh:zb} is $\alpha=y/t+Q(\alpha,\rho)$, where
\[
 Q(\alpha,\rho)=-\frac{\Im\tilde{\mathcal C}(w)}{2\pi t\rho}
 =\frac{\alpha}{\lvert w\rvert^4}\Bigl(\frac{\mass}t+O(\lvert w\rvert^{-2})\Bigr).
\]
The even Laurent series in \eqref{B:sh:inverse} gives a smooth even extension of $Q$ to $\rho=0$. Termwise differentiation gives $\partial_\alpha Q=O(\lvert w\rvert^{-4})$ and $\partial_\rho Q=O(\alpha\rho\lvert w\rvert^{-6})$, uniformly for $\alpha\ge y/t$ and $\rho\ge0$. Since $\mass>0$, $\alpha\mapsto y/t+Q(\alpha,\rho)$ contracts $[y/t,2y/t]$ into itself for large $y$. By \eqref{B:sh:far-bounds}, every root with $\rho>0$ has $\Re w$ in this interval, hence equal to the unique fixed point $\alpha(y,\rho)$. Let $z(y,\rho)$ be given by the third equation in \eqref{B:sh:zb}. Both $\alpha$ and $z$ are even in $\rho$. Implicit differentiation gives $\partial_\rho\alpha=(\partial_\rho Q)/(1-\partial_\alpha Q)$. Using $\partial_\rho\Re\tilde{\mathcal C}(\alpha+i\pi\rho)=O(\rho\lvert w\rvert^{-4})$ at fixed $\alpha$ and $\tilde{\mathcal C}'(w)=O(\lvert w\rvert^{-3})$, we obtain $\partial_\rho z=-2\pi^2t\rho\,(1+O(\lvert w\rvert^{-4}))$. Thus $z(y,\cdot)$ decreases to $-\infty$ from $z_e(y)=z(y,0)=\mass\,t^2y^{-2}+O(y^{-4})$, since $\alpha(y,0)=y/t+O(y^{-3})$. Conversely, for $\rho>0$ we have $z(y,\rho)<z_e(y)<\zeta+cy^2$ for large $y$. Set $s=\zeta+cy^2-z(y,\rho)>0$. With $w=\alpha(y,\rho)+i\pi\rho$, \eqref{B:sh:inverse} and \eqref{B:sh:zb} give $E=(y+w)^2-s$, so $\Im E=2\pi(y+\alpha)\rho>0$. As $B(E)^2=w^2$ and both $B(E)$ and $w$ lie in the first quadrant, $B(E)=w$. Hence $G_+(E)=0$, so $E=E(y,s)$ by Lemma~\ref{B:lem:pick}\textup{(ii)}. Therefore $\rho>0$ exactly for $z<z_e(y)$. For $z_e(y)\le z<\zeta+cy^2$ all four integrands in Proposition~\ref{B:lem:far}\textup{(i)} vanish since $\rho=j=\rho_*=0$. On changing variables to $\rho>0$, $\lvert\diff z\rvert\le C\rho\,\diff\rho$ and $\lvert w\rvert^2\ge(y/t)^2+\pi^2\rho^2$. By \eqref{B:sh:far-bounds}, \eqref{B:sh:far-H} and \eqref{B:sh:pressure-bound} we have $\lvert j\rvert\le Cy\rho\lvert w\rvert^{-4}$, $\lvert h\rvert\le Cy\lvert w\rvert^{-2}$ and $\lvert z+\pi^2t\rho^2\rvert\le C\lvert w\rvert^{-2}$. Thus the first three integrals are bounded respectively by
\[
 C\int_0^\infty\frac{\diff\rho}{(y^2+\rho^2)^2},\qquad
 C\int_0^\infty\frac{\diff\rho}{y^2+\rho^2},\qquad
 Cy\int_0^\infty\frac{\diff\rho}{(y^2+\rho^2)^2},
\]
of orders $y^{-3}$, $y^{-1}$ and $y^{-2}$ by scaling $\rho=yu$. For the last integral, $j=-2Q\rho$ and the expansion of $\partial_\rho z$ above give $j\lvert\partial_\rho z\rvert=-4\pi^2\mass\alpha\rho^2\lvert w\rvert^{-4}(1+O(\lvert w\rvert^{-2}))$. Replacing $\alpha$ by $y/t$ in the resulting integral incurs a relative error $O(y^{-4})$ uniformly in $\rho$, and the substitution $u=\pi t\rho/y$ with $\int_0^\infty u^2(1+u^2)^{-2}\diff u=\pi/4$ then gives
\[
 \int j\,\diff z=-4\pi^2\mass\int_0^\infty\frac{\alpha\,\rho^2\diff\rho}{(\alpha^2+\pi^2\rho^2)^2}+O(y^{-2})=-\mass+O(y^{-2}).
\]

\subsection{The minimizer outside the edges}\label{B:ss:exterior}

In this subsection we prove Theorem~\ref{B:thm:minimizer} for $\zeta\ge R(t)$ and for $\zeta<L(t)$. For $\zeta\ge R(t)$ the proof uses no multiplier: in the mass rank of Lemma~\ref{prop:quantile} the action is at least an integral of the actions of single paths, and no single path gains by rising above the parabola.

\begin{proof}[Proof of Theorem~\ref{B:thm:minimizer}\textup{(i)}]
Write $R=R(t)$, so that $3R(1+R)=t$ by \eqref{edges}. For $(\rho_*,0)$ both terms in \eqref{B:sh:min} vanish by \eqref{action} and $\rho_*(z)=0$ for $z>\zeta+cy^2\ge R>0$. So, by the uniqueness in Theorem~\ref{thm:laplace}, it suffices to show that, for every pair $(\rho,j)$ of finite action,
\begin{equation}\label{B:sh:path-bound}
 \Bulk(\rho,j)-\int_{\{z>\zeta+cy^2\}}\rho\,\diff y\,\diff z\ge0.
\end{equation}
Let $q$ be the function on $\R\times(0,\infty)$ that Lemma~\ref{prop:quantile} gives on every strip. By (\ref{quantile-velocity}), the bound $g_t(z,\rho)\ge z_+\rho/t$, which holds by (\ref{pressure}), and the change of variables $z=q(y,m)$, the left side of \eqref{B:sh:path-bound} is at least the integral over $m$ of
\begin{equation}\label{B:sh:path}
 \int_\R\Bigl\{\frac{\dot Z^2}4+\frac{Z_+}t-\mathbf 1_{\{Z(y)>\zeta+cy^2\}}\Bigr\}\diff y,\qquad Z=q(\cdot,m),
\end{equation}
and for almost every $m$ the path $Z$ is locally absolutely continuous, with $\int_\R(\dot Z^2+Z_+)\diff y<\infty$, because $\iint\lvert\partial_yq\rvert^2\diff m\,\diff y=\iint j^2/\rho$ and $\iint q_+\diff m\,\diff y=\iint z_+\rho\le t\,\Bulk(\rho,j)$. We show that \eqref{B:sh:path} is nonnegative for every such path. Since the indicator decreases as $\zeta$ increases, we may take $\zeta=R$.

Since $\lvert Z(y)-Z(0)\rvert\le\lvert y\rvert^{1/2}\|\dot Z\|_{L^2}$, the open set $\{y:Z(y)>R+cy^2\}$ is bounded. If it is empty, the integrand of \eqref{B:sh:path} is nonnegative. Otherwise let $y_-<y_+$ be its infimum and its supremum, so that $Z(y_\pm)=R+cy_\pm^2$, and the indicator vanishes outside $[y_-,y_+]$. We bound the parts of \eqref{B:sh:path} outside and inside this interval. Almost everywhere,
\[
 \frac{\dot Z^2}4+\frac{Z_+}t\ge\lvert\dot Z\rvert\sqrt{\frac{Z_+}t}=\Bigl\lvert\frac{\diff}{\diff y}\frac{2Z_+^{3/2}}{3\sqrt t}\Bigr\rvert,
\]
and $Z_+\in L^1(\R)$ gives sequences tending to $-\infty$ and $+\infty$ along which $Z_+\to0$. Integrating this inequality from the left sequence to $y_-$ and from $y_+$ to the right sequence, we find that the part of \eqref{B:sh:path} outside $[y_-,y_+]$ is at least $\frac2{3\sqrt t}\{(R+cy_-^2)^{3/2}+(R+cy_+^2)^{3/2}\}$. On $[y_-,y_+]$ we bound the indicator by $1$ and $Z_+$ from below by $Z$. Among the paths with given values at $y_-$ and $y_+$, the integral of $\dot Z^2/4+Z/t$ over $[y_-,y_+]$ is smallest for the parabola with $\ddot Z=2/t$, so
\[
 \int_{y_-}^{y_+}\Bigl\{\frac{\dot Z^2}4+\frac Zt-1\Bigr\}\diff y\ge\frac{(Z(y_+)-Z(y_-))^2}{4(y_+-y_-)}+(y_+-y_-)\Bigl(\frac{Z(y_-)+Z(y_+)}{2t}-1\Bigr)-\frac{(y_+-y_-)^3}{12t^2}.
\]
With $Z(y_\pm)=R+cy_\pm^2$, each term of the two lower bounds is a convex function of $y_-+y_+$ at fixed $y_+-y_-$, and their sum does not change under $(y_-,y_+)\mapsto(-y_+,-y_-)$. So the sum is at least its value at $(y_-,y_+)=(-\bar y,\bar y)$, where $\bar y=\frac12(y_+-y_-)$, which is
\[
 \frac2{3t^2}\bigl(2Q+(2+3R)\,\bar y\bigr)\bigl(Q-(2+3R)\,\bar y\bigr)^2\ge0,\qquad Q=\sqrt{t\,(R+c\bar y^2)};
\]
indeed, this value is $\frac{2}{3t^2}(2Q^3+3\bar y Q^2-3t^2\bar y-\bar y^3)$, and the factorization follows from $Q^2=tR+(1+t)\bar y^2$ and $3R(1+R)=t$.
\end{proof}

\paragraph{A converse to the path bound.}
One can also see directly that $F(t,\zeta)<0$ for $\zeta<R=R(t)$. Set $a=R/\sqrt{1+2R}$, $Q=(2+3R)a=\sqrt{t(R+ca^2)}$ and
\[
 Z(y)=\begin{cases}R+a^2+y^2/t,& |y|\le a,\\
 (a+Q-|y|)_+^2/t,& |y|>a.\end{cases}
\]
This continuous path has cost
\[
 \int_\R\left(\frac{\dot Z^2}4+\frac Zt\right)\diff y
 =\frac{2a(R+a^2)}t+\frac{4(a^3+Q^3)}{3t^2}=2a,
\]
using $3R(1+R)=t$. On $[-a,a]$, $Z-R-cy^2=a^2-y^2$. Hence for some $b>a$ the path stays strictly above $\zeta+cy^2$ on $[-b,b]$.

Translate the top $\delta$ units of equilibrium mass by $Z$, using $q(y,m)=q_*(m)+Z(y)\mathbf1_{\{0<m<\delta\}}$. Give this layer velocity $\dot Z$ and the rest velocity zero. The layers are disjoint up to their endpoints, and integration along the paths gives \eqref{continuity}. At each $y$ the integrated change in $\rho^3$ is zero by translation, while the linear part of \eqref{pressure} increases by $\delta Z/t$. The action is therefore $2a\delta$. Since $q_*(\delta)\to0$, the translated layer lies above the parabola on $[-b,b]$ for all sufficiently small $\delta$. Thus $F(t,\zeta)\le2(a-b)\delta<0$. This proves the strict inequality in Theorem~\ref{B:thm:minimizer}\textup{(i)} independently of the interior solution.

Now let $\zeta<L(t)$, and let $B$ be the function \eqref{B:sh:left-B}. Since $L(t)=k^{-1}-(1+t)$ by \eqref{edges}, $e_0=k^{-1}-\zeta>1+t$. By \eqref{B:sh:pm} and the choice of $S_+$ in Section~\ref{B:ss:interior},
\[
 B_-(E)=k\sqrt{E-e_0},\qquad S_-(E)=\tfrac{2k}3(E-e_0)^{3/2},\qquad s_0:=1-e_0=\zeta+1-k^{-1}<-t.
\]
\begin{proof}[Proof of Theorem~\ref{B:thm:minimizer}\textup{(ii)} for $\zeta<L(t)$]
We define $\rho$, $J$ and $\psi$ for $y\ge0$, as in Sections~\ref{B:ss:interior} and~\ref{B:ss:local}, and apply Lemma~\ref{B:lem:comparison}. Here the functions above the parabola are explicit.

\textit{Below the parabola.} For $s>0$ let $\rho$, $J$ and $\Psi$ be the functions \eqref{B:sh:fields-def}, with the root $E(y,s)$ of Lemma~\ref{B:lem:roots}. The proof of Lemma~\ref{B:lem:Psi} applies because $B$ is analytic near each root for $y>0$ (the real roots selected by Lemma~\ref{B:lem:roots}\textup{(iii)} lie in $(e_0,\infty)$). Thus $\Psi$ is continuously differentiable on $\{y>0,\ s>0\}$, with $\diff\Psi=p\,\diff s-E\,\diff y$.

\textit{Above the parabola.} Let $s<0$ and $y>0$. Equation \eqref{B:sh:G} with $B_-=k\sqrt{E-e_0}$ says that $E=e_0+k^{-2}(p-y)^2$, where $p=y+B_-(E)$ is a root of $p^2-2cyp+cy^2+(s-s_0)/t=0$, that is, $p=cy\pm\sqrt{(cy^2-s+s_0)/t}$. For $s-s_0>cy^2$ we have $\Im E=2cy\,\Im p$, so only $p=cy+i\sqrt{(s-s_0-cy^2)/t}$ gives $\Im E>0$. Here $p-y$ lies in the first quadrant, as required by $p-y=k\sqrt{E-e_0}$. For $s-s_0\le cy^2$ both choices give real $E$. We take $p=cy+\sqrt{(cy^2-s+s_0)/t}$, for which $p-y\ge0$ as required by the square root. At $y=0$ we use the limits as $y\downarrow0$. For $s_0<s<0$ and $y\ge0$ we define $\rho$, $J$ and $\Psi$ by \eqref{B:sh:fields-def} with this $p$ and $E=e_0+k^{-2}(p-y)^2$, and for $s\le s_0$ we let $\rho=J=0$. Then $\pi\rho=\sqrt{(s-s_0-cy^2)_+/t}$ and $J=2cy\,\rho$. Since $s-s_0-cy^2=k^{-1}-1-z$, this is the pair of the theorem above the parabola, $\rho=\rho_*(z-k^{-1}+1)$ and $j=0$. By \eqref{B:sh:dPsi} on each side of the curve $s-s_0=cy^2$, across which $p$ and $E$ are continuous, $\Psi$ is continuously differentiable on $\{y>0,\ s_0<s<0\}$, with $\diff\Psi=p\,\diff s-E\,\diff y$.

\textit{The parabola.} We show that $\Psi$ is continuous across the parabola. At a point of the parabola with $y>0$ let $p$ and $E$ be the limits from above. Then $p=\sqrt{E-1}$, so $y+B(E)=p+\Delta(E)=\sqrt E$: the point $E$ is a zero of $G_+$ at $s=0$. It is the root $E_+(y,0)$. If $\Im E>0$, this is Lemma~\ref{B:lem:pick}\textup{(ii)}. If $E$ is real, then $E>e_0$ and $p\ge cy$, and $\partial_EG_+=-2\sqrt E\,Y'(E)$, as in \eqref{B:sh:factor}, where $Y=\sqrt{E-1}-k\sqrt{E-e_0}$. Since $2Y'(E)=1/p-k^2/(p-y)$ and $p\ge cy=y/(1-k^2)$, we have $Y'(E)\ge0$. Thus $\Theta_+'(E)=1+c\,\partial_EG_+(E)\le1$ in \eqref{B:sh:Theta}, and Lemma~\ref{B:lem:pick}\textup{(iii)} applies. In \eqref{B:sh:fields-def} the difference $\tfrac23(E^{3/2}-(E-1)^{3/2})$ of the two cubic terms equals $S_+(E)-S_-(E)$ by \eqref{B:sh:pm}, giving continuity of $\Psi$.

\textit{The function $\psi$.} Let $\psi=\Re\Psi$ for $s>s_0$, and for $s\le s_0$ let
\[
 \psi(y,s)=\frac{y\,(s-s_0)}{1-k}-e_0\,y-\frac{y^3}{3(1-k)^2}.
\]
As $s\downarrow s_0$ the limits are $p=y/(1-k)$ and $E=e_0+y^2/(1-k)^2$, so \eqref{B:sh:fields-def} gives $\Psi=-e_0y-y^3/(3(1-k)^2)$ there. This is the value of the polynomial, whose $y$ and $s$ derivatives there are $-E$ and $p$. For $s<s_0$ we have $\partial_y\psi+(\partial_s\psi)^2-s-U=k(s-s_0)/(1-k)<0$. With \eqref{B:sh:real-imag}, $\psi$, $\rho$ and $J$ satisfy \eqref{B:sh:EL-s} almost everywhere, and $\Im\Psi$, extended by $0$ to $s\le s_0$, is Lipschitz on bounded sets, with $\partial_s\Im\Psi=\pi\rho$ and $\partial_y\Im\Psi=-\pi J$ almost everywhere. At $y=0$ and $s>0$, $G_+(E)=B(E)^2-E-s$ tends to $+\infty$ as $E\to-\infty$ by \eqref{B:sh:left-cauchy}, and $G_+(0)=-(k\sqrt{e_0}-1)^2-s<0$. Its largest negative zero has $\partial_EG_+\le0$, so it is $E(0,s)$ by \eqref{B:sh:Theta} and Lemma~\ref{B:lem:pick}\textup{(iii)}. There $p=B(E)$ and $S_+(E)$ are imaginary. For $s_0<s<0$ we have $p=i\sqrt{(s-s_0)/t}$, hence $E=e_0+k^{-2}p^2<e_0$ and $S_-(E)$ is imaginary. Thus $J(0,s)=0$ and $\Re\Psi(0,s)=0$ on both intervals by \eqref{B:sh:fields-def}. Continuity at $s=0$ and the polynomial for $s\le s_0$ give $\psi(0+,s)=0$ for every $s$.

\textit{Conclusion.} Define $(\rho,j)$ and $h$ on the plane by \eqref{B:sh:pair}; then $(\rho,j)$ is the pair of the theorem, and above the parabola $\rho$ vanishes outside the bounded set $\{\zeta+cy^2<z<k^{-1}-1\}$. The hypotheses of Lemma~\ref{B:lem:comparison} follow as in the proof for $L(t)<\zeta<R(t)$, with this bounded set in the place of the set of Proposition~\ref{B:prop:local}\textup{(iv)}, and with \textup{(a)} from $h(0+,z)=\psi(0+,s)=0$.
\end{proof}

\subsection{Comparison with the Whitham equations}\label{B:ss:whitham}

We compare the mean and defect in Theorem~\ref{B:thm:values} with Whitham modulation for the cylindrical Korteweg--de Vries equation \eqref{cyl}. No proof in this paper uses this subsection. Setting $X=2\zeta$ and $u(t,X)=-w_\varepsilon(t,X/2)$ gives $\partial_\zeta=2\partial_X$, so \eqref{cyl} becomes
\begin{equation}\label{B:sh:ckdv}
 \partial_tu+u\,\partial_Xu+\varepsilon_1^2\,\partial_X^3u+\frac u{2(1+t)}=0,\qquad u(0,X)=\mathbf 1_{\{X<0\}},\qquad\varepsilon_1=\sqrt{2/3}\,\varepsilon,
\end{equation}
the normalization of Ablowitz, Cole and Rumanov \cite[Appendix~D, (D.1)]{AblowitzColeRumanov} with $t_0=1$ and dispersion parameter $\varepsilon_1$. By \eqref{B:sh:zeta}, $u(t,2\zeta)=1-\phi_\varepsilon(t,x,r)$ when $\zeta=r+t/2+x^2/(1+t)$.

Whitham's theory \cite{Whitham1974} models the oscillations in \eqref{B:sh:ckdv} by periodic travelling waves of KdV with slowly varying parameters. For $r_1<r_2<r_3$ let
\begin{equation}\label{B:sh:wave}
 \mathcal U(\theta)=r_1+r_2-r_3+2(r_3-r_1)\operatorname{dn}^2\Bigl(\sqrt{\tfrac{r_3-r_1}6}\;\theta;m\Bigr),\qquad m=\frac{r_2-r_1}{r_3-r_1},\qquad v_0=\frac{r_1+r_2+r_3}3,
\end{equation}
where $\operatorname{dn}(\cdot\,;m)$ is the Jacobi elliptic function of parameter $m$. Then $\mathcal U((X-v_0t)/\varepsilon_1)$ solves $\partial_tu+u\,\partial_Xu+\varepsilon_1^2\,\partial_X^3u=0$, and these are its nonconstant periodic travelling waves, up to translation. The period of $\mathcal U$ is $1/\kappa$, where $\kappa=\sqrt{(r_3-r_1)/6}\,/(2\mathrm K(m))$ and $\mathrm K$, $\mathrm E$ are the complete elliptic integrals of the first and second kind; we write $\langle\cdot\rangle$ for the mean over a period, and $\eta=\mathrm E(m)/\mathrm K(m)$. In the modulation theory the $r_i$ are functions of $(t,X)$, and for \eqref{B:sh:ckdv} the modulation equations are \cite[Appendix~D, (D.2)--(D.4)]{AblowitzColeRumanov}, \cite[Section~3]{AblowitzDemirciMa}
\begin{equation}\label{B:sh:whitham}
 \partial_tr_i+v_i\,\partial_Xr_i+\frac{2r_i-v_i}{2(1+t)}=0,\qquad v_i=v_0+\frac1{3\,\partial_{r_i}\log\kappa},\qquad i=1,2,3.
\end{equation}
Fix $r_1<r_3$. As $r_2\downarrow r_1$, $m\downarrow0$ and the wave tends uniformly to $r_3$. As $r_2\uparrow r_3$, $m\uparrow1$, $\mathrm K(m)\to\infty$ and $\eta\to0$, so the period tends to infinity and the mean to $r_1$.

\begin{proposition}\label{B:prop:whitham}
Let $L(t)<\zeta<R(t)$, let $(e_1,e_2,e_3)$ be the triple of Proposition~\ref{B:prop:triple}, and let
\[
 r_i=k^2(\zeta+e_i),\qquad i=1,2,3,
\]
so that $m=(e_2-e_1)/(e_3-e_1)$ in \eqref{B:sh:wave}. Recall $k=(1+t)^{-1/2}$ and the probability measure $\gamma$ on $(e_1,e_2)$, its moments $\gamma_1,\gamma_2$ and the sum $\Sigma$ from \eqref{B:sh:gap-measure}.
\begin{enumerate}[label=\textup{(\roman*)}]
\item The image under $\mathcal U$ of the uniform probability measure on a period is the image of $\gamma$ under $E\mapsto k^2(\zeta+\Sigma-2E)$. Consequently, at $(t,x,r)$ related to $(t,\zeta)$ by \eqref{B:sh:zeta}, $1-\bar\phi=\langle\mathcal U\rangle$ and the density of $\mathfrak D$ is $\langle\mathcal U^2\rangle-\langle\mathcal U\rangle^2$. Moreover,
\begin{equation}\label{B:sh:elliptic}
 \gamma_1=e_3-(e_3-e_1)\,\eta,\qquad\gamma_2-\gamma_1^2=(e_3-e_1)^2\Bigl\{\frac{m-1}3+\frac{4-2m}3\,\eta-\eta^2\Bigr\}.
\end{equation}
\item As functions of $t$ and $X=2\zeta$, the $r_i$ satisfy \eqref{B:sh:whitham} throughout $L(t)<\zeta<R(t)$.
\item Let $X_*(t)=2R(t)$ and $r_*(t)=(1+4t/3)^{-1/2}$. As $X\uparrow X_*(t)$, we have $r_1\to0$, $r_2\to r_*$, $r_3\to r_*$, $v_2\to X_*'(t)$, $v_3\to X_*'(t)$, $\partial_Xr_2\to+\infty$, $\partial_Xr_3\to-\infty$, and
\begin{equation}\label{B:sh:edge-term}
 \bigl(v_i-X_*'(t)\bigr)\,\partial_Xr_i\longrightarrow-\frac{2t\,r_*^3}{9(1+t)},\qquad i=2,3.
\end{equation}
\end{enumerate}
\end{proposition}

\begin{proof}
\textup{(i)} The substitution $E=e_1+(e_2-e_1)\sin^2\varphi$ gives $e_3-E=(e_3-e_1)(1-m\sin^2\varphi)$ and $\gamma(\diff E)=\mathrm K(m)^{-1}(1-m\sin^2\varphi)^{-1/2}\diff\varphi$ on $(0,\frac\pi2)$. With $\varphi$ the Jacobi amplitude of $x$, for which $\diff x=(1-m\sin^2\varphi)^{-1/2}\diff\varphi$ and $\operatorname{dn}^2(x;m)=1-m\sin^2\varphi$, this says that $\gamma$ is the image of the uniform probability measure on $(0,\mathrm K(m))$ under $x\mapsto e_3-(e_3-e_1)\operatorname{dn}^2(x;m)$. Since $\operatorname{dn}^2$ is even and has the period $2\mathrm K(m)$, the same holds for the uniform measure on a period. Now $k^2(\zeta+\Sigma-2E)$ at $E=e_3-(e_3-e_1)\operatorname{dn}^2$ is $r_1+r_2-r_3+2(r_3-r_1)\operatorname{dn}^2$, which proves the first assertion. The second follows from \eqref{B:sh:interior-values}, and \eqref{B:sh:elliptic} from $\langle\operatorname{dn}^2\rangle=\eta$ and $3\langle\operatorname{dn}^4\rangle=2(2-m)\eta+m-1$.

\textup{(ii)} For $\zeta\ne\zeta_*(t)$ the triple is continuously differentiable and $e_2\ne1$ by Proposition~\ref{B:prop:triple}. Recall $P(E)=\prod_{j=1}^3(E-e_j)$ and the functions $\beta_i$ of Lemma~\ref{B:lem:B2}\textup{(iii)}. Multiply \eqref{B:sh:dB} by $W$ and evaluate at $e_i$ using Lemma~\ref{B:lem:variation}. Since $2\,\partial_tk=-k^3$ and $e_1<\gamma_1<e_2$, eliminating $\beta_i(e_i)P'(e_i)$ from the $t$ derivative gives
\begin{equation}\label{B:sh:de}
 -\beta_i(e_i)P'(e_i)\,\partial_\zeta e_i=k\,(e_i-\gamma_1),\qquad
 \partial_te_i+k^2\Bigl\{\frac{e_i^2-\gamma_2}{e_i-\gamma_1}+\frac{\zeta-\Sigma}2\Bigr\}\,\partial_\zeta e_i=0.
\end{equation}
We show that the coefficient of $\partial_\zeta e_i$ in the second equation is $v_i/2$. Using $P'(e_i)=3(e_i^2-\gamma_2)-2\Sigma(e_i-\gamma_1)$ from \eqref{B:sh:Pprime} and $v_0=k^2(\zeta+\Sigma/3)$, twice this coefficient is
\begin{equation}\label{B:sh:speeds}
 v_0+\frac{2k^2P'(e_i)}{3\,(e_i-\gamma_1)}.
\end{equation}
Differentiating $\log\kappa=\tfrac12\log(r_3-r_1)-\log\mathrm K(m)-\log(2\sqrt6)$ with $m$ from \eqref{B:sh:wave} and $2m(1-m)\mathrm K'(m)=\mathrm E(m)-(1-m)\mathrm K(m)$ gives
\[
 \partial_{r_1}\log\kappa=-\frac{1-\eta}{2(r_2-r_1)},\qquad\partial_{r_2}\log\kappa=-\frac{\eta-(1-m)}{2m(1-m)(r_3-r_1)},\qquad\partial_{r_3}\log\kappa=\frac\eta{2(r_3-r_2)}.
\]
By \eqref{B:sh:elliptic}, these are $(e_i-\gamma_1)/(2k^2P'(e_i))$ for $i=1,2,3$, so \eqref{B:sh:speeds} is the velocity $v_i$ of \eqref{B:sh:whitham}. Hence $\partial_te_i+\frac{v_i}2\,\partial_\zeta e_i=0$. Since $\partial_Xr_i=\frac{k^2}2(1+\partial_\zeta e_i)$ and $\partial_tr_i=-k^2r_i+k^2\,\partial_te_i$, it follows that $\partial_tr_i+v_i\,\partial_Xr_i=-k^2r_i+\frac{k^2}2v_i$, which is \eqref{B:sh:whitham}.

To pass through $\zeta=\zeta_*(t)$ put $d=|e_2-1|$. For $e_2>1$ use \eqref{B:sh:Bminus} near $\lambda=1-v$, and for $e_2<1$ use the negative of \eqref{B:sh:Y} near $\lambda=1+v$. The contribution to $\beta_2(e_2)$ from $0<v<b$, for fixed small $b$, is positive and comparable to
\[
 \int_0^b\frac{\sqrt v}{(v+d)^{3/2}}\diff v\asymp\log(1/d).
\]
Indeed $e_1,e_3$ stay separated from $1$, and the remaining integrals stay bounded. At $e_1,e_3$ the integrals in \eqref{B:sh:B} and \eqref{B:sh:Bminus} give matching nonzero limits of $\beta_1(e_1),\beta_3(e_3)$ by dominated convergence. Thus \eqref{B:sh:de} gives matching gradients of $e_1,e_3$ and both derivatives of $e_2$ tend to zero. Continuity across the $C^1$ curve and integration along transverse segments now give continuous differentiability there, so \eqref{B:sh:whitham} extends by continuity.

\textup{(iii)} By \eqref{B:sh:de}, \eqref{B:sh:speeds} and $\partial_Xr_i=\frac{k^2}2(1+\partial_\zeta e_i)$, cancelling $P'(e_i)$ and $e_i-\gamma_1$ for $e_2\ne1$ gives
\begin{equation}\label{B:sh:edge-exact}
 (v_i-v_0)\,\partial_Xr_i=\frac{k^2}2\,(v_i-v_0)-\frac{k^5}{3\,\beta_i(e_i)},\qquad v_i-v_0=\frac{2k^2P'(e_i)}{3\,(e_i-\gamma_1)}.
\end{equation}
Fix $t>0$ and let $\zeta\uparrow R=R(t)$. Write $\delta=e_3-e_2$. By Proposition~\ref{B:prop:triple} the triple tends to $(-R,e_*,e_*)$, and $k^2(R+e_*)=(1+2R)^{-1}=r_*$, so the $r_i$ and $v_0$ tend to $0$, $r_*$, $r_*$ and $\frac23r_*$, which is $X_*'(t)=2R'(t)$. For $i=2,3$, $\lvert P'(e_i)\rvert\le(e_3-e_1)(e_3-e_2)$, while by \eqref{B:sh:elliptic} $e_3-\gamma_1=(e_3-e_1)\eta$ and $e_2-\gamma_1=(e_3-e_1)(\eta-(1-m))$, where $1-m=\delta/(e_3-e_1)\to0$. Since $\mathrm E(m)\to1$ and $\mathrm K(m)\sim\tfrac12\log(1/(1-m))$, both $e_i-\gamma_1$ are asymptotic to $2(e_*+R)/\log(1/\delta)$. Thus $v_i-v_0=O(\delta\log(1/\delta))$ by \eqref{B:sh:edge-exact}. Since $e_2>1$ near the edge, $\beta_2$ and $\beta_3$ are both the right side of \eqref{B:sh:Bminus}, by Lemma~\ref{B:lem:B2}\textup{(iii)}. The numerator in the integral \eqref{B:sh:Bminus} vanishes for $\lambda\ge1$, so convergence is locally uniform near $e_*>1$ (substitute $\lambda=e_1+(1-e_1)u$ on $[e_1,1]$). Since $B(E)\to k\sqrt{E+R}$ by \eqref{B:sh:B} as the band shrinks, the limit of $B_-/W$ is
\[
 \frac{k\sqrt{E+R}-\Delta(E)}{\sqrt{E+R}\,(E-e_*)}.
\]
The numerator vanishes at $e_*$ by \eqref{B:sh:right-edge}. Differentiating it there and dividing by $\sqrt{e_*+R}$ gives
\[
 \lim_{\zeta\uparrow R}\beta_i(e_i)=\frac k2\left(\frac1{e_*+R}+\frac1{\sqrt{e_*(e_*-1)}}\right)=\frac{3}{2t(1+t)^{3/2}r_*^3},
\]
using $e_*=(1+R)^2/(1+2R)$ and $3R(1+R)=t$. Thus \eqref{B:sh:edge-exact} gives $(v_i-v_0)\partial_Xr_i\to-2t\,r_*^3/(9(1+t))$. Since $P'(e_2)=-(e_2-e_1)\delta$ and $P'(e_3)=(e_3-e_1)\delta$, \eqref{B:sh:de} gives $\partial_Xr_2\to+\infty$ and $\partial_Xr_3\to-\infty$, both of order $1/(\delta\log(1/\delta))$.

It remains to show that $(v_0-X_*'(t))\,\partial_Xr_i\to0$. We have $e_2\le e_*\le e_3$, because $e_2$ increases and $e_3$ decreases with $\zeta$ (proof of Lemma~\ref{B:lem:monotone}). Thus $\lvert\lambda-e_*\rvert\le\delta$ throughout the band. With $\omega(\diff\lambda)=\diff\lambda/(\pi\sqrt{(\lambda-e_2)(e_3-\lambda)})$ on $(e_2,e_3)$, the moments in Section~\ref{B:ss:triple} satisfy, for $j=0,1$,
\[
 M_j=\int_{e_2}^{e_3}\frac{\lambda^j\Delta(\lambda)}{\sqrt{\lambda-e_1}}\,\omega(\diff\lambda)
 =\frac{e_*^j\Delta(e_*)}{\sqrt{e_*-e_1}}+O(\delta),
\]
since $\omega$ is a probability measure and the integrands have uniformly bounded derivatives there. From $M_0=k$ and $\Delta(e_*)=k\sqrt{e_*+R}$ we get $e_1+R=O(\delta)$. Hence $M_1=ke_*+O(\delta)$ and $\zeta=2M_1/k-\Sigma=R+O(\delta)$. Thus $v_0-X_*'(t)=O(\delta)$ and $(v_0-X_*'(t))\partial_Xr_i=O(1/\log(1/\delta))\to0$. This proves \eqref{B:sh:edge-term}.
\end{proof}

We do not prove that $1-\phi_\varepsilon$ is close to the wave \eqref{B:sh:wave} with these parameters.

As $\zeta\downarrow L(t)$, Proposition~\ref{B:prop:triple} gives $(r_1,r_2,r_3)\to(k-1,k-1,k)$. These values and $X=2L(t)=2(\sqrt{1+t}-(1+t))$ agree with \cite[Appendix~D, (D.9)--(D.10)]{AblowitzColeRumanov} at $t_0=1$. At the right edge the distinction is the nonzero limit in \eqref{B:sh:edge-term}. The common limit $r_*$ of $r_2$ and $r_3$ satisfies
\begin{equation}\label{B:sh:edge-ode}
 \frac{\diff r_*}{\diff t}+\frac{2r_*}{3(1+t)}=\frac{2t\,r_*^3}{9(1+t)},\qquad r_*(0)=1,
\end{equation}
since $r_*'=-2r_*^3/3$ and $r_*^{-2}=1+4t/3$. To compare this identity with the limit from $X<X_*(t)$, write \eqref{B:sh:whitham} for $i=2,3$ as $\partial_tr_i+X_*'\,\partial_Xr_i=-(v_i-X_*')\,\partial_Xr_i-(2r_i-v_i)/(2(1+t))$. By \eqref{B:sh:edge-term} its right side tends to $2t\,r_*^3/(9(1+t))-2r_*/(3(1+t))=r_*'$ as $X\uparrow X_*(t)$, even though $v_i-X_*'\to0$. In \cite[Appendix~D, (D.7)--(D.8)]{AblowitzColeRumanov} the right edge is $X=2\zeta_0(t)$, where $\zeta_0(t)=(1+t)^{1/3}-1$. In the arXiv version, between (D.7) and (D.8), they use $\partial_Xr_3=0$ ahead of the leading edge to derive the evolution of $r_3$ at the edge. However, approaching from the oscillatory region, $\partial_Xr_3\to-\infty$ and by \eqref{B:sh:edge-term}
\[
 \lim_{X\uparrow X_*(t)}(v_3-X_*'(t))\partial_Xr_3=-2tr_*^3/[9(1+t)]<0 .
\]
The location of the right edge follows from Theorem~\ref{thm:shock} independently of Whitham modulation theory. Omitting the displayed term gives $r_3'+2r_3/(3(1+t))=0$ with $r_3(0)=1$. Their edge value is therefore $(1+t)^{-2/3}$, and integrating the speed $\tfrac23(1+t)^{-2/3}$ from $0$ to $t$ gives $2\zeta_0(t)$. Since $3\zeta_0(1+\zeta_0)=t-\zeta_0^3<t=3R(1+R)$, we have $\zeta_0(t)<R(t)$, so this edge lies in $\{L(t)<\zeta<R(t)\}$, where $\mathfrak D$ has a positive density (Figure~\ref{fig:shock}).

In the fast variables of \eqref{B:sh:ckdv}, the conjugate dispersion relation of El \cite[(62), (69)]{El05} is $\widetilde\omega=\bar u\widetilde k+\widetilde k^3$, where $\bar u$ is the background and $\widetilde k$ the exponential decay rate in $\theta$. Ahead of the pulse $\bar u=0$. The limiting profile $2r_*\operatorname{sech}^2(\sqrt{r_*/6}\,\theta)$ gives $\widetilde k^2=2r_*/3$, so for a given amplitude this gives the speed $\widetilde\omega/\widetilde k=2r_*/3=X_*'(t)$.

El, Grimshaw and Kamchatnov \cite[Section~6.5, (6.40)--(6.49), pp.~238--239]{EGK} identified the possibility that the spatial derivatives of the Riemann invariants diverge at the leading edge in perturbed KdV equations. They distinguish the case in which the leading solitary wave evolves as an isolated solitary wave from the case in which its evolution depends on the modulation in the interior. In our problem \eqref{B:sh:edge-term} establishes the second behaviour and gives the additional term explicitly.

\subsection{Numerical checks}\paragraph{Direct evolution of cylindrical KdV.}
With $\tau=\sqrt{1+t}-1$ and $v=-(1+\tau)w_\varepsilon$,
equation~\eqref{cyl} becomes
\[
 v_\tau+v v_\zeta+\tfrac16\varepsilon^2(1+\tau)v_{\zeta\zeta\zeta}=0,\qquad v(0,\zeta)=\mathbf 1_{\{\zeta<0\}}.
\]
We solved this equation without using either edge formula. The plots show $-w_\varepsilon$ at $\varepsilon=0.01$.
The vertical lines mark $\zeta_0(t)$ (dashed) and $R(t)$ (solid).
\par\begingroup\centering
\includegraphics[width=.98\linewidth]{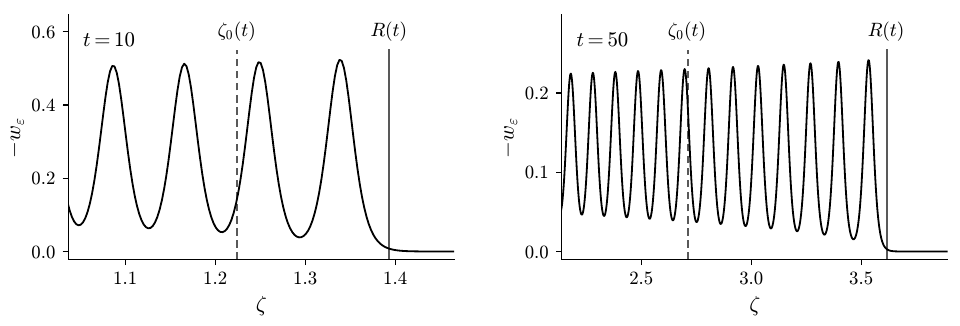}
\par\endgroup

We located the rightmost local maximum of $-w_\varepsilon$ above $0.05$ in
$0<\zeta<9$ by quadratic interpolation through three grid values. The last two columns give the limiting predictions.
\par\begingroup\centering
\begin{tabular}{c@{\qquad}ccc@{\qquad}cc}
\toprule
$t$ & $\varepsilon=0.04$ & $\varepsilon=0.02$ & $\varepsilon=0.01$ & $\zeta_0(t)$ & $R(t)$ \\
\midrule
10 & 1.201 & 1.290 & 1.338 & 1.224 & 1.393 \\
50 & 3.326 & 3.459 & 3.531 & 2.708 & 3.613 \\
\bottomrule
\end{tabular}
\par\endgroup
At $t=50$ the number of peaks above $0.05$ between $\zeta_0(t)$ and $R(t)$ increases from two to four to seven as $\varepsilon$ decreases. The last peak moves towards $R(t)$. Theorem~\ref{thm:shock} determines the boundary of the limiting defect independently of these computations.

\vspace{3pt}
{\small
\textit{Numerical method.} On $[-60,20)$ we used the Fourier projection of
$(\tanh((\zeta+36)/1.5)-\operatorname{sgn}\zeta)/2$, with damping near the ends. We retained modes $|j|<N/3$ on $N$ points, integrated the dispersive phase exactly and used fourth-order Runge--Kutta in the transformed variables, with $\Delta\zeta=\varepsilon/4$ and $\Delta\tau\le0.04\varepsilon$.
At $\varepsilon=0.01$ we repeated the calculation on $[-75,25)$ with $\Delta\zeta=\varepsilon/5$, $\Delta\tau\le0.02\varepsilon$ and the return transition centred at $-45$. We also replaced $\operatorname{sgn}\zeta$ by $\tanh(\zeta/\varepsilon)$ on the original grid. Each change shifted the rightmost maximum by less than $0.001$ at both times.\par}
\paragraph{Independent optimization of the variational problem.}
\begingroup\def\D{\mathfrak D_0}\def\p{\mathfrak p}

We compare two computations of $F$, $\partial_\zeta F$ and the defect density $\D$ at $t=1$.
The finite element computation uses the dual of \eqref{B:sh:min} without any input from the proposed minimizer. The formula rows use Theorem~\ref{B:thm:values}.
\par\begingroup\centering
\renewcommand{\arraystretch}{1.06}
\begin{tabular}{r@{\qquad}l@{\qquad}rrr}
\toprule
$\zeta$ & Method & $F$ & $\partial_\zeta F$ & $\D$ \\
\midrule
$-0.2$ & Finite elements, $n=48$ & $-0.031789$ & $0.14488$ & $0.0448$ \\
 & Finite elements, $n=96$ & $-0.031781$ & $0.14491$ & $0.0420$ \\
 & Formula & $-0.031749$ & $0.14480$ & $0.0410$ \\[3pt]
$0$ & Finite elements, $n=48$ & $-0.009643$ & $0.07723$ & $0.1025$ \\
 & Finite elements, $n=96$ & $-0.009629$ & $0.07724$ & $0.0990$ \\
 & Formula & $-0.009612$ & $0.07716$ & $0.0988$ \\[3pt]
$0.12$ & Finite elements, $n=48$ & $-0.002694$ & $0.03917$ & $0.1445$ \\
 & Finite elements, $n=96$ & $-0.002678$ & $0.03918$ & $0.1441$ \\
 & Formula & $-0.002665$ & $0.03909$ & $0.1443$ \\[3pt]
\bottomrule
\end{tabular}\par
\endgroup

\textbf{Finite elements.}
Write $c=1+1/t$ and $\p(q)=2(q_+)^{3/2}/(3\pi)$. By \eqref{dual} and symmetry,
\[
 F(t,\zeta)=-2\inf_h\int_{y>0}\!\left[
 \p\!\left(h_y+h_z^2-z/t+\mathbf 1_{\{z>\zeta+cy^2\}}\right)-\p(-z/t)
 \right]dy\,dz ,
\]
where $h$ ranges over odd functions of $y$ in $C_c^\infty(\R^2)$. Indeed, reflection $h(y,z)\mapsto-h(-y,z)$ leaves the full-plane integral unchanged. By convexity, averaging the two functions can only decrease the integral.

In coordinates $Y=\sqrt c\,y$ and $Z=z-\zeta$, we use nodes $Y_i=1.25i/n$ and $Z_i=Y_i^2$ for $0\le i\le n$. We extend the grid by
\[
Y_{n+j}=Y_{n+j-1}+\tfrac{1.25}{n}1.12^j,\qquad Z_{-j}=Z_{1-j}-\tfrac{1.25}{n}1.085^j,\qquad j=1,2,\ldots,
\]
retaining $Y\le32$ and $Z\ge-1024$. We split each rectangle along its increasing diagonal and replace $Z=Y^2$ by the chords joining the grid points on the parabola. We use continuous piecewise affine functions, zero at $y=0$ and at the largest $y$, with free values on the two boundaries in $z$. We minimize by damped Newton iteration. We subtract $\p'(-z/t)h_y$ from the integrand to reduce cancellation; its integral vanishes by the boundary conditions.

\textbf{Derivatives.}
On each mesh we substitute centred differences of $F$, with steps $0.04$ in $\zeta$ and $0.06$ in $t$, in \eqref{B:sh:defect}:
\[
 \D=8F_{\zeta t}+\frac4{1+t}F_\zeta-4F_{\zeta\zeta}^2 .
\]
On the finer mesh the largest absolute discrepancies with the formulas are approximately $3.2\times10^{-5}$ for $F$, $1.1\times10^{-4}$ for $F_\zeta$, and $9.75\times10^{-4}$ for $\D$. Halving both difference steps at $n=96$ gives $\D=0.0420$, $0.0969$ and $0.1446$, respectively. These comparisons measure agreement at three points in $L(1)<\zeta<\zeta_*(1)$; they give no error bound.

Of the 78 optimizations, five reached the 120-iteration limit. Restarting those five from zero with a limit of 450 iterations changed each value of $F$ by less than $3\times10^{-11}$.

\textbf{Formulas.}
We solve \eqref{B:sh:spectral} for $e_1,e_2,e_3$ by quadrature and root finding. We obtain $F_\zeta=|\mathfrak m|$ from the coefficient of $-E^{-1}$ in \eqref{B:sh:translation} and integrate from $L(1)$ using \eqref{B:sh:left-value} for the initial value. Equation \eqref{B:sh:interior-values} gives $\D=4k^4(\gamma_2-\gamma_1^2)$.

\endgroup

\par\endgroup
\section{The zero-dispersion limit of KP}\label{C:app:kp}

This appendix proves Theorem~\ref{thm:kp}, along the derivation that follows the theorem. The passage to the limit, Lemma~\ref{C:lem:limits}, is stated in a form that also applies to the Korteweg--de Vries equation (Appendix~\ref{C:app:kdv-limit}) and to the parabolic shock (Appendix~\ref{B:app:shock}).

\begin{lemma}\label{C:lem:uniform}
Let $V\in C_c(\R^2)$ be real. Then $F_\varepsilon(V_{t,x,r})\to F_0(V_{t,x,r})$ as $\varepsilon\to0$, uniformly for $(t,x,r)$ in compact subsets of $(0,\infty)\times\R^2$.
\end{lemma}

\begin{proof}
Let $P\subset(0,\infty)\times\R^2$ be compact. The potentials $V_{t,x,r}$, $(t,x,r)\in P$, are bounded by $\sup\lvert V\rvert$. They vanish outside one compact subset of $\R^2$: where $V_{t,x,r}(y,z)\ne0$, both $y$ and $r+(y-x)^2/t-z$ lie in bounded sets, and $t$ is bounded away from $0$ on $P$. They depend continuously on $(t,x,r)$ in the uniform norm, because $V$ is uniformly continuous. So they form a compact subset of $L^1_{\rm loc}(\R^2)$, and Theorem~\ref{thm:laplace-full}\ gives the convergence uniformly on $P$.
\end{proof}

\begin{lemma}\label{C:lem:square}
Let $V\in C_c^\infty(\R^2)$ be real, and let $\varepsilon>0$. Then $F_\varepsilon(t,x,r)=F_\varepsilon(V_{t,x,r})$ is a smooth function on $(0,\infty)\times\R^2$, and $\phi_\varepsilon=2\partial_r^2F_\varepsilon$ satisfies the identity \eqref{square},
\begin{equation}\label{C:eq:square}
 \phi_\varepsilon^2=8\partial_r\partial_tF_\varepsilon+2\partial_x^2F_\varepsilon+\frac{2\varepsilon^2}3\partial_r^4F_\varepsilon.
\end{equation}
\end{lemma}

\begin{proof}
We first reduce to $\varepsilon=1$. Let $V^\varepsilon=V(\varepsilon\,\cdot,\varepsilon\,\cdot)$. The substitution $y=\varepsilon Y$ in \eqref{free-energy}, with \eqref{scaled}, shows that $\langle V_{t,x,r},\rho_\varepsilon\rangle$ is $\varepsilon^2$ times the same pairing for $\varepsilon=1$, the data $V^\varepsilon$ and the point $(t/\varepsilon,x/\varepsilon,r/\varepsilon)$. So $F_\varepsilon(t,x,r)=\varepsilon^2\tilde F(t/\varepsilon,x/\varepsilon,r/\varepsilon)$, where $\tilde F$ is the function $F_1$ for the data $V^\varepsilon$, and each of the four terms of \eqref{C:eq:square} is the same term for $\tilde F$ and $\varepsilon=1$, at the point $(t/\varepsilon,x/\varepsilon,r/\varepsilon)$.

Let $\varepsilon=1$. By \cite[Theorem~2.1 and Proposition~2.6]{\QR}, $e^{-F_1}$ is the Fredholm determinant of a trace-class operator that is real analytic in $(t,x,r)$ and that tends to $0$ in trace norm, with all its derivatives in $t$, $x$ and $r$, as $r\to+\infty$. So $F_1$ is smooth, and its derivatives tend to $0$ as $r\to+\infty$, because a derivative of the logarithm of a Fredholm determinant $\det(I-A)$ is a sum of traces of products of $(I-A)^{-1}$ and of derivatives of $A$. By \cite[Theorem~2.5]{\QR}, whose hypotheses this operator satisfies by \cite[Theorem~2.1 and Proposition~2.6]{\QR}, $\phi_1=2\partial_r^2F_1$ satisfies
\begin{equation}\label{C:eq:KP-potential}
 \partial_t\phi_1-\tfrac12\phi_1\,\partial_r\phi_1+\tfrac1{12}\partial_r^3\phi_1+\tfrac14\partial_x^2\bigl(2\partial_rF_1\bigr)=0,
\end{equation}
which is the equation in \eqref{KP}\ for $\varepsilon=1$, with $2\partial_rF_1$ in the place of $\partial_r^{-1}\phi_1$; in the notation of \cite{\QR} it is the equation~(26) there, multiplied by $-2$. Since $\partial_t\phi_1=2\partial_r(\partial_r\partial_tF_1)$, $\phi_1\,\partial_r\phi_1=\frac12\partial_r(\phi_1^2)$ and $\partial_r^3\phi_1=2\partial_r(\partial_r^4F_1)$, the left side of \eqref{C:eq:KP-potential} is
\[
 \tfrac14\,\partial_r\Bigl\{8\partial_r\partial_tF_1+2\partial_x^2F_1+\tfrac23\partial_r^4F_1-\phi_1^2\Bigr\}.
\]
So the expression in braces, which is the difference of the two sides of \eqref{C:eq:square}, does not depend on $r$. Each of its terms tends to $0$ as $r\to+\infty$, so it vanishes.
\end{proof}

For the passage to the limit, we identify a locally integrable function with the measure that has this density; all measures are locally finite.

\begin{lemma}\label{C:lem:limits}
Let $\Omega\subset\R^d$ be open, with one coordinate called $r$, and let $\mathsf L$ and $\mathsf P$ be linear differential operators on $\Omega$ with smooth coefficients. For $\varepsilon>0$ let $F_\varepsilon\in L^1_{\rm loc}(\Omega)$ be such that $\phi_\varepsilon=2\partial_r^2F_\varepsilon$ belongs to $L^2_{\rm loc}(\Omega)$ and
\begin{equation}\label{C:eq:square-form}
 \phi_\varepsilon^2=\mathsf LF_\varepsilon+\varepsilon^2\,\mathsf PF_\varepsilon
\end{equation}
in the sense of distributions, and suppose that $F_\varepsilon\to F$ in $L^1_{\rm loc}(\Omega)$ as $\varepsilon\to0$. Then $\mathsf LF$ is a nonnegative measure on $\Omega$, the distribution $\phi=2\partial_r^2F$ belongs to $L^2_{\rm loc}(\Omega)$, and, as $\varepsilon\to0$,
\begin{equation}\label{C:eq:three-limits}
 \phi_\varepsilon\rightharpoonup\phi\ \text{ weakly in }L^2_{\rm loc}(\Omega),\qquad
 \phi_\varepsilon^2\to\mathsf LF\quad\text{and}\quad(\phi_\varepsilon-\phi)^2\to\mathsf LF-\phi^2\ \text{ vaguely}.
\end{equation}
In particular, $\mathsf LF-\phi^2$ is a nonnegative measure, and if it vanishes on an open set $O\subset\Omega$, then $\phi_\varepsilon\to\phi$ in $L^2_{\rm loc}(O)$.
\end{lemma}

\begin{proof}
Since $F_\varepsilon\to F$ in $L^1_{\rm loc}(\Omega)$, in the sense of distributions $\mathsf LF_\varepsilon\to\mathsf LF$, $\varepsilon^2\,\mathsf PF_\varepsilon\to0$ and $\phi_\varepsilon\to\phi$. So $\phi_\varepsilon^2\to\mathsf LF$ in the sense of distributions, by \eqref{C:eq:square-form}. As a limit of nonnegative functions, $\mathsf LF$ is a nonnegative distribution, hence a nonnegative measure. For every nonnegative $\chi\in C_c^\infty(\Omega)$, $\int\chi\,\phi_\varepsilon^2$ converges to $\int\chi\,\diff(\mathsf LF)$, so the functions $\phi_\varepsilon$ are bounded in $L^2(K)$ as $\varepsilon\to0$, for every compact set $K\subset\Omega$. Therefore $\phi\in L^2_{\rm loc}(\Omega)$, $\phi_\varepsilon\rightharpoonup\phi$ weakly in $L^2_{\rm loc}(\Omega)$, and $\phi_\varepsilon^2\to\mathsf LF$ vaguely. Finally, for $\psi\in C_c(\Omega)$,
\[
 \int\psi\,(\phi_\varepsilon-\phi)^2=\int\psi\,\phi_\varepsilon^2-2\int\psi\,\phi\,\phi_\varepsilon+\int\psi\,\phi^2\longrightarrow\int\psi\,\diff(\mathsf LF)-\int\psi\,\phi^2,
\]
because $\psi\phi$ belongs to $L^2(\Omega)$ and has compact support. This is the last limit in \eqref{C:eq:three-limits}. The left side is nonnegative if $\psi\ge0$, so $\mathsf LF-\phi^2$ is a nonnegative measure. If it vanishes on $O$, and $K\subset O$ is compact, then for $\psi$ supported in $O$ with $\psi\ge\mathbf 1_K$ the limit is $0$, and $\phi_\varepsilon\to\phi$ in $L^2(K)$.
\end{proof}

The remaining assertions of Theorem~\ref{thm:kp}\ rest on the following properties of $F_0$.

\begin{proposition}\label{C:prop:F0}
Let $V\in C_c^\infty(\R^2)$ be real, let $s_+$ be such that $V(x,s)=0$ for $s>s_+$, and let $V_-=\max(-V,0)$.
\begin{enumerate}[label=\textup{(\roman*)}]
\item $F_0$ is continuously differentiable on $(0,\infty)\times\R^2$, and $\nabla F_\varepsilon\to\nabla F_0$ uniformly on compact subsets of $(0,\infty)\times\R^2$.
\item $F_0$ is semiconcave on every closed box $P\subset(0,\infty)\times\R^2$: there is a constant $C$ such that, for $p,p'\in P$,
\begin{equation}\label{C:eq:semiconcave}
 F_0(p')\le F_0(p)+\nabla F_0(p)\cdot(p'-p)+\frac C2\lvert p'-p\rvert^2.
\end{equation}
\item $F_0(t,x,r)=0$ for $r>s_++t\|V_-\|_\infty$.
\item As $t\downarrow0$, $F_0(t,x,r)\to\frac12\int_r^\infty(s-r)V(x,s)\diff s$, uniformly for $(x,r)$ in compact subsets of $\R^2$.
\end{enumerate}
\end{proposition}

\begin{proof}
The lines \eqref{scaled}\ depend on $t$, and with them the measure $\rho_\varepsilon$, the action, and the functionals $F_\varepsilon(U)$ and $F_0(U)$. We write $\rho^{(1)}_\varepsilon$, $\Bulk^{(1)}$, $F^{(1)}_\varepsilon$ and $F^{(1)}_0$ for these objects at $t=1$, with the same lines $\Aib_i$. By \eqref{scaled}, the line $\Aib_i^\varepsilon$ at the point $t^{2/3}y$ is $t^{1/3}$ times the line $\Aib_i^\varepsilon$ for $t=1$ at the point $y$. So the substitution $y\mapsto t^{2/3}y$ in \eqref{free-energy}\ gives $\langle V_{t,x,r},\rho_\varepsilon\rangle=\langle U_p,\rho^{(1)}_\varepsilon\rangle$ and
\begin{equation}\label{C:eq:unit}
 F_\varepsilon(p)=F^{(1)}_\varepsilon(U_p),\qquad
 U_p(y,z)=t^{2/3}\,V\Bigl(t^{2/3}y,\ r+\frac{(t^{2/3}y-x)^2}t-t^{1/3}z\Bigr),\qquad p=(t,x,r).
\end{equation}
Letting $\varepsilon\to0$, by Theorem~\ref{thm:laplace}\ for $t$ and for $1$, we get $F_0(p)=F^{(1)}_0(U_p)$. In this form $p$ enters only through the potential $U_p$, which is a smooth function of $(p,y,z)$. The pairs $(\rho,j)$ over which $F_0(p)$ is the minimum of $\Bulk^{(1)}(\rho,j)+\int U_p\,\rho$ do not depend on $p$, so the minimizer for one $p$ is a competitor for every other. Here and below, $\int g$ is $\int_{\R^2}g\,\diff y\,\diff z$, and $\partial_i$ is the derivative in the $i$th coordinate of $p$.

Let $P\subset(0,\infty)\times\R^2$ be a closed box. There is a compact set $K\subset\R^2$ outside which $U_p$ vanishes for every $p\in P$. Let $(\rho_p,j_p)$ be the minimizer of $F^{(1)}_0(U_p)$. By Lemma~\ref{lem:minimizer}\ for $t=1$, with one constant $C_U$ for all the potentials $U_p$, $p\in P$, the actions $\Bulk^{(1)}(\rho_p,j_p)$ are bounded, and hence, by \eqref{coercive}\ for the potential $\mathbf 1_K$,
\begin{equation}\label{C:eq:mass}
 \sup_{p\in P}\int_K\rho_p\,\diff y\,\diff z<\infty.
\end{equation}

\textit{Proof of \textup{(i)}.} We first show that, for $\varepsilon_n\to0$ and $p_n\to p$ in $P$,
\begin{equation}\label{C:eq:gradient-limit}
 \partial_iF_{\varepsilon_n}(p_n)\longrightarrow\int\partial_iU_p\,\rho_p.
\end{equation}
Indeed, for $\varepsilon>0$ and $p'\in P$, $\partial_iF_\varepsilon(p')$ is the derivative at $\lambda=0$ of $F^{(1)}_\varepsilon(U_{p'}+\lambda\,\partial_iU_{p'})$: both are the mean of $\langle\partial_iU_{p'},\rho^{(1)}_\varepsilon\rangle$ under the probability with density proportional to $\exp\{-\varepsilon^{-2}\langle U_{p'},\rho^{(1)}_\varepsilon\rangle\}$ (the differentiation under the expectation is justified by Lemma~\ref{lem:weighted}). The function $\lambda\mapsto F^{(1)}_\varepsilon(U_{p'}+\lambda\,\partial_iU_{p'})$ is concave, by H\"older's inequality, so for $0<\lambda\le1$
\[
 \frac{F^{(1)}_\varepsilon(U_{p'}+\lambda\,\partial_iU_{p'})-F^{(1)}_\varepsilon(U_{p'})}\lambda
 \le\partial_iF_\varepsilon(p')
 \le\frac{F^{(1)}_\varepsilon(U_{p'})-F^{(1)}_\varepsilon(U_{p'}-\lambda\,\partial_iU_{p'})}\lambda.
\]
The potentials $U_{p'}+\lambda\,\partial_iU_{p'}$, $p'\in P$, $\lvert\lambda\rvert\le1$, are uniformly bounded, vanish outside $K$ and form a compact set for the uniform norm. On this set $F^{(1)}_\varepsilon\to F^{(1)}_0$ uniformly, and $F^{(1)}_0$ is continuous, by Theorem~\ref{thm:laplace-full}\ for $t=1$. So, for each $\lambda$, the two bounds at $\varepsilon=\varepsilon_n$ and $p'=p_n$ converge as $n\to\infty$ to the same two quotients for $F^{(1)}_0$ and $p'=p$. By \eqref{F0-derivative}, these quotients tend to $\int\partial_iU_p\,\rho_p$ as $\lambda\to0$, which proves \eqref{C:eq:gradient-limit}.

The right side of \eqref{C:eq:gradient-limit} is continuous in $p\in P$, because $\partial_iU_p$ is continuous in $p$ for the uniform norm, $\int_K\rho_p$ is bounded by \eqref{C:eq:mass}, and $p\mapsto\rho_p-\rho_*^{(1)}$ is continuous into $L^3(\R^2)$ by \eqref{stability}, where $\rho_*^{(1)}(z)=\pi^{-1}\sqrt{(-z)_+}$. So \eqref{C:eq:gradient-limit} gives $\partial_iF_\varepsilon(p)\to\int\partial_iU_p\,\rho_p$ uniformly for $p\in P$. Since $F_\varepsilon\to F_0$ uniformly on $P$ (Lemma~\ref{C:lem:uniform}), $F_0$ is continuously differentiable in the interior of $P$, with
\begin{equation}\label{C:eq:gradient}
 \partial_iF_0(p)=\int\partial_iU_p\,\rho_p.
\end{equation}
Every compact subset of $(0,\infty)\times\R^2$ lies in the interior of such a box $P$, so this proves \textup{(i)}, and \eqref{C:eq:gradient} holds for every $p$.

\textit{Proof of \textup{(ii)}.} Let $p,p'\in P$. Since $(\rho_p,j_p)$ is a pair of finite action for $t=1$,
\[
 F_0(p')\le\Bulk^{(1)}(\rho_p,j_p)+\int U_{p'}\,\rho_p=F_0(p)+\int(U_{p'}-U_p)\,\rho_p.
\]
By Taylor's formula on the segment from $p$ to $p'$, which lies in $P$, $U_{p'}-U_p\le\sum_i\partial_iU_p\,(p'_i-p_i)+\frac12C'\lvert p'-p\rvert^2\,\mathbf 1_K$, where $C'$ is a bound for the second derivatives of $U_p$ in $p$ on $P\times K$. With \eqref{C:eq:gradient} and \eqref{C:eq:mass} this gives \eqref{C:eq:semiconcave}.

\textit{Proof of \textup{(iii)}.} Let $r>s_++t\|V_-\|_\infty$. If $V_{t,x,r}(y,z)\ne0$, then $r+(y-x)^2/t-z\le s_+$, so $z\ge r-s_+>t\|V_-\|_\infty$, and by the first form of the pressure in \eqref{pressure}, $g_t(z,\rho)\ge\frac zt\,\rho\ge-V_{t,x,r}(y,z)\,\rho$. So $g_t(z,\rho)+V_{t,x,r}\,\rho\ge0$ everywhere, and $\Bulk(\rho,j)+\int V_{t,x,r}\,\rho\ge0$ for every pair of finite action. For the pair $(\rho_*,0)$ this quantity is $0$, because $\rho_*(z)=0$ for $z\ge0$. So $F_0(t,x,r)=0$.

\textit{Proof of \textup{(iv)}.} Let $M=\|V\|_\infty$ and $U=V_{t,x,r}$. The pair $(\rho_*,0)$ has action $0$, so $F_0(t,x,r)\le\int U\rho_*$. For a lower bound we drop the term $j^2/(4\rho)$ of the action and minimize the rest of the integrand over $\rho\ge0$ at each point: by \eqref{fp}, $g_t(z,\rho)+U\rho\ge\fp(-z/t)-\fp(-z/t-U)$. Since $\rho_*(z)=\fp'(-z/t)$, the two bounds give
\begin{equation}\label{C:eq:initial-gap}
 0\le\int U\rho_*-F_0(t,x,r)\le\int\Bigl\{\fp\Bigl(-\frac zt-U\Bigr)-\fp\Bigl(-\frac zt\Bigr)+\fp'\Bigl(-\frac zt\Bigr)\,U\Bigr\}\diff y\,\diff z.
\end{equation}
The function $\fp'(u)=\pi^{-1}\sqrt{u_+}$ is H\"older continuous with exponent $\frac12$, so the integrand in \eqref{C:eq:initial-gap} is at most $M^{3/2}$. It vanishes outside the set $\{r+(y-x)^2/t-s_+\le z\le tM\}$, whose area is $O(\sqrt t)$ as $t\downarrow0$, uniformly for $r$ in compact sets. So the right side of \eqref{C:eq:initial-gap} tends to $0$ as $t\downarrow0$, uniformly for $(x,r)$ in compact sets. The substitution $y=x+\sqrt t\,Y$, $z=r+Y^2-s$ gives
\[
 \int U\rho_*=\frac1\pi\iint V\bigl(x+\sqrt t\,Y,s\bigr)\sqrt{(s-r-Y^2)_+}\,\diff Y\,\diff s
 \longrightarrow\frac1\pi\iint V(x,s)\sqrt{(s-r-Y^2)_+}\,\diff Y\,\diff s,
\]
uniformly for $(x,r)$ in compact sets, because $V$ is uniformly continuous with compact support. The limit is $\frac12\int_r^\infty(s-r)V(x,s)\diff s$, since $\int_\R\sqrt{(a-Y^2)_+}\,\diff Y=\frac\pi2a_+$.
\end{proof}

\begin{proof}[Proof of Theorem~\ref{thm:kp}]
Let $\Omega=(0,\infty)\times\R^2$.

\textit{The limits.} By Lemmas~\ref{C:lem:uniform} and~\ref{C:lem:square}, Lemma~\ref{C:lem:limits} applies on $\Omega$ with $\mathsf L=8\partial_r\partial_t+2\partial_x^2$, $\mathsf P=\frac23\partial_r^4$ and $F=F_0$. It gives the limits \eqref{limits}, that $\overline{\phi^2}=\mathsf LF_0$ is a nonnegative measure, and that $\mathfrak D=\overline{\phi^2}-\bar\phi^2$ is the vague limit of $(\phi_\varepsilon-\bar\phi)^2$. So $\mathfrak D$ is a nonnegative measure, and $\phi_\varepsilon\to\bar\phi$ in $L^2_{\rm loc}(O)$ if $\mathfrak D$ vanishes on an open set $O$.

\textit{The equation.} Let $s_+$ and $V_-$ be as in Proposition~\ref{C:prop:F0}. The function $2\partial_rF_0$ is continuous on $\Omega$ by Proposition~\ref{C:prop:F0}\textup{(i)}, it vanishes for $r>s_++t\|V_-\|_\infty$ by Proposition~\ref{C:prop:F0}\textup{(iii)}, and its derivative in $r$, in the sense of distributions, is the function $\bar\phi\in L^2_{\rm loc}(\Omega)$. So $\bar\phi(t,x,r)=0$ for $r>s_++t\|V_-\|_\infty$, and $2\partial_rF_0(t,x,r)=-\int_r^\infty\bar\phi(t,x,u)\diff u$ for almost every $(t,x)$ and every $r$; that is, $\partial_r^{-1}\bar\phi=2\partial_rF_0$. Therefore, in the sense of distributions,
\[
 \partial_t\bar\phi+\tfrac14\partial_x^2\partial_r^{-1}\bar\phi
 =\tfrac14\partial_r\bigl(8\partial_r\partial_tF_0+2\partial_x^2F_0\bigr)
 =\tfrac14\partial_r\bigl(\bar\phi^2+\mathfrak D\bigr),
\]
which is \eqref{limit-equation}.

\textit{The densities.} We show that $\overline{\phi^2}$ has a density in $L^{3/2}_{\rm loc}(\Omega)$. Since $0\le\mathfrak D\le\overline{\phi^2}$, the same then holds for $\mathfrak D$. Let $P\subset\Omega$ be a closed box, and let $C\ge0$ be a constant for which \eqref{C:eq:semiconcave} holds on $P$. The idea is that, by \eqref{C:eq:semiconcave}, the second derivatives of $F_0$ are measures on the interior of $P$, and the second derivative in every direction of unit length is at most $C$. So in $\overline{\phi^2}=8\partial_t\partial_rF_0+2\partial_x^2F_0$ the last term is at most $2C$. The mixed derivative is, up to sign, an off-diagonal entry of the nonnegative matrix with the entries $C\delta_{ij}-\partial_i\partial_jF_0$, so it is bounded by the geometric mean of the diagonal entries $C-\partial_t^2F_0$ and $C-\partial_r^2F_0=C-\frac12\bar\phi$. Since $\bar\phi^2\le\overline{\phi^2}$, this bounds the density of $\overline{\phi^2}$, where it is large, by the power $\frac23$ of a locally integrable function.

Since $\lvert p'\rvert^2=\lvert p\rvert^2+2p\cdot(p'-p)+\lvert p'-p\rvert^2$, \eqref{C:eq:semiconcave} says that the function $F_0(p)-\frac C2\lvert p\rvert^2$ lies below its tangent planes on $P$. So this function is concave, and its second derivative in every direction $e\in\R^3$ is a nonpositive measure on the interior of $P$: with $\partial_e$ the derivative in the direction $e$, $C\lvert e\rvert^2-\partial_e^2F_0\ge0$. By polarization, all the second derivatives of $F_0$ are signed measures there. For $e=(1,0,0)$, $(0,1,0)$ and $(\theta,0,1)$, $\theta\in\R$, since $\partial_r^2F_0=\frac12\bar\phi$, the nonnegative measures $C\lvert e\rvert^2-\partial_e^2F_0$ are
\begin{equation}\label{C:eq:three-measures}
 \gamma=C-\partial_t^2F_0,\qquad C-\partial_x^2F_0\qquad\text{and}\qquad\theta^2\gamma-2\theta\,\partial_t\partial_rF_0+C-\tfrac12\bar\phi.
\end{equation}
For a signed measure $\nu$ we write $\nu^{\rm s}$ for its singular part with respect to Lebesgue measure and $\nu^{\rm ac}$ for the density of its absolutely continuous part.

We first show that $\overline{\phi^2}$ is absolutely continuous on the interior of $P$. The function $C-\frac12\bar\phi$ is locally integrable, so the singular part of the third measure in \eqref{C:eq:three-measures} is $\theta^2\gamma^{\rm s}-2\theta\,(\partial_t\partial_rF_0)^{\rm s}$, and it is nonnegative. For $\theta>0$ this says that $(\partial_t\partial_rF_0)^{\rm s}\le\frac\theta2\gamma^{\rm s}$, and for $\theta<0$ that $(\partial_t\partial_rF_0)^{\rm s}\ge\frac\theta2\gamma^{\rm s}$; letting $\theta\to0$ gives $(\partial_t\partial_rF_0)^{\rm s}=0$. So the singular part of $\overline{\phi^2}=8\partial_t\partial_rF_0+2C-2(C-\partial_x^2F_0)$ is $-2(C-\partial_x^2F_0)^{\rm s}\le0$. It is also nonnegative, because $\overline{\phi^2}$ is a nonnegative measure, so it vanishes.

Next we bound the density of $\overline{\phi^2}$, which we call $\omega$. Let $\beta=(\partial_t\partial_rF_0)^{\rm ac}$. The same decomposition of $\overline{\phi^2}$ gives $\omega\le2C+8\beta$, because the density of the absolutely continuous part of $C-\partial_x^2F_0$ is nonnegative. The density $\theta^2\gamma^{\rm ac}-2\theta\beta+C-\frac12\bar\phi$ of the absolutely continuous part of the third measure in \eqref{C:eq:three-measures} is nonnegative almost everywhere, for all rational $\theta$ and hence for all real $\theta$. So, almost everywhere,
\[
 \beta^2\le\gamma^{\rm ac}\bigl(C-\tfrac12\bar\phi\bigr)\le\gamma^{\rm ac}\bigl(C+\tfrac12\sqrt\omega\bigr),
\]
where the second inequality is $\bar\phi^2\le\omega$, that is, $\mathfrak D\ge0$. With $\omega\le2C+8\beta$ this gives
\[
 \omega\le2C+8\Bigl\{\gamma^{\rm ac}\bigl(C+\tfrac12\sqrt\omega\bigr)\Bigr\}^{1/2}.
\]
Where $\omega\ge\max(4C,1)$ we have $\frac12\omega\le\omega-2C$ and $C+\frac12\sqrt\omega\le(C+\frac12)\sqrt\omega$, so $\frac12\omega\le8\{(C+\frac12)\gamma^{\rm ac}\}^{1/2}\omega^{1/4}$, that is, $\omega^{3/2}\le256\,(C+\frac12)\,\gamma^{\rm ac}$. Since $\gamma^{\rm ac}$ is locally integrable, $\omega\in L^{3/2}_{\rm loc}$ on the interior of $P$, and hence on $\Omega$. In particular $\bar\phi\in L^3_{\rm loc}(\Omega)$, since $\bar\phi^2\le\omega$.

\textit{The initial data.} By Proposition~\ref{C:prop:F0}\textup{(iv)}, as $t\downarrow0$ the functions $F_0(t,\cdot,\cdot)$ converge locally uniformly on $\R^2$ to the function $\frac12\int_r^\infty(s-r)V(x,s)\diff s$, whose second derivative in $r$ is $\frac12V(x,r)$. So $\bar\phi(t)=2\partial_r^2F_0(t,\cdot,\cdot)\to V$ in $\mathcal D'(\R^2)$.
\end{proof}
\subsection*{Proof of Proposition~\ref{prebreak}}
By a mild solution we mean a solution of the integral equation obtained by variation of constants with the unitary group of Fourier multiplier $\exp(-it\xi_x^2/(4\xi_r))$ and nonlinearity $\tfrac12 v\partial_r v$.

Let $v\in C([0,T];H^3(\R^2))$ be a mild solution of \eqref{KP} with $\varepsilon=0$ and the same initial datum. On every such interval,
\[
 \sup_{0\le t\le T}\|\phi_\varepsilon(t)-v(t)\|_2\le C_{v,T}\varepsilon^2.
\]
In particular $\bar\phi=v$ and $\mathfrak D=0$ on $(0,T)\times\R^2$. To prove the estimate, put $w=\phi_\varepsilon-v$. Apply the inverse transverse group to the difference equation before differentiating the squared norm. The remaining terms are continuous in $L^2$, so unitarity and integration by parts give
\[
 \tfrac12\frac{\diff}{\diff t}\|w\|_2^2
 =\tfrac14\int_{\R^2}(\partial_r v)w^2
   -\tfrac{\varepsilon^2}{12}\int_{\R^2}w\,\partial_r^3v.
\]
Indeed the transport difference is $\tfrac12\partial_r(vw)+\tfrac12w\partial_rw$, and $\int w\partial_r^3w=0$. The estimate follows by Gronwall's inequality since $\partial_r v$ is bounded. Strong convergence also gives convergence of the squares in $L^1$.

For completeness, such an interval exists. Let $P_N$ project onto frequencies of length at most $N$. Use initial datum $P_NV$ and nonlinearity $\tfrac12 P_N(v_N\partial_r v_N)$ in the mild equation. On this subspace the nonlinearity is locally Lipschitz in $H^4$. Commuting derivatives through the group and the projection gives
$\frac{\diff}{\diff t}\|v_N\|_{H^4}^2\le C\|v_N\|_{H^4}^3$:
integrate the term with all derivatives on $\partial_r v_N$ by parts, and in the other products put the factor with at most two derivatives in $L^\infty$. Thus the $H^4$ norms are uniformly bounded for a common positive time. The omitted part of the nonlinearity has $L^2$ norm at most $CN^{-3}$ since the product is bounded in $H^3$. The same difference estimate with these errors gives a Cauchy sequence in $C_tL^2$, hence in $C_tH^3$ by interpolation. Passing to the mild equation gives $v$; the difference estimate also proves uniqueness in this class.

\section{Proofs for nonpositive initial data}\label{A:app:np}
\begingroup\setlength{\emergencystretch}{4em}

We prove Proposition~\ref{A:prop:ll} and Theorem~\ref{A:thm:multisoliton} of Section~\ref{A:ss:np}. First we use positivity of the interaction energy to show that the maximizing $k$-marginal in \eqref{Jspec} is unique. We then approximate the maximum by selecting subsets of sampled states and use the resulting multisolitons to approximate $V$ in $L^2(\R)$. In both results $V\le0$ is bounded and measurable with support in $[s_-,s_+]$, and $M=\|V\|_\infty$.

\subsection{The Lax--Levermore problem}\label{A:app:ll}

For $t\ge0$, $r\in\R$ and a population $0\le\eta\le\sigma_V$ (Definition~\ref{def:spectral-population}), write $\bar\eta(\diff k)=\eta(\diff k,\R)$. In terms of the interaction energy $\lEG(\bar\eta)=\iint G(k,k')\,\bar\eta(\diff k)\bar\eta(\diff k')$ of Appendix~\ref{A:app:energy}, the objective $\cL_{t,r}(\eta)$ in \eqref{Jspec} is
\[
 \cL_{t,r}(\eta)=2\int\Bigl(\theta_V^0(k,s)-rk+\frac t3k^3\Bigr)\,\eta(\diff k,\diff s)-\lEG(\bar\eta),
\]
where $\theta_V^0$ is given by \eqref{phase}, and $\Jspec(t,r;V)=\sup_{0\le\eta\le\sigma_V}\cL_{t,r}(\eta)$.

\begin{proof}[Proof of Proposition~\ref{A:prop:ll}]
\textup{(i)} We first show that the supremum is attained. By \eqref{sigma} and \eqref{A:moments}, $\sigma_V$ has total mass $\pi^{-1}\int_\R\sqrt{-V(s)}\diff s$ and is carried by $[0,\sqrt M]\times[s_-,s_+]$. The populations form a weakly compact set: their masses are uniformly bounded on this compact rectangle, and the inequalities $0\le\int\varphi\diff\eta\le\int\varphi\diff\sigma_V$ for every continuous $\varphi\ge0$ pass to weak limits. The formula $\theta_V^0(k,s)=ks_+-\int_s^{s_+}\sqrt{(k^2+V(u))_+}\diff u$ following \eqref{phase} gives a continuous function of $(k,s)$ on the rectangle, by dominated convergence, including at $k=0$. Hence the linear term of $\cL_{t,r}(\eta)$ is weakly continuous in $\eta$. Extend $G(k,k')=\log((k+k')/|k-k'|)$ to $[0,\infty)^2$ by $G(k,k)=+\infty$ for $k>0$ and $G=0$ on the two axes. The extension is nonnegative and lower semicontinuous.

If finite measures $\mu_j$ converge weakly to $\mu$ and $f\ge0$ is lower semicontinuous, then
\[
 \int f\,\diff\mu\le\liminf_{j\to\infty}\int f\,\diff\mu_j.
\]
This form of the Portmanteau theorem follows by approximating $f$ from below by an increasing sequence of bounded continuous functions and using monotone convergence. If $\eta_j\to\eta$ weakly, then $\bar\eta_j\otimes\bar\eta_j\to\bar\eta\otimes\bar\eta$ weakly. Applying the inequality with $f=G$ gives $\lEG(\bar\eta)\le\liminf_j\lEG(\bar\eta_j)$. Since $\bar\eta\le\bar\sigma_V$ and $G\ge0$, Lemma~\ref{A:lem:available} gives $\lEG(\bar\eta)\le\lEG(\bar\sigma_V)\le(s_+-s_-)\|V\|_1/4$. So $\cL_{t,r}$ is finite and upper semicontinuous on a compact set, and it attains its supremum.

To prove uniqueness of the maximizing $k$-marginal, take two maximizers $\eta,\eta'$. Their average is admissible, and expanding its quadratic energy gives
\[
 \cL_{t,r}\bigl(\tfrac12(\eta+\eta')\bigr)=\tfrac12\cL_{t,r}(\eta)+\tfrac12\cL_{t,r}(\eta')+\tfrac14\lEG(\bar\eta-\bar\eta'),
\]
and maximality bounds the left side by $\Jspec(t,r;V)$, the common value of $\cL_{t,r}(\eta)$ and $\cL_{t,r}(\eta')$. Thus $\lEG(\bar\eta-\bar\eta')\le0$. The signed measure $\bar\eta-\bar\eta'$ is carried by $(0,\sqrt M]$, and $|\bar\eta-\bar\eta'|\le\bar\sigma_V$ since both marginals lie between $0$ and $\bar\sigma_V$. Thus $\lEG(|\bar\eta-\bar\eta'|)<\infty$, and Lemma~\ref{A:lem:energy} gives $\lEG(\bar\eta-\bar\eta')\ge0$. Hence $\lEG(\bar\eta-\bar\eta')=0$, so $\bar\eta=\bar\eta'$ by the equality case of the lemma. Thus all maximizers have the same $k$-marginal $\bar\eta_{t,r}$.

\textup{(ii)} To prove \eqref{A:J-derivative}, first vary $(t,r)$ while keeping $\eta$ fixed. By \eqref{Jspec},
\[
 \cL_{t',r'}(\eta)=\cL_{t,r}(\eta)-2(r'-r)\int k\,\bar\eta(\diff k)+\frac23(t'-t)\int k^3\,\bar\eta(\diff k).
\]
For maximizers $\eta$ at $(t,r)$ and $\eta'$ at $(t',r')$, use $\cL_{t',r'}(\eta)\le\Jspec(t',r';V)$ and $\cL_{t,r}(\eta')\le\Jspec(t,r;V)$ in the preceding identity. With the unique maximizing marginals from part~\textup{(i)}, this gives
\begin{multline}\label{A:envelope}
 -2(r'-r)\int k\,\bar\eta_{t,r}(\diff k)+\frac23(t'-t)\int k^3\,\bar\eta_{t,r}(\diff k)\le\Jspec(t',r';V)-\Jspec(t,r;V)\\
 \le-2(r'-r)\int k\,\bar\eta_{t',r'}(\diff k)+\frac23(t'-t)\int k^3\,\bar\eta_{t',r'}(\diff k).
\end{multline}
Using $\bar\eta_{t,r}\le\bar\sigma_V$ and the moments in \eqref{A:moments}, we obtain from \eqref{A:envelope} the bound
\[
 |\Jspec(t',r';V)-\Jspec(t,r;V)|
 \le\tfrac12\|V\|_1|r'-r|+\tfrac18\|V\|_2^2|t'-t|.
\] Next we show that $(t,r)\mapsto\bar\eta_{t,r}$ is weakly continuous. Let $(t_n,r_n)\to(t,r)$, and let $\eta_n$ be maximizers at $(t_n,r_n)$. By compactness, every subsequence of $(\eta_n)$ has a further subsequence converging weakly to a population $\eta$. Along this further subsequence the linear term in \eqref{Jspec} converges by weak convergence and uniform convergence of its integrand on the rectangle. By lower semicontinuity of $\lEG$ and continuity of $\Jspec$, $\cL_{t,r}(\eta)\ge\limsup_n\cL_{t_n,r_n}(\eta_n)=\Jspec(t,r;V)$. So $\eta$ is a maximizer at $(t,r)$, and $\bar\eta=\bar\eta_{t,r}$ by \textup{(i)}. Every subsequence of $\bar\eta_{t_n,r_n}$ thus has a further subsequence with limit $\bar\eta_{t,r}$, proving weak continuity. The integrals of $k$ and of $k^3$ are weakly continuous on the measures on $[0,\sqrt M]$, so taking $t'=t$ and letting $r'\to r$ in the difference quotient of \eqref{A:envelope} gives the first formula in \eqref{A:J-derivative}. Taking $r'=r$ and letting $t'\to t$ with $t'\ge0$ gives the second, with a right derivative at $t=0$. Both derivatives are continuous by weak continuity of the marginals.

\textup{(iii)} To evaluate the maximum at $t=0$, take $\eta_r=\mathbf 1_{\{s\ge r\}}\sigma_V$. By \eqref{sigma}, $\eta_r=\sigma_{V\mathbf 1_{[r,\infty)}}$. Applying \eqref{A:capacity-potential} with $V\mathbf 1_{[r,\infty)}$ in place of $V$ gives, by \eqref{phase}, for $k>0$,
\[
 \int G(k,\lambda)\,\bar\eta_r(\diff\lambda)=\int_r^\infty\Bigl(k-\sqrt{(k^2+V(s))_+}\Bigr)\diff s=\theta_V^0(k,r)-kr.
\]
For any population $\eta$, the preceding identity gives the mixed term in the expansion of $-\lEG(\bar\eta)$ about $\bar\eta_r$:
\[
 -2\lEG(\bar\eta_r,\bar\eta-\bar\eta_r)
 =-2\int\theta_V^0(k,r)\,(\bar\eta-\bar\eta_r)(\diff k)
   +2r\int k\,(\bar\eta-\bar\eta_r)(\diff k).
\]
The last term cancels $-2r\int k\,(\bar\eta-\bar\eta_r)(\diff k)$ from the linear part of \eqref{Jspec}. Thus
\[
 \cL_{0,r}(\eta)-\cL_{0,r}(\eta_r)=2\int\bigl(\theta_V^0(k,s)-\theta_V^0(k,r)\bigr)\,(\eta-\eta_r)(\diff k,\diff s)-\lEG(\bar\eta-\bar\eta_r).
\]
By \eqref{phase}, $\theta_V^0(k,\cdot)$ is absolutely continuous on bounded intervals with derivative $\sqrt{(k^2+V(s))_+}\ge0$ almost everywhere, hence is nondecreasing. On $\{s\ge r\}$ we have $\theta_V^0(k,s)\ge\theta_V^0(k,r)$ and $\eta-\eta_r\le0$; on $\{s<r\}$ both inequalities reverse. Thus the integral is nonpositive, while $\lEG(\bar\eta-\bar\eta_r)\ge0$ by Lemma~\ref{A:lem:energy} as in part~\textup{(i)}. So $\eta_r$ is a maximizer at $(0,r)$, and $\bar\eta_{0,r}=\bar\eta_r$. By \eqref{A:J-derivative} and \eqref{A:moments} for $V\mathbf 1_{[r,\infty)}$,
\[
 \partial_r\Jspec(0,r;V)=-2\int k\,\bar\eta_r(\diff k)=\frac12\int_r^\infty V(s)\diff s,
\]
which is the derivative of $-\frac12\int_r^\infty(s-r)V(s)\diff s$. For $r\ge s_+$ this integral vanishes and $\eta_r=0$, so $\Jspec(0,r;V)=\cL_{0,r}(0)=0$. This fixes the integration constant and gives $\Jspec(0,r;V)=-\frac12\partial_r^{-2}V(r)$.
\end{proof}

\subsection{Multisolitons}\label{A:app:multisoliton}

To deduce $L^2$ convergence in Theorem~\ref{A:thm:multisoliton} from convergence of $\varepsilon^2\log\tau_\varepsilon$, we will need the norm of a multisoliton initial profile. We compute it together with the free energy used in \eqref{A:soliton-F}. For $V\in\Sexp$ and $t>0$, Proposition~\ref{C:prop:representation} in Appendix~\ref{C:app:kdv} gives finiteness of $F_\varepsilon(t,r;V)=F_\varepsilon(V_{t,r})$ in \eqref{free-energy}, where $V_{t,r}(y,z)=V(r+y^2/t-z)$.

\begin{lemma}\label{A:lem:soliton}
Let $\varepsilon>0$ and $n\ge1$, let $k_1,\dots,k_n>0$ be distinct and $\theta^0_1,\dots,\theta^0_n$ real, let $\tau$ be the multisoliton function \eqref{tau} with these parameters, and in this lemma write $V=-2\varepsilon^2\partial_r^2\log\tau(0,\cdot)$ for its initial profile. Then $V\in\Sexp$, and for $t>0$ and $r\in\R$,
\begin{equation}\label{A:soliton-identities}
 F_\varepsilon(t,r;V)=-\varepsilon^2\log\tau(t,r),\qquad\tfrac12\partial_r^{-2}V(r)=-\varepsilon^2\log\tau(0,r),\qquad\|V\|_2^2=\frac{16}3\,\varepsilon\sum_{i=1}^nk_i^3.
\end{equation}
\end{lemma}

\begin{proof}
Let $\phi=-2\varepsilon^2\partial_r^2\log\tau$. We use the asymptotics of $\log\tau$ at both ends of the real line to verify $V\in\Sexp$ and to compute the first moment of $\phi(t,\cdot)$. Fix $\varepsilon$, the $k_i$ and the $\theta_i^0$, and let $t$ range over a bounded interval. In \eqref{tau-subsets} the empty set contributes $1$. Each nonempty $\Lambda$ contributes a bounded coefficient times $\exp\{-2r\sum_{i\in\Lambda}k_i/\varepsilon\}$. Hence $\tau-1$ and all its fixed-order $r$-derivatives are $O(e^{-2r\min_i k_i/\varepsilon})$ as $r\to+\infty$. So $\log\tau$ and its derivatives in $r$ tend to $0$ exponentially fast as $r\to+\infty$. As $r\to-\infty$, divide \eqref{tau-subsets} by the term with $\Lambda=\{1,\dots,n\}$. Each other term of the quotient is $O(e^{2r\min_i k_i/\varepsilon})$, with the same bound after any fixed number of derivatives in $r$. Taking logarithms gives
\begin{equation}\label{A:left-asymptotics}
 \log\tau(t,r)+\frac{2r}\varepsilon\sum_{i=1}^nk_i\to c(t)=\frac2\varepsilon\sum_{i=1}^n\Bigl(\theta^0_i+\frac t3k_i^3\Bigr)-2\sum_{i<l}G(k_i,k_l)
\end{equation}
with error $O(e^{2r\min_i k_i/\varepsilon})$ as $r\to-\infty$, also after differentiation in $r$, locally uniformly in $t$. Hence $\phi(t,\cdot)$ is a Schwartz function that decays exponentially at $\pm\infty$ with its derivatives, locally uniformly in $t$, and $V=\phi(0,\cdot)\in\Sexp$.

For $t\ge0$, integrate $(u-r)\partial_u^2\log\tau(t,u)$ over $u\ge r$. The boundary terms at $+\infty$ vanish by exponential decay, so the integral equals $\log\tau(t,r)$. Thus $\frac12\partial_r^{-2}\phi(t,\cdot)(r)=-\varepsilon^2\log\tau(t,r)$, which gives the second identity in \eqref{A:soliton-identities} at $t=0$. By the multisoliton formula following \eqref{tau}, $\phi$ solves \eqref{kdv} with initial data $V$. The solution $\phi_\varepsilon(t,r;V)$ of \eqref{kdv} with these Schwartz data is smooth, Schwartz in $r$ and has bounded $r$-derivatives on $[0,T]\times\R$ for each $T<\infty$, as recalled in Appendix~\ref{C:app:kdv}. To prove uniqueness, set $w=\phi-\phi_\varepsilon(\cdot\,;V)$. Subtracting the two equations gives
\[
 \partial_t w=\tfrac14\partial_r((\phi+\phi_\varepsilon)w)-\tfrac{\varepsilon^2}{12}\partial_r^3w.
\]
Multiply by $2w$ and integrate by parts in $r$. Since $\int w\partial_r^3w\diff r=0$, we obtain $\frac{\diff}{\diff t}\int w^2\diff r=\frac14\int\partial_r\bigl(\phi+\phi_\varepsilon(\cdot\,;V)\bigr)\,w^2\diff r$ and $w(0)=0$, so $w=0$ by Gronwall's inequality. Therefore $F_\varepsilon(t,r;V)=\frac12\partial_r^{-2}\phi(t,\cdot)(r)=-\varepsilon^2\log\tau(t,r)$, by \eqref{C:eq:representation}.

To compute $\|V\|_2^2$, we derive the evolution of the first moment $\int r\,\phi(t,r)\diff r$. Two integrations by parts give $\int r\,\phi(t,r)\diff r=-2\varepsilon^2c(t)$: with $g=\log\tau(t,\cdot)$, the integral of $r\,\partial_r^2g$ over $[-L,L]$ is $L\,\partial_rg(L)-g(L)+L\,\partial_rg(-L)+g(-L)$, where the two terms at $L$ vanish as $L\to\infty$. At $-L$, \eqref{A:left-asymptotics} gives $L\partial_rg(-L)+g(-L)\to c(t)$, since the linear terms $-2L\sum_i k_i/\varepsilon$ and $2L\sum_i k_i/\varepsilon$ cancel. The exponential decay of $\phi$ and its $r$-derivatives, locally uniformly in $t$, gives the same decay of $\partial_t\phi$ by \eqref{kdv}. Differentiating under the integral and substituting \eqref{kdv} gives
\[
 \frac{\diff}{\diff t}\int_\R r\,\phi(t,r)\diff r
 =\frac12\int_\R r\phi\partial_r\phi\diff r
  -\frac{\varepsilon^2}{12}\int_\R r\partial_r^3\phi\diff r
 =-\frac14\int_\R\phi(t,r)^2\diff r,
\]
where $\int_\R r\partial_r^3\phi\diff r=0$ by integration by parts. Combining the two expressions for the first moment gives $\|\phi(t)\|_2^2=8\varepsilon^2c'(t)=\frac{16}3\varepsilon\sum_i k_i^3$ by \eqref{A:left-asymptotics}. Evaluating at $t=0$ proves the third identity in \eqref{A:soliton-identities}.
\end{proof}

\begin{proof}[Proof of Theorem~\ref{A:thm:multisoliton}]
Return to the potential $V$ of Theorem~\ref{A:thm:multisoliton}. To approximate $\sigma_V$ by a sum of point masses of size $\varepsilon$, set
\[
 |\sigma_V|=\sigma_V((0,\infty)\times\R)=\pi^{-1}\int_\R\sqrt{-V(s)}\diff s
\]
by \eqref{A:moments}. Since $V$ is bounded, compactly supported and nonzero on a set of positive measure, $0<|\sigma_V|<\infty$.  Sample the states $(k_i,s_i)_{i\ge1}$ independently with common law $\sigma_V/\lvert\sigma_V\rvert$. By \eqref{sigma}, the $k$-marginal of the sampling law has a density on $(0,\sqrt M]$, so almost surely all $k_i>0$ are distinct. With $n_\varepsilon=\lfloor|\sigma_V|/\varepsilon\rfloor$ we have $\varepsilon n_\varepsilon\to|\sigma_V|$ and $n_\varepsilon\to\infty$. The strong law of large numbers applied to a countable dense family of continuous test functions on the compact rectangle gives, almost surely,
\begin{equation}\label{A:sample-limit}
 \varepsilon\sum_{i\le n_\varepsilon}\delta_{(k_i,s_i)}\to\sigma_V\qquad\text{weakly, as measures on }[0,\sqrt M]\times[s_-,s_+].
\end{equation}

Fix $t\ge0$ and $r\in\R$. For $\Lambda\subset\{1,\dots,n_\varepsilon\}$ let $\eta^\varepsilon_\Lambda=\varepsilon\sum_{i\in\Lambda}\delta_{(k_i,s_i)}$ and $\bar\eta^\varepsilon_\Lambda=\varepsilon\sum_{i\in\Lambda}\delta_{k_i}$. With $\theta_i^0=\theta_V^0(k_i,s_i)$ in \eqref{tau}, the exponent of the $\Lambda$ term in \eqref{tau-subsets} is $\varepsilon^{-2}\cL_\varepsilon(\Lambda)$, where by \eqref{A:L-eps}
\[
 \cL_\varepsilon(\Lambda)=2\int (\theta_V^0(k,s)-rk+tk^3/3)\,\eta^\varepsilon_\Lambda(\diff k,\diff s)
 -\varepsilon^2\sum_{\substack{i,l\in\Lambda\\i\ne l}}G(k_i,k_l).
\] Since $\varepsilon^2n_\varepsilon\log2\to0$, \eqref{A:max-subsets} reduces the first limit in \eqref{A:multisoliton-limit} to proving $\max_\Lambda\cL_\varepsilon(\Lambda)\to\Jspec(t,r;V)$.

\textit{Upper bound.} We show that $\limsup_{\varepsilon\to0}\max_\Lambda\cL_\varepsilon(\Lambda)\le\Jspec(t,r;V)$. Work on the event in \eqref{A:sample-limit}. For maximizers $\Lambda_\varepsilon$ of \eqref{A:L-eps}, choose a sequence $\varepsilon\to0$ along which the maxima approach their limit superior. The measures $\eta^\varepsilon_{\Lambda_\varepsilon}$ have uniformly bounded total mass by \eqref{A:sample-limit}, and are supported on the compact rectangle. Passing to a subsequence gives a weak limit $\eta$. Testing $\eta^\varepsilon_{\Lambda_\varepsilon}\le\varepsilon\sum_{i\le n_\varepsilon}\delta_{(k_i,s_i)}$ against continuous nonnegative functions and using \eqref{A:sample-limit} gives $0\le\eta\le\sigma_V$. The integral of $2(\theta_V^0(k,s)-rk+tk^3/3)$ against $\eta^\varepsilon_{\Lambda_\varepsilon}$ converges to its integral against $\eta$ by weak convergence. To control the nonnegative interaction sum subtracted in \eqref{A:L-eps}, let $a>0$, and let $G$ be extended to $[0,\infty)^2$ as in the proof of Proposition~\ref{A:prop:ll}. For $\Lambda=\Lambda_\varepsilon$ the diagonal in the integral below contributes exactly $a\varepsilon^2|\Lambda|$, since the $k_i$ are positive and distinct. Thus
\[
 \varepsilon^2\sum_{\substack{i,l\in\Lambda\\ i\ne l}}G(k_i,k_l)\ge\iint\min(G,a)\diff\bar\eta^\varepsilon_\Lambda\diff\bar\eta^\varepsilon_\Lambda-a\,\varepsilon^2n_\varepsilon.
\]
With $\Lambda=\Lambda_\varepsilon$, the product measures in this integral converge weakly to $\bar\eta\otimes\bar\eta$. For fixed $a$, $a\varepsilon^2n_\varepsilon\to0$, so the weak convergence inequality in the proof of Proposition~\ref{A:prop:ll}\textup{(i)}, applied to the lower semicontinuous function $\min(G,a)$, gives
\[
 \liminf_{\varepsilon\to0}\varepsilon^2
 \sum_{\substack{i,l\in\Lambda_\varepsilon\\i\ne l}}G(k_i,k_l)
 \ge\iint\min(G,a)\,\diff\bar\eta\,\diff\bar\eta
 \ \xrightarrow[a\to\infty]{}\ \lEG(\bar\eta)
\]
along the chosen subsequence, by monotone convergence. Subtracting the interaction in \eqref{A:L-eps} therefore gives $\limsup_{\varepsilon\to0}\max_\Lambda\cL_\varepsilon(\Lambda)\le\cL_{t,r}(\eta)\le\Jspec(t,r;V)$.

\textit{Lower bound.} Next we show that $\liminf_{\varepsilon\to0}\max_\Lambda\cL_\varepsilon(\Lambda)\ge\Jspec(t,r;V)$ almost surely. Choose a maximizer $\eta$ of \eqref{Jspec} by Proposition~\ref{A:prop:ll}\textup{(i)}. Let $n$ be a Borel version of the occupation fraction $\diff\eta/\diff\sigma_V$ with values in $[0,1]$ (Definition~\ref{def:spectral-population}).  To realize this population, take independent uniform points $u_i$ on $[0,1]$, independent of the entire sample of states. Let $\Lambda_\varepsilon$ be the set of the $i\le n_\varepsilon$ with $u_i\le n(k_i,s_i)$. Conditional on $(k_i,s_i)$, the probability that $i\in\Lambda_\varepsilon$ is $n(k_i,s_i)$ for $i\le n_\varepsilon$. Since $n\,\sigma_V=\eta$ and $\varepsilon n_\varepsilon\to|\sigma_V|$, the strong law gives, almost surely,
\[
 2\varepsilon\sum_{i\in\Lambda_\varepsilon}
 \bigl(\theta_V^0(k_i,s_i)-rk_i+tk_i^3/3\bigr)
 \longrightarrow 2\int\bigl(\theta_V^0(k,s)-rk+tk^3/3\bigr)\,\eta(\diff k,\diff s).
\] For the interaction sum, divide $\varepsilon^2\sum_{\substack{i,l\in\Lambda_\varepsilon\\i\ne l}}G(k_i,k_l)$ by $\varepsilon^2n_\varepsilon(n_\varepsilon-1)$. This gives the average over all ordered pairs of distinct indices among the first $n_\varepsilon$ triples $(k_i,s_i,u_i)$ of the symmetric kernel
\[
 G(k,k')\,\mathbf 1\{u\le n(k,s)\}\,\mathbf 1\{u'\le n(k',s')\}.
\]
Set the kernel to zero on the null set $k=k'$. Integrating over the two independent uniform points $u,u'$ gives the factor $n(k,s)n(k',s')$, so the kernel has mean $\lEG(\bar\eta)/|\sigma_V|^2\le\lEG(\bar\sigma_V)/|\sigma_V|^2<\infty$ by Lemma~\ref{A:lem:available}. By the strong law for U-statistics \cite{Hoeffding1961}, the average of an integrable symmetric kernel over pairs of distinct indices in an i.i.d.\ sample converges almost surely to its mean. Applying this to the triples and using $\varepsilon^2n_\varepsilon(n_\varepsilon-1)\to|\sigma_V|^2$, we obtain almost surely
\[
 \varepsilon^2\sum_{\substack{i,l\in\Lambda_\varepsilon\\i\ne l}}G(k_i,k_l)
 \longrightarrow\lEG(\bar\eta),
\] and $\cL_\varepsilon(\Lambda_\varepsilon)\to\cL_{t,r}(\eta)=\Jspec(t,r;V)$ almost surely. Since $\max_\Lambda\cL_\varepsilon(\Lambda)\ge\cL_\varepsilon(\Lambda_\varepsilon)$, this proves the lower bound. For each rational pair $(t,r)$ with $t\ge0$, choose a maximizer of \eqref{Jspec} and use the same sample of triples. Intersect the probability-one events of convergence for these pairs with the event that \eqref{A:sample-limit} holds and the $k_i$ are positive and distinct. This countable intersection has probability one. Fix a realization of the triples in it. Its states $(k_i,s_i)$ give $\varepsilon^2\log\tau_\varepsilon(t,r)\to\Jspec(t,r;V)$ at every such pair by \eqref{A:max-subsets}.

To extend this convergence uniformly to compact sets, we bound the derivatives independently of $\varepsilon$. As a function of $(t,r)$, each $\cL_\varepsilon(\Lambda)$ is affine, with $\partial_r\cL_\varepsilon(\Lambda)=-2\varepsilon\sum_{i\in\Lambda}k_i$ and $\partial_t\cL_\varepsilon(\Lambda)=\frac23\varepsilon\sum_{i\in\Lambda}k_i^3$. For $b\in\{t,r\}$, differentiating the sum in \eqref{tau-subsets} gives
\[
 \partial_b(\varepsilon^2\log\tau_\varepsilon)
 =\sum_\Lambda\frac{\exp\{\varepsilon^{-2}\cL_\varepsilon(\Lambda)\}}{\tau_\varepsilon}
 \,\partial_b\cL_\varepsilon(\Lambda).
\]
The weights sum to $1$ and $k_i>0$, so
\[
 \lvert\partial_r\,\varepsilon^2\log\tau_\varepsilon\rvert\le2\varepsilon\sum_{i\le n_\varepsilon}k_i,\qquad0\le\partial_t\,\varepsilon^2\log\tau_\varepsilon\le\frac23\varepsilon\sum_{i\le n_\varepsilon}k_i^3,
\]
and by \eqref{A:sample-limit} and \eqref{A:moments} the right sides tend to $\frac12\|V\|_1$ and $\frac18\|V\|_2^2$. By \eqref{A:J-derivative} and $\bar\eta_{t,r}\le\bar\sigma_V$, the corresponding bounds for $|\partial_r\Jspec(t,r;V)|$ and $\partial_t\Jspec(t,r;V)$ are $\frac12\|V\|_1$ and $\frac18\|V\|_2^2$. So the functions $\varepsilon^2\log\tau_\varepsilon-\Jspec(\cdot,\cdot\,;V)$ are Lipschitz, uniformly for small $\varepsilon$, and they tend to $0$ on a dense set. Hence they tend to $0$ uniformly on the compact subsets of $[0,\infty)\times\R$.

Finally, to prove $V_\varepsilon\to V$ in $L^2(\R)$, we use the limit of $\varepsilon^2\log\tau_\varepsilon$ at $t=0$ and the norm identity \eqref{A:soliton-identities}. By the uniform convergence on compact sets and Proposition~\ref{A:prop:ll}\textup{(iii)}, $\varepsilon^2\log\tau_\varepsilon(0,\cdot)\to-\frac12\partial_r^{-2}V$ locally uniformly. Testing $V_\varepsilon=-2\partial_r^2(\varepsilon^2\log\tau_\varepsilon(0,\cdot))$ against $\varphi\in C_c^\infty(\R)$ and integrating by parts twice gives
\[
 \int_\R V_\varepsilon\varphi\diff r\to\int_\R (\partial_r^{-2}V)\varphi''\diff r=\int_\R V\varphi\diff r.
\] By Lemma~\ref{A:lem:soliton}, \eqref{A:sample-limit} and \eqref{A:moments},
\[
 \|V_\varepsilon\|_2^2=\frac{16}3\,\varepsilon\sum_{i\le n_\varepsilon}k_i^3\to\frac{16}3\int k^3\,\bar\sigma_V(\diff k)=\|V\|_2^2.
\]
The norms $\|V_\varepsilon\|_2$ are therefore bounded. By density of $C_c^\infty(\R)$ in $L^2(\R)$, distributional convergence implies weak convergence in $L^2(\R)$. Convergence of the norms then gives $\|V_\varepsilon-V\|_2\to0$.
\end{proof}

\par\endgroup
\section{The free energy for the Korteweg--de Vries equation}\label{C:app:kdv}

This appendix proves that, for bounded data $V$ with compact support, the solution of \eqref{kdv}\ in $L^2(\R)$ is $2\partial_r^2F_\varepsilon(t,\cdot\,;V)$, as stated in Section~\ref{sec:intro-kdv}, and it bounds $F_\varepsilon(t,r;V)$ and its dependence on $V$ uniformly in $\varepsilon\le1$ (Proposition~\ref{C:prop:bounded-data}). Its results are used in Section~\ref{A:ss:np} and in Appendices~\ref{A:app:np} and~\ref{C:app:kdv-limit}. For Schwartz data that decay exponentially as $r\to+\infty$, together with their derivatives, the representation of \cite{\QR} gives $F_\varepsilon(t,r;V)=\frac12\partial_r^{-2}\phi_\varepsilon(t;V)(r)$ (Proposition~\ref{C:prop:representation}). By \eqref{kdv}, $F_\varepsilon$ then solves a linear Airy equation with a source, and the absolute value of the source is at most $\frac18\|V\|_2^2$, because the solution conserves its norm in $L^2(\R)$. So Duhamel's formula bounds the difference between the mean of $\langle V_{t,r},\rho_\varepsilon\rangle$ and $F_\varepsilon(t,r;V)$ by a constant times $t\,\|V\|_2^2$, uniformly in $\varepsilon$ and $r$ (Proposition~\ref{C:prop:duhamel}). This difference is convex in $V$, so the bound makes it Lipschitz continuous on bounded sets of $L^2(\R)$ (Proposition~\ref{C:prop:lipschitz}), and this carries the results over to bounded data with compact support.

Throughout this appendix $\varepsilon>0$, and $\partial_r^{-2}h(r)=\int_r^\infty(u-r)\,h(u)\diff u$, the square of the operator $\partial_r^{-1}$ of \eqref{KP}. For real $V\in L^2(\R)$ we write $\phi_\varepsilon(t;V)$, or $\phi_\varepsilon(t,r;V)$, for the solution of \eqref{kdv}. It exists for all $t\ge0$ and depends continuously on $V$ as a map from $L^2(\R)$ to $C([0,T];L^2(\R))$ for every $T$. If $V$ is a Schwartz function, then $\phi_\varepsilon(t;V)$ is a Schwartz function of $r$, smooth in $(t,r)$, and it is continuous in $t$ with values in every Sobolev space $H^s(\R)$, so that its derivatives in $r$ are bounded on $[0,T]\times\R$ \cite[Corollary~5.3 and Section~1]{KillipVisanKdV}; the equation there becomes \eqref{kdv}\ after a change of scale. The norm $\|\phi_\varepsilon(t;V)\|_2$ does not depend on $t$: for Schwartz functions $V$ this is an integration by parts in \eqref{kdv}, and it extends to all $V$ by the continuity in $V$. Let $\Sexp$ be the space of real Schwartz functions $V$ on $\R$ for which there is $\delta>0$ such that $e^{\delta r}\partial_r^{k}V(r)$ is bounded on $[0,\infty)$ for every $k\ge0$, and for $V\in\Sexp$ let $F_\varepsilon(t,r;V)=F_\varepsilon(V_{t,r})$.

\begin{proposition}\label{C:prop:representation}
Let $V\in\Sexp$, $t>0$ and $r\in\R$. Then the expectation $\E\exp\{-\varepsilon^{-2}\langle V_{t,r},\rho_\varepsilon\rangle\}$ is finite and positive, and
\begin{equation}\label{C:eq:representation}
 F_\varepsilon(t,r;V)=\tfrac12\,\partial_r^{-2}\phi_\varepsilon(t;V)(r).
\end{equation}
\end{proposition}

Proposition~\ref{C:prop:representation} is \cite[Theorem~3.13(ii)]{\QR} for solutions that do not depend on $x$. The main hypothesis of that theorem is that the solution and its first three derivatives in $r$ decay exponentially as $r\to+\infty$, uniformly for $t$ in bounded intervals. For data in $\Sexp$ we prove this decay in the next lemma, by the exponentially weighted energy estimate of Kato \cite{Kato83}. In it, and below, $e^{-\varepsilon^2t\partial_r^3/12}V$ is the solution of the linear equation $\partial_t\phi+\frac{\varepsilon^2}{12}\partial_r^3\phi=0$ with the initial data $V$.

\begin{lemma}\label{C:lem:decay}
Let $V\in\Sexp$ and $T>0$. Then there are $\delta>0$ and $C<\infty$ such that, for $0\le t\le T$, $r\in\R$ and $k\le3$, $\lvert\partial_r^k\phi_\varepsilon(t,r;V)\rvert\le Ce^{-\delta r_+}$. The same holds for $e^{-\varepsilon^2t\partial_r^3/12}V$ in place of $\phi_\varepsilon(t;V)$.
\end{lemma}

\begin{proof}
Let $\phi=\phi_\varepsilon(\cdot\,;V)$. Choose $\delta>0$ such that $e^{\delta r}\partial_r^{k}V\in L^2(\R)$ for $k\le4$, and for $N\ge1$ let $w_N(r)=e^{2\delta r}/(1+e^{2\delta(r-N)})$. The weight $w_N$ is bounded with its derivatives, it increases to $e^{2\delta r}$ as $N\to\infty$, and $0\le w_N'\le2\delta w_N$ and $\lvert w_N'''\rvert\le8\delta^3w_N$. For $k\le4$, \eqref{kdv}\ and integrations by parts give
\[
 \frac{\diff}{\diff t}\int_\R w_N\,(\partial_r^k\phi)^2\diff r=-\frac{\varepsilon^2}4\int_\R w_N'\,(\partial_r^{k+1}\phi)^2\diff r+\frac{\varepsilon^2}{12}\int_\R w_N'''\,(\partial_r^k\phi)^2\diff r+\int_\R w_N\,\partial_r^k\phi\;\partial_r^k(\phi\,\partial_r\phi)\diff r.
\]
The first term on the right is nonpositive. The functions $\partial_r^j\phi$, $j\le4$, are bounded on $[0,T]\times\R$. So the other two terms are at most a constant, which does not depend on $N$, times $E_N(t)=\sum_{k\le4}\int_\R w_N(\partial_r^k\phi)^2\diff r$; in the last term, the part of $\partial_r^k(\phi\,\partial_r\phi)$ with $\partial_r^{k+1}\phi$ is integrated by parts once more. By Gronwall's inequality and monotone convergence in $N$, the norms $\|e^{\delta r}\partial_r^k\phi(t)\|_2$, $k\le4$, are bounded on $[0,T]$. For $k\le3$, the inequality $g(r)^2\le2\|g\|_2\|\partial_rg\|_2$ for $g=e^{\delta r}\partial_r^k\phi(t)$ then bounds $e^{\delta r}\lvert\partial_r^k\phi(t,r)\rvert$, and with the bound on $\partial_r^k\phi$ itself this proves the lemma for $\phi_\varepsilon(t;V)$. The same argument, without the nonlinear term, applies to $e^{-\varepsilon^2t\partial_r^3/12}V$.
\end{proof}

\begin{proof}[Proof of Proposition~\ref{C:prop:representation}]
We first reduce to $\varepsilon=1$. Let $V^\varepsilon=V(\varepsilon\,\cdot)$. By the substitution in the proof of Lemma~\ref{C:lem:square}, $F_\varepsilon(t,r;V)=\varepsilon^2F_1(t/\varepsilon,r/\varepsilon;V^\varepsilon)$. By \eqref{kdv}, $\phi_\varepsilon(t,r;V)=\phi_1(t/\varepsilon,r/\varepsilon;V^\varepsilon)$, so that $\partial_r^{-2}\phi_\varepsilon(t;V)(r)=\varepsilon^2\,\partial_r^{-2}\phi_1(t/\varepsilon;V^\varepsilon)(r/\varepsilon)$. So \eqref{C:eq:representation} follows from the same identity for $\varepsilon=1$ and the data $V^\varepsilon$, which belong to $\Sexp$.

Let $\varepsilon=1$. The function $\phi(t,x,r)=\phi_1(t,r;V)$ solves the equation in \eqref{KP}, and by \cite[Theorem~3.13(ii)]{\QR}, for the initial potential $V$ independent of $x$, the expectation $\E\exp\{-\langle V_{t,x,r},\rho_1\rangle\}$ is finite and equal to $\exp\{-\frac12\partial_r^{-2}\phi(t,x,\cdot)(r)\}$. At $x=0$, where $V_{t,0,r}=V_{t,r}$, this is the proposition. The theorem applies because $\phi$ is smooth and bounded, $\phi(t)\to V$ uniformly as $t\downarrow0$, and, by Lemma~\ref{C:lem:decay}, $\phi$ and its first three derivatives in $r$ are at most $Ce^{-\delta r}$ in absolute value for $t$ in bounded intervals.
\end{proof}

For $V\in\Sexp$, the function $F_\varepsilon(t,r)=F_\varepsilon(t,r;V)$ satisfies, on $(0,\infty)\times\R$,
\begin{equation}\label{C:eq:F-equation}
 \partial_tF_\varepsilon+\frac{\varepsilon^2}{12}\partial_r^3F_\varepsilon=-\frac18\int_r^\infty\phi_\varepsilon(t,u;V)^2\diff u.
\end{equation}
Indeed, by Lemma~\ref{C:lem:decay}, $\phi=\phi_\varepsilon(\cdot\,;V)$ and its first three derivatives in $r$ decay exponentially as $r\to+\infty$, uniformly for $t$ in bounded intervals. So $\frac12\partial_r^{-2}$ can be applied to each term of \eqref{kdv}, written as $\partial_t\phi=\frac14\partial_r(\phi^2)-\frac{\varepsilon^2}{12}\partial_r^3\phi$, and $\partial_r^{-2}\partial_r(\phi^2)=\partial_r^{-1}(\phi^2)$ and $\partial_r^{-2}\partial_r^3\phi=\partial_r\phi$, which is $2\partial_r^3F_\varepsilon$ by \eqref{C:eq:representation}.

By \eqref{C:eq:F-equation}, $F_\varepsilon$ differs by a Duhamel integral of the source from the solution $\frac12\partial_r^{-2}(e^{-\varepsilon^2t\partial_r^3/12}V)$ of the linear equation with the same initial value. For the data $\lambda V$ the source is of order $\lambda^2$, so this solution is the derivative of $F_\varepsilon(t,r;\lambda V)$ in $\lambda$ at $\lambda=0$, which is the mean of $\langle V_{t,r},\rho_\varepsilon\rangle$.

\begin{proposition}\label{C:prop:duhamel}
Let $V\in\Sexp$, $t>0$ and $r\in\R$. Then
\begin{equation}\label{C:eq:mean}
 \E\langle V_{t,r},\rho_\varepsilon\rangle=\tfrac12\,\partial_r^{-2}\bigl(e^{-\varepsilon^2t\partial_r^3/12}V\bigr)(r)
\end{equation}
and
\begin{equation}\label{C:eq:duhamel}
 \E\langle V_{t,r},\rho_\varepsilon\rangle-F_\varepsilon(t,r;V)=\frac18\int_0^t\!\!\int_\R\Bigl(\int_{(r-u)/(\varepsilon^2(t-t')/4)^{1/3}}^\infty\Ai(w)\diff w\Bigr)\,\phi_\varepsilon(t',u;V)^2\diff u\,\diff t'.
\end{equation}
\end{proposition}

\begin{proof}
We first prove \eqref{C:eq:duhamel} with the right side of \eqref{C:eq:mean} in place of $\E\langle V_{t,r},\rho_\varepsilon\rangle$. By \eqref{C:eq:representation}, the left side of \eqref{C:eq:duhamel} is then  $\frac12\partial_r^{-2}\bigl(e^{-\varepsilon^2t\partial_r^3/12}V-\phi_\varepsilon(t;V)\bigr)(r)$. Both sides tend to zero as $r\to+\infty$, the left by Lemma~\ref{C:lem:decay} and the right by dominated convergence, because the inner integral in \eqref{C:eq:duhamel} tends to $0$ as its lower limit tends to $+\infty$, and it is a bounded function of this limit, since $\int_0^\infty\Ai$ and $\int_{-\infty}^0\Ai$ converge \cite[Eq.~9.10.11]{DLMF}.  It suffices to equate the second derivatives in $r$, since the difference is then affine. The solution operator of the linear equation over a time $\tau$ is the convolution with $a^{-1}\Ai(\cdot/a)$, $a=(\varepsilon^2\tau/4)^{1/3}$, and the derivative in $r$ of $\int_{(r-u)/a}^\infty\Ai(w)\diff w$ is $-a^{-1}\Ai((r-u)/a)$.  The second derivative of the integral is
\[
 -\frac18\int_0^te^{-\varepsilon^2(t-t')\partial_r^3/12}\,\partial_r\bigl(\phi_\varepsilon(t';V)^2\bigr)\diff t'
 =\tfrac12\bigl(e^{-\varepsilon^2t\partial_r^3/12}V-\phi_\varepsilon(t;V)\bigr),
\]
 which is the second derivative of the left side by Duhamel's formula for \eqref{kdv}, written as $\partial_t\phi+\frac{\varepsilon^2}{12}\partial_r^3\phi=\frac14\partial_r(\phi^2)$.

Next we prove \eqref{C:eq:mean}. Since the inner integral in \eqref{C:eq:duhamel} is bounded and $\|\phi_\varepsilon(t';\lambda V)\|_2=\lvert\lambda\rvert\,\|V\|_2$ for $\lambda\in\R$, the identity just proved, for the data $\lambda V$, shows that $F_\varepsilon(t,r;\lambda V)$ differs from $\lambda$ times the right side of \eqref{C:eq:mean} by at most a constant times $\lambda^2$. So its derivative in $\lambda$ at $\lambda=0$ is the right side of \eqref{C:eq:mean}. On the other hand, $F_\varepsilon(t,r;\lambda V)=-\varepsilon^2\log\E\exp\{-\lambda\,\varepsilon^{-2}\langle V_{t,r},\rho_\varepsilon\rangle\}$, and this expectation is finite for every real $\lambda$, by Proposition~\ref{C:prop:representation}. So the derivative at $\lambda=0$ is also $\E\langle V_{t,r},\rho_\varepsilon\rangle$.
\end{proof}

For $V\in\Sexp$, and for bounded measurable $V$ with compact support, let
\begin{equation}\label{C:eq:centred}
 \bar F_\varepsilon(t,r;V)=F_\varepsilon(t,r;V)-\E\langle V_{t,r},\rho_\varepsilon\rangle
 =-\varepsilon^2\log\E\exp\bigl\{-\varepsilon^{-2}\bigl(\langle V_{t,r},\rho_\varepsilon\rangle-\E\langle V_{t,r},\rho_\varepsilon\rangle\bigr)\bigr\}.
\end{equation}
For bounded $V$ with compact support the expectations are finite by Lemma~\ref{lem:weighted}, because $V_{t,r}$ vanishes outside a set $\{z\ge y^2/t-C_0\}$. Since $\langle V_{t,r},\rho_\varepsilon\rangle$ is linear in $V$, the function $V\mapsto\bar F_\varepsilon(t,r;V)$ is concave, by H\"older's inequality, and it is nonpositive, by Jensen's inequality. For $V\in\Sexp$, \eqref{C:eq:duhamel} and the conservation of the norm in $L^2(\R)$ give
\begin{equation}\label{C:eq:quadratic}
 -\frac{c_{\rm Ai}\,t}8\,\|V\|_2^2\le\bar F_\varepsilon(t,r;V)\le0,\qquad c_{\rm Ai}=\sup_{x\in\R}\Bigl\lvert\int_x^\infty\Ai(w)\diff w\Bigr\rvert.
\end{equation}

\begin{proposition}\label{C:prop:lipschitz}
Let $t>0$ and $r\in\R$. The function $V\mapsto\bar F_\varepsilon(t,r;V)$ on $\Sexp$ extends continuously to the real functions in $L^2(\R)$. The extension satisfies \eqref{C:eq:quadratic} and
\begin{equation}\label{C:eq:lipschitz}
 \bigl\lvert\bar F_\varepsilon(t,r;V)-\bar F_\varepsilon(t,r;\tilde V)\bigr\rvert\le\frac{c_{\rm Ai}\,t}4\bigl(\|V\|_2+\|\tilde V\|_2\bigr)\|V-\tilde V\|_2
\end{equation}
for all real $V,\tilde V\in L^2(\R)$, and for bounded measurable $V$ with compact support it is given by \eqref{C:eq:centred}. So \eqref{C:eq:lipschitz} holds, with $\bar F_\varepsilon$ as in \eqref{C:eq:centred}, when each of $V$ and $\tilde V$ is in $\Sexp$ or is bounded and measurable with compact support.
\end{proposition}

\begin{proof}
We first prove \eqref{C:eq:lipschitz} for $V,\tilde V\in\Sexp$. Let $g\in\Sexp$ be nonzero, and let $e\in\Sexp$ with $\|e\|_2=1$. For $\lvert\lambda\rvert\le\|g\|_2$ we have $\|g+\lambda e\|_2\le2\|g\|_2$, so by \eqref{C:eq:quadratic} the concave function $\lambda\mapsto\bar F_\varepsilon(t,r;g+\lambda e)$ takes values between $-\frac12c_{\rm Ai}t\|g\|_2^2$ and $0$ on this interval, and its one-sided derivatives at $\lambda=0$ are at most $\frac12c_{\rm Ai}t\|g\|_2$ in absolute value. At the point $g=(1-\theta)\tilde V+\theta V$ of the segment from $\tilde V$ to $V$ we have $\|g\|_2\le(1-\theta)\|\tilde V\|_2+\theta\|V\|_2$, and integrating over $0\le\theta\le1$ gives \eqref{C:eq:lipschitz}. Since $\Sexp$ is dense in $L^2(\R)$, $\bar F_\varepsilon(t,r;\cdot)$ extends continuously to $L^2(\R)$, and \eqref{C:eq:quadratic} and \eqref{C:eq:lipschitz} hold for the extension.

It remains to show that the extension is given by \eqref{C:eq:centred} for bounded measurable $V$ that vanish outside an interval $[s_-,s_+]$. For bounded measurable $g$ that vanish outside $[s_--1,s_++1]$,
\begin{equation}\label{C:eq:mean-bound}
 \E\bigl\langle\lvert g\rvert_{t,r},\rho_\varepsilon\bigr\rangle\le\frac t2\exp\Bigl\{\frac{\varepsilon^2}{12t^2}+\frac{s_++1-r}t\Bigr\}\|g\|_1,
\end{equation}
where $\lvert g\rvert_{t,r}(y,z)=\lvert g(r+y^2/t-z)\rvert$. Indeed, let $D=\lvert g\rvert_{t,r}$. By Jensen's inequality and \eqref{weighted}\ with $s=1$, for every $\kappa>0$,
\[
 \E\langle D,\rho_\varepsilon\rangle\le\frac{\varepsilon^2}\kappa\log\E\exp\bigl\{\kappa\,\varepsilon^{-2}\langle D,\rho_\varepsilon\rangle\bigr\}
 \le\frac1{\sqrt{4\pi}}\exp\Bigl\{\kappa\|g\|_\infty+\frac{\varepsilon^2}{12t^2}\Bigr\}\int_{\R^2}e^{-z/t}D\,\diff y\,\diff z.
\]
Letting $\kappa\downarrow0$, and substituting $u=r+y^2/t-z$ in the integral, gives \eqref{C:eq:mean-bound}.

Choose $V_n\in C_c^\infty(\R)$ that vanish outside $[s_--1,s_++1]$, with $\lvert V_n\rvert\le\|V\|_\infty$ and $V_n\to V$ in $L^2(\R)$. By \eqref{C:eq:mean-bound} for $g=V_n-V$, the variables $\langle(V_n)_{t,r},\rho_\varepsilon\rangle$ converge in mean to $\langle V_{t,r},\rho_\varepsilon\rangle$. The variables $\exp\{-\varepsilon^{-2}\langle(V_n)_{t,r},\rho_\varepsilon\rangle\}$ are bounded by one variable that has moments of every order, by \eqref{weighted}, so their expectations converge too. Hence $\bar F_\varepsilon(t,r;V_n)$ converges to the right side of \eqref{C:eq:centred} for $V$. It also converges to the extension at $V$.
\end{proof}

The mean $\E\langle V_{t,r},\rho_\varepsilon\rangle$ is close to $\frac12\partial_r^{-2}V(r)$, its limit as $\varepsilon\to0$.

\begin{lemma}\label{C:lem:mean}
Let $t>0$. For $V\in\Sexp$, and for bounded measurable $V$ with compact support,
\begin{equation}\label{C:eq:mean-initial}
 \sup_{r\in\R}\Bigl\lvert\E\langle V_{t,r},\rho_\varepsilon\rangle-\tfrac12\,\partial_r^{-2}V(r)\Bigr\rvert\le\frac{\varepsilon\sqrt t}{12}\,\|V\|_2.
\end{equation}
\end{lemma}

\begin{proof}
Let $V\in\Sexp$. By \eqref{C:eq:mean}, the left side of \eqref{C:eq:mean-initial} is the supremum of $\lvert\frac12\partial_r^{-2}g\rvert$, where $g=e^{-\varepsilon^2t\partial_r^3/12}V-V$. With $\hat V(\xi)=\int e^{-ir\xi}V(r)\diff r$, the operator $e^{-\varepsilon^2t\partial_r^3/12}$ is the Fourier multiplier $e^{i\varepsilon^2t\xi^3/12}$. So $\hat g(\xi)=(e^{i\varepsilon^2t\xi^3/12}-1)\hat V(\xi)$, which vanishes to third order at $\xi=0$, and $\frac12\partial_r^{-2}g$ has the Fourier transform $m\hat V$, where
\[
 m(\xi)=-\frac{e^{i\varepsilon^2t\xi^3/12}-1}{2\xi^2},\qquad
 \|m\|_2^2=\frac{\varepsilon^2t}{48}\int_\R\frac{\lvert e^{iu^3}-1\rvert^2}{u^4}\diff u=\frac{\pi\varepsilon^2t}{72};
\]
the last integral is $\frac43\int_0^\infty v^{-2}(1-\cos v)\diff v=\frac{2\pi}3$, by the substitution $v=u^3$. By Fourier inversion, the Cauchy--Schwarz inequality and Plancherel's identity, $\|\frac12\partial_r^{-2}g\|_\infty\le(2\pi)^{-1}\|m\|_2\|\hat V\|_2=\frac{\varepsilon\sqrt t}{12}\|V\|_2$.

For bounded measurable $V$ with compact support, let $V_n$ be as in the proof of Proposition~\ref{C:prop:lipschitz}. As $n\to\infty$, $\E\langle(V_n)_{t,r},\rho_\varepsilon\rangle\to\E\langle V_{t,r},\rho_\varepsilon\rangle$ by \eqref{C:eq:mean-bound}, and $\partial_r^{-2}V_n(r)\to\partial_r^{-2}V(r)$. So \eqref{C:eq:mean-initial} for $V_n$ gives \eqref{C:eq:mean-initial} for $V$.
\end{proof}

\begin{proposition}\label{C:prop:bounded-data}
Let $V,\tilde V\in L^\infty(\R)$ be real and vanish outside $[s_-,s_+]$, and let $F_\varepsilon(0,r;V)=\frac12\partial_r^{-2}V(r)$. Then, for $t\ge0$ and $r\in\R$,
\begin{equation}\label{C:eq:uncentred}
 \bigl\lvert F_\varepsilon(t,r;V)-F_\varepsilon(t,r;\tilde V)\bigr\rvert\le\Bigl[\tfrac12(s_+-r)_+(s_+-s_-)^{1/2}+\frac{\varepsilon\sqrt t}{12}+\frac{c_{\rm Ai}\,t}4\bigl(\|V\|_2+\|\tilde V\|_2\bigr)\Bigr]\|V-\tilde V\|_2
\end{equation}
and
\begin{equation}\label{C:eq:initial-uniform}
 \Bigl\lvert F_\varepsilon(t,r;V)-\tfrac12\,\partial_r^{-2}V(r)\Bigr\rvert\le\frac{\varepsilon\sqrt t}{12}\,\|V\|_2+\frac{c_{\rm Ai}\,t}8\,\|V\|_2^2.
\end{equation}
The function $F_\varepsilon(\cdot,\cdot\,;V)$ is continuous on $[0,\infty)\times\R$, and $\phi_\varepsilon(t;V)=2\partial_r^2F_\varepsilon(t,\cdot\,;V)$ in the sense of distributions on $\R$, for every $t\ge0$. With $\phi_\varepsilon=\phi_\varepsilon(\cdot\,;V)$ and $F_\varepsilon=F_\varepsilon(\cdot,\cdot\,;V)$,
\begin{equation}\label{C:eq:kdv-square}
 \phi_\varepsilon=2\partial_r^2F_\varepsilon\qquad\text{and}\qquad\phi_\varepsilon^2=8\partial_r\partial_tF_\varepsilon+\frac{2\varepsilon^2}3\partial_r^4F_\varepsilon
\end{equation}
in the sense of distributions on $(0,\infty)\times\R$.
\end{proposition}

\begin{proof}
At $t=0$ both sides of \eqref{C:eq:initial-uniform} vanish, and \eqref{C:eq:uncentred} holds because $\lvert\frac12\partial_r^{-2}(V-\tilde V)(r)\rvert\le\frac12(s_+-r)_+(s_+-s_-)^{1/2}\|V-\tilde V\|_2$, by the Cauchy--Schwarz inequality. Let $t>0$. By \eqref{C:eq:centred}, $F_\varepsilon(t,r;V)=\E\langle V_{t,r},\rho_\varepsilon\rangle+\bar F_\varepsilon(t,r;V)$. By Lemma~\ref{C:lem:mean} for $V-\tilde V$ and the bound at $t=0$, the means for $V$ and $\tilde V$ differ by at most the first two terms in the bracket of \eqref{C:eq:uncentred} times $\|V-\tilde V\|_2$, and by \eqref{C:eq:lipschitz} the functions $\bar F_\varepsilon$ differ by at most the third. In the same way, \eqref{C:eq:initial-uniform} follows from Lemma~\ref{C:lem:mean} and \eqref{C:eq:quadratic}.

Now let $V_n$ be as in the proof of Proposition~\ref{C:prop:lipschitz}. For each $n$, by \eqref{C:eq:representation} and Lemma~\ref{C:lem:decay}, $F_\varepsilon(\cdot,\cdot\,;V_n)$ is continuous on $[0,\infty)\times\R$ and $\phi_\varepsilon(t;V_n)=2\partial_r^2F_\varepsilon(t,\cdot\,;V_n)$ for $t\ge0$, and the second identity in \eqref{C:eq:kdv-square} for $V_n$ follows by applying $8\partial_r$ to \eqref{C:eq:F-equation}. As $n\to\infty$, $F_\varepsilon(\cdot,\cdot\,;V_n)\to F_\varepsilon(\cdot,\cdot\,;V)$ locally uniformly on $[0,\infty)\times\R$, by \eqref{C:eq:uncentred} for the interval $[s_--1,s_++1]$, and $\phi_\varepsilon(\cdot\,;V_n)\to\phi_\varepsilon(\cdot\,;V)$ in $C([0,T];L^2(\R))$ for every $T$, so that $\phi_\varepsilon(\cdot\,;V_n)^2\to\phi_\varepsilon(\cdot\,;V)^2$ in $L^1([0,T]\times\R)$. So these assertions hold for $V$.
\end{proof}

\section{The zero-dispersion limit of the Korteweg--de Vries equation}\label{C:app:kdv-limit}

This appendix proves Theorem~\ref{thm:kdv}. For bounded compactly supported data the density bounds in part~\textup{(ii)} and the range bounds in part~\textup{(iii)} are proved in Section~\ref{A:ss:regularity}.

We first take $V$ bounded with support in $[s_-,s_+]$. We write $\phi_\varepsilon(t)$, $F_\varepsilon(t,r)$ and $F_0(t,r)$ for $\phi_\varepsilon(t;V)$, $F_\varepsilon(t,r;V)$ and $F_0(t,r;V)$, with $F_\varepsilon(0,r)$ as in Proposition~\ref{C:prop:bounded-data}, and we set $F_0(0,r)=\frac12\partial_r^{-2}V(r)$.

\begin{proposition}\label{C:prop:kdv-free-energy}
For every $t\ge0$ the functions $F_\varepsilon(t,\cdot)$ and $F_0(t,\cdot)$ are continuously differentiable. As $\varepsilon\to0$, $F_\varepsilon\to F_0$ and $\partial_rF_\varepsilon\to\partial_rF_0$ uniformly on compact subsets of $[0,\infty)\times\R$.
\end{proposition}

\begin{proof}
\textit{The free energy.} Let $P\subset(0,\infty)\times\R$ be compact. The potentials $V_{t,r}$, $(t,r)\in P$, are bounded by $\|V\|_\infty$ and vanish outside one set $\{z\ge c_0y^2-C_0\}$. They depend continuously on $(t,r)$ in $L^1_{\rm loc}(\R^2)$, because translations are continuous in $L^1(\R)$, so they form a compact subset of $L^1_{\rm loc}(\R^2)$. So, as in the proof of Lemma~\ref{C:lem:uniform}, Theorem~\ref{thm:laplace-full}\ gives $F_\varepsilon\to F_0$ uniformly on $P$. Letting $\varepsilon\to0$ in \eqref{C:eq:initial-uniform} therefore gives
\[
 \Bigl\lvert F_0(t,r)-\tfrac12\,\partial_r^{-2}V(r)\Bigr\rvert\le\frac{c_{\rm Ai}\,t}8\,\|V\|_2^2,\qquad t\ge0,\ r\in\R,
\]
and with \eqref{C:eq:initial-uniform} again,
\[
 \sup_{r\in\R}\lvert F_\varepsilon(t,r)-F_0(t,r)\rvert\le\frac{\varepsilon\sqrt t}{12}\,\|V\|_2+\frac{c_{\rm Ai}\,t}4\,\|V\|_2^2,\qquad t\ge0.
\]
Since the right side tends to $0$ as $t$ and $\varepsilon$ tend to $0$, and $F_\varepsilon\to F_0$ uniformly on compact subsets of $(0,\infty)\times\R$, the convergence is uniform on compact subsets of $[0,\infty)\times\R$.

\textit{The derivative.} Let $t\ge0$. By Proposition~\ref{C:prop:bounded-data}, $F_\varepsilon(t,\cdot)$ is continuous, and its second derivative, in the sense of distributions, is $\frac12\phi_\varepsilon(t)$, a function in $L^2(\R)$ with norm $\frac12\|V\|_2$. So $F_\varepsilon(t,\cdot)$ is continuously differentiable, and by the Cauchy--Schwarz inequality $\lvert\partial_rF_\varepsilon(t,r')-\partial_rF_\varepsilon(t,r)\rvert\le\frac12\|V\|_2\,\lvert r'-r\rvert^{1/2}$. Averaging over $r'\in[r,r+h]$ gives
\begin{equation}\label{C:eq:quotient}
 \Bigl\lvert\frac{F_\varepsilon(t,r+h)-F_\varepsilon(t,r)}h-\partial_rF_\varepsilon(t,r)\Bigr\rvert\le\tfrac12\|V\|_2\sqrt h
\end{equation}
for all $\varepsilon>0$, $t\ge0$, $r\in\R$ and $h>0$. Let $K\subset[0,\infty)\times\R$ be compact. By \eqref{C:eq:quotient} for $\varepsilon$ and for $\varepsilon'$, and the convergence of $F_\varepsilon$,
\[
 \limsup_{\varepsilon,\varepsilon'\to0}\ \sup_K\,\lvert\partial_rF_\varepsilon-\partial_rF_{\varepsilon'}\rvert\le\|V\|_2\sqrt h
\]
for every $h>0$. So $\partial_rF_\varepsilon$ converges uniformly on $K$. Letting $\varepsilon\to0$ in the identity $F_\varepsilon(t,r+h)-F_\varepsilon(t,r)=\int_r^{r+h}\partial_rF_\varepsilon(t,u)\diff u$ shows that $F_0(t,\cdot)$ is continuously differentiable and that the limit is $\partial_rF_0$.
\end{proof}

\begin{proof}[Proof of Theorem~\ref{thm:kdv}]
\textit{Part \textup{(i)}.} Let $\psi\in C_c^\infty(\R)$ and $T<\infty$. By Propositions~\ref{C:prop:bounded-data} and~\ref{C:prop:kdv-free-energy},
\[
 \int_\R\phi_\varepsilon(t,r)\,\psi(r)\diff r=2\int_\R F_\varepsilon(t,r)\,\psi''(r)\diff r\longrightarrow2\int_\R F_0(t,r)\,\psi''(r)\diff r,
\]
uniformly for $t\in[0,T]$. The left side is at most $\|V\|_2\|\psi\|_2$ in absolute value. So, for every $t\ge0$, the distribution $2\partial_r^2F_0(t,\cdot)$ is a function in $L^2(\R)$ with norm at most $\|V\|_2$. This function is $\bar\phi(t)$, also at $t=0$, where $2\partial_r^2F_0(0,\cdot)=V$. For $g\in L^2(\R)$,
\[
 \Bigl\lvert\int_\R\bigl(\phi_\varepsilon(t)-\bar\phi(t)\bigr)\,g\,\diff r\Bigr\rvert\le\Bigl\lvert\int_\R\bigl(\phi_\varepsilon(t)-\bar\phi(t)\bigr)\,\psi\,\diff r\Bigr\rvert+2\|V\|_2\|g-\psi\|_2,
\]
and $C_c^\infty(\R)$ is dense in $L^2(\R)$. So $\phi_\varepsilon(t)\rightharpoonup\bar\phi(t)$ weakly in $L^2(\R)$, uniformly for $t\in[0,T]$ against each $g$.

\textit{Part \textup{(ii)}.} By Propositions~\ref{C:prop:bounded-data} and~\ref{C:prop:kdv-free-energy}, Lemma~\ref{C:lem:limits} applies on $(0,\infty)\times\R$ with $\mathsf L=8\partial_r\partial_t$, $\mathsf P=\frac23\partial_r^4$ and $F=F_0$, and the function $2\partial_r^2F_0$ of the lemma is $\bar\phi$, by part~\textup{(i)} and Fubini's theorem, since $F_0$ is continuous. So $\phi_\varepsilon^2\to8\partial_r\partial_tF_0$ vaguely, and $8\partial_r\partial_tF_0$ and $8\partial_r\partial_tF_0-\bar\phi^2$ are nonnegative measures. That these two measures have bounded densities, and part~\textup{(iii)}, are proved in Section~\ref{A:ss:regularity}.
\end{proof}

\subsection*{Proof for general \texorpdfstring{$L^2$}{L2} data}
Let $V\in L^2(\R)$ be real. Put $S_\varepsilon(t)=e^{-\varepsilon^2t\partial_r^3/12}$ and $H_\varepsilon=\bar F_\varepsilon$ as extended in Proposition~\ref{C:prop:lipschitz}, with $H_\varepsilon(0,r)=0$. For smooth compactly supported data, the convergence proved above and \eqref{C:eq:mean-initial} give
\[
 H_\varepsilon\longrightarrow H_0=F_0-\tfrac12\partial_r^{-2}V
 \quad\text{locally uniformly on }[0,\infty)\times\R .
\]
By \eqref{C:eq:lipschitz}, uniformly in $\varepsilon$ and on bounded time intervals, the change in $H_\varepsilon$ under $L^2$ approximation tends to zero. The same estimate holds for $H_0$ on the dense class by passage to the limit. Thus $H_0$ extends by continuity and the convergence holds for every real $V\in L^2(\R)$, even when the primitive of $V$ does not exist.

For smooth compactly supported data, \eqref{C:eq:mean} and \eqref{C:eq:kdv-square} give
\[
 \phi_\varepsilon=S_\varepsilon(t)V+2\partial_r^2H_\varepsilon,\qquad
 \phi_\varepsilon^2=8\partial_r\partial_tH_\varepsilon+
            \tfrac{2\varepsilon^2}{3}\partial_r^4H_\varepsilon .
\]
The mean cancels from the second identity by the linear Airy equation. At fixed $\varepsilon$ the $L^2$ flow is continuous into $C([0,T];L^2)$, so the squares converge under approximation in $C([0,T];L^1)$. Together with \eqref{C:eq:lipschitz} this extends both identities to $V$, the first distributionally in space at each time and the second in space-time for $t>0$.

Since $S_\varepsilon(t)V\to V$ in $L^2$ uniformly for $0\le t\le T$ by strong continuity, the first identity gives convergence against smooth compactly supported tests, uniformly in time. Conservation of the norm and density of these tests give weak $L^2$ convergence, uniform against each fixed test in $L^2$, to $V+2\partial_r^2H_0$. The second identity gives vague convergence to $8\partial_r\partial_tH_0$: the measures are positive and have mass at most $T\|V\|_2^2$ on the strip. Weak lower semicontinuity after multiplication by a compactly supported continuous weight gives a nonnegative defect.

If also $V\in L^\infty$, use $V_n=V\mathbf1_{[-n,n]}$. Its range lies between the essential bounds of $V$, since these enclose zero. The range inequalities pass to distributions at each time. In Lemma~\ref{A:lem:convex-pair} one may use the same $B>\|V\|_\infty$ for all $n$; the Hessians of $P,Q$ are independent of $s_+$ and uniformly bounded. Thus the mixed derivatives giving the square limits are bounded independently of $n$, since the centring term at dispersion zero is independent of time. This bound passes to the limit in distributions, giving bounded densities for both measures. This proves the bounded-density assertion for $L^2\cap L^\infty$.

\section{List of notation}\label{P:sec:lda-app-notation}\label{P:app:lda-list-notation}

{\small
\begin{longtable}{@{}>{\raggedright\arraybackslash}p{0.20\linewidth}>{\raggedright\arraybackslash}p{0.54\linewidth}>{\raggedright\arraybackslash}p{0.20\linewidth}@{}}
\toprule
Symbol & Meaning & Where defined\\ \midrule
\endfirsthead
\toprule
Symbol & Meaning & Where defined\\ \midrule
\endhead
\bottomrule
\endlastfoot
\multicolumn{3}{@{}l}{\emph{Coordinates and data}}\\[2pt]
$t$ & KP time & \eqref{KP}\\
$x$ & transverse variable & \eqref{KP}\\
$r$ & height & \eqref{KP}\\
$\varepsilon$ & dispersion parameter & \eqref{KP}\\
$V$ & initial datum of KP & \eqref{KP}\\
$\partial_r^{-1}$ & primitive vanishing at $+\infty$; applied to $\phi_\varepsilon-1$ for the upward step & \eqref{KP}\\
$\partial_r^{-2}$ & second primitive vanishing at $r=+\infty$ & Theorem~\ref{thm:kdv}\\
$y$ & coordinate along the Airy lines & Section~\ref{sec:intro}\\
$z$ & height in the Airy plane & \eqref{scaled}\\
$U$ & potential on the Airy plane & \eqref{free-energy}\\
$V$ & initial datum of KdV & \eqref{kdv}\\
$s$ & argument of the KdV datum & Section~\ref{sec:intro-kdv}\\
$m$ (Airy paths) & mass rank counted from the top & \eqref{sheet}\\
$I=[s_-,s_+]$ & interval containing the support of $V$ & Section~\ref{sec:intro-kdv}\\[4pt]
\multicolumn{3}{@{}l}{\emph{Airy lines and free energies}}\\[2pt]
$\Aib_i$ & stationary Airy line ensemble & Section~\ref{sec:intro}\\
$\Aib_i^\varepsilon$ & rescaled Airy lines & \eqref{scaled}\\
$\rho_\varepsilon$ & occupation measure of the rescaled lines & \eqref{scaled}\\
$V_{t,x,r}$ & potential of the KP datum at $(t,x,r)$ & \eqref{formula}\\
$V_{t,r}$ & potential of the KdV datum at $(t,r)$ & Section~\ref{sec:intro-kdv}\\
$F_\varepsilon(U)$ & free energy of a potential & \eqref{free-energy}\\
$F_0(U)$ & variational limit of $F_\varepsilon(U)$ & \eqref{F0}\\
$F_\varepsilon(t,x,r)$ & $F_\varepsilon(V_{t,x,r})$ & Section~\ref{sec:intro-kp}\\
$F_0(t,x,r)$ & $F_0(V_{t,x,r})$ & Section~\ref{sec:intro-kp}\\
$F_\varepsilon(t,r;V)$ & $F_\varepsilon(V_{t,r})$ & Section~\ref{sec:intro-kdv}\\
$F_0(t,r;V)$ & $F_0(V_{t,r})$ & Section~\ref{sec:intro-kdv}\\
$\phi_\varepsilon$ & solution of KP or KdV with dispersion $\varepsilon$ & \eqref{formula}, Section~\ref{sec:intro-kdv}\\
$\bar\phi$ & weak limit of $\phi_\varepsilon$ & \eqref{limits}\\
$\overline{\phi^2}$ & vague limit of $\phi_\varepsilon^2$ & \eqref{limits}\\
$\mathfrak D$ & KP defect measure $\overline{\phi^2}-\bar\phi^2\diff t\,\diff x\,\diff r$ & \eqref{defect}\\[4pt]
\multicolumn{3}{@{}l}{\emph{Density, current, action}}\\[2pt]
$\rho_*$ & equilibrium density & \eqref{rhostar}\\
$(\rho,j)$ & density and current & \eqref{continuity}\\
$g_t$ & pressure of a density $\rho$ at height $z$ & \eqref{pressure}\\
$\mathcal B_A$, $\mathcal B$ & action on $A\times\R$, on $\R^2$ & \eqref{BA}, \eqref{action}\\
pair of finite action & $(\rho,j)$ with \eqref{continuity} and $\mathcal B_A<\infty$ & Sections~\ref{sec:intro-ldp} and~\ref{ss:action}\\
$\nu_y$ & slices of a pair of finite action & Lemma~\ref{lem:pairs}\\
$\lE$ & logarithmic energy & \eqref{log-energy}\\
$I$ & rate function of the Airy lines at a fixed $y$ & \eqref{static-rate}\\
$I_{y_1,y_2}$ & action on a strip with the endpoint terms $\frac12I$, of a pair or of a measure & \eqref{strip-action}, Proposition~\ref{cor:strip}\\
$\Mp$ & positive locally finite measures, vague topology & Section~\ref{sec:intro-ldp}\\
$\fp$ & Legendre transform of $\frac{\pi^2}3\rho^3$ on $\rho\ge0$ & \eqref{fp}\\
$\Xi_{U,h}$ & dual variable of a multiplier $h$ & \eqref{fp}\\
$\mathcal P_U(h)$ & dual functional & \eqref{dual-def}\\[4pt]
\multicolumn{3}{@{}l}{\emph{Mass rank and controls}}\\[2pt]
$\sH$ & Hilbert transform: principal value first, then removal of the lower cutoff & \eqref{hilbert-improper}\\
$q_*(m)$, $q(y,m)$ & quantile function of $\rho_*$; quantile function of a solution or of a pair of finite action & Section~\ref{ss:controlled}, Lemma~\ref{prop:quantile}\\
$q_\nu$ & quantile function of a measure & Section~\ref{ss:controlled}\\
$\rho_\varepsilon(y,\diff z)$, $q_\varepsilon(y,m)$ & empirical measure at $y$ and its decreasing quantile & Sections~\ref{sec:intro-ldp}, \ref{sec:intro-derivation}\\
$Z^\varepsilon$, $\nu^\varepsilon_y$ & controlled lines, and their measure at $y$ & \eqref{controlled-lines}, Section~\ref{ss:hydro}\\
$B_i$, $\hat B_i$ & Brownian motions of the Airy lines, as $y$ increases and as $y$ decreases & \eqref{W}, \eqref{What}\\
$\tilde\xi(y,m)$ & noise of the mass-rank equation & \eqref{sheet}\\
$b_i$ & drift at rank $i$ in a configuration & \eqref{P:eq:lda-height-drift}\\
$b_\varepsilon$ & drift at a line of the empirical measure & \eqref{W}\\
$b$ & drift of a density $\rho$ & Section~\ref{ss:controlled}\\
$u$, $\frac14\|u\|^2$ & control and its cost & Section~\ref{ss:controlled}\\
$\hat b_\nu(\varphi)$ & symmetrized drift functional including the diagonal & \eqref{force}\\
$\Pi_\varepsilon$, $J$ & trajectory measure of the Airy lines or of the controlled lines on a strip, and the rate function of Theorem~\ref{thm:traj} & Section~\ref{ss:hydro}, \eqref{J}\\
compactly perturbed pair & pair equal to $(\rho_*,0)$ off a rectangle & Lemma~\ref{P:lem:lda-localization}\\[4pt]
\multicolumn{3}{@{}l}{\emph{KdV and spectral objects}}\\[2pt]
KdV & Korteweg--de Vries equation & \eqref{kdv}\\
$\Sexp$ &  real Schwartz functions whose derivatives, including order zero, decay exponentially at $+\infty$ at a common rate &  Section~\ref{A:ss:np}, Appendix~\ref{C:app:kdv}\\
$\bar F_\varepsilon$ & centred free energy for $V\in\Sexp$ or bounded compactly supported $V$ & \eqref{C:eq:centred}\\
$H_\varepsilon$ & continuous extension of $\bar F_\varepsilon$ to $L^2$ data & Proposition~\ref{C:prop:lipschitz}\\
$H_0$ & continuous extension of $F_0-\tfrac12\partial_r^{-2}V$ to $L^2$ data & Theorem~\ref{thm:kdv}, Appendix~\ref{C:app:kdv-limit}\\
$c_{\rm Ai}$ & $\sup_x\bigl\lvert\int_x^\infty\Ai\bigr\rvert$ & \eqref{C:eq:quadratic}\\
$F_\varepsilon(t,\zeta)$, $F(t,\zeta)$ & free energies of the parabolic shock & \eqref{B:sh:U}\\
$\zeta$ (parabolic shock) & reduced coordinate & Section~\ref{sec:intro-shock}\\

$L(t),R(t)$ & edges of the region of positive defect & \eqref{edges}\\
$e_1<e_2<e_3$; $\gamma_1,\gamma_2$ & spectral parameters and gap moments & Proposition~\ref{B:prop:triple}, \eqref{B:sh:gap-measure}\\
$\xi$ & classical momentum conjugate to $s$, with $E=\xi^2+V(s)$ & Section~\ref{sec:intro-kdv}\\
$k$, $\lambda$ &  positive spectral parameters, with $E=-k^2$ in the original energy coordinate and $E=B-k^2$ in the shifted coordinate &  Sections~\ref{sec:intro-kdv}, \ref{A:ss:signed}, Appendix~\ref{A:app:energy}\\
$\sigma_V^E$ & measure in position per unit energy $E$ & \eqref{sigma-energy}\\
$\sigma_V$ & measure of the states of $V$, with $k$-marginal $\bar\sigma_V$ & \eqref{sigma}\\
$\theta_V^0$ & initial phase & \eqref{phase}\\
$G$ & logarithmic kernel & Section~\ref{sec:intro-kdv}\\
$\lE_G$ & energy with kernel $G$ & Appendix~\ref{A:app:energy}\\
$\eta$ & population of states, $0\le \eta\le\sigma_V$ & Definition~\ref{def:spectral-population}\\
$n$ & occupation fraction of a population & Definition~\ref{def:spectral-population}\\
$\bar\eta$ & $k$-marginal of $\eta$ & Section~\ref{A:ss:np}\\
$\Jspec$ & spectral value for nonpositive data & \eqref{Jspec}\\
$\cL_{t,r}(\eta)$ &  spectral objective of the population $\eta$ & \eqref{Jspec}\\
$d_v$ & $k$-density of the states per unit length of a constant well & \eqref{A:slice}\\
$m$ & number of wells & Section~\ref{A:ss:np}\\
$I_j$ & wells & Section~\ref{A:ss:np}\\
$c_j$ & minimum point of $V$ on $I_j$ & Section~\ref{A:ss:np}\\
$\sigma_j$ & $k$-density of the states of well $j$ & Section~\ref{A:ss:np}\\
$\theta_V^0(k,c_j)$ & initial phase of well $j$ & \eqref{A:wells}\\
$\eta_j$ & population of well $j$, a density in $k$ & \eqref{A:wells}\\

$\tau$ & tau function of a multisoliton & \eqref{tau}\\
$\tau_\varepsilon$ & multisoliton tau functions with $\varepsilon^2\log\tau_\varepsilon\to\Jspec$ & Theorem~\ref{A:thm:multisoliton}\\
$V_\varepsilon$ & initial profile of $\tau_\varepsilon$ & Theorem~\ref{A:thm:multisoliton}\\[4pt]
\multicolumn{3}{@{}l}{\emph{Signed data}}\\[2pt]
$B$ & reference height, $V\le B$ & Theorem~\ref{thm:signed}\\
$-B\chi_R$ & plateau of depth $B$ & Theorem~\ref{thm:signed}\\
$\cJ_R$ & supremum in \eqref{A:cJ} subject to \eqref{A:bounds} & Section~\ref{A:ss:signed}\\
$c_R$ & density per unit energy of the reference population & Appendix~\ref{A:app:energy}\\
$E$, $E'$ & energies, $E<B$ & Section~\ref{A:ss:signed}\\
$\beta_V$ & barrier integral from $s$ to $s_+$ &  \hyperlink{spectral-barrier-definition}{Section~\ref*{A:ss:signed}}\\
$\Gamma_V$ & barrier integral between the turning points of a positive bump & \eqref{A:beta}\\
$m_V$ & density in $E$ of the states of $V$ in $I$ & \eqref{A:N}\\
$\Psi_E$ & filling cost & \eqref{A:cost}\\
$N_E(b)$ & density in $E$ of the states of $V$ in $I$ with cost at most $b$ & \eqref{A:N}\\
$G_B(E,E')$ & logarithmic kernel $\log\frac{(\sqrt{B-E}+\sqrt{B-E'})^2}{|E-E'|}$ for $E,E'<B$ & Section~\ref{A:ss:signed}\\
$\lE_B$ & energy with kernel $G_B$ & \eqref{A:energy-B}\\
$\omega_{t,r}$ & linear phase at negative energy & \eqref{A:free}\\
$p^0_{t,r}$ & relative density of the datum $V=0$ & \eqref{A:free}\\
$p(E)$ & relative density of a population & Definition~\ref{def:relative-density}\\
$\cD$ & admissible densities $p$ in the limiting problem & \eqref{A:admissible-density}\\
$\Phi_{t,r}(p)$ & functional whose supremum over $\cD$ is $\cJ(t,r;V)$ & \eqref{A:Phi}\\
$\cJ$ & spectral value for data of both signs & \eqref{A:cJ}\\

 &  & \\
$s_m$ & maximum point of a bump & Section~\ref{A:ss:venakides}\\
$s_1(E)$, $s_2(E)$ & solutions of $V(s)=E$ & Section~\ref{A:ss:venakides}\\
 &  & \\
$\alpha_{\rm V}$ & Venakides' phase & \eqref{A:ven-phase}\\

$\mathcal Q_{\rm V}$ & Venakides' objective & \eqref{A:ven-objective}\\
$M_{\rm V}$ & Venakides' value & \eqref{A:ven-value}\\
\end{longtable}
}

\section*{Tool and computational resource disclosure}
\addcontentsline{toc}{section}{Tool and computational resource disclosure}
OpenAI's ChatGPT and Anthropic's Claude were used extensively in preparing this manuscript. The authors sketched the Airy large deviation principle and its proof and had the AI check details. AI was used heavily in comparing the Airy large deviation variational formula with the earlier formulas of Lax--Levermore--Venakides, and for the computation of the parabolic step example. On finding that Ablowitz, Cole and Rumanov \cite{AblowitzColeRumanov} had obtained a different formula for the right edge, the AI initially suggested that our formula was incorrect.

ChatGPT subsequently performed two independent numerical checks of the parabolic step example: a direct numerical solution of the cylindrical Korteweg--de Vries equation and a numerical optimization of the dual variational problem. The direct numerical solution used neither formula for the right edge. The numerical optimization used no information about the proposed minimizer.

Python scripts and \LaTeX{} tools were used to assemble and typeset the document. Responsibility for the correctness and adequacy of the mathematical arguments, and for the accuracy and completeness of the references and attribution, remains entirely with the authors.

\phantomsection

\bigskip
{\footnotesize
(J.~Quastel) \textsc{Department of Mathematics, University of Toronto, 40 St.~George Street, Toronto, Ontario M5S 2E4, Canada}\par\nopagebreak
\textit{Email address}: \href{mailto:jeremy.quastel@utoronto.ca}{\texttt{jeremy.quastel@utoronto.ca}}\par
\bigskip
(C.~A.~Rodriguez) \textsc{Department of Mathematics, University of Michigan, 2074 East Hall, 530 Church Street, Ann Arbor, MI 48109-1043, USA}\par\nopagebreak
\textit{Email address}: \href{mailto:rodrigca@umich.edu}{\texttt{rodrigca@umich.edu}}\par}

\end{document}